\documentclass[a4paper,11pt,pdftex]{article}

\usepackage{amsmath,amssymb,amsthm,mathrsfs}
\DeclareFontFamily{U}{rsfs}{\skewchar\font127}
\DeclareFontShape{U}{rsfs}{m}{n}{<-6.5>rsfs5 <6.5-8>rsfs7 <8->rsfs10}{}
\usepackage{enumerate}
\usepackage[inline]{enumitem}
\setlist[enumerate,1]{label={\normalfont(\roman*)},ref={(\roman*)}}
\IfFileExists{newtxtext.sty}{%
	\IfFileExists{newtxmath.sty}{\usepackage{newtxtext,newtxmath}}{\usepackage{txfonts}}%
}{\usepackage{txfonts}}
\usepackage{microtype}
\usepackage{cite}
\usepackage[
draft=false,
setpagesize=false,
pdfstartview=FitH,
colorlinks=true,
linkcolor=blue,
citecolor=magenta,
pagebackref=true,
bookmarks=true,
pdfusetitle
]{hyperref}
\usepackage[truedimen,margin=15truemm,bottom=20truemm]{geometry}
\usepackage{authblk}

\newcommand{\R}{\mathbb R}
\newcommand{\dd}{\mathrm d}
\newcommand{\dist}{\operatorname{dist}}

\ifdefined\pdfgentounicode
\IfFileExists{glyphtounicode.tex}{\input{glyphtounicode.tex}\pdfgentounicode=1}{}
\fi
\newcommand{\Om}{\Omega}
\newcommand{\bd}{\partial\Omega}
\newcommand{\dx}{\,\dd x}
\newcommand{\II}{\mathrm{II}}
\newcommand{\tr}{\operatorname{tr}}
\newcommand{\HS}{\nabla^2}
\newcommand{\norm}[1]{\lVert #1\rVert}
\numberwithin{equation}{section}
\allowdisplaybreaks[2]
\hypersetup{pdftitle={A complete resolution of the critical Lin--Ni conjecture},
	pdfauthor={Haidong Yang and Xu Zhang}}

\theoremstyle{definition}
\newtheorem{definition}{Definition}[section]
\theoremstyle{plain}
\newtheorem{theorem}[definition]{Theorem}
\newtheorem{lemma}[definition]{Lemma}
\newtheorem{proposition}[definition]{Proposition}
\newtheorem{corollary}[definition]{Corollary}
\theoremstyle{remark}

\title{\bfseries On the critical Lin--Ni conjecture}

\author[a]{Haidong Yang\thanks{hdyang@csu.edu.cn, hdyang\_math@163.com}}
\author[a]{Xu Zhang\thanks{zhangxu0725@csu.edu.cn, darkblue1121@163.com}}
\affil[a]{\footnotesize School of Mathematics and Statistics, HNP-LAMA,
	Central South University, Changsha 410083, P. R. China}
\date{}

\begin{document}
	\maketitle
	
	\noindent\hfill\begin{minipage}{16.5cm}
		\small
		\textbf{Abstract.}
		Let $\Omega\subset\R^n$ be a smooth bounded connected domain
		with $n\ge3$. The critical Lin--Ni conjecture asserts that
		every positive solution of
		\[
		\begin{cases}
			-\Delta u+\mu u=u^{(n+2)/(n-2)} & \text{in }\Omega,\\
			\partial_\nu u=0 & \text{on }\partial\Omega
		\end{cases}
		\]
		is constant for all sufficiently small $\mu>0$.
		In this paper, we prove that, for $n=3$, the conjecture holds
		if and only if $\min_{\partial\Omega}H\ge0$, where $H$ denotes
		the mean curvature of $\partial\Omega$ with respect to the
		outward unit normal.
		For $n\ge7$, we construct, for every fixed $\mu>0$,
		nonconstant positive solutions with arbitrarily large energy.
		Consequently, the conjecture fails on every such domain
		in dimensions $n\ge7$.
		Together with the results of Wei, Xu and Yang~\cite{WXY}
		in dimensions four and six and of Rey and Wei~\cite{RW}
		in dimension five, our results completely resolve the
		critical Lin--Ni conjecture.
		
		
	\end{minipage}\hfill\null
	
	\section{Introduction}\label{sec:intro}
	
	The Lin--Ni conjecture arose from the study of steady states in the
	Keller--Segel model of chemotaxis. For logarithmic sensitivity,
	the cell density at a positive steady state is proportional to a
	power of the chemical concentration. As shown by Lin, Ni and
	Takagi~\cite{LNT}, after normalization the steady-state problem
	reduces to finding positive solutions of
	\[
	\begin{cases}
		-d\Delta v+v=v^p & \text{in }\Omega,\\
		\partial_\nu v=0 & \text{on }\partial\Omega,
	\end{cases}
	\]
	where $\Omega\subset\R^n$ is a smooth bounded connected domain,
	$n\ge3$, and $\nu$ is the outward unit normal to $\partial\Omega$.
	Here $p>1$, $v$ is the normalized chemical concentration and
	$d>0$ is the rescaled diffusion coefficient of the chemical.
	The constant solution $v\equiv1$ corresponds to a spatially
	homogeneous steady state. Lin and Ni~\cite{LN} conjectured that,
	for each fixed $p>1$, this is the only positive solution for all
	sufficiently large $d$. Lin, Ni and Takagi~\cite{LNT} proved this
	assertion in the subcritical range $1<p<(n+2)/(n-2)$.
	For quantitative bounds on convex domains, see Dolbeault and
	Kowalczyk~\cite{DKow}.
	
	At the critical Sobolev exponent, the change of variables
	$\mu=d^{-1}$ and $u=\mu^{(n-2)/4}v$ leads to
	\begin{equation}\label{eq:main}
		\begin{cases}
			-\Delta u+\mu u=u^p  & \text{in }\Omega,\\
			\partial_\nu u=0 & \text{on }\partial\Omega,
		\end{cases}
		\qquad \mu>0,\qquad p=\dfrac{n+2}{n-2}.
	\end{equation}
	We write $2^*=p+1=2n/(n-2)$.
	For related results on the concentration of solutions of
	\eqref{eq:main} as $\mu$ tends to a positive limit or to
	infinity, see~\cite{DPMRW,GL,LWW,NPT,Rey}.
	In this paper, we study the \emph{critical Lin--Ni conjecture},
	which asserts that, for all sufficiently small $\mu>0$,
	the only positive solution of \eqref{eq:main} is the constant
	solution $u\equiv\mu^{(n-2)/4}$.
	Adimurthi and Yadava~\cite{AY93} proved that, in every dimension
	$n\ge3$, the constant solution is the unique least-energy solution
	of \eqref{eq:main} for all sufficiently small $\mu>0$.
	
	The dependence of the conjecture on the dimension was first
	observed in the study of radial solutions on balls.
	Adimurthi and Yadava~\cite{AY91,AY97} and Budd, Knaap and
	Peletier~\cite{BKP} showed that, for all sufficiently small
	$\mu>0$, every radial solution of \eqref{eq:main} is constant
	if $n=3$ or $n\ge7$, whereas nonconstant radial solutions
	exist if $n=4,5,6$.
	In dimensions $n=4,5,6$, the conjecture was subsequently
	disproved on arbitrary smooth bounded domains.
	In dimension five, Rey and Wei~\cite{RW} proved that,
	for each integer $k\ge1$, there exists $\mu_k>0$ such that
	for every $0<\mu<\mu_k$, problem \eqref{eq:main} admits a
	solution $u_\mu$ concentrating at exactly $k$ interior points
	of $\Omega$ as $\mu\to0^+$.
	In dimensions four and six, Wei, Xu and Yang~\cite{WXY}
	constructed solutions concentrating at a single interior
	point of $\Omega$ as $\mu\to0^+$.
	
	For $n=3$ or $n\ge7$, the geometry of the boundary plays
	an important role in the concentration of solutions of
	\eqref{eq:main}. Let $H$ denote the mean curvature of
	$\partial\Omega$ with respect to the outward unit normal $\nu$,
	normalized so that the unit sphere has mean curvature one.
	Druet, Robert and Wei~\cite{DRW} proved that, as $\mu\to0^+$,
	a family of solutions $u_\mu$ of \eqref{eq:main} satisfying
	$\int_\Omega u_\mu^{2^*}\dx\le M$ for some $M>0$
	can concentrate only at points $P\in\partial\Omega$
	with $H(P)\le0$.
	As a consequence, if $H>0$ on $\partial\Omega$, then for
	every $M>0$ there exists $\mu_0=\mu_0(\Omega,M)>0$ such that
	every solution $u$ of \eqref{eq:main} satisfying
	$\int_\Omega u^{2^*}\dx\le M$ is constant for $0<\mu<\mu_0$.
	
	In dimension three, Zhu~\cite{Zhu} proved by blow-up analysis
	that the conjecture holds on convex domains without any
	restriction on the energy. Wei and Xu~\cite{WX} later gave
	a direct proof of this result by integration by parts.
	On the other hand, Wang, Wei and Yan~\cite{WWYneg} proved
	that, for $n\ge3$ and every fixed $\mu>0$, problem
	\eqref{eq:main} admits infinitely many positive solutions
	with arbitrarily large energy on a class of symmetric
	nonconvex domains. A key geometric assumption in their
	construction is that $H$ is negative along a circle
	on $\partial\Omega$.
	Since convexity implies that $H\ge0$ on $\partial\Omega$,
	these results naturally lead to the following question.
	
	\medskip
	\noindent\textbf{Question 1.} \emph{In dimension three, what geometric
		property of $\partial\Omega$ determines whether the critical
		Lin--Ni conjecture holds? Is it the nonnegativity of the mean
		curvature $H$?}
	\medskip
	
	Our first theorem answers \textbf{Question 1}.
	For $\Lambda>0$ and $Q\in\R^n$, let
	\begin{equation}\label{eq:bubble}
		U_{\Lambda,Q}(x)=\alpha_n
		\left(\frac{\Lambda}{\Lambda^2+|x-Q|^2}\right)^{(n-2)/2},
		\qquad \alpha_n=[n(n-2)]^{(n-2)/4},
	\end{equation}
	be the standard Talenti bubble, which solves
	$-\Delta U=U^{(n+2)/(n-2)}$ in $\R^n$.
	For $n=3$, we write $U_\delta=U_{\delta,0}$ for $\delta>0$.
	
	\begin{theorem}\label{thm:existence}
		Let $\Omega\subset\R^3$ be a smooth bounded connected domain.
		There exists $\mu_0=\mu_0(\Omega)>0$ such that, for every
		$0<\mu<\mu_0$, problem \eqref{eq:main} admits a nonconstant
		positive solution if and only if
		\[
		\min_{\partial\Omega}H<0.
		\]
		If this minimum is negative, one can choose a solution $u_\mu$,
		a point $P_\mu\in\partial\Omega$ and a scale $\delta_\mu>0$ such
		that, as $\mu\to0^+$,
		\begin{equation}\label{eq:exist-profile}
			\norm{u_\mu-U_{\delta_\mu}(\,\cdot-P_\mu)}_{H^1(\Omega)}\to0,
			\qquad H(P_\mu)=\min_{\partial\Omega}H+O(\mu),\qquad
			\log\frac1{\delta_\mu}
			=\frac{4\pi}{\mu|\Omega|\,|\min_{\partial\Omega}H|}+O(1).
		\end{equation}
	\end{theorem}
	
	Theorem~\ref{thm:existence} extends the uniqueness result of
	Zhu~\cite{Zhu}, later reproved by Wei and Xu~\cite{WX}, from
	convex domains to domains with nonnegative boundary mean curvature.
	It also improves the result of Druet, Robert and Wei~\cite{DRW}
	in dimension three by removing the energy bound and weakening
	the assumption $H>0$ to $H\ge0$.
	Conversely, if $H$ is negative somewhere on $\partial\Omega$,
	nonconstant positive solutions exist for all sufficiently small
	$\mu>0$, without any symmetry assumption on $\Omega$.
	This characterization also holds on compact connected
	three-dimensional Riemannian manifolds with smooth nonempty
	boundary, as shown in our recent result~\cite{YZ}.
	
	In dimensions $n\ge4$, the known existence results suggest that
	the critical Lin--Ni conjecture fails on every smooth bounded
	domain, regardless of the geometry of its boundary.
	This was proved by Rey and Wei~\cite{RW} in dimension five
	and by Wei, Xu and Yang~\cite{WXY} in dimensions four and six.
	On a class of symmetric domains including balls, Wang, Wei and
	Yan~\cite{WWYconv} obtained a stronger conclusion in every
	dimension $n\ge4$. They proved that, for every fixed $\mu>0$,
	problem \eqref{eq:main} admits infinitely many positive
	solutions with arbitrarily large energy.

	On the other hand, Druet, Robert and Wei~\cite{DRW} proved
	that if $n\ge7$ and $H>0$ on $\partial\Omega$, the conjecture
	holds under a uniform energy bound. More precisely, given
	any $M>0$, every positive solution of \eqref{eq:main} with
	energy at most $M$ is constant for all sufficiently small
	$\mu>0$, where the threshold depends on $M$ and $\Omega$.
	Their result suggests seeking positive solutions of arbitrarily large
	energy for each fixed $\mu>0$. However, in constructions based on
	Lyapunov--Schmidt reduction, one often determines the centers
	and scales of the bubbles by exploiting the symmetries of
	$\Omega$ or by perturbing a nondegenerate critical point
	of a limiting reduced functional. The two constructions of Wang, Wei and Yan \cite{WWYconv,WWYneg} illustrate how
	symmetry enters the choice of the approximate solution.
	For fixed $\mu>0$, they use the number $k$ of bubbles as a
	large parameter and obtain solutions whose energy tends to
	infinity as $k\to\infty$. In both cases they place $k$ bubbles
	of the same scale at the vertices of a regular polygon.
	Since rotation through $2\pi/k$ preserves
	$\Omega$ and takes each vertex to the next, the equations
	for all $k$ bubbles are equivalent up to rotation.
	Together with the reflection symmetries of $\Omega$, this
	reduces the problem to determining the common scale in the
	first case and the common scale and the radius of the circle
	in the second. The idea of allowing the number of peaks to grow can be
	traced back to Lin, Ni and Wei~\cite{LNW}, who constructed
	solutions of a singularly perturbed Neumann problem with an
	increasing number of interior peaks as the perturbation
	parameter tends to zero. Motivated in part by this work,
	Wei and Yan~\cite{WYSch} used the number of peaks itself
	as a large parameter for a fixed nonlinear Schr\"odinger
	equation. They also applied this idea to the prescribed
	scalar curvature problem on the sphere~\cite{WYcurv}. We refer to \cite{DMPP, SWY} for the application of this method. 
	
	To our knowledge, no previous work has used the number \(k\) of peaks as the large parameter in a Lyapunov–Schmidt reduction to construct high-energy positive solutions without additional assumptions on the domain or the potential, such as rotational symmetry, periodicity or prescribed asymptotic behavior at infinity. Without any symmetry assumption on $\Omega$, the main
	difficulty is to choose the bubble centers so as to obtain
	a balanced approximate solution.
	This leads to the following question.
	
	\medskip
	\noindent\textbf{Question 2.} \emph{Let $n\ge7$ and let $\Omega\subset\R^n$
		be an arbitrary smooth bounded connected domain. Can we construct high-energy positive
		solutions of \eqref{eq:main} for all sufficiently small $\mu>0$,
		thereby disproving the critical Lin--Ni conjecture on $\Omega$?}
	\medskip
	
	Our second theorem gives an affirmative answer to
	\textbf{Question 2}. In fact, we establish the existence of
	positive solutions with arbitrarily large energy for every
	fixed $\mu>0$.
	For $v\in H^1(\Omega)$, we set $v_+=\max\{v,0\}$ and define
	the energy functional
	\begin{equation}\label{eq:energy-functional}
		J_\mu(v)=\frac12\int_\Omega\bigl(|\nabla v|^2+\mu v^2\bigr)\dx
		-\frac1{2^*}\int_\Omega (v_+)^{2^*}\dx .
	\end{equation}

	\begin{theorem}\label{thm:main}
		Let $n\ge7$ and let $\Omega\subset\R^n$ be a smooth bounded connected
		domain. For every $\mu>0$, problem \eqref{eq:main} admits a sequence
		of nonconstant positive solutions $u_k$ such that
		$
		J_\mu(u_k)\to+\infty .
		$
		In particular, \eqref{eq:main} has infinitely many positive solutions.
	\end{theorem}
	
	Combining Theorems~\ref{thm:existence} and~\ref{thm:main}
	with the results of Rey and Wei~\cite{RW} in dimension five
	and Wei, Xu and Yang~\cite{WXY} in dimensions four and six,
	we obtain the following complete characterization of the domains
	for which the critical Lin--Ni conjecture holds.
	
	\medskip
	\noindent\textbf{Complete resolution of the critical Lin--Ni conjecture.}\enspace
	\begingroup\itshape
	Let $\Omega\subset\R^n$ be a smooth bounded connected domain, $n\ge3$.
	The critical Lin--Ni conjecture holds on $\Omega$ if and only if
	\[
	n=3\quad\text{and}\quad \min_{\partial\Omega}H\ge0.
	\]
	\par\endgroup
	\medskip
	
	We next outline the proof of our
	results.\\

	\pdfbookmark[2]{Proof in dimension three}{intro.three}
	\noindent\textbf{Outline of the proof of Theorem~\ref{thm:existence}.}\enspace
	We first consider the case $\min_{\partial\Omega}H<0$.
	An important consideration in the construction of approximate
	solutions is that every solution of \eqref{eq:main} satisfies
	$\mu\int_\Omega u\dx=\int_\Omega u^5\dx$.
	For $P\in\partial\Omega$, the Talenti bubble in \eqref{eq:bubble}
	can be written as
	\[
	U_{\delta,P}(x)
	=\delta^{-1/2}U_{1,0}\!\left(\frac{x-P}{\delta}\right)
	=3^{1/4}\left(\frac{\delta}{\delta^2+|x-P|^2}\right)^{1/2}.
	\]
	Here $\delta>0$ is the scaling parameter that determines the
	width of the peak. 
	Both $\int_\Omega U_{\delta,P}\dx$ and
	$\int_\Omega U_{\delta,P}^5\dx$ are of order $\sqrt\delta$,
	so varying the scale alone cannot compensate for the small
	factor $\mu$ on the left. We therefore add to the bubble a
	constant $b$ of order $\sqrt\delta/\mu$ to balance the two
	sides to leading order. For $\delta$ exponentially small in
	$1/\mu$, the Lyapunov--Schmidt reduction yields the following
	expansion of the reduced energy:
	\[
	F_\mu(\delta,P)=\frac{\sqrt3\,\pi^2}{8}
	-\frac{\pi\sqrt3}{2}\,H(P)\delta\log\frac1\delta
	-\frac{2\pi^2\sqrt3}{|\Omega|}\frac{\delta}{\mu}+O(\delta).
	\]
	The constant correction also plays a crucial role in
	determining the concentration scale. When $H(P)<0$, its
	negative contribution to the reduced energy competes with
	the positive contribution of the boundary curvature.
	This competition gives rise to the exponential scale in
	\eqref{eq:exist-profile}, while the dependence of the curvature
	term on $P$ favors concentration near the set of minima of $H$.
	We obtain the desired solution by finding an interior maximum
	of the reduced energy.
	
	We then assume that $H\ge0$ on $\partial\Omega$.
	For a positive solution $u$ of \eqref{eq:main}, setting
	$f=\log u$, we establish the identity
	\[
	\int_\Omega|T(f)|^2\dx
	+\int_{\partial\Omega}\II(\nabla f,\nabla f)\,\dd\sigma
	=\frac83\mu\int_\Omega|\nabla f|^2\dx,
	\]
	where $T(f)$ is the trace-free part of
	$\nabla^2 f-2\nabla f\otimes\nabla f$ and $\II$ is the second
	fundamental form of $\partial\Omega$.
	Unlike convexity, the assumption $H\ge0$ does not guarantee
	the nonnegativity of the boundary term. The key idea is to
	express the contribution of the trace-free part of $\II$
	as the flux of a vector field whose divergence exhibits
	a cancellation of the cubic terms in $\nabla f$.
	This allows us to obtain an $L^2$ bound of order $\sqrt\mu$
	for $T(f)$ without any a priori energy bound on $u$.
	Using the relation between $T(f)$ and the trace-free Hessian
	of $u^{-2}$ together with the embedding
	$H^2(\Omega)\hookrightarrow C^0(\overline\Omega)$ in dimension
	three, we obtain $\|u\|_\infty\le C\mu^{1/4}$.
	Uniqueness then follows from the Poincar\'e--Wirtinger
	inequality for sufficiently small $\mu>0$.
	
	\medskip
	\pdfbookmark[2]{Proof in dimensions seven and higher}{intro.high}
	\noindent\textbf{Outline of the proof of Theorem~\ref{thm:main}.}\enspace
	As we mentioned before, we aim to apply Lyapunov–Schmidt reduction to construct high-energy solutions for $n\ge7$. On a general
	domain, stationarity under variations of the common scale and
	the radius of the polygon need not imply stationarity under
	variations of each scale and center. We therefore carry out
	the reduction with all $(n+1)k$ parameters free and obtain
	estimates uniform in $k$.
	
	\medskip
	\noindent\hspace*{1em}\enspace
	\textit{Approximate solutions and the reduced energy.}\enspace
	To each bubble $U_i=U_{\Lambda_i,Q_i}$ we add its reflection
	across $\partial\Omega$, multiplied by a cutoff function equal
	to one near the boundary. The two normal derivatives cancel on
	$\partial\Omega$, so the sum $W$ of the resulting profiles
	satisfies the Neumann condition. Let $D=\sum_{i=1}^k\Lambda_i^2$
	and let $S$ denote the total interaction, including that of
	each bubble with its own reflection.
	For $D+S$ sufficiently small, independently of $k$, we solve
	the projected equation for a correction $\phi$ to $W$.
	This reduces the problem to finding critical points of
	$\mathcal I_k(\Lambda,Q)=J_\mu(W+\phi)$. Writing $E_0$ for the
	energy of a Talenti bubble in $\R^n$, we obtain
	\begin{equation}\label{eq:outline}
		E:=\mathcal I_k(\Lambda,Q)-kE_0=A\mu D-BS+\mathcal R,\qquad
		|\mathcal R|\le C_\mu(D+S)^{1+\kappa},
	\end{equation}
	where $A,B,\kappa>0$ are independent of $k$.
	
	\medskip
	\noindent\hspace*{1em}\enspace
	\textit{Variations of the scales and centers.}\enspace
	When $A\mu D$ and $BS$ in \eqref{eq:outline} are nearly equal,
	a natural way to increase $E$ is to decrease $BS$ faster than
	$A\mu D$. Suppose first that the scales are small compared
	with the distances between the centers and their distances
	from the boundary. Multiplying all scales by $s$ then changes
	the leading part of $E$ to approximately
	\[
	A\mu s^2D-Bs^{n-2}S.
	\]
	Since $n-2>2$, this expression increases as $s$ decreases
	slightly from one.
	
	Small interactions, however, do not imply that the centers
	are well separated. Two bubbles with the same center can
	interact weakly if their scales are very different. Their
	direct interaction depends only on the ratio of the scales,
	so a common dilation leaves it unchanged. To reduce it, we
	shrink the smaller bubble at a faster relative rate. This
	leads us to consider relative rates of decrease proportional
	to $\Lambda_i^{-\theta}$ for small $\theta>0$. Since the scales
	have no positive lower bound, these rates can be arbitrarily
	large. By estimating $\phi$ in
	$W^{1,r}(\Omega)$ for $r$ slightly larger than $2$, we obtain
	a weighted bound on the scale derivatives of $\mathcal R$
	that allows us to use these rates.
	
	Moving two distinct centers apart reduces their direct
	interaction but may bring them closer to other centers.
	We construct a vector field tangent to $\partial\Omega$
	whose flow increases the distances between sufficiently
	close distinct centers to first order while limiting the
	relative decrease of all other distances, including those
	involving reflected centers.
	
	\medskip
	\noindent\hspace*{1em}\enspace
	\textit{The finite-dimensional problem.}\enspace
	To find critical points of the reduced energy, we make use
	of the following geometric observation. Suppose that all
	the scales are equal and the centers lie in order on a line
	parallel to the last coordinate axis. Since the centers lie on a segment of bounded length,
	many neighboring bubbles must be close to one another
	when $k$ is large. Moreover, the equality of the scales
	rules out the possibility of weakening their interactions
	by choosing very different scales. The resulting competition
	between the two leading terms in \eqref{eq:outline} yields
	the upper bound
	\[
	E\le C_1k^{-n/(n-4)}
	\]
	for some $C_1>0$ independent of $k$.
	
	This upper bound suggests the following strategy.
	Suppose, to the contrary, that the reduced energies have
	no critical points in the parameter range considered below.
	Using the variations described above, we construct an
	ascending flow for a suitable family of initial configurations.
	We show that, at some time $T$ common to the entire family,
	equality of the scales alone implies $E>C_1k^{-n/(n-4)}$.
	We then use the Brouwer degree to find initial data in
	this family for which, at time $T$, the scales are equal
	and the centers lie in order on a line parallel to the
	last coordinate axis. For this configuration, the ascending
	flow gives $E>C_1k^{-n/(n-4)}$, whereas the geometric
	observation above gives $E\le C_1k^{-n/(n-4)}$,
	a contradiction.
	
	The construction of the initial family is central to this
	argument. We need to control the interactions uniformly in
	the initial parameters while retaining enough freedom to
	impose the two geometric conditions at time $T$.
	For $k=2^m$, we take $D=t_0k^{-n/(n-4)}$ and
	$\Lambda_i^2=Dz_i$, where the weights $z_i$ are positive
	and sum to one. Starting with all the centers at a common
	interior point, we divide them into two groups of equal
	size and translate the groups in opposite directions
	along an arbitrary unit vector. We repeat this procedure
	within each group until every group contains a single
	center, choosing the direction of separation independently
	at each division. By adapting the distances of translation
	to the weights of the bubbles in the corresponding groups,
	we keep all the centers in a fixed interior ball and make
	the interaction term $BS$ small compared with $A\mu D$
	for sufficiently small $t_0>0$. In particular, we obtain
	\[
	E\ge c_1k^{-n/(n-4)}
	\]
	for some $c_1>0$ independent of $k$, uniformly in the
	weights and directions.
	
	To construct the ascending flow, we first establish a
	compactness result for sequences of almost critical points
	of $\mathcal I_k$. Since some scales may tend to zero,
	the limiting configuration may contain fewer than $k$
	bubbles. We show that the remaining bubbles give rise
	to a critical point of some $\mathcal I_j$ with
	$1\le j\le k$. In the absence of such critical points,
	we thus obtain a positive lower bound for the scaled
	gradient of $\mathcal I_k$ in the parameter range of
	interest for fixed $k$.
	Using this estimate, we deform the entire initial family
	along a common ascending flow. To keep the parameters
	in the region where the reduction is valid, we need to
	control the growth of $D$. When $D$ becomes large
	compared with $E$, the two leading terms in
	\eqref{eq:outline} nearly cancel. The variations of the
	scales and centers described above then allow us to
	ensure that any further increase in $D$ is accompanied
	by a comparable increase in $E$. Moreover, by controlling
	the growth of each scale and the decay of $D$, we show
	that if the final scales are equal, none of the scales
	can become arbitrarily small at earlier times.
	These estimates allow us to continue increasing $E$
	until it exceeds the geometric upper bound and to choose
	a common time $T$ for the entire family.
	
	It remains to find initial parameters for which both
	geometric conditions hold at time $T$. Here the recursive
	construction of the initial centers plays a second role.
	The $k-1$ independent weights and the $k-1$ freely chosen
	unit vectors provide precisely $n(k-1)$ parameters,
	matching the number of equations expressing equality of
	the scales and equality of the first $n-1$ coordinates
	of the centers. We consider these equations under the
	additional requirement that the last coordinates of the
	centers be strictly increasing.
	At $t=0$, the successive divisions of the centers allow
	us to reduce the computation of the Brouwer degree,
	by a homotopy, to a system with a unique nondegenerate
	zero corresponding to equal weights and all directions
	of separation equal to $-e_n$, where $e_n$ is the last
	coordinate vector. The initial degree is therefore $\pm1$.
	Since no zero reaches the boundary of the parameter set
	during the flow, the degree remains nonzero at time $T$
	by homotopy invariance. We thus obtain a trajectory whose
	final scales are equal and whose final centers lie in
	order on a line parallel to the last coordinate axis.
	For this trajectory, the lower bound furnished by the
	ascending flow and the geometric upper bound give a contradiction
	\[
	C_1k^{-n/(n-4)}<E(T)\le C_1k^{-n/(n-4)}.
	\]

	We have thus obtained, for each sufficiently large $k=2^m$,
	a critical point of some $\mathcal I_{j_k}$ with
	$1\le j_k\le k$, $D\to0$ and $S\le CD$.
	It remains to show that $j_k\to\infty$. Otherwise, along
	a subsequence, the largest squared scale would account
	for a fixed fraction of $D$. By varying the scales and
	centers simultaneously, we could then increase $A\mu D$
	at a rate of at least $cD$, with a loss of at most $o(D)$
	from the remaining terms in \eqref{eq:outline},
	contradicting the fact that the derivative of the reduced
	energy vanishes in every direction at a critical point. Hence $j_k\to\infty$, and
	the corresponding solutions satisfy
	\[
	J_\mu(u_k)=j_kE_0+o(1)\to+\infty.
	\]
	
	An essential feature of our approach is that the geometric
	conditions on the scales and centers are imposed only
	at the endpoint of the selected trajectory and place no
	restriction on the critical point itself. This allows us
	to exploit the geometry of a particular arrangement of
	bubbles without requiring any symmetry of the domain.
	We expect that the construction of the initial family
	and the combination of finite-dimensional reduction,
	energy deformation and topological degree developed here
	may also be useful in the study of other critical elliptic
	problems. One possible application is the construction
	of solutions with multiple concentration points for the
	Br\'ezis--Nirenberg problem on domains without symmetry.
	
	\medskip
	\noindent\textbf{Organization of the paper.}\enspace
	Sections~\ref{sec:existence} and~\ref{sec:rigidity} establish
	the existence and uniqueness assertions of Theorem~\ref{thm:existence},
	respectively. For $n\ge7$, we construct the approximate solutions
	in Section~\ref{sec:analytic} and carry out the Lyapunov--Schmidt
	reduction in Section~\ref{sec:reduction}. Section~\ref{sec:energy}
	contains the energy expansion, the weighted derivative estimates
	and the compactness result for fixed $k$. In Section~\ref{sec:flow}
	we solve the finite-dimensional problem and complete the proof
	of Theorem~\ref{thm:main}. The \hyperref[app:variations]{Appendix}
	contains auxiliary estimates for the higher-dimensional problem.
	
	\medskip
	\noindent\textbf{Notation.}\enspace
	For $X,Y\in\R^n$, the Euclidean inner product, norm and tensor product are given by
	\[
	\langle X,Y\rangle=X\cdot Y=\sum_{i=1}^n X_iY_i,\qquad
	|X|=\langle X,X\rangle^{1/2},\qquad
	(X\otimes Y)_{ij}=X_iY_j.
	\]
	For $n\times n$ matrices $A$ and $B$, we write
	$A:B=\sum_{i,j=1}^n A_{ij}B_{ij}$ and $|A|=(A:A)^{1/2}$.
	If $A$ is symmetric, we set $A(X,Y)=\langle AX,Y\rangle$ and
	denote its trace-free part by $A^\circ=A-\frac{1}{n}(\tr A)I$,
	where $I$ is the identity matrix.
	
	We denote by $B_R(x)$ the open ball of radius $R$ centered at $x$
	and write $B_R=B_R(0)$ and $\R^n_+=\{x\in\R^n:x_n>0\}$.
	For a measurable set $O\subset\R^n$, we write $\mathbf{1}_O(x)=1$
	if $x\in O$ and $\mathbf{1}_O(x)=0$ otherwise. We use the notation
	\[
	|u|_{q,O}=\left(\int_O |u|^q\dx\right)^{1/q}\quad(1\le q<\infty),
	\qquad |u|_{\infty,O}=\operatorname*{ess\,sup}_{x\in O}|u(x)|,\qquad
	|u|_q=|u|_{q,\Om}.
	\]
	For $1<q<\infty$, we write $q'=q/(q-1)$ for the conjugate exponent.
	Boundary norms $\norm{\cdot}_{L^q(\partial\Om)}$ are taken with respect
	to surface measure $\dd\sigma$. We denote by $D^{1,2}(\R^n)$ the completion
	of $C_c^\infty(\R^n)$ in the norm $|\nabla u|_{2,\R^n}$.
	
	For $\mu>0$, we equip $H^1(\Om)$ with the inner product and norm
	\[
	(u,v)_\mu=\int_\Om(\nabla u\cdot\nabla v+\mu uv)\dx,\qquad
	\norm{u}_\mu=(u,u)_\mu^{1/2}.
	\]
	We use this inner product to define orthogonality and to identify
	$H^1(\Om)$ with its dual. The dual norm of $g\in(H^1(\Om))^*$ and
	the gradient of the functional $J_\mu$ in \eqref{eq:energy-functional}
	are characterized by
	\[
	\norm{g}_{-1}=\sup_{\norm{v}_\mu=1}|g[v]|,\qquad
	(\nabla J_\mu(u),v)_\mu=J_\mu'(u)[v]\quad\text{for all }u,v\in H^1(\Om).
	\]
	Let $E$ be $H^1(\Om)$ or one of its nonzero closed subspaces.
	A bounded linear map $T\colon E\to E$ has operator norm
	\[
	\norm{T}_{*}
	=\sup_{\substack{v\in E\\\norm{v}_\mu=1}}\norm{Tv}_\mu
	=\sup_{\substack{v,w\in E\\\norm{v}_\mu=\norm{w}_\mu=1}}|(Tv,w)_\mu|.
	\]
	
	In Sections~\ref{sec:existence} and~\ref{sec:rigidity}, we take
	$n=3$, so that $p=5$ and $2^*=6$. In these two sections,
	$\bar v=|\Om|^{-1}\int_\Om v\dx$ denotes the average of $v\in L^1(\Om)$,
	and constants are independent of $\mu$ as $\mu\to0^+$ unless otherwise stated.
	In Sections~\ref{sec:analytic}--\ref{sec:flow} and the Appendix,
	we fix $n\ge7$ and $\mu>0$. Unless otherwise stated, the positive
	constants $C$, $c$ and $\kappa$ may vary from line to line but are
	independent of $k$, the centers and the scales. We write $C_\mu$
	to indicate dependence on $\mu$ in Section~\ref{sec:analytic}
	and may omit the subscript thereafter. For $A,B\ge0$, we write
	$A\asymp B$ if $C^{-1}B\le A\le CB$ for some uniform $C\ge1$.
	
	\section{Existence result in dimension \texorpdfstring{$n=3$}{n=3}}\label{sec:existence}
	
	In this section, we consider the critical Lin--Ni conjecture in dimension $n=3$ and prove the existence part of Theorem~\ref{thm:existence}.
	More precisely, the following proposition constructs a nonconstant positive
	solution and describes the location and scale of its concentration.
	
	\begin{proposition}\label{prop:existence}
		Let $\Omega\subset\R^3$ be a smooth bounded connected domain such that
		$\min_{\partial\Omega}H<0$. There exists $\mu_0=\mu_0(\Omega)>0$ such
		that, for every $0<\mu<\mu_0$, problem \eqref{eq:main} admits a
		nonconstant positive solution $u_\mu$.
		Moreover, there exist a point $P_\mu\in\partial\Omega$ and a scale
		$\delta_\mu>0$ such that, as $\mu\to0^+$,
		\begin{equation}\label{eq:exist-profile-3d}
			\norm{u_\mu-U_{\delta_\mu}(\,\cdot-P_\mu)}_{H^1(\Omega)}\to0,
			\qquad H(P_\mu)=\min_{\partial\Omega}H+O(\mu),
		\end{equation}
		where the concentration scale satisfies
		\begin{equation}\label{eq:exist-delta}
			\log\frac1{\delta_\mu}
			=\frac{4\pi}{\mu|\Omega|\,|\min_{\partial\Omega}H|}+O(1).
		\end{equation}
	\end{proposition}
	
	Throughout this section, let $\Omega$ be as in Proposition~\ref{prop:existence}.
	In dimension three, \eqref{eq:energy-functional} becomes
	\[
	J_\mu(v)=\frac12\norm{v}_\mu^2-\frac16\int_\Omega(v_+)^6\dx.
	\]
	
	For $P\in\partial\Omega$, the second fundamental form of $\partial\Omega$
	at $P$ is defined by
	\begin{equation}\label{eq:second-fundamental-form}
		\II_P(X,Y):=\langle (D_X\nu)(P),Y\rangle,
		\qquad X,Y\in T_P\partial\Omega.
	\end{equation}
	Here $T_P\partial\Omega=\{X\in\R^3:\langle X,\nu(P)\rangle=0\}$
	is the tangent space to $\partial\Omega$ at $P$, and $D_X$ denotes
	the Euclidean directional derivative along $X$.
	Choose orthonormal coordinates $x=(x',x_3)$ centered at $P$,
	with $x'=(x_1,x_2)$, $e_3=-\nu(P)$ and $\II_P(e_1,e_2)=0$.
	Thus $e_1$ and $e_2$ are principal directions of $\partial\Omega$ at $P$.
	We denote the corresponding principal curvatures by
	$\kappa_i(P):=\II_P(e_i,e_i)$ for $i=1,2$.
	Then $H(P)=\tfrac12\bigl(\kappa_1(P)+\kappa_2(P)\bigr)$.
	Since $\partial\Omega$ is smooth and compact, we may choose
	$r_0>0$ independently of $P$ such that, in the cylinder
	\[
	Q_{r_0}:=\{x\in\R^3:|x'|<r_0,\ |x_3|<r_0\},
	\]
	the boundary $\partial\Omega$ is the graph of a smooth function $h$
	defined for $|x'|<r_0$.
	Here $h(0)=0$, $\nabla h(0)=0$ and the $C^3$ norm of $h$ is bounded
	independently of $P$.
	Since $e_3=-\nu(P)$ points into $\Omega$,
	the part of $\Omega$ inside $Q_{r_0}$ lies above the graph of $h$. Thus
	\[
	\partial\Omega\cap Q_{r_0}
	=\{(x',x_3)\in Q_{r_0}: x_3=h(x')\},\qquad
	\Omega\cap Q_{r_0}
	=\{(x',x_3)\in Q_{r_0}: x_3>h(x')\}.
	\]
	Since $\partial_{ij}h(0)=\II_P(e_i,e_j)$
	for $i,j=1,2$, Taylor's expansion gives
	\[
	h(x')=\tfrac12\big(\kappa_1(P)x_1^2+\kappa_2(P)x_2^2\big)
	+O(|x'|^3).
	\]
	
	To construct the solution, we use Lyapunov--Schmidt reduction.
	We first add a constant to a boundary bubble and solve the projected
	equation. In view of \eqref{eq:exist-delta},
	we fix $\tau_0>0$ and consider $P\in \partial\Omega$ and scales $\delta$ satisfying
	\begin{equation}\label{eq:exist-range}
		0<\delta\le \exp(-\tau_0/\mu).
	\end{equation}
	In particular, by \eqref{eq:exist-range}, for any fixed
	$\alpha,\beta>0$, we have
	$\delta^\alpha\mu^{-\beta}
	\le e^{-\alpha\tau_0/\mu}\mu^{-\beta}\to0$
	as $\mu\to0^+$.
	In the original coordinates, define
	\begin{equation}\label{eq:exist-W}
		U(x):=U_{\delta,P}(x)=U_\delta(x-P)
		=\frac{3^{1/4}\sqrt{\delta}}{(\delta^2+|x-P|^2)^{1/2}}.
	\end{equation}
	Moreover, we choose $b:=\frac{2\pi\,3^{1/4}\sqrt{\delta}}{\mu|\Omega|}$ so that
	$\mu b|\Omega|$ equals the leading term of $\int_\Omega U^5\dx$
	in \eqref{eq:exist-mass} below. We take $W=U+b$ as our approximate
	solution.
	
	The following lemma gives an estimate for $\nabla J_\mu(W)$
	and the expansion of $J_\mu(W)$.
	\begin{lemma}\label{lem:exist-error}
		For all sufficiently small $\mu>0$, all $P\in\partial\Omega$ and
		all $\delta$ satisfying \eqref{eq:exist-range}, we have
		\begin{equation}\label{eq:exist-error}
			\norm{\nabla J_\mu(W)}_\mu\le C\sqrt\delta .
		\end{equation}
		Moreover, the following expansion holds.
		\begin{equation}\label{eq:exist-energy}
			J_\mu(W)=\frac{\sqrt3\,\pi^2}{8}
			-\frac{\pi\sqrt3}{2}\,\delta
			\left(H(P)\log\frac1\delta+\frac{4\pi}{\mu|\Omega|}\right)+O(\delta).
		\end{equation}
	\end{lemma}
	
	\begin{proof}
		For $y\in\R^3$, let $x_i=\langle y-P,e_i\rangle$ for $i=1,2,3$.
		Then $y=P+\sum_{i=1}^3 x_i e_i$, $|y-P|=|x|$ and $\dd y=\dd x$.
		Hence \eqref{eq:exist-W} gives $U(y)=U_\delta(x)$.
		By Taylor's expansion, we know that $|h(x')|\le C|x'|^2$ for $|x'|<r_0$.
		Taking $r_0$ sufficiently small, we have $|h(x')|<r_0$ for $|x'|<r_0$.
		
		For $q=5,6$, we compare the integral of $U^q$ over $\Omega$ with that
		of $U_\delta^q$ over $\R^3_+$. Since $B_{r_0}\subset Q_{r_0}$,
		every $x\notin Q_{r_0}$ satisfies
		$|x|\ge r_0$. Using \eqref{eq:exist-W} and spherical coordinates
		with $\rho=|x|$, we obtain
		\begin{equation}\label{calcu}
			\begin{aligned}
				\int_{\R^3\setminus Q_{r_0}}U_\delta^q\dx
				\le \int_{\R^3\setminus B_{r_0}(0)}U_\delta^q\dx
				\le 4\pi\,3^{q/4}\delta^{q/2}
				\int_{r_0}^{\infty}\rho^{2-q}\,\dd\rho=\frac{4\pi\,3^{q/4}}{q-3}\,r_0^{3-q}\delta^{q/2}
				\le C\delta^{q/2}.
			\end{aligned}
		\end{equation}
		Here we used $(\delta^2+\rho^2)^{q/2}\ge\rho^q$ and the fact that
		$\rho^{3-q}\to0$ as $\rho\to\infty$ since $q>3$.
		As $r_0$ is fixed independently of $P$, the constant $C$ is
		independent of both $P$ and $\delta$. We then conclude
		\[
		\int_{\{y\in\Omega:\,x(y)\notin Q_{r_0}\}} U(y)^q\,\dd y
		=O(\delta^{q/2}),
		\qquad
		\int_{\R^3_+\setminus Q_{r_0}} U_\delta(x)^q\dx
		=O(\delta^{q/2}).
		\]
		Applying Fubini's theorem inside $Q_{r_0}$, we obtain
		\[
		\begin{aligned}
			\int_\Omega U^q\,\dd y-\int_{\R^3_+}U_\delta^q\dx
			&=\int_{|x'|<r_0}
			\left(
			\int_{h(x')}^{r_0}U_\delta^q\dx_3
			-\int_0^{r_0}U_\delta^q\dx_3
			\right)\dx'+O(\delta^{q/2})\\
			&=-\int_{|x'|<r_0}\int_0^{h(x')}U_\delta^q\dx_3\dx'
			+O(\delta^{q/2}).
		\end{aligned}
		\]
		For $r=|x'|<r_0$, the bounds $U_\delta(x',x_3)\le U_\delta(x',0)$
		and $|h(x')|\le Cr^2$ give
		\[
		\begin{aligned}
			\left|\int_0^{h(x')}U_\delta^q\dx_3\right|
			&\le |h(x')|\,U_\delta(x',0)^q
			\le C\delta^{q/2}\frac{r^2}{(\delta+r)^q},
		\end{aligned}
		\]
		where we used $(\delta+r)^2\le 2(\delta^2+r^2)$ in the last inequality.
		Using $\dd x'=r\,\dd r\,\dd\theta$ and setting $r=\delta s$, we obtain
		\begin{equation}\label{eq:exist-comparison}
			\begin{aligned}
				\left|\int_\Omega U^q\dx-\int_{\R^3_+}U_\delta^q\dx\right|
				&\le C\delta^{q/2}\left(1+\int_0^{r_0}
				\frac{r^3}{(\delta+r)^q}\,\dd r\right)\\
				&\le C\delta^{q/2}+C\delta^{4-q/2}
				\int_0^{r_0/\delta}\frac{s^3}{(1+s)^q}\,\dd s \le C\delta^{4-q/2},
			\end{aligned}
		\end{equation}
		since $\int_0^\infty s^3(1+s)^{-q}\,\dd s<\infty$ for $q>4$.
		Using spherical coordinates in $\R^3_+$ and setting $|x|=\delta s$,
		we obtain
		\[
		\int_{\R^3_+}U_\delta^5\dx
		=2\pi 3^{5/4}\sqrt{\delta}
		\int_0^\infty\frac{s^2}{(1+s^2)^{5/2}}\,\dd s
		=2\pi 3^{1/4}\sqrt{\delta},
		\]
		and
		\[
		\int_{\R^3_+}U_\delta^6\dx
		=2\pi 3^{3/2}
		\int_0^\infty\frac{s^2}{(1+s^2)^3}\,\dd s
		=\frac{3\sqrt3\,\pi^2}{8}.
		\]
		Combining these identities with \eqref{eq:exist-comparison}, we obtain
		\begin{equation}\label{eq:exist-mass}
			\int_\Omega U^5\dx=2\pi 3^{1/4}\sqrt\delta+O(\delta^{3/2}),
			\qquad
			\int_\Omega U^6\dx=\frac{3\sqrt3\,\pi^2}{8}+O(\delta).
		\end{equation}
		By \eqref{eq:exist-W}, we also have
		\begin{equation}\label{eq:exist-norms}
			|U|_2+|U^4|_{6/5}\le C\sqrt\delta,\qquad
			\int_\Omega U^4\dx\le C\delta.
		\end{equation}
		
		We now prove \eqref{eq:exist-error}. Let $v\in H^1(\Omega)$.
		Since $\int_\Omega(v-\bar v)\dx=0$, Poincar\'e's inequality gives
		\[
		|v-\bar v|_2\le C|\nabla(v-\bar v)|_2
		=C|\nabla v|_2.
		\]
		By the Sobolev and trace inequalities, we obtain
		\begin{equation}\label{eq:exist-zero-mean}
			|v-\bar v|_6+\norm{v-\bar v}_{L^4(\partial\Omega)}
			\le C\norm{v-\bar v}_{H^1(\Omega)}
			\le C|\nabla v|_2\le C\norm{v}_\mu.
		\end{equation}
		Moreover, the Cauchy--Schwarz inequality gives
		\begin{equation}\label{eq:exist-mean}
			|\bar v|\le |\Omega|^{-1/2}|v|_2
			\le (\mu|\Omega|)^{-1/2}\norm{v}_\mu.
		\end{equation}
		For $x\in\partial\Omega$ near $P$, write $x-P=(x',h(x'))$
		in the orthonormal basis $(e_1,e_2,e_3)$. Since $\Omega$ lies
		locally above the graph of $h$, the outward unit normal in these
		coordinates is
		\[
		\nu(x)=\frac{\bigl(\partial_{x_1}h(x'),\partial_{x_2}h(x'),-1\bigr)}{\sqrt{1+|\nabla h(x')|^2}}.
		\]
		Thus
		\[
		(x-P)\cdot\nu(x)
		=\frac{x'\cdot\nabla h(x')-h(x')}{(1+|\nabla h(x')|^2)^{1/2}}
		=O(|x'|^2).
		\]
		Hence $|(x-P)\cdot\nu(x)|\le C|x-P|^2$ on $\partial\Omega$.
		Differentiating \eqref{eq:exist-W} in the normal direction gives
		\[
		\partial_\nu U(x)=-\frac{3^{1/4}\sqrt{\delta}\,(x-P)\cdot\nu(x)}
		{(\delta^2+|x-P|^2)^{3/2}}.
		\]
		Since $\int_0^{r_0}r(\delta+r)^{-4/3}\,\dd r\le C$, we obtain
		\begin{equation}\label{eq:exist-normal}
			|\partial_\nu U(x)|\le\frac{C\sqrt\delta}{\delta+|x-P|},
			\qquad \norm{\partial_\nu U}_{L^{4/3}(\partial\Omega)}
			\le C\sqrt\delta .
		\end{equation}
		Since $-\Delta U=U^5$ in $\R^3$, integration by parts against
		$v-\bar v$ gives
		\begin{equation}\label{eq:exist-first-variation}
			\begin{aligned}
				J_\mu'(W)[v]
				=\int_{\partial\Omega}\partial_\nu U\,(v-\bar v)\,\dd\sigma
				+\mu\int_\Omega Uv\dx+\left(\mu b|\Omega|-\int_\Omega U^5\dx\right)\bar v
				-\int_\Omega(W^5-U^5)v\dx .
			\end{aligned}
		\end{equation}
		We now estimate the right-hand side of \eqref{eq:exist-first-variation}
		term by term.
		By H\"older's inequality, \eqref{eq:exist-zero-mean} and
		\eqref{eq:exist-normal}, we have
		\begin{equation}\label{eq:exist-boundary-term}
			\begin{aligned}
				\left|\int_{\partial\Omega}\partial_\nu U\,(v-\bar v)\,\dd\sigma\right|
				&\le \norm{\partial_\nu U}_{L^{4/3}(\partial\Omega)}
				\norm{v-\bar v}_{L^4(\partial\Omega)}\le C\sqrt{\delta}\,\norm{v}_\mu.
			\end{aligned}
		\end{equation}
		By the Cauchy--Schwarz inequality, \eqref{eq:exist-norms} and the facts that $|U|_2\leq C\sqrt{
			\delta}$ and
		$\sqrt{\mu}\,|v|_2\le\norm{v}_\mu$, we have
		\begin{equation}\label{eq:exist-mass-term}
			\left|\mu\int_\Omega Uv\dx\right|
			\le\mu|U|_2|v|_2
			\le C\sqrt{\mu\delta}\,\norm{v}_\mu.
		\end{equation}
		By the definition of $b$ and \eqref{eq:exist-mass}, one has
		\begin{equation}\label{eq:exist-mass-cancellation}
			\mu b|\Omega|-\int_\Omega U^5\dx
			=2\pi\,3^{1/4}\sqrt{\delta}-\int_\Omega U^5\dx
			=O(\delta^{3/2}).
		\end{equation}
		Combining \eqref{eq:exist-mass-cancellation} with \eqref{eq:exist-mean}, we obtain
		\begin{equation}\label{eq:exist-mean-term}
			\left|\left(\mu b|\Omega|-\int_\Omega U^5\dx\right)\bar v\right|
			\le C\delta^{3/2}|\bar v|
			\le C\frac{\delta^{3/2}}{\sqrt{\mu}}\,\norm{v}_\mu.
		\end{equation}
		Finally, since
		\[
		0\le W^5-U^5\le C(bU^4+b^5),\quad
		|v|_6\le C\mu^{-1/2}\norm{v}_\mu,
		\]
		we get from \eqref{eq:exist-norms} and \eqref{eq:exist-range} that
		\begin{equation}\label{eq:exist-nonlinear-term}
			\left|\int_\Omega(W^5-U^5)v\dx\right|
			\le C\mu^{-1/2}(b\sqrt\delta+b^5)\norm{v}_\mu
			=o(\sqrt\delta)\norm{v}_\mu .
		\end{equation}
		It then follows from \eqref{eq:exist-boundary-term}--\eqref{eq:exist-nonlinear-term}
		that $|J_\mu'(W)[v]|\le C\sqrt{\delta}\,\norm{v}_\mu$,
		which proves \eqref{eq:exist-error}.
		
		We next compute the term in the energy that depends on $H(P)$.
		For $y=P+\sum_{i=1}^3 x_i e_i$, the chain rule gives
		$\partial_{x_i}U_\delta(x)=\nabla U(y)\cdot e_i$ for $i=1,2,3$.
		Since $e_1,e_2,e_3$ are orthonormal, \eqref{eq:exist-W} yields
		\[
		|\nabla U(y)|^2=|\nabla U_\delta(x)|^2
		=\frac{\sqrt3\,\delta |x|^2}{(\delta^2+|x|^2)^3}.
		\]
		Since $B_{r_0}(0)\subset Q_{r_0}$, a calculation similar to that in \eqref{calcu} gives
		\[
		\int_{\R^3\setminus Q_{r_0}}|\nabla U_\delta|^2\dx
		\le C\delta\int_{r_0}^\infty\frac{\dd\rho}{\rho^2}\le C\delta.
		\]
		For $x\in Q_{r_0}$, we have $y\in\Omega$ if and only if $x_3>h(x')$.
		Thus Fubini's theorem gives
		\[
		\int_\Omega|\nabla U|^2\,\dd y-\int_{\R^3_+}|\nabla U_\delta|^2\dx
		=-\int_{|x'|<r_0}\int_0^{h(x')}|\nabla U_\delta(x',x_3)|^2\dx_3\dx'
		+O(\delta).
		\]
		
		We compare the inner integral with $h(x')|\nabla U_\delta(x',0)|^2$.
		For $r=|x'|<r_0$, direct differentiation gives
		\[
		\partial_3\bigl(|\nabla U_\delta(x)|^2\bigr)
		=\frac{2\sqrt3\,\delta x_3(\delta^2-2|x|^2)}{(\delta^2+|x|^2)^4}.
		\]
		Since $|x_3|\le |x|$ and $|x|\ge r$, the mean value theorem yields
		\[
		\bigl||\nabla U_\delta(x',x_3)|^2-|\nabla U_\delta(x',0)|^2\bigr|
		\le |x_3|\sup_{|t|\le |x_3|}
		\bigl|\partial_3(|\nabla U_\delta|^2)(x',t)\bigr|
		\le \frac{C\delta |x_3|}{(\delta+r)^5}.
		\]
		Then using the fact $|h(x')|\le Cr^2$, we obtain
		\[
		\begin{aligned}
			&\left|\int_0^{h(x')}|\nabla U_\delta(x',x_3)|^2\dx_3
			-h(x')|\nabla U_\delta(x',0)|^2\right|\\
			&\quad\quad=\left|\int_0^{h(x')}
			\left(|\nabla U_\delta(x',x_3)|^2
			-|\nabla U_\delta(x',0)|^2\right)\dx_3\right|\\
			&\quad\quad\le \int_{\min\{0,h(x')\}}^{\max\{0,h(x')\}}
			\left|\,|\nabla U_\delta(x',x_3)|^2
			-|\nabla U_\delta(x',0)|^2\,\right|\dx_3\\
			&\quad\quad\le \frac{C\delta}{(\delta+r)^5}
			\int_{\min\{0,h(x')\}}^{\max\{0,h(x')\}}|x_3|\dx_3 =\frac{C\delta |h(x')|^2}{2(\delta+r)^5}
			\le \frac{C\delta r^4}{(\delta+r)^5}.
		\end{aligned}
		\]
		This indicates that
		\begin{align*}
			&\int_{|x'|<r_0}
			\left|\int_0^{h(x')}|\nabla U_\delta(x',x_3)|^2\dx_3
			-h(x')|\nabla U_\delta(x',0)|^2\right|\dx'\le C\delta\int_0^{r_0}\frac{r^5}{(\delta+r)^5}\,\dd r
			\le C\delta.
		\end{align*}
		Then we conclude that
		\[
		\int_\Omega|\nabla U|^2\dx-\int_{\R^3_+}|\nabla U_\delta|^2\dx
		=-\int_{|x'|<r_0} h(x')|\nabla U_\delta(x',0)|^2\dx'+O(\delta).
		\]
		
		Applying Taylor's expansion at the origin, we get
		\[
		\left|h(x')-\tfrac12\bigl(\kappa_1(P)x_1^2+\kappa_2(P)x_2^2\bigr)\right|
		\le \frac{r^3}{6}\sup_{|y'|\le r}|D^3h(y')|
		\le Cr^3.
		\]
		Evaluating $|\nabla U_\delta|^2$ at $x_3=0$, we obtain
		\begin{align*}
			\left|h(x')-\tfrac12\bigl(\kappa_1(P)x_1^2+\kappa_2(P)x_2^2\bigr)\right|
			\,|\nabla U_\delta(x',0)|^2
			&\le Cr^3\,\frac{\sqrt3\,\delta r^2}{(\delta^2+r^2)^3}\le \frac{C\delta r^3}{(\delta+r)^4}.
		\end{align*}
		Then integrating the above formula over $|x'|<r_0$, one has
		\begin{align*}
			\int_{|x'|<r_0}
			\left|h(x')-\tfrac12\bigl(\kappa_1(P)x_1^2+\kappa_2(P)x_2^2\bigr)\right|
			|\nabla U_\delta(x',0)|^2\dx'\le C\delta\int_0^{r_0}\frac{r^4}{(\delta+r)^4}\,\dd r
			\le C\delta.
		\end{align*}
		Writing $x'=r(\cos\theta,\sin\theta)$ and $\dd x'=r\,\dd r\,\dd\theta$,
		we obtain
		\begin{equation}\label{eq:exist-gradient-difference}
			\begin{aligned}
				&\int_\Omega|\nabla U|^2\dx-\int_{\R^3_+}|\nabla U_\delta|^2\dx\\
				&\quad=-\frac12\int_{|x'|<r_0}
				\bigl(\kappa_1(P)x_1^2+\kappa_2(P)x_2^2\bigr)
				\frac{\sqrt3\,\delta |x'|^2}{(\delta^2+|x'|^2)^3}\dx'+O(\delta)\\
				&\quad=-\frac{\sqrt3\,\delta}{2}\int_0^{2\pi}\int_0^{r_0}
				r^2\bigl(\kappa_1(P)\cos^2\theta+\kappa_2(P)\sin^2\theta\bigr)
				\frac{r^2}{(\delta^2+r^2)^3}\,r\,\dd r\,\dd\theta+O(\delta)\\
				&\quad=-\frac{\sqrt3\,\delta}{2}
				\left[\int_0^{2\pi}
				\bigl(\kappa_1(P)\cos^2\theta+\kappa_2(P)\sin^2\theta\bigr)\,\dd\theta\right]
				\int_0^{r_0}\frac{r^5}{(\delta^2+r^2)^3}\,\dd r+O(\delta)\\
				&\quad=-\frac{\pi\sqrt3\,\delta}{2}
				\bigl(\kappa_1(P)+\kappa_2(P)\bigr)
				\int_0^{r_0}\frac{r^5}{(\delta^2+r^2)^3}\,\dd r+O(\delta)\\
				&\quad=-\pi\sqrt3\,H(P)\delta
				\int_0^{r_0}\frac{r^5}{(\delta^2+r^2)^3}\,\dd r+O(\delta).
			\end{aligned}
		\end{equation}
		In the last two equalities we used
		\[
		\int_0^{2\pi}\cos^2\theta\,\dd\theta
		=\int_0^{2\pi}\sin^2\theta\,\dd\theta=\pi,
		\qquad H(P)=\tfrac12\bigl(\kappa_1(P)+\kappa_2(P)\bigr).
		\]
		Setting $r=\delta s$, we calculate
		\begin{equation}\label{eq:exist-radial}
			\int_0^{r_0}\frac{r^5}{(\delta^2+r^2)^3}\,\dd r
			=\int_0^{r_0/\delta}\frac{s^5}{(1+s^2)^3}\,\dd s
			=\log\frac1\delta+O(1).
		\end{equation}
		Since $-\Delta U_\delta=U_\delta^5$ in $\R^3_+$ and
		$\partial_{x_3}U_\delta=0$ on $\{x_3=0\}$, integration by parts gives
		\begin{equation}\label{eq:exist-half-space-energy}
			\int_{\R^3_+}|\nabla U_\delta|^2\dx
			=\int_{\R^3_+}U_\delta^6\dx=\frac{3\sqrt3\,\pi^2}{8}.
		\end{equation}
		Using \eqref{eq:exist-mass}--\eqref{eq:exist-norms} and
		\eqref{eq:exist-gradient-difference}--\eqref{eq:exist-half-space-energy},
		we obtain
		\begin{equation}\label{eq:exist-energy-U}
			J_\mu(U)=\frac{\sqrt3\,\pi^2}{8}
			-\frac{\pi\sqrt3}{2}H(P)\delta\log\frac1\delta+O(\delta).
		\end{equation}
		It remains to compute the change in energy when we add the
		constant $b$ to $U$. Recall that $W=U+b$.
		Since $\nabla W=\nabla U$ and $U,W>0$, we have
		\[
		\begin{aligned}
			J_\mu(W)
			&=\frac12\int_\Omega|\nabla U|^2\dx
			+\frac{\mu}{2}\int_\Omega(U+b)^2\dx
			-\frac16\int_\Omega(U+b)^6\dx\\
			&=J_\mu(U)+\mu b\int_\Omega U\dx
			+\frac{\mu b^2}{2}|\Omega|
			-\frac16\int_\Omega\bigl((U+b)^6-U^6\bigr)\dx.
		\end{aligned}
		\]
		By the definition of $b$, \eqref{eq:exist-range} and
		\eqref{eq:exist-norms}, we have
		\[
		\mu b\int_\Omega U\dx
		\le\mu b|\Omega|^{1/2}|U|_2\le C\delta,
		\qquad b\delta^{3/2}+b^2\delta+b^6=o(\delta).
		\]
		Using
		\[
		0\le (U+b)^6-U^6-6bU^5\le C(b^2U^4+b^6)
		\]
		together with \eqref{eq:exist-norms} and
		\eqref{eq:exist-mass-cancellation}, we obtain
		\[
		\begin{aligned}
			\frac16\int_\Omega\bigl((U+b)^6-U^6\bigr)\dx
			=b\int_\Omega U^5\dx+O(b^2\delta+b^6)=\mu b^2|\Omega|+o(\delta).
		\end{aligned}
		\]
		Substituting these estimates into the expression for $J_\mu(W)$ gives
		\begin{equation}\label{eq:exist-energy-shift}
			\begin{aligned}
				J_\mu(W)-J_\mu(U)
				&=\frac{\mu b^2}{2}|\Omega|-\mu b^2|\Omega|+O(\delta)\\
				&=-\frac{\mu|\Omega|}{2}
				\left(\frac{2\pi\,3^{1/4}\sqrt{\delta}}{\mu|\Omega|}\right)^2
				+O(\delta) =-\frac{2\pi^2\sqrt3}{|\Omega|}\frac{\delta}{\mu}+O(\delta).
			\end{aligned}
		\end{equation}
		Adding \eqref{eq:exist-energy-U} and \eqref{eq:exist-energy-shift}
		gives \eqref{eq:exist-energy}.
	\end{proof}
	
	We next consider the projected linear operator.
	Let $P=P(s_1,s_2)$ be a local parametrization of $\partial\Omega$.
	For $q=(q_0,q_1,q_2)=(\delta,s_1,s_2)$, put
	\[
	Z_j=\delta\,\partial_{q_j}U,\qquad
	K_{\delta,P}=\operatorname{span}\{Z_0,Z_1,Z_2\}.
	\]
	We write $K$ for $K_{\delta,P}$ when the parameters are clear.
	It is clear that this space is independent of the choice of local coordinates on $\partial\Omega$.
	Let $\Pi^\perp\colon H^1(\Omega)\to K^\perp$ denote the orthogonal projection.
	For $v\in H^1(\Omega)$, $\Pi^\perp v$ is uniquely determined by
	\[
	v-\Pi^\perp v\in K,\qquad
	(\Pi^\perp v,Z_j)_\mu=0\quad(j=0,1,2).
	\]
	Define $L\colon H^1(\Omega)\to H^1(\Omega)$ by
	\[
	(Lv,w)_\mu:=(v,w)_\mu-5\int_\Omega U^4vw\dx .
	\]
	From \eqref{eq:exist-mass}--\eqref{eq:exist-mean}, we get
	\begin{equation}\label{eq:exist-weight}
		\int_\Omega U^4v^2\dx
		\le 2|U|_6^4|v-\bar v|_6^2
		+2\bar v^2\int_\Omega U^4\dx
		\le C(1+\delta/\mu)\norm{v}_\mu^2 .
	\end{equation}
	By \eqref{eq:exist-weight} and the Cauchy--Schwarz inequality, it is easy to check that
	$\norm{L}_{*}\le C$ for all sufficiently small $\mu>0$, all
	$P\in\partial\Omega$ and all $\delta$ satisfying \eqref{eq:exist-range}.
	
	The following lemma proves the uniform invertibility of the projected linear operator.
	\begin{lemma}\label{lem:exist-inverse}
		For all sufficiently small $\mu>0$, all $P\in\partial\Omega$ and
		all $\delta$ satisfying \eqref{eq:exist-range}, the operator
		$\Pi^\perp L\colon K^\perp\to K^\perp$ is invertible and
		\begin{equation}\label{eq:exist-inverse}
			\norm{v}_\mu\le C\norm{\Pi^\perp Lv}_\mu
			\qquad\text{for all }v\in K^\perp ,
		\end{equation}
		where $C$ is independent of $\mu$, $\delta$ and $P$.
	\end{lemma}
	
	\begin{proof}
		We first identify the kernel of the limiting equation. Let
		$U_*(y):=3^{1/4}(1+|y|^2)^{-1/2}$ be the standard Aubin-Talenti bubble located at the origin. Then the solutions of
		\begin{equation}\label{eq:exist-half}
			-\Delta z=5U_*^4z\quad\text{in }\R^3_+,\qquad
			\partial_{y_3}z=0\quad\text{on }\{y_3=0\},
		\end{equation}
		with $z\in L^6(\R^3_+)$ and $\nabla z\in L^2(\R^3_+)$ are spanned by
		\[
		z_0=-\tfrac12 U_*-y\cdot\nabla U_*,\qquad
		z_i=-\partial_{y_i}U_*\quad(i=1,2).
		\]
		Indeed, writing $y'=(y_1,y_2)$, we extend $z$ evenly across $\{y_3=0\}$
		by setting $\widetilde z(y',y_3)=z(y',|y_3|)$. Then
		$\widetilde z\in D^{1,2}(\R^3)$. For any $\psi\in C_c^\infty(\R^3)$, testing
		\eqref{eq:exist-half} with $\psi(y',y_3)+\psi(y',-y_3)$ gives
		\[
		\int_{\R^3}\nabla\widetilde z\cdot\nabla\psi\,\dd y
		=5\int_{\R^3}U_*^4\widetilde z\,\psi\,\dd y.
		\]
		By the nondegeneracy of the Aubin-Talenti bubble in $\R^3$
		(see \cite[Lemma~A1]{BE} and \cite[Theorem~1.1]{PV} ), we get
		\[
		\widetilde z\in\operatorname{span}\{z_0,z_1,z_2,\partial_{y_3}U_*\}.
		\]
		Since $\widetilde z$ is even in $y_3$, the coefficient of the odd
		function $\partial_{y_3}U_*$ vanishes. The remaining functions
		$z_0,z_1,z_2$ are even in $y_3$ and hence satisfy the Neumann
		condition in \eqref{eq:exist-half}.
		
		For each $P\in\partial\Omega$, use the local parametrization
		$P(s)=P+s_1e_1+s_2e_2+h(s)e_3$ introduced above.
		Since $h(0)=0$, $\nabla h(0)=0$ and the $C^3$ norm of $h$
		is bounded independently of $P$, we have
		$P(0)=P$, $\partial_{s_i}P(0)=e_i$ and
		$|\partial_{s_i}\partial_{s_j}P(0)|\le C$
		for $i,j=1,2$.
		Set $R_P=(e_1,e_2,-\nu(P))\in O(3)$.
		Then for $x=P+\delta R_Py$, we have
		\begin{equation}\label{eq:exist-rescale}
			\sqrt\delta\,Z_j(x)=z_j(y),\qquad
			\delta^{3/2}\nabla_x Z_j(x)=R_P\nabla_y z_j(y)
			\quad(j=0,1,2).
		\end{equation}
		Differentiating \eqref{eq:exist-W}
		at fixed $x$, we obtain, for $0\le i,j\le2$ and $\ell=0,1$,
		\begin{equation}\label{eq:exist-Z-bounds}
			|D_x^\ell Z_i(x)|+|D_x^\ell(\delta\,\partial_{q_j}Z_i)(x)|
			\le\frac{C\sqrt\delta}{(\delta+|x-P|)^{1+\ell}}.
		\end{equation}
		Integrating \eqref{eq:exist-Z-bounds} over $\Omega$ gives
		\begin{equation}\label{eq:exist-Z-norms}
			|Z_i|_2\le C\sqrt\delta,\qquad
			\norm{Z_i}_\mu+\norm{\delta\,\partial_{q_j}Z_i}_\mu\le C.
		\end{equation}
		
		Under the change of variables $x=P+\delta R_Py$, define
		\[
		\Omega_{\delta,P}
		:=\{y\in\R^3:P+\delta R_Py\in\Omega\}.
		\]
		Fix $y=(y',y_3)$ with $y_3\ne0$.
		Since $r_0$ and the constant in $|h(x')|\le C|x'|^2$ are independent
		of $P$, there exists $\delta_0(y)>0$ such that for all
		$0<\delta<\delta_0(y)$ and $P\in\partial\Omega$,
		\[
		\delta y\in Q_{r_0},\qquad
		\frac{|h(\delta y')|}{\delta}\le C\delta|y'|^2<|y_3|.
		\]
		In the local coordinates centered at $P$, a point $(x',x_3)\in Q_{r_0}$
		belongs to $\Omega$ if and only if it lies above the boundary graph
		$x_3=h(x')$. The point $P+\delta R_Py$ has local coordinates
		$(\delta y',\delta y_3)$. Since $|h(\delta y')|<\delta|y_3|$, this point
		lies above the graph if $y_3>0$ and below it if $y_3<0$.
		Thus $\mathbf{1}_{\Omega_{\delta,P}}(y)=\mathbf{1}_{\R^3_+}(y)$
		for all $0<\delta<\delta_0(y)$ and all $P\in\partial\Omega$.
		Since $\{y_3=0\}$ has measure zero,
		$\mathbf{1}_{\Omega_{\delta,P}}(y)$ converges to $\mathbf{1}_{\R^3_+}(y)$
		for almost every $y\in\R^3$, even when $P$ depends on $\delta$. Applying the dominated
		convergence theorem with the integrable bound $|\nabla z_j|^2$, we
		obtain, as $\delta$ tends to zero,
		\begin{equation}\label{eq:exist-strong}
			\sup_{P\in\partial\Omega}
			\bigl|\bigl(\mathbf{1}_{\Omega_{\delta,P}}-\mathbf{1}_{\R^3_+}\bigr)
			\nabla z_j\bigr|_{2,\R^3}=o(1).
		\end{equation}
		By \eqref{eq:exist-rescale}, \eqref{eq:exist-Z-norms} and
		\eqref{eq:exist-strong}, we obtain
		\begin{equation}\label{eq:exist-gram}
			\begin{aligned}
				(Z_i,Z_j)_\mu
				=\int_{\R^3_+}\nabla z_i\cdot\nabla z_j\,\dd y+o(1).
			\end{aligned}
		\end{equation}
		For every $\xi=(\xi_0,\xi_1,\xi_2)^T\in\R^3\setminus\{0\}$, we have
		\[
		\xi^T\!\left(\int_{\R^3_+}\nabla z_i\cdot\nabla z_j\,\dd y\right)_{i,j=0}^2\!\xi
		=\int_{\R^3_+}\Bigg|\sum_{j=0}^2\xi_j\nabla z_j\Bigg|^2\,\dd y>0,
		\]
		since $z_0,z_1,z_2$ are linearly independent and vanish at infinity.
		We claim that
		\begin{equation}\label{eq:exist-LZ}
			\norm{LZ_j}_\mu\le C\sqrt{\delta/\mu}=o(1).
		\end{equation}
		Indeed, since $Z_j$ satisfies $-\Delta Z_j=5U^4Z_j$, for every $v\in H^1(\Omega)$,
		integration by parts yields
		\[
		(LZ_j,v)_\mu
		=\int_{\partial\Omega}\partial_\nu Z_j\,v\,\dd\sigma
		+\mu\int_\Omega Z_jv\dx.
		\]
		For $x\in\partial\Omega$, differentiating \eqref{eq:exist-W} yields
		\begin{samepage}
			\abovedisplayskip=\abovedisplayshortskip
			\[
			\partial_\nu Z_0
			=\left(\frac12-\frac{3\delta^2}{\delta^2+|x-P|^2}\right)\partial_\nu U,
			\]
			and
			\[
			\partial_\nu Z_i
			=\frac{\delta\,\partial_{s_i}P\cdot
				\bigl[U\nu(x)+3(x-P)\partial_\nu U\bigr]}{\delta^2+|x-P|^2}
			\qquad (i=1,2).
			\]
		\end{samepage}
		Since $|\partial_{s_i}P\cdot\nu(x)|\le|\nu(x)-\nu(P)|\le C|x-P|$,
		\eqref{eq:exist-W} and \eqref{eq:exist-normal} give
		\begin{equation}\label{eq:exist-Z-normal}
			|\partial_\nu Z_j(x)|\le\frac{C\sqrt\delta}{\delta+|x-P|},
			\qquad \norm{\partial_\nu Z_j}_{L^{4/3}(\partial\Omega)}\le C\sqrt\delta.
		\end{equation}
		By \eqref{eq:exist-zero-mean}--\eqref{eq:exist-mean} and the
		definition of $\norm{\cdot}_\mu$, we have $
		\sqrt\mu\,|v|_2\le\norm{v}_\mu$ and
		\begin{equation}\label{eq:exist-test-norms}
			\begin{aligned}
				\norm{v}_{L^4(\partial\Omega)}
				&\le \norm{v-\bar v}_{L^4(\partial\Omega)}+|\partial\Omega|^{1/4}|\bar v|
				\le C\mu^{-1/2}\norm{v}_\mu.
			\end{aligned}
		\end{equation}
		Applying H\"older's inequality and
		\eqref{eq:exist-Z-normal}--\eqref{eq:exist-test-norms} to the
		boundary integral, we obtain
		\[
		\left|\int_{\partial\Omega}\partial_\nu Z_j\,v\,\dd\sigma\right|
		\le \norm{\partial_\nu Z_j}_{L^{4/3}(\partial\Omega)}
		\norm{v}_{L^4(\partial\Omega)}
		\le C\sqrt{\delta/\mu}\,\norm{v}_\mu.
		\]
		By \eqref{eq:exist-Z-norms} and
		$\sqrt\mu\,|v|_2\le\norm{v}_\mu$, we have
		\[
		\left|\mu\int_\Omega Z_jv\dx\right|
		\le\mu|Z_j|_2|v|_2
		\le C\sqrt{\mu\delta}\,\norm{v}_\mu.
		\]
		Hence $|(LZ_j,v)_\mu|\le C\sqrt{\delta/\mu}\,\norm{v}_\mu$.
		Taking the supremum over $\norm{v}_\mu=1$ and using
		\eqref{eq:exist-range} proves \eqref{eq:exist-LZ}.
		
		We prove \eqref{eq:exist-inverse} by contradiction, adapting the
		compactness argument in \cite[proof of Proposition~3.2]{PST}.
		Suppose there exist $\mu_k\to0^+$, $P_k\in\partial\Omega$, $\delta_k$
		satisfying \eqref{eq:exist-range} with $\mu=\mu_k$, and
		$v_k\in K_{\delta_k,P_k}^\perp$ such that
		\[
		\norm{v_k}_{\mu_k}=1,\qquad \norm{\Pi_k^\perp L_kv_k}_{\mu_k}=o(1).
		\]
		Here $\Pi_k^\perp$, $L_k$ and $Z_{j,k}$ correspond to
		$(\mu_k,\delta_k,P_k)$. By the self-adjointness of $L_k$,
		\eqref{eq:exist-gram} and \eqref{eq:exist-LZ},
		\[
		\norm{L_kv_k}_{\mu_k}
		\le \norm{\Pi_k^\perp L_kv_k}_{\mu_k}
		+C\sum_{j=0}^2 |(v_k,L_kZ_{j,k})_{\mu_k}|=o(1).
		\]
		
		Since $\Omega$ is smooth and bounded, the Sobolev extension theorem
		gives a linear operator $\mathcal E\colon H^1(\Omega)\to H^1(\R^3)$
		such that, for every $v\in H^1(\Omega)$,
		\[
		(\mathcal E v)(x)=v(x)\quad\text{for a.e. }x\in\Omega,
		\qquad
		\norm{\mathcal E v}_{H^1(\R^3)}\le C_\Omega\norm{v}_{H^1(\Omega)},
		\]
		where $C_\Omega>0$ depends only on $\Omega$.
		Write $\Omega_k=\Omega_{\delta_k,P_k}$ and set
		\[
		w_k(y)=\sqrt{\delta_k}\,\mathcal E(v_k-\bar v_k)(P_k+\delta_k R_{P_k}y).
		\]
		By Poincar\'e's inequality, \eqref{eq:exist-mean} and \eqref{eq:exist-range}, we have
		\[
		|\nabla w_k|_{2,\R^3}+|w_k|_{6,\R^3}\le C,\qquad
		\sqrt{\delta_k}\,|\bar v_k|\le C\sqrt{\delta_k/\mu_k}=o(1).
		\]
		Passing to a subsequence, we have $w_k\rightharpoonup w$ in
		$D^{1,2}(\R^3)$. By the compact embedding of $D^{1,2}(\R^3)$
		into $L^2(\R^3,U_*^4\,\dd y)$ (see \cite[Appendix]{BE}),
		we obtain
		\[
		\int_{\R^3}U_*^4|w_k-w|^2\,\dd y\to0.
		\]
		Since $\mathbf{1}_{\Omega_k}\to\mathbf{1}_{\R^3_+}$ almost everywhere
		and $U_*^4\in L^1(\R^3)$, it follows from $(L_kv_k,v_k)_{\mu_k}=o(1)$ that
		\begin{equation}\label{eq:exist-nonzero}
			1=5\lim_{k\to\infty}\int_{\Omega_k}U_*^4(w_k+\sqrt{\delta_k}\,\bar v_k)^2\,\dd y
			=5\int_{\R^3_+}U_*^4w^2\,\dd y.
		\end{equation}
		
		For $\psi\in C_c^\infty(\R^3)$, set
		$\psi_k(x)=\delta_k^{-1/2}\psi(\delta_k^{-1}R_{P_k}^{\,T}(x-P_k))$.
		Since $\norm{\psi_k}_{\mu_k}=O(1)$ and $|\psi_k|_2=O(\delta_k)$,
		passing to the limit in $(L_kv_k,\psi_k)_{\mu_k}=o(1)$ gives
		\[
		\int_{\R^3_+}\nabla w\cdot\nabla\psi\,\dd y
		=5\int_{\R^3_+}U_*^4w\psi\,\dd y.
		\]
		Similarly, \eqref{eq:exist-strong} and the fact $(v_k,Z_{j,k})_{\mu_k}=0$ yield
		\[
		\int_{\R^3_+}\nabla w\cdot\nabla z_j\,\dd y=0\qquad(j=0,1,2).
		\]
		Since $w$ is a weak solution of \eqref{eq:exist-half}, there exist
		$c_0,c_1,c_2\in\R$ such that $w=\sum_{j=0}^2c_jz_j$ in $\R^3_+$.
		Hence, by the orthogonality conditions,
		\[
		\int_{\R^3_+}|\nabla w|^2\,\dd y
		=\sum_{j=0}^2c_j\int_{\R^3_+}\nabla w\cdot\nabla z_j\,\dd y=0.
		\]
		Thus $w$ is constant in $\R^3_+$. Since $w\in L^6(\R^3_+)$,
		we obtain $w\equiv0$ in $\R^3_+$, contradicting \eqref{eq:exist-nonzero}.
		This proves \eqref{eq:exist-inverse}.
		
		By \eqref{eq:exist-inverse}, $\Pi^\perp L$ is injective on $K^\perp$.
		We now aim to prove that its range is closed. Let $v_k\in K^\perp$ and suppose
		that $\Pi^\perp Lv_k\to w$ in $K^\perp$. Applying
		\eqref{eq:exist-inverse} to $v_k-v_\ell$, we obtain
		\[
		\norm{v_k-v_\ell}_\mu
		\le C\norm{\Pi^\perp Lv_k-\Pi^\perp Lv_\ell}_\mu\to0
		\qquad\text{as }k,\ell\to\infty.
		\]
		Since $K^\perp$ is complete, $v_k\to v$ for some $v\in K^\perp$.
		By continuity, $\Pi^\perp Lv=w$, so the range of $\Pi^\perp L$ is closed.
		
		If $\varphi\in K^\perp$ is orthogonal to this range,
		then the self-adjointness of $L$ gives
		\[
		(v,\Pi^\perp L\varphi)_\mu=(\Pi^\perp Lv,\varphi)_\mu=0
		\qquad\text{for all }v\in K^\perp.
		\]
		Thus $\Pi^\perp L\varphi=0$, so $\varphi=0$. Hence the range is both
		closed and dense in $K^\perp$ and equals $K^\perp$. This proves that
		$\Pi^\perp L\colon K^\perp\to K^\perp$ is invertible.
	\end{proof}
	
	With the inverse obtained in Lemma~\ref{lem:exist-inverse}, we can now
	solve the projected equation. The next lemma reduces the construction
	of a solution of \eqref{eq:main} to finding a critical point of a
	function of $\delta$ and $P$.
	
	\begin{lemma}\label{lem:exist-reduction}
		For all sufficiently small $\mu>0$, all $P\in\partial\Omega$ and
		all $\delta$ satisfying \eqref{eq:exist-range}, there exists
		$\phi=\phi_{\delta,P}\in K^\perp$ such that
		\begin{equation}\label{eq:exist-projection}
			\Pi^\perp\nabla J_\mu(W+\phi)=0,\qquad
			\norm{\phi}_\mu\le C\sqrt\delta .
		\end{equation}
		For each sufficiently small $\mu>0$, the map
		\[
		(\delta,P)\in (0,e^{-\tau_0/\mu})\times\partial\Omega
		\longmapsto \phi_{\delta,P}\in H^1(\Omega)
		\]
		is of class $C^2$. The reduced energy $F_\mu(\delta,P)=J_\mu(W+\phi)$ satisfies
		\begin{equation}\label{eq:exist-reduced}
			F_\mu(\delta,P)=\frac{\sqrt3\,\pi^2}{8}
			-\frac{\pi\sqrt3}{2}\,\delta
			\left(H(P)\log\frac1\delta+\frac{4\pi}{\mu|\Omega|}\right)+O(\delta).
		\end{equation}
		The bound on $\norm{\phi}_\mu$ in \eqref{eq:exist-projection} and
		the $O(\delta)$ remainder in \eqref{eq:exist-reduced} hold with
		constants independent of $\mu$, $\delta$ and $P$.
		At any interior critical point of $F_\mu$, the function $W+\phi$ is a
		critical point of $J_\mu$.
	\end{lemma}
	
	\begin{proof}
		We first compare the linearization at $W+\phi$ with $L$.
		Fix $A>0$ and suppose that $\norm{\phi}_\mu\le A\sqrt\delta$.
		For $u,v,w\in H^1(\Omega)$, differentiating $J_\mu$ gives
		\[
		\begin{aligned}
			(\nabla J_\mu(u),w)_\mu
			=(u,w)_\mu-\int_\Omega u_+^5w\dx,\qquad
			\bigl(D(\nabla J_\mu)(u)[v],w\bigr)_\mu
			=(v,w)_\mu-5\int_\Omega u_+^4vw\dx.
		\end{aligned}
		\]
		Taking $u=W+\phi$ and subtracting $(Lv,w)_\mu$, we obtain
		\[
		\Bigl(\bigl(D(\nabla J_\mu)(W+\phi)-L\bigr)[v],w\Bigr)_\mu
		=-5\int_\Omega\bigl((W+\phi)_+^4-U^4\bigr)vw\dx.
		\]
		By \eqref{eq:exist-zero-mean} and \eqref{eq:exist-mean}, for $0<\mu\le1$,
		\[
		|v|_6
		\le|v-\bar v|_6+|\Omega|^{1/6}|\bar v|
		\le C(1+\mu^{-1/2})\norm{v}_\mu
		\le C\mu^{-1/2}\norm{v}_\mu.
		\]
		Then it follows from H\"older's inequality 
		that
		\[
		\begin{aligned}
			\left|\Bigl(\bigl(D(\nabla J_\mu)(W+\phi)-L\bigr)[v],w\Bigr)_\mu\right|
			\le 5|(W+\phi)_+^4-U^4|_{3/2}|v|_6|w|_6 \le C\mu^{-1}|(W+\phi)_+^4-U^4|_{3/2}
			\norm{v}_\mu\norm{w}_\mu.
		\end{aligned}
		\]
		
		Applying the same $L^6$ estimate to $\phi$ gives
		\[
		\begin{aligned}
			|W+\phi-U|_6
			\le|\Omega|^{1/6}b+C\mu^{-1/2}\norm{\phi}_\mu\le C_A\bigl(b+\sqrt{\delta/\mu}\bigr)=o(1)
		\end{aligned}
		\]
		by \eqref{eq:exist-range}. Hence \eqref{eq:exist-mass} implies
		$|W+\phi|_6\le|U|_6+|W+\phi-U|_6\le C$.
		Since $U>0$, we have $|(W+\phi)_+-U|\le|W+\phi-U|$.
		Noticing that
		\[
		\bigl|(W+\phi)_+^4-U^4\bigr|
		\le C|W+\phi-U|\bigl(|W+\phi|^3+U^3\bigr),
		\]
		we deduce from H\"older's inequality that
		\[
		\begin{aligned}
			|(W+\phi)_+^4-U^4|_{3/2}
			\le C|W+\phi-U|_6
			\bigl(|W+\phi|_6^3+|U|_6^3\bigr) \le C_A\bigl(b+\sqrt{\delta/\mu}\bigr).
		\end{aligned}
		\]
		Taking the supremum over $\norm{v}_\mu=\norm{w}_\mu=1$ in the
		bilinear estimate and using the definition of $b$ and
		\eqref{eq:exist-range}, we conclude that
		\begin{equation}\label{eq:exist-operator}
			\begin{aligned}
				\norm{D(\nabla J_\mu)(W+\phi)-L}_{*}
				\le C\mu^{-1}|(W+\phi)_+^4-U^4|_{3/2}\le C_A\mu^{-1}\bigl(b+\sqrt{\delta/\mu}\bigr) \le C_A\frac{\sqrt\delta}{\mu^2}
				=o(1).
			\end{aligned}
		\end{equation}
		Define $\mathcal T\colon K^\perp\to K^\perp$ by
		\[
		\mathcal T(\phi):=
		\phi-(\Pi^\perp L|_{K^\perp})^{-1}
		\Pi^\perp\nabla J_\mu(W+\phi).
		\]
		By \eqref{eq:exist-inverse} and \eqref{eq:exist-error}, we have
		\[
		\norm{\mathcal T(0)}_\mu
		=\norm{(\Pi^\perp L|_{K^\perp})^{-1}\Pi^\perp\nabla J_\mu(W)}_\mu
		\le C\norm{\nabla J_\mu(W)}_\mu
		\le C\sqrt\delta.
		\]
		For $\phi\in K^\perp$ with $\norm{\phi}_\mu\le A\sqrt\delta$,
		\eqref{eq:exist-inverse} and \eqref{eq:exist-operator} give
		\[
		\begin{aligned}
			\norm{D\mathcal T(\phi)}_{*}
			=\sup_{\substack{v\in K^\perp\\ \norm{v}_\mu=1}}
			\norm{(\Pi^\perp L|_{K^\perp})^{-1}\Pi^\perp
				\bigl(L-D(\nabla J_\mu)(W+\phi)\bigr)[v]}_\mu\le C\norm{D(\nabla J_\mu)(W+\phi)-L}_{*}=o(1).
		\end{aligned}
		\]
		Fix $A>2C$ and take $\mu>0$ sufficiently small that
		$\norm{D\mathcal T(\phi)}_{*}\le\tfrac12$ on the closed ball
		$\{\phi\in K^\perp:\norm{\phi}_\mu\le A\sqrt\delta\}$. Since
		\[
		\norm{\mathcal T(\phi)}_\mu
		\le\norm{\mathcal T(0)}_\mu+\tfrac12\norm{\phi}_\mu
		\le A\sqrt\delta,
		\]
		$\mathcal T$ is a contraction of this ball into itself.
		The unique fixed point $\phi_{\delta,P}$ of $\mathcal T$ in this ball
		satisfies \eqref{eq:exist-projection}.
		
		Fix $\mu>0$ sufficiently small and recall $q=(\delta,s_1,s_2)$.
		For $v\in H^1(\Omega)$, write
		$v-\Pi^\perp v=\sum_{j=0}^2 a_j Z_j$. Since $(\Pi^\perp v,Z_i)_\mu=0$,
		\[
		\sum_{j=0}^2 (Z_i,Z_j)_\mu a_j=(v,Z_i)_\mu,
		\qquad i=0,1,2.
		\]
		By \eqref{eq:exist-gram} and the positive definiteness of the limiting
		matrix, we obtain that the coefficient matrix $G(q)=\bigl((Z_i,Z_j)_\mu\bigr)_{i,j=0}^2$
		is invertible. Solving for $a_0,a_1,a_2$ gives
		\[
		\Pi^\perp v=v-\sum_{i,j=0}^2
		\bigl(G(q)^{-1}\bigr)_{ij}(v,Z_j)_\mu Z_i.
		\]
		By \eqref{eq:exist-W}, we know that $W$ and $Z_j=\delta\,\partial_{q_j}U$
		depend smoothly on $q$ for $\delta>0$. Since $G(q)^{-1}$ also depends
		smoothly on $q$, the projection formula shows that $q\mapsto\Pi^\perp$
		is smooth in the operator norm $\norm{\cdot}_{*}$.
		
		By H\"older's inequality, the map $\mathcal N(v)=(v_+)^5$ is of class
		$C^2$ from $L^6(\Omega)$ to $L^{6/5}(\Omega)$. For $h_1,h_2\in L^6(\Omega)$,
		the first and second Fr\'echet derivatives of $\mathcal N$ at $v$ satisfy
		\[
		D\mathcal N(v)[h_1]=5(v_+)^4h_1,\qquad
		D^2\mathcal N(v)[h_1,h_2]=20(v_+)^3h_1h_2.
		\]
		On the fixed space $H^1(\Omega)$, define
		\[
		\mathcal P(q,v):=(I-\Pi^\perp)v
		+\Pi^\perp\nabla J_\mu(W+\Pi^\perp v).
		\]
		By the embedding $H^1(\Omega)\hookrightarrow L^6(\Omega)$,
		we know that $\mathcal P$ is of class $C^2$ in $(q,v)$.
		Since
		\[
		(I-\Pi^\perp)v\in K,\qquad
		\Pi^\perp\nabla J_\mu(W+\Pi^\perp v)\in K^\perp,
		\]
		orthogonality gives
		\[
		\norm{\mathcal P(q,v)}_\mu^2
		=\norm{(I-\Pi^\perp)v}_\mu^2
		+\norm{\Pi^\perp\nabla J_\mu(W+\Pi^\perp v)}_\mu^2.
		\]
		Since $\Pi^\perp v=v$ exactly when $v\in K^\perp$, we have
		$\mathcal P(q,v)=0$ if and only if $v\in K^\perp$ and
		$\Pi^\perp\nabla J_\mu(W+v)=0$.
		For $\phi=\phi_{\delta,P}$, $h\in K$ and $\psi\in K^\perp$,
		\[
		\begin{aligned}
			D_v\mathcal P(q,\phi)[h+\psi]
			=h+\Pi^\perp L\bigl(\psi-D\mathcal T(\phi)[\psi]\bigr).
		\end{aligned}
		\]
		Since $\norm{D\mathcal T(\phi)}_{*}\le\tfrac12$, on $K^\perp$ we have
		\[
		(I-D\mathcal T(\phi))^{-1}
		=\sum_{\ell=0}^\infty\bigl(D\mathcal T(\phi)\bigr)^\ell.
		\]
		By Lemma~\ref{lem:exist-inverse}, $D_v\mathcal P(q,\phi)$ is therefore
		invertible on $H^1(\Omega)=K\oplus K^\perp$.
		At the fixed point $\phi=\mathcal T(\phi)$, we have
		\[
		\norm{\phi}_\mu\le C\sqrt\delta+\tfrac12\norm{\phi}_\mu,
		\qquad
		\norm{\phi}_\mu\le 2C\sqrt\delta<A\sqrt\delta.
		\]
		The implicit function theorem gives a local $C^2$ solution $v(q)$
		of $\mathcal P(q,v(q))=0$. By continuity, $\norm{v(q)}_\mu<A\sqrt\delta$
		in a neighborhood of the chosen parameter. Since $\mathcal T(v(q))=v(q)$,
		uniqueness gives $v(q)=\phi_{\delta,P}$ throughout this neighborhood.
		
		By \eqref{eq:exist-weight} and \eqref{eq:exist-operator},
		\[
		\begin{aligned}
			\sup_{\substack{0\le t\le 1\\ \norm{v}_\mu=\norm{w}_\mu=1}}
			|D^2J_\mu(W+t\phi)[v,w]|\le \norm{L}_{*}+o(1)\le C.
		\end{aligned}
		\]
		Hence Taylor's expansion gives
		\[
		|F_\mu(\delta,P)-J_\mu(W)|
		\le \norm{\nabla J_\mu(W)}_\mu\norm{\phi}_\mu+C\norm{\phi}_\mu^2
		\le C\delta ,
		\]
		which proves \eqref{eq:exist-reduced}.
		
		By \eqref{eq:exist-projection}, we write
		$\nabla J_\mu(W+\phi)=\sum_{i=0}^2 c_i Z_i$.
		At a critical point of $F_\mu$ we have
		\[
		0=\delta\,\partial_{q_j}F_\mu
		=\sum_{i=0}^2 c_i (Z_i,\delta\,\partial_{q_j}(W+\phi))_\mu
		\qquad (j=0,1,2).
		\]
		Differentiating $(Z_i,\phi)_\mu=0$ gives
		\[
		(Z_i,\delta\,\partial_{q_j}(W+\phi))_\mu
		=(Z_i,Z_j)_\mu+(Z_i,\delta\,\partial_{q_j}b)_\mu
		-(\delta\,\partial_{q_j}Z_i,\phi)_\mu.
		\]
		It follows from the definition of $b$ that
		\begin{equation}\label{eq:exist-b-derivatives}
			\delta\,\partial_\delta b=\frac b2,\qquad
			\partial_{s_1}b=\partial_{s_2}b=0,\qquad
			\norm{b}_\mu=\sqrt{\mu|\Omega|}\,b=O(\sqrt{\delta/\mu}).
		\end{equation}
		Since $(q_0,q_1,q_2)=(\delta,s_1,s_2)$, we obtain from
		\eqref{eq:exist-b-derivatives}, \eqref{eq:exist-Z-norms} and
		\eqref{eq:exist-range} that
		\begin{align*}
			|(Z_i,\delta\,\partial_{q_0}b)_\mu|
			&=\tfrac12|(Z_i,b)_\mu|
			\le\tfrac12\norm{Z_i}_\mu\norm{b}_\mu
			\le C\sqrt{\delta/\mu}=o(1),
		\end{align*}
		and
		$$
		(Z_i,\delta\,\partial_{q_j}b)_\mu
		=0,\qquad j=1,2.
		$$
		By \eqref{eq:exist-Z-norms} and \eqref{eq:exist-projection},
		$|(\delta\,\partial_{q_j}Z_i,\phi)_\mu|\le C\sqrt\delta$.
		Consequently,
		\[
		(Z_i,\delta\,\partial_{q_j}(W+\phi))_\mu
		=(Z_i,Z_j)_\mu+o(1),\qquad 0\le i,j\le 2.
		\]
		Hence the coefficient matrix is invertible
		by \eqref{eq:exist-gram}, and all $c_i$ vanish.
	\end{proof}
	
	We now use the expansion \eqref{eq:exist-reduced} to find an
	interior maximum $(\delta_\mu,P_\mu)$ of $F_\mu$. By
	Lemma~\ref{lem:exist-reduction}, this choice of scale and center
	makes $W+\phi$ a critical point of $J_\mu$.
	
	\begin{proof}[Proof of Proposition~\ref{prop:existence}]
		Set $m=-\min_{\partial\Omega}H>0$ and choose
		$0<\tau_0<\frac{4\pi}{|\Omega|m}$ in \eqref{eq:exist-range}.
		To locate the maximum of the reduced energy, we write
		\[
		s=\log\frac1\delta-\frac{4\pi}{\mu|\Omega|m},\qquad
		\delta=\delta(s):=\exp\!\left(-\frac{4\pi}{\mu|\Omega|m}-s\right).
		\]
		Then \eqref{eq:exist-reduced} gives
		\begin{equation}\label{eq:exist-max}
			\begin{aligned}
				\frac{2}{\pi\sqrt3}\exp\!\left(\frac{4\pi}{\mu|\Omega|m}\right)
				\left(F_\mu(\delta,P)-\frac{\sqrt3\,\pi^2}{8}\right) =e^{-s}\left[ms-(H(P)+m)\log\frac1\delta+R_\mu(s,P)\right],
			\end{aligned}
		\end{equation}
		where $|R_\mu(s,P)|\le C$ whenever $P\in\partial\Omega$ and
		$\delta=\delta(s)$ satisfies \eqref{eq:exist-range}.
		Choose $P_*\in\partial\Omega$ with $H(P_*)=-m$ and fix $s_0>C/m$.
		For sufficiently small $\mu>0$,
		\[
		e^{-s_0}\bigl[ms_0+R_\mu(s_0,P_*)\bigr]\ge e^{-s_0}(ms_0-C)>0.
		\]
		For every $P\in\partial\Omega$, we have $H(P)+m\ge0$. Thus
		\[
		e^{-s}\left[ms-(H(P)+m)\log\frac1\delta+R_\mu(s,P)\right]
		\le e^{-s}(ms+C).
		\]
		Choose $s_*>s_0$ so large that
		\[
		-ms_*+C<0,\qquad e^{-s_*}(ms_*+C)<e^{-s_0}(ms_0-C).
		\]
		Since $\tau_0<4\pi/(|\Omega|m)$, for $|s|\le s_*$ and all sufficiently
		small $\mu>0$ we have
		\[
		\log\frac1\delta=\frac{4\pi}{\mu|\Omega|m}+s
		\ge\frac{4\pi}{\mu|\Omega|m}-s_*>\frac{\tau_0}{\mu}.
		\]
		It follows from \eqref{eq:exist-max} and the choice of $s_*$ that
		\[
		F_\mu(\delta(\pm s_*),P)<F_\mu(\delta(s_0),P_*)
		\qquad\text{for all }P\in\partial\Omega.
		\]
		Hence $(s,P)\mapsto F_\mu(\delta(s),P)$ attains its maximum on
		$[-s_*,s_*]\times\partial\Omega$ at some $(s_\mu,P_\mu)$ with
		$-s_*<s_\mu<s_*$. Since $\delta'(s)=-\delta(s)\ne0$,
		$(\delta_\mu,P_\mu)$ is a critical point of $F_\mu$, where
		$\delta_\mu=\delta(s_\mu)$. The bound $|s_\mu|<s_*$ gives
		\eqref{eq:exist-delta}. Moreover, since
		$F_\mu(\delta_\mu,P_\mu)>\frac{\sqrt3\,\pi^2}{8}$,
		\eqref{eq:exist-max} gives
		\[
		0\le H(P_\mu)+m
		\le \frac{ms_*+C}{\log(1/\delta_\mu)}
		=O(\mu).
		\]
		Hence $H(P_\mu)\to\min_{\partial\Omega}H$.
		
		For $u_\mu=W+\phi$ at $(\delta_\mu,P_\mu)$, the definition of $b$
		and \eqref{eq:exist-projection} give
		\begin{equation}\label{eq:exist-closeness}
			\norm{u_\mu-U_{\delta_\mu}(\,\cdot-P_\mu)}_{H^1(\Omega)}
			\le C\left(\frac{\sqrt{\delta_\mu}}{\mu}
			+\sqrt{\frac{\delta_\mu}{\mu}}\right)\to0 .
		\end{equation}
		By Lemma~\ref{lem:exist-reduction}, $\nabla J_\mu(u_\mu)=0$, and
		testing with the negative part of $u_\mu$ shows that $u_\mu$ is a
		nonnegative weak solution of \eqref{eq:main}.
		For sufficiently small $\mu>0$, $u_\mu$ is nonconstant since
		\[
		J_\mu(u_\mu)=F_\mu(\delta_\mu,P_\mu)>\frac{\sqrt3\,\pi^2}{8}
		>J_\mu(\mu^{1/4})=\frac{|\Omega|\mu^{3/2}}{3}>J_\mu(0).
		\]
		The regularity argument of Cherrier~\cite[Theorem~1]{Cherrier}
		gives $u_\mu\in C^2(\overline\Omega)$. The strong maximum principle and Hopf's
		lemma then give $u_\mu>0$ on $\overline\Omega$.
	\end{proof}
	
	\section{Proof of Theorem~\ref{thm:existence}}\label{sec:rigidity}
	
	To complete the proof of Theorem~\ref{thm:existence}, we establish the
	following proposition on the nonexistence of nonconstant positive solutions.
	
	\begin{proposition}\label{prop:nonexistence}
		Let $\Omega\subset\R^3$ be a smooth bounded connected domain such that
		$H\ge0$ on $\partial\Omega$. There exists $\mu_0=\mu_0(\Omega)>0$
		such that, for every $0<\mu<\mu_0$, the only positive solution
		of \eqref{eq:main} is $u\equiv\mu^{1/4}$.
	\end{proposition}
	
	For $f\in C^2(\overline\Omega;\R)$, set
	\begin{equation}\label{eq:tensor-energies}
		T(f)=(\HS f-2\,\nabla f\otimes\nabla f)^\circ,
	\end{equation}
	and
	\[
	D(f)=\int_\Omega|\nabla f|^2\dx,\qquad
	E(f)=\int_\Omega|T(f)|^2\dx.
	\]
	For tangent vectors $X,Y$ to $\partial\Omega$, let
	\[
	S(X,Y):=\II(X,Y)-H\langle X,Y\rangle.
	\]
	Since $\kappa_1+\kappa_2=2H$, the tangential trace of $S$ is zero.
	We write $\nabla_T f=\nabla f-(\partial_\nu f)\nu$ on $\partial\Omega$.
	
	We first estimate the boundary integral involving the trace-free part
	$S$ of the second fundamental form. Even when $H\ge0$ on $\partial\Omega$,
	the integrand $S(\nabla_T f,\nabla_T f)$ may change sign.
	The following lemma allows us to control this integral without
	assuming that the domain is convex.
	
	\begin{lemma}\label{lem:flux}
		For every $f\in C^\infty(\overline\Omega)$,
		\begin{equation}\label{eq:flux}
			\left|\int_{\partial\Omega} S(\nabla_T f,\nabla_T f)\,\dd\sigma\right|
			\le C D(f)+C\sqrt{D(f)E(f)} .
		\end{equation}
	\end{lemma}
	\begin{proof}
		For each $y\in\partial\Omega$, let $\mathcal A(y)$ be the unique symmetric
		$3\times3$ matrix such that $\mathcal A(y)\nu(y)=0$ and
		\[
		\langle \mathcal A(y)X,Y\rangle=\II_y(X,Y)-H(y)\langle X,Y\rangle
		\qquad\text{for all }X,Y\in T_y\partial\Omega.
		\]
		For $\varepsilon>0$ sufficiently small, each point in
		\[
		U=\{x\in\overline\Omega:\operatorname{dist}(x,\partial\Omega)<\varepsilon\}
		\]
		can be written uniquely as $x=y-t\nu(y)$ with $y\in\partial\Omega$
		and $0\le t<\varepsilon$. 
		Choose $\chi\in C^\infty([0,\infty))$ with $0\le\chi\le1$ such that
		\[
		\chi(t)=1\quad\text{for }0\le t\le\frac{\varepsilon}{4},
		\qquad
		\chi(t)=0\quad\text{for }t\ge\frac{\varepsilon}{2}.
		\]
		Define
		\[
		X(x)=\chi(t)\bigl(\langle\mathcal A(y)\nabla f(x),\nabla f(x)\rangle\nu(y)
		-\langle\nu(y),\nabla f(x)\rangle\mathcal A(y)\nabla f(x)\bigr)
		\]
		for $x\in U$ and set $X=0$ on $\overline\Omega\setminus U$.
		On $\partial\Omega$, we have
		\begin{equation}\label{eq:flux-boundary}
			\langle X,\nu\rangle=\langle \mathcal A \nabla f,\nabla f\rangle
			=S(\nabla_T f,\nabla_T f).
		\end{equation}
		In the following calculation, $\nu$ and $\mathcal A$ are evaluated
		at $y$, and all derivatives are taken with respect to $x$.
		The product rule gives
		\begin{align*}
			\operatorname{div}\bigl(\langle\mathcal A\nabla f,\nabla f\rangle\nu\bigr)
			&=(\operatorname{div}\nu)\langle\mathcal A\nabla f,\nabla f\rangle+\langle(D_\nu\mathcal A)\nabla f,\nabla f\rangle
			+2(\HS f)(\nu,\mathcal A\nabla f),
		\end{align*}
		and
		\begin{align*}
			\operatorname{div}\bigl(\langle\nu,\nabla f\rangle\mathcal A\nabla f\bigr)
			&=\langle D_{\mathcal A\nabla f}\nu,\nabla f\rangle
			+(\HS f)(\mathcal A\nabla f,\nu)+\langle\nu,\nabla f\rangle
			\bigl(\langle\operatorname{div}\mathcal A,\nabla f\rangle+\mathcal A:\HS f\bigr).
		\end{align*}
		Here $(\operatorname{div}\mathcal A)_j=\sum_{i=1}^3\partial_i\mathcal A_{ij}$.
		Noticing that for $0\le t(x)\le\frac{\varepsilon}{2}$ we have
		\[
		\bigl|\nabla_x[\chi(t(x))]\bigr|
		+\bigl|\nabla_x[\nu(y(x))]\bigr|
		+\bigl|\nabla_x[\mathcal A(y(x))]\bigr|
		\le C,
		\]
		we thus obtain
		\begin{equation}\label{eq:flux-remainder}
			\operatorname{div} X=\chi(t)\bigl((\HS f)(\nu,\mathcal A \nabla f)
			-\langle \nu,\nabla f\rangle \mathcal A:\HS f\bigr)+\mathcal R,
			\qquad |\mathcal R|\le C|\nabla f|^2.
		\end{equation}
		Using the decomposition
		\[
		\HS f=T(f)+2\,\nabla f\otimes \nabla f+
		\tfrac13(\Delta f-2|\nabla f|^2)I
		\]
		and the facts that $\mathcal A\nu=0$ and $\tr \mathcal A=0$, we deduce
		\begin{equation}\label{eq:flux-divergence}
			\operatorname{div} X=\chi(t)\bigl(T(f)(\nu,\mathcal A \nabla f)
			-\langle \nu,\nabla f\rangle \mathcal A:T(f)\bigr)+\mathcal R.
		\end{equation}
		Combining \eqref{eq:flux-boundary}--\eqref{eq:flux-divergence}
		with the divergence theorem and the Cauchy--Schwarz inequality, we obtain
		\begin{align*}
			\left|\int_{\partial\Omega}S(\nabla_T f,\nabla_T f)\,\dd\sigma\right|
			\le C\int_\Omega\bigl(|T(f)|\,|\nabla f|+|\nabla f|^2\bigr)\dx\le C\sqrt{D(f)E(f)}+CD(f).
		\end{align*}
		This proves \eqref{eq:flux}.
	\end{proof}

	Let $u$ be a positive solution of \eqref{eq:main}. The strong maximum
	principle and the boundary point lemma give positivity up to the
	boundary. By elliptic regularity, $u\in C^\infty(\overline\Omega)$.
	Put $f=\log u$. By \eqref{eq:main}, we have
	\begin{equation}\label{eq:log-neumann}
		\langle\nabla f,\nu\rangle=\partial_\nu f
		=\frac{\partial_\nu u}{u}=0
		\qquad\text{on }\partial\Omega.
	\end{equation}
	Computing $\Delta f$ and integrating over $\Omega$ using
	\eqref{eq:log-neumann}, we obtain
	\begin{equation}\label{eq:log}
		\Delta f=\mu-u^4-|\nabla f|^2,\qquad
		D(f)+\int_\Omega u^4\dx=\mu|\Omega|.
	\end{equation}
	We now present an identity satisfied by $f$.
	
	\begin{lemma}\label{lem:longtensor}
		For $f=\log u$, we have
		\begin{equation}\label{eq:identity}
			E(f)+\int_{\partial\Omega}\II(\nabla f,\nabla f)\,\dd\sigma
			=\tfrac83\mu D(f).
		\end{equation}
	\end{lemma}
	\begin{proof}
		By \eqref{eq:tensor-energies} and $\operatorname{div}(\HS f)=\nabla\Delta f$,
		the product rule gives
		\begin{equation}\label{eq:div-tensor-expansion}
			\operatorname{div} T(f)=\tfrac23\nabla\Delta f
			-2(\Delta f)\nabla f-\tfrac23(\HS f)\nabla f.
		\end{equation}
		Differentiating the first identity in \eqref{eq:log} gives
		\begin{equation}\label{eq:grad-laplacian-log}
			\nabla\Delta f=-4u^4\nabla f-2(\HS f)\nabla f.
		\end{equation}
		By the definition of $T(f)$ in \eqref{eq:tensor-energies}, we have
		\begin{equation}\label{eq:hess-gradient}
			(\HS f)\nabla f=T(f)\nabla f
			+\tfrac13\bigl(\Delta f+4|\nabla f|^2\bigr)\nabla f.
		\end{equation}
		Substituting \eqref{eq:grad-laplacian-log} and \eqref{eq:hess-gradient}
		into \eqref{eq:div-tensor-expansion} and using \eqref{eq:log}, we obtain
		\begin{equation}\label{eq:div-tensor}
			\begin{aligned}
				\operatorname{div} T(f)
				=-2T(f)\nabla f
				-\tfrac83\bigl(\Delta f+|\nabla f|^2+u^4\bigr)\nabla f=-2T(f)\nabla f-\tfrac83\mu\nabla f.
			\end{aligned}
		\end{equation}
		Since $T(f)$ is trace-free, \eqref{eq:tensor-energies} gives
		\begin{equation}\label{eq:tensor-contraction}
			T(f):\HS f=|T(f)|^2+2T(f)(\nabla f,\nabla f).
		\end{equation}
		By the product rule, \eqref{eq:div-tensor} and \eqref{eq:tensor-contraction}, we obtain
		\begin{equation}\label{eq:tensor-interior}
			\operatorname{div}\bigl(T(f)\nabla f\bigr)
			=\langle\operatorname{div} T(f),\nabla f\rangle+T(f):\HS f
			=|T(f)|^2-\tfrac83\mu|\nabla f|^2.
		\end{equation}
		
		By \eqref{eq:log-neumann}, $\nabla f$ is tangent to $\partial\Omega$.
		Differentiating \eqref{eq:log-neumann} along $\nabla f$ and using the
		definition of the second fundamental form in \eqref{eq:second-fundamental-form},
		we obtain
		\begin{equation}\label{eq:neumann-hessian}
			\begin{aligned}
				0&=D_{\nabla f}\langle\nabla f,\nu\rangle=(\HS f)(\nabla f,\nu)+\II(\nabla f,\nabla f).
			\end{aligned}
		\end{equation}
		Taking the inner product of \eqref{eq:hess-gradient} with $\nu$ and using
		\eqref{eq:log-neumann} and \eqref{eq:neumann-hessian}, we obtain on $\partial\Omega$
		\begin{equation}\label{eq:tensor-normal}
			\begin{aligned}
				\langle T(f)\nabla f,\nu\rangle
				=(\HS f)(\nabla f,\nu)
				-\tfrac13\bigl(\Delta f+4|\nabla f|^2\bigr)\partial_\nu f=(\HS f)(\nabla f,\nu)=-\II(\nabla f,\nabla f).
			\end{aligned}
		\end{equation}
		Integrating \eqref{eq:tensor-interior} over $\Omega$ and applying the
		divergence theorem together with \eqref{eq:tensor-normal}, we obtain
		\[
		E(f)-\tfrac83\mu D(f)
		=\int_{\partial\Omega}\langle T(f)\nabla f,\nu\rangle\,\dd\sigma
		=-\int_{\partial\Omega}\II(\nabla f,\nabla f)\,\dd\sigma.
		\]
		This proves \eqref{eq:identity}.
	\end{proof}
	
	Assume $H\ge0$ on $\partial\Omega$ and $0<\mu\le1$.
	Since $\nabla f$ is tangential on $\partial\Omega$, we have
	\[
	\II(\nabla f,\nabla f)=H|\nabla f|^2+S(\nabla f,\nabla f).
	\]
	Lemmas~\ref{lem:flux} and~\ref{lem:longtensor} imply
	\[
	E(f)+\int_{\partial\Omega}H|\nabla f|^2\,\dd\sigma
	\le C D(f)+C\sqrt{E(f)D(f)}.
	\]
	By Young's inequality,
	\[
	C\sqrt{E(f)D(f)}\le\tfrac12 E(f)+\tfrac{C^2}{2}D(f).
	\]
	We then conclude from \eqref{eq:log} that
	\begin{equation}\label{eq:small}
		\tfrac12 E(f)+\int_{\partial\Omega}H|\nabla f|^2\,\dd\sigma\le C D(f),
		\qquad E(f)+D(f)\le C\mu .
	\end{equation}

	We next prove an $H^2$ estimate under the Neumann boundary condition.
	\begin{lemma}\label{lem:longhess}
		Let $v\in C^\infty(\overline\Omega)$ satisfy $\partial_\nu v=0$
		on $\partial\Omega$. Then
		\begin{equation}\label{eq:hess}
			\norm{v-\bar v}_{H^2(\Omega)}\le
			C\big(|(\HS v)^\circ|_2+|\nabla v|_2\big).
		\end{equation}
	\end{lemma}
	\begin{proof}
		The product rule and the fact $\operatorname{div}(\HS v)=\nabla\Delta v$ give
		\[
		\operatorname{div}\big((\Delta v)\nabla v\big)
		=\langle\nabla\Delta v,\nabla v\rangle+(\Delta v)^2,
		\qquad
		\operatorname{div}\big((\HS v)\nabla v\big)
		=\langle\nabla\Delta v,\nabla v\rangle+|\HS v|^2.
		\]
		Subtracting, we obtain
		\[
		\operatorname{div}\big((\Delta v)\nabla v-(\HS v)\nabla v\big)
		=(\Delta v)^2-|\HS v|^2.
		\]
		On $\partial\Omega$, $(\Delta v)\nabla v$ is tangential and
		$(\HS v)(\nabla v,\nu)=-\II(\nabla v,\nabla v)$. The divergence theorem then gives the Neumann case of Reilly's identity \cite{Reilly},
		\[
		\int_\Omega(\Delta v)^2\dx=\int_\Omega|\HS v|^2\dx
		+\int_{\partial\Omega}\II(\nabla v,\nabla v)\,\dd\sigma .
		\]
		Noticing that $$|(\HS v)^\circ|^2=|\HS v|^2-(\Delta v)^2/3,$$ we then obtain
		\begin{equation}\label{eq:hessian-decomposition}
			|\HS v|_2^2=\tfrac32|(\HS v)^\circ|_2^2
			+\tfrac12\int_{\partial\Omega}\II(\nabla v,\nabla v)\,\dd\sigma.
		\end{equation}
		
		We now estimate $\tfrac12\int_{\partial\Omega}\II(\nabla v,\nabla v)\,\dd\sigma$.
		Extend $\nu$ to a smooth vector field $Y$ on $\overline\Omega$
		supported near $\partial\Omega$. The divergence theorem gives
		\begin{equation}\label{eq:boundary-gradient}
			\begin{aligned}
				\int_{\partial\Omega}|\nabla v|^2\,\dd\sigma
				=\int_\Omega\big((\operatorname{div} Y)|\nabla v|^2+2(\HS v)(Y,\nabla v)\big)\dx \le C|\nabla v|_2^2+C|\HS v|_2|\nabla v|_2.
			\end{aligned}
		\end{equation}
		Since $\II$ is bounded on $\partial\Omega$, \eqref{eq:hessian-decomposition},
		\eqref{eq:boundary-gradient} and Young's inequality give
		\begin{align*}
			|\HS v|_2^2
			\le \tfrac32|(\HS v)^\circ|_2^2
			+C\int_{\partial\Omega}|\nabla v|^2\,\dd\sigma\le \tfrac32|(\HS v)^\circ|_2^2
			+\tfrac12|\HS v|_2^2+C|\nabla v|_2^2 .
		\end{align*}
		Subtracting $\tfrac12|\HS v|_2^2$ from both sides and applying Poincar\'e's inequality to $v-\bar v$, we obtain
		\begin{align*}
			\|v-\bar v\|_{H^2(\Omega)}
			\le C\big(|v-\bar v|_2+|\nabla v|_2+|\HS v|_2\big)\le C\big(|(\HS v)^\circ|_2+|\nabla v|_2\big).
		\end{align*}
		This completes the proof.
	\end{proof}
	
	\begin{proof}[Proof of Proposition~\ref{prop:nonexistence}]
		Assume $H\ge0$ on $\partial\Omega$ and $0<\mu\le1$.
		To apply Lemma~\ref{lem:longhess}, we first construct a function whose
		trace-free Hessian is a multiple of $T(f)$. Set
		\[
		v=\frac{e^{-2f}}{|e^{-2f}|_\infty}
		=\left(\frac{\min_{\overline\Omega} u}{u}\right)^2 .
		\]
		It satisfies $\partial_\nu v=0$, $0<v\le1$ and $\max_{\overline\Omega} v=1$. Direct differentiation gives
		\begin{equation}\label{eq:v}
			\nabla v=-2v\nabla f,\qquad
			(\HS v)^\circ=-2vT(f).
		\end{equation}
		By \eqref{eq:small}, \eqref{eq:hess} and \eqref{eq:v},
		\[
		\|v-\bar v\|_{H^2(\Omega)}
		\le 2C\big(\sqrt{D(f)}+\sqrt{E(f)}\big)
		\le C\sqrt{\mu}.
		\]
		In dimension three, $H^2(\Omega)$ embeds continuously into $C^0(\overline\Omega)$. Hence
		\begin{equation}\label{eq:profile-ratio}
			1-\left(\frac{\min_{\overline\Omega} u}{\max_{\overline\Omega} u}\right)^2
			=1-\min_{\overline\Omega} v
			\le 2|v-\bar v|_\infty\le C\sqrt{\mu}.
		\end{equation}
		Integrating \eqref{eq:main} over $\Omega$ gives
		\begin{equation}\label{eq:profile-extrema}
			(\min_{\overline\Omega} u)^4
			\le \frac{\int_\Omega u^5\dx}{\int_\Omega u\dx}
			=\mu\le(\max_{\overline\Omega} u)^4.
		\end{equation}
		Choose $\mu_1>0$ so that $C\sqrt{\mu}\le\tfrac12$ for $0<\mu<\mu_1$.
		Combining \eqref{eq:profile-ratio} with \eqref{eq:profile-extrema}, we obtain
		\begin{equation}\label{eq:profile-uniform}
			(1-C\sqrt{\mu})^{1/2}\mu^{1/4}
			\le \min_{\overline\Omega} u\le\mu^{1/4}\le\max_{\overline\Omega} u
			\le (1-C\sqrt{\mu})^{-1/2}\mu^{1/4}.
		\end{equation}
		More explicitly, integration of \eqref{eq:profile-uniform} gives
		\[
		(1-C\sqrt{\mu})^3 \le
		\frac{\int_\Omega u^6\dx}{\mu^{3/2}|\Omega|}
		\le (1-C\sqrt{\mu})^{-3}.
		\]
		By \eqref{eq:profile-uniform}, we get $(\max_{\overline\Omega} u)^4\le4\mu$ for $0<\mu<\mu_1$.
		
		Let $\lambda_1^N>0$ be the first positive Neumann eigenvalue of $-\Delta$
		in $\Omega$.
		Since $\int_\Omega(u-\bar u)\dx=0$, the variational characterization of
		$\lambda_1^N$ gives the Poincar\'e--Wirtinger inequality
		(see \cite[proof of Lemma~2.1]{DKow})
		\begin{equation}\label{eq:neumann-poincare}
			\lambda_1^N|u-\bar u|_2^2
			\le \int_\Omega|\nabla(u-\bar u)|^2\dx
			=\int_\Omega|\nabla u|^2\dx.
		\end{equation}
		Testing \eqref{eq:main} with $u-\bar u$ and using $\partial_\nu u=0$, we obtain
		\begin{equation}\label{eq:test-mean}
			\int_\Omega|\nabla u|^2\dx+\mu\int_\Omega(u-\bar u)^2\dx
			=\int_\Omega(u^5-\bar u^5)(u-\bar u)\dx.
		\end{equation}
		Since $\min_{\overline\Omega} u\le u(x)\le\max_{\overline\Omega} u$ for every $x\in\overline\Omega$ and
		$\min_{\overline\Omega} u\le\bar u\le\max_{\overline\Omega} u$, the mean value theorem gives
		\begin{equation}\label{eq:power-difference}
			(u^5-\bar u^5)(u-\bar u)\le5(\max_{\overline\Omega} u)^4(u-\bar u)^2.
		\end{equation}
		We apply \eqref{eq:neumann-poincare} to the left-hand side of
		\eqref{eq:test-mean} and \eqref{eq:power-difference} to the right-hand side.
		Using \eqref{eq:profile-uniform}, we obtain
		\[
		(\lambda_1^N+\mu)|u-\bar u|_2^2
		\le 5(\max_{\overline\Omega} u)^4|u-\bar u|_2^2
		\le 20\mu|u-\bar u|_2^2 .
		\]
		Take $\mu_0=\min\{1,\mu_1,\lambda_1^N/19\}$. For $0<\mu<\mu_0$ we obtain
		$u=\bar u$ in $\Omega$. Substitution in \eqref{eq:main} gives $u=\mu^{1/4}$.
	\end{proof}
	
	\begin{proof}[Proof of Theorem~\ref{thm:existence}]
		If $\min_{\partial\Omega}H<0$, Proposition~\ref{prop:existence} provides
		a nonconstant positive solution satisfying
		\eqref{eq:exist-profile-3d} and \eqref{eq:exist-delta}. If $H\ge0$ on $\partial\Omega$,
		Proposition~\ref{prop:nonexistence} shows that $u\equiv\mu^{1/4}$ is the
		only positive solution of \eqref{eq:main} for all sufficiently small $\mu>0$.
	\end{proof}
	
	\section{Approximate solutions}\label{sec:analytic}
	
	We now turn to Theorem~\ref{thm:main}. In the following construction,
	$U$, $W$, $K$ and $\phi$ denote the bubble, the approximate solution,
	the finite-dimensional space and the correction, respectively.
	
	For $\Lambda=(\Lambda_1,\ldots,\Lambda_k)\in(0,\infty)^k$ and
	$Q=(Q_1,\ldots,Q_k)\in\Om^k$, let
	\[
	U=U_{1,0},\qquad U_i=U_{\Lambda_i,Q_i},\qquad
	U_\Sigma=\sum_{i=1}^k U_i ,
	\]
	where $U_{\Lambda_i,Q_i}$ is defined in \eqref{eq:bubble}.
	
	Set $h(x)=\dist(x,\bd)$ and $h_i=h(Q_i)$.
	Choose $h_0>0$ so that the nearest point projection $\pi$ onto
	$\bd$ is smooth on a neighborhood of $\{x\in\R^n\mid h(x)\le4h_0\}$.
	For $h(x)<4h_0$, set
	\[
	F(x)=x^*:=2\pi(x)-x.
	\]
	Let $\chi\in C^\infty(\overline\Omega)$ be a function
	depending on $h(x)$, with $0\le\chi\le1$, such that
	\[
	\chi(x)=
	\begin{cases}
		1, & h(x)\le h_0,\\
		0, & h(x)\ge 2h_0.
	\end{cases}
	\]
	Define
	\begin{equation}\label{an:profiles}
		\bar U_i(x)=\chi(x)U_i(x^*),\qquad
		W_i=U_i+\bar U_i,\qquad W=\sum_i W_i.
	\end{equation}
	Here and below, terms containing $x^*$ and a cutoff are extended
	by zero outside the support of that cutoff.
	For $x\in\bd$ and sufficiently small $t>0$, we have
	$\pi(x-t\nu(x))=\pi(x)=x$. Thus,
	$D\pi(x)\nu(x)=0$.
	It follows that $DF(x)\nu(x)=-\nu(x)$.
	Since $F(x)=x$
	on $\bd$, we have $\partial_\nu W_i=0$ there.
	
	For $h_i<4h_0$, set $Q_i^*=F(Q_i)$. For $i\ne j$, define
	\begin{equation}\label{an:parameters}
		\begin{alignedat}{2}
			&L_{ij}^2=\Lambda_i^2+\Lambda_j^2+|Q_i-Q_j|^2,\qquad
			&&\varepsilon_{ij}=\left(\frac{\Lambda_i\Lambda_j}{L_{ij}^2}\right)^{(n-2)/2},\\
			&L_{i^*j}^2=\Lambda_i^2+\Lambda_j^2+|Q_i^*-Q_j|^2,\qquad
			&&\bar\varepsilon_{ij}=\chi(Q_i)\left(\frac{\Lambda_i\Lambda_j}{L_{i^*j}^2}\right)^{(n-2)/2},\quad h_i<4h_0.
		\end{alignedat}
	\end{equation}
	For the remaining reflected interactions, set
	\begin{equation}\label{an:self-image}
		\bar\varepsilon_{ii}=\chi(Q_i)\left(\frac{\Lambda_i}{2h_i}\right)^{n-2}
		\quad\text{if }h_i<4h_0,\qquad
		\bar\varepsilon_{ij}=0
		\quad\text{for }1\le j\le k\text{ if }h_i\ge4h_0.
	\end{equation}
	Put
	\begin{equation}\label{eq:totals}
		D=\sum_{i=1}^k\Lambda_i^2,\qquad
		S=\sum_{1\leq i<j\leq k}\varepsilon_{ij}
		+\frac12\sum_{i=1}^k\sum_{j=1}^k\bar\varepsilon_{ij},
		\qquad \varepsilon=D+S.
	\end{equation}
	For fixed $\mu>0$, let $\varepsilon_0>0$ be a sufficiently small
	constant depending only on $n$, $\Om$ and $\mu$.
	For each integer $k\ge1$, define the set of admissible parameters by
	\begin{equation}\label{eq:parameter-space}
		\mathcal P_k:=\bigl\{(\Lambda,Q)\in(0,\infty)^k\times\Om^k
		\mid \varepsilon(\Lambda,Q)<\varepsilon_0\bigr\}.
	\end{equation}
	Throughout the reduction we take $(\Lambda,Q)\in\mathcal P_k$.
	We choose $\varepsilon_0$ so that the reduction and the energy expansion
	in Sections~\ref{sec:reduction} and~\ref{sec:energy} hold uniformly
	in $k$, the centers and the scales, and decrease it if necessary.
	
	\subsection{Preliminary estimates}
	
	For $\varepsilon<1$, we have
	\begin{equation}\label{an:height}
		\left(\frac{\Lambda_i}{h_i}\right)^{n-2}
		\le C\bigl(\bar\varepsilon_{ii}+\Lambda_i^{n-2}\bigr),
		\quad  1\le i\le k,\qquad
		\sum_{i=1}^k\left(\frac{\Lambda_i}{h_i}\right)^{n-2}
		\le C\varepsilon,\qquad
		\max_{1\le i\le k}\frac{\Lambda_i}{h_i}
		\le C\varepsilon^{1/(n-2)}.
	\end{equation}
	Indeed, if $h_i\le h_0$, then $\chi(Q_i)=1$ and
	$(\Lambda_i/h_i)^{n-2}=2^{n-2}\bar\varepsilon_{ii}$.
	If $h_i>h_0$, then $(\Lambda_i/h_i)^{n-2}\le h_0^{2-n}\Lambda_i^{n-2}$.
	Summing the first estimate and using
	$
	\sum_{i=1}^k\bar\varepsilon_{ii}\le 2S,\ 
	\sum_{i=1}^k\Lambda_i^{n-2}\le D^{(n-2)/2}\le D,
	$
	we obtain the second estimate. The third follows immediately.
	Taking $\varepsilon_0$ sufficiently small, we obtain $\Lambda_i<h_i$
	for every $(\Lambda,Q)\in\mathcal P_k$ and $1\le i\le k$.
	
	If $x\in\Om$ and $h(x)<4h_0$, then
	\begin{equation}\label{an:reflection-distance}
		C^{-1}(h_i+|x-Q_i|)\le |x^*-Q_i|
		\le C(h_i+|x-Q_i|).
	\end{equation}
	To prove \eqref{an:reflection-distance}, note that
	$\pi(x^*)=\pi(x)$ by the uniqueness of normal coordinates near $\bd$.
	Thus $h(x^*)=|x^*-\pi(x)|=|x-\pi(x)|=h(x)$.
	Since the line segment joining $x^*$ and $Q_i$ meets $\bd$
	at some point $P$, we have
	$|x^*-Q_i|=|x^*-P|+|P-Q_i|\ge h(x^*)+h_i=h(x)+h_i$.
	By the triangle inequality, we have
	$|x-Q_i|\le |x-x^*|+|x^*-Q_i|=2h(x)+|x^*-Q_i|$.
	Hence
	$h_i+|x-Q_i|\le h_i+2h(x)+|x^*-Q_i|\le 3|x^*-Q_i|$,
	which proves the lower bound.  
	The upper bound follows from
	$|x^*-Q_i|\le |x^*-x|+|x-Q_i|=2h(x)+|x-Q_i|
	\le 2h_i+3|x-Q_i|\le 3(h_i+|x-Q_i|)$,
	where we used $h(x)\le h_i+|x-Q_i|$.
	
	For $i\ne j$ and $h_i<4h_0$, \eqref{an:reflection-distance} gives
	$|Q_i^*-Q_j|\ge C^{-1}|Q_i-Q_j|$. Hence, by
	\eqref{an:parameters} and \eqref{an:self-image},
	\begin{equation}\label{an:reflection-interaction}
		\bar\varepsilon_{ij}\le C\varepsilon_{ij},
		\qquad i\ne j.
	\end{equation}
	Differentiating \eqref{an:profiles} and using \eqref{eq:bubble},
	\eqref{an:reflection-distance}, $\Lambda_i<h_i$ and the boundedness
	of $DF$ and $\nabla\chi$, we obtain
	\begin{equation}\label{an:reflection-profile}
		0\le\bar U_i
		\le C\Lambda_i^{(n-2)/2}
		(h_i+|x-Q_i|)^{2-n}\le C U_i,\qquad
		|\nabla\bar U_i|
		\le C\Lambda_i^{(n-2)/2}
		(h_i+|x-Q_i|)^{1-n}.
	\end{equation}
	
	Let $\tau_1,\ldots,\tau_k\in\R$ and let $X\in C^1(\overline\Om;\R^n)$
	be tangent to $\bd$. Its flow $\Phi(t,x)$ satisfies
	\[
	\partial_t\Phi(t,x)=X(\Phi(t,x)),\qquad \Phi(0,x)=x,\qquad
	x\in\overline\Om.
	\]
	By tangency, $\Phi(t,\Om)=\Om$ for $|t|$ small. We consider the variations
	\begin{equation}\label{an:variations}
		\Lambda_i(t)=e^{t\tau_i}\Lambda_i,\qquad
		Q_i(t)=\Phi(t,Q_i),\qquad
		\max_{1\le i\le k}|\tau_i|+\norm{X}_{C^1(\overline\Om)}\le1.
	\end{equation}
	Since $\mathcal P_k$ is open by \eqref{eq:totals} and
	\eqref{eq:parameter-space}, these variations remain in $\mathcal P_k$
	for $|t|$ sufficiently small. Set
	\begin{equation}\label{an:varied-profiles}
		U_i(t,x)=U_{\Lambda_i(t),Q_i(t)}(x),\qquad
		\bar U_i(t,x)=\chi(x)U_i(t,x^*),\qquad h_i(t)=h(Q_i(t)).
	\end{equation}
	For $i\ne j$, define $L_{ij}(t)$ and $L_{i^*j}(t)$ by
	\eqref{an:parameters}, with $Q_i^*(t)=F(Q_i(t))$ for $h_i(t)<4h_0$.
	For any other function $g$ of the parameters and $x$, write
	$g(t,x)=g_{\Lambda(t),Q(t)}(x)$. For smooth $g(t,x)$, set
	\begin{equation}\label{an:material}
		\dot g(0,x):=\left.\frac{d}{dt}g(t,\Phi(t,x))\right|_{t=0}
		=\partial_t g(0,x)+\nabla_x g(0,x)\cdot X(x).
	\end{equation}
	Since $X\cdot\nu=0$ on $\bd$, integration by parts gives
	\begin{equation}\label{an:transport}
		\begin{aligned}
			\left.\frac{d}{dt}\int_\Om g(t,x)\dx\right|_{t=0}
			=\int_\Om\bigl(\dot g(0,x)-\nabla_x g(0,x)\cdot X(x)\bigr)\dx =\int_\Om\bigl(\dot g(0,x)+g(0,x)\operatorname{div}X(x)\bigr)\dx .
		\end{aligned}
	\end{equation}
	For $g$ of class $C^1$ in $t$ with values in $H^1(\Om)$,
	we define $\dot g(0,\cdot)$ by the right-hand side of
	\eqref{an:material} in $L^2(\Om)$. Then \eqref{an:transport}
	follows by weak integration by parts.
	The following lemma is proved in the \hyperref[app:variations]{Appendix}.
	\begin{lemma}\label{lem:variations}
		For every variation in \eqref{an:variations}, the following estimates hold.
		\begin{enumerate}[beginpenalty=10000,topsep=3pt,itemsep=2pt,parsep=0pt]
			\item\label{it:varprofiles} For $1\le i\le k$,
			$
			|\dot U_i(0,x)|\le C U_i(x),\ 
			|\dot{\bar U}_i(0,x)|\le C\Lambda_i^{(n-2)/2}(h_i+|x-Q_i|)^{2-n}.
			$
			\item\label{it:varlengths} For $i\ne j$, we have
			$|\dot L_{ij}(0)|\le C L_{ij}$. If $h_i<4h_0$, we also have
			$|\dot L_{i^*j}(0)|\le C L_{i^*j}$.
		\end{enumerate}
	\end{lemma}
	
	For $x\in\Om$ with $h(x)<4h_0$, differentiating
	$h^2(x)=|x-\pi(x)|^2$ and using the fact that $\partial_j\pi(x)$
	is tangent to $\bd$ at $\pi(x)$, we obtain
	\[
	h(x)\partial_j h(x)
	=(x-\pi(x))\cdot(e_j-\partial_j\pi(x))
	=x_j-\pi_j(x),\qquad 1\le j\le n.
	\]
	Hence $\nabla h(x)=(x-\pi(x))/h(x)=-\nu(\pi(x))$.
	Since $X(\pi(x))\cdot\nu(\pi(x))=0$, we have
	\begin{equation}\label{an:height-derivative}
		\begin{aligned}
			&|\nabla h(x)\cdot X(x)|
			=|\nu(\pi(x))\cdot(X(x)-X(\pi(x)))|
			\le C|x-\pi(x)|=Ch(x),\\
			&|\dot h_i(0)|=|\nabla h(Q_i)\cdot X(Q_i)|\le Ch_i,\quad h_i<4h_0.
		\end{aligned}
	\end{equation}
	
	For $f\in(H^1(\Om))^*$, let $u=(-\Delta+\mu I)^{-1}f$
	be the unique weak solution of the homogeneous Neumann problem
	$
	(u,\varphi)_\mu=f[\varphi],\  \varphi\in H^1(\Om).
	$
	For $f\in L^{2n/(n+2)}(\Om)$, by the classical Green function
	estimate \cite[Corollary to Theorem~3.3]{Krasovskii}
	and a density argument, we have
	\begin{equation}\label{an:green}
		|(-\Delta+\mu I)^{-1}f(x)|
		\le C_\mu\int_\Om\frac{|f(y)|}{|x-y|^{n-2}}\,\dd y,
		\qquad \text{a.e. }x\in\Om.
	\end{equation}
	Since $-\Delta U_i=U_i^p$ in $\R^n$, the Newton potential
	representation gives
	\begin{equation}\label{an:green-bubble}
		\int_{\R^n}\frac{U_i^p(y)}{|x-y|^{n-2}}\,\dd y
		=(n-2)|\mathbb S^{n-1}|\,U_i(x),\qquad x\in\R^n.
	\end{equation}
	Hence \eqref{an:green} gives $|(-\Delta+\mu I)^{-1}f|\le C_\mu U_i$
	a.e. in $\Om$ whenever $|f|\le U_i^p$.	
	In the following estimate, allow $\Lambda_i,\Lambda_j\ge0$
	and $Q_i,Q_j\in\R^n$ with $L_{ij}>0$ as in \eqref{an:parameters}.
	For $a,b>0$ with $a+b>n$, we use the standard convolution bounds
	in the three cases below.
	\begin{equation}\label{an:convolution}
		\int_{\R^n}\frac{\dx}{(\Lambda_i+|x-Q_i|)^a(\Lambda_j+|x-Q_j|)^b}
		\le C
		\begin{cases}
			L_{ij}^{n-a-b}, & a,b<n,\\[3pt]
			\Lambda_i^{n-a}L_{ij}^{-b}, & a>n>b,\ \Lambda_i>0,\\[3pt]
			L_{ij}^{-n}\Bigl(1+\log\frac{L_{ij}^2}{\Lambda_i\Lambda_j}\Bigr),
			& a=b=n,\ \Lambda_i,\Lambda_j>0,
		\end{cases}
	\end{equation}
	where $C=C(n,a,b)$ is locally bounded in each of the indicated ranges.
	For $i\ne j$, integration by parts and \eqref{an:convolution}
	with $(a,b)=(n+2,n-2)$ and $(n-2,n-2)$, respectively, give
	\begin{equation}\label{an:cross}
		\int_{\R^n}U_i^p U_j\dx
		=\int_{\R^n}\nabla U_i\cdot\nabla U_j\dx
		\le C\varepsilon_{ij},\qquad
		\int_{\R^n}U_i U_j\dx\le C L_{ij}^2\varepsilon_{ij}.
	\end{equation}
	
	In estimating the error and the derivatives of the reduced
	energy, we need to control the interactions involving each
	$U_i$ separately. For $1\le i\le k$, set
	\[
	b_i=\Lambda_i^2+\bar\varepsilon_{ii}
	+\sum_{\substack{1\le j\le k\\j\ne i}}\varepsilon_{ij}.
	\]
	By \eqref{eq:totals} and \eqref{an:reflection-interaction},
	we have
	\begin{equation}\label{an:bi}
		\sum_{i=1}^k b_i
		=D+\sum_{i=1}^k\bar\varepsilon_{ii}
		+2\sum_{1\le i<j\le k}\varepsilon_{ij}
		\asymp\varepsilon.
	\end{equation}
	
	We also have that, for any fixed $\beta>0$, there exists
	$\kappa>0$ such that
	\begin{equation}\label{an:small}
		\sum_{\substack{1\le j\le k\\j\ne i}}
		L_{ij}^\beta\varepsilon_{ij}
		\le C\varepsilon^\kappa b_i,\qquad 1\le i\le k.
	\end{equation}
	Indeed, since $n\ge7$ and
	$\Lambda_i\Lambda_j\le D=\sum_{\ell=1}^k\Lambda_\ell^2
	\le\varepsilon$, by \eqref{an:parameters} we have
	\[
	\begin{aligned}
		\sum_{\substack{1\le j\le k\\j\ne i}}
		L_{ij}^{n-2}\varepsilon_{ij}
		=\sum_{\substack{1\le j\le k\\j\ne i}}
		(\Lambda_i\Lambda_j)^{(n-2)/2} \le D^{(n-6)/2}\Lambda_i^2
		\sum_{j=1}^k\Lambda_j^2
		=D^{(n-4)/2}\Lambda_i^2
		\le\varepsilon^{(n-4)/2}b_i.
	\end{aligned}
	\]
	For $0<\beta< n-2$, H\"older's inequality gives
	\[
	\begin{aligned}
		\sum_{\substack{1\le j\le k\\j\ne i}}
		L_{ij}^\beta\varepsilon_{ij}\le
		\Big(\sum_{\substack{1\le j\le k\\j\ne i}}
		L_{ij}^{n-2}\varepsilon_{ij}
		\Big)^{\frac{\beta}{n-2}}
		\Big(\sum_{\substack{1\le j\le k\\j\ne i}}
		\varepsilon_{ij}
		\Big)^{1-\frac{\beta}{n-2}}
		\le\varepsilon^{\frac{(n-4)\beta}{2(n-2)}}b_i.
	\end{aligned}
	\]
	For $\beta>n-2$, since
	$L_{ij}^2\le D+(\operatorname{diam}\Om)^2\le C$, we have
	\[
	\sum_{\substack{1\le j\le k\\j\ne i}}
	L_{ij}^\beta\varepsilon_{ij}
	\le C\sum_{\substack{1\le j\le k\\j\ne i}}
	L_{ij}^{n-2}\varepsilon_{ij}
	\le C\varepsilon^{(n-4)/2}b_i.
	\]
	
	To separate the pointwise maximum of the bubbles from the
	remaining terms, set
	\begin{equation}\label{an:decomposition}
		\begin{aligned}
			&M_0=\max_{1\le i\le k}U_i,\qquad
			V_i^0=\min\{U_i,U_\Sigma-U_i\},
			\quad\text{in }\R^n,\\
			&R_*=W-M_0,\qquad\
			V_i=V_i^0+\bar U_i,\quad\text{in }\Om.
		\end{aligned}
	\end{equation}
	
	\begin{lemma}\label{lem:profiles}
		The following estimates hold.
		\begin{enumerate}[beginpenalty=10000,topsep=3pt,itemsep=2pt,parsep=0pt]
			\item\label{it:minor} For all $t_1,\ldots,t_k\in\R$,
			\[
			\Big\|\sum_{i=1}^k |t_i|V_i\Big\|_{H^1(\Om)}^2
			\le C\sum_{i=1}^k b_i |t_i|^2 .
			\]
			\item\label{it:quadratic} We have
			\[
			|R_*|_{2^*}\le C\sqrt\varepsilon,\qquad
			\int_\Om M_0^pV_i\dx\le Cb_i\quad\text{for }1\le i\le k.
			\]
			\item\label{it:potential} For every $v\in H^1(\Om)$,
			\[
			\int_\Om W^{p-1}v^2\dx\le C_\mu \norm{v}_\mu^2 .
			\]
		\end{enumerate}
	\end{lemma}
	
	\begin{proof}
		\ref*{it:minor} Both $U_i$ and $U_\Sigma-U_i$ are superharmonic
		since $-\Delta U_j=U_j^p\ge0$ for $1\le j\le k$.
		Hence $V_i^0=\min\{U_i,U_\Sigma-U_i\}$ is weakly superharmonic
		and belongs to $D^{1,2}(\R^n)$.
		Testing $-\Delta V_i^0\ge0$ with $U_j-V_j^0\ge0$, we obtain
		\[
		\int_{\R^n}\nabla V_i^0\cdot\nabla V_j^0\dx
		\le\int_{\R^n}\nabla V_i^0\cdot\nabla U_j\dx
		=\int_{\R^n}V_i^0U_j^p\dx.
		\]
		By the above inequality and the Sobolev inequality,
		using $V_i^0\le U_i$ for $i\ne j$ and
		$V_i^0\le U_\Sigma-U_i$ for $i=j$,
		we deduce from \eqref{an:cross} that
		\[
		\begin{aligned}
			\Big\|\sum_{i=1}^k|t_i|V_i^0\Big\|_{H^1(\Om)}^2
			\le C\sum_{i=1}^k\sum_{j=1}^k
			|t_it_j|\int_{\R^n}V_i^0U_j^p\dx \le C\sum_{1\le i<j\le k}
			(|t_i|+|t_j|)^2\varepsilon_{ij}
			\le C\sum_{i=1}^k b_i|t_i|^2.
		\end{aligned}
		\]
		On the other hand, by \eqref{an:reflection-profile} and the
		boundedness of $\Om$, we have
		$
		|\nabla\bar U_i|+\bar U_i
		\le C\Lambda_i^{(n-2)/2}(h_i+|x-Q_i|)^{1-n}.
		$
		Applying \eqref{an:convolution} with $a=b=n-1$ and
		$\Lambda_i,\Lambda_j$ replaced by $h_i,h_j$, respectively,
		we obtain
		\[
		\begin{aligned}
			\int_\Om\bigl(|\nabla\bar U_i||\nabla\bar U_j|
			+\bar U_i\bar U_j\bigr)\dx\le C\left(\frac{\Lambda_i\Lambda_j}
			{h_i^2+h_j^2+|Q_i-Q_j|^2}\right)^{(n-2)/2}.
		\end{aligned}
		\]
		For $i=j$, by \eqref{an:height}, we have
		$
		\norm{\bar U_i}_{H^1(\Om)}^2
		\le C\left( \Lambda_i/h_i \right)^{n-2}
		\le C(\bar\varepsilon_{ii}+\Lambda_i^{n-2})
		\le Cb_i.
		$
		For $i\ne j$, since $h_i>\Lambda_i$ and $h_j>\Lambda_j$,
		we have
		$
		\int_\Om\bigl(|\nabla\bar U_i||\nabla\bar U_j|
		+\bar U_i\bar U_j\bigr)\dx
		\le C\left((\Lambda_i\Lambda_j)/L_{ij}^2\right)^{(n-2)/2}
		=C\varepsilon_{ij}.
		$
		Hence, using $2|t_it_j|\le |t_i|^2+|t_j|^2$
		and the definition of $b_i$, we obtain
		\[
		\Big\|\sum_{i=1}^k|t_i|\bar U_i\Big\|_{H^1(\Om)}^2
		\le C\sum_{i=1}^k b_i|t_i|^2.
		\]
		Thus we have proved \ref{it:minor} since $V_i=V_i^0+\bar U_i$.
		
		\ref*{it:quadratic} For each $x\in\Om$, choose $j$ such that $U_j(x)=M_0(x)$.
		For $i\ne j$, we have $U_\Sigma-U_i\ge U_j\ge U_i$, so $V_i=W_i$.
		Since $0\le V_j^0\le U_\Sigma-U_j\le R_*$, it follows that
		\begin{equation}\label{eq:minor-sum}
			R_*\le\sum_{i=1}^k V_i
			=\sum_{\substack{1\le i\le k\\i\ne j}}W_i+\bar U_j+V_j^0
			=R_*+V_j^0\le2R_*.
		\end{equation}
		By the Sobolev embedding, \ref{it:minor} with $t_i=1$ for $1\le i\le k$
		and \eqref{an:bi},
		\[
		|R_*|_{2^*}^2
		\le C\Big\|\sum_{i=1}^k V_i\Big\|_{H^1(\Om)}^2
		\le C\sum_{i=1}^k b_i\le C\varepsilon.
		\]
		By \eqref{an:reflection-profile} and \eqref{eq:bubble},
		\begin{equation}\label{an:self-integral}
			\int_\Om U_i^p\bar U_i\dx
			\le C\Lambda_i^{(n-2)/2}h_i^{2-n}
			\int_{\R^n}U_i^p\dx
			\le C(\Lambda_i/h_i)^{n-2}.
		\end{equation}
		For $1\le i\le k$, by \eqref{an:decomposition} and
		\eqref{an:reflection-profile}, we have
		$
		V_i\le U_\Sigma-U_i+\bar U_i
		=\sum_{\substack{1\le l\le k\\l\ne i}}U_l+\bar U_i,
		\  V_i\le W_i\le CU_i.
		$
		Since $M_0^p\le\sum_{l=1}^k U_l^p$,  we obtain
		\[
		\begin{aligned}
			\int_\Om M_0^pV_i\dx
			\le\int_\Om U_i^pV_i\dx
			+\sum_{\substack{1\le l\le k\\l\ne i}}
			\int_\Om U_l^pV_i\dx \le\int_\Om U_i^p\bar U_i\dx
			+\sum_{\substack{1\le l\le k\\l\ne i}}
			\int_\Om U_i^pU_l\dx
			+C\sum_{\substack{1\le l\le k\\l\ne i}}
			\int_\Om U_l^pU_i\dx.
		\end{aligned}
		\]
		Hence, by \eqref{an:self-integral}, \eqref{an:cross},
		\eqref{an:height} and the definition of $b_i$, we have
		\[
		\int_\Om M_0^pV_i\dx
		\le C(\Lambda_i/h_i)^{n-2}
		+C\sum_{\substack{1\le l\le k\\l\ne i}}\varepsilon_{il}
		\le C\Big(\Lambda_i^2+\bar\varepsilon_{ii}
		+\sum_{\substack{1\le l\le k\\l\ne i}}\varepsilon_{il}\Big)
		=Cb_i.
		\]
		
		\ref*{it:potential} Since $W=M_0+R_*$, $W\ge U_\Sigma$ and $1<p<2$,
		the mean value theorem gives
		\[
		W^{p-1}=\frac{M_0^p}{W}+\frac{W^p-M_0^p}{W}
		\le\frac{\sum_{i=1}^k U_i^p}{U_\Sigma}+pW^{p-2}R_*
		\le\frac{\sum_{i=1}^k U_i^p}{U_\Sigma}+pR_*^{p-1}.
		\]
		By the Sobolev extension theorem, take $w\in H^1(\R^n)$ with
		$w=v$ in $\Om$ and $\norm{w}_{H^1(\R^n)}\le C\norm{v}_{H^1(\Om)}$.
		Applying Picone's inequality \cite[Theorem~1.1]{AH} to $U_\Sigma$
		and compactly supported smooth functions, then passing to $w$
		by density and Fatou's lemma, we obtain
		\[
		\int_\Om\frac{\sum_{i=1}^k U_i^p}{U_\Sigma}v^2\dx
		\le\int_{\R^n}\frac{-\Delta U_\Sigma}{U_\Sigma}w^2\dx
		\le\int_{\R^n}|\nabla w|^2\dx
		\le C_\mu\norm{v}_\mu^2.
		\]
		By H\"older's inequality, \ref{it:quadratic} and the Sobolev embedding,
		\[
		\int_\Om R_*^{p-1}v^2\dx
		\le |R_*|_{2^*}^{p-1}|v|_{2^*}^2
		\le C_\mu\varepsilon^{(p-1)/2}\norm v_\mu^2.
		\]
		Combining these estimates proves \ref{it:potential}.
	\end{proof}
	
	\subsection{Error estimates}
	
	Since $\partial_\nu W=0$ on $\bd$ and $-\Delta U_i=U_i^p$ in $\R^n$,
	integration by parts in \eqref{eq:energy-functional} gives, for
	$\varphi\in H^1(\Om)$,
	\begin{equation}\label{an:residual-identity}
		J_\mu'(W)[\varphi]
		=\int_\Om\Big[\mu W-\sum_{i=1}^k\Delta\bar U_i
		-\Big(W^p-\sum_{i=1}^k U_i^p\Big)\Big]\varphi\dx.
	\end{equation}
	For the scale derivatives in Subsection~\ref{sec:unequal}, we estimate
	the linear terms in \eqref{an:residual-identity} with arbitrary weights.
	The following lemma is proved in the \hyperref[app:variations]{Appendix}.
	
	\begin{lemma}\label{lem:linearerror}
		The following estimates hold.
		\begin{enumerate}[beginpenalty=10000,topsep=3pt,itemsep=2pt,parsep=0pt]
			\item\label{it:defect} For every variation in \eqref{an:variations} and $1\le i\le k$,
			\[
			|\Delta\bar U_i(x)|
			+\left|\frac{d}{dt}(\Delta_x\bar U_i)(t,\Phi(t,x))\right|_{t=0}
			\le C\Big[
			\frac{\Lambda_i^{(n-2)/2}}{(h_i+|x-Q_i|)^{n-1}}
			+\frac{\Lambda_i^{(n+2)/2}}{(h_i+|x-Q_i|)^{n+2}}\Big],
			\quad x\in\Om.
			\]
			In particular, the same bound holds for
			$|\Lambda_i\partial_{\Lambda_i}\Delta\bar U_i|$.
			\item\label{it:linearzero} For $1\le i\le k$, let $g_i$ be measurable
			on $\Om$ and suppose that $|g_i|$ is bounded by $C_\mu U_i$
			plus the right-hand side of \ref{it:defect}. 
			Then, for all $t_1,\ldots,t_k\in\R$,
			\[
			\Big\|\sum_{i=1}^k |t_i|\,|g_i|\Big\|_{-1}^2
			\le C_\mu\varepsilon^\kappa\sum_{i=1}^k b_i|t_i|^2.
			\]
		\end{enumerate}
	\end{lemma}
	
	For the nonlinear term in \eqref{an:residual-identity}, we write
	\begin{equation}\label{eq:Fi}
		W^p-\sum_{i=1}^k U_i^p=\sum_{i=1}^k F_i,\qquad
		F_i=W^{p-1}W_i-U_i^p
		=U_i(W^{p-1}-U_i^{p-1})+\bar U_i W^{p-1}.
	\end{equation}
	
	\begin{lemma}\label{lem:nonlinearerror}
		The following estimates hold.
		\begin{enumerate}[beginpenalty=10000,topsep=3pt,itemsep=2pt,parsep=0pt]
			\item\label{it:pointwiseF} For $1\le i\le k$,
			$0\le F_i\le C W^{p-1}V_i$ in $\Om$.
			\item\label{it:Fzero} For all $t_1,\ldots,t_k\in\R$,
			$\big\|\sum_{i=1}^k |t_i|F_i\big\|_{-1}^2
			\le C_\mu\varepsilon^\kappa\sum_{i=1}^k b_i|t_i|^2$.
		\end{enumerate}
	\end{lemma}
	
	\begin{proof}
		\ref*{it:pointwiseF} Since $0<p-1<1$ and $0<U_i/W\le1$, we have
		$0\le1-(U_i/W)^{p-1}\le1-U_i/W$. Hence, by \eqref{eq:Fi},
		\[
		0\le F_i\le W^{p-1}\Big(U_i(1-U_i/W)+\bar U_i\Big)
		\le W^{p-1}\bigl(\min\{U_i,W-U_i\}+\bar U_i\bigr).
		\]
		By \eqref{an:reflection-profile},
		$W-U_i=\bar U_i+\sum_{\substack{1\le j\le k\\j\ne i}}W_j
		\le\bar U_i+C(U_\Sigma-U_i)$.
		Thus, by \eqref{an:decomposition},
		\begin{equation}\label{eq:minor-min}
			\min\{U_i,W-U_i\}\le CV_i^0+\bar U_i\le CV_i.
		\end{equation}
		
		\ref*{it:Fzero} Set $v=\sum_{i=1}^k |t_i|V_i$.
		By Cauchy--Schwarz and \eqref{eq:minor-sum},
		$v^2\le(\sum_{i=1}^k V_i)\sum_{i=1}^k |t_i|^2V_i
		\le2R_*\sum_{i=1}^k |t_i|^2V_i$.
		Since $1<p<2$, we have
		$v=(v^2)^{(p-1)/p}v^{(2-p)/p}
		\le (2R_*\sum_{i=1}^k|t_i|^2V_i)^{(p-1)/p}v^{(2-p)/p}$.
		For $\varphi\in H^1(\Om)$, H\"older's inequality and
		Lemma~\ref{lem:profiles}\,\ref{it:quadratic} give
		\[
		\begin{aligned}
			\int_\Om M_0^{p-1}v|\varphi|\dx
			&\le\Big(2\sum_{i=1}^k |t_i|^2\int_\Om M_0^pV_i\dx\Big)^{(p-1)/p}
			\Big(\int_\Om R_*^{p-1}v^{2-p}|\varphi|^p\dx\Big)^{1/p}\\
			&\le C\Big(\sum_{i=1}^k b_i|t_i|^2\Big)^{(p-1)/p}
			|R_*|_{2^*}^{(p-1)/p}|v|_{2^*}^{(2-p)/p}
			|\varphi|_{2^*}
			\le C_\mu\varepsilon^{(p-1)/(2p)}
			\Big(\sum_{i=1}^k b_i|t_i|^2\Big)^{1/2}\norm{\varphi}_\mu,
		\end{aligned}
		\]
		where $|v|_{2^*}^2\le C\sum_{i=1}^k b_i|t_i|^2$ by the Sobolev embedding
		and Lemma~\ref{lem:profiles}\,\ref{it:minor}.
		Similarly,
		\[
		\int_\Om R_*^{p-1}v|\varphi|\dx
		\le|R_*|_{2^*}^{p-1}|v|_{2^*}|\varphi|_{2^*}
		\le C_\mu\varepsilon^{(p-1)/2}
		\Big(\sum_{i=1}^k b_i|t_i|^2\Big)^{1/2}\norm{\varphi}_\mu.
		\]
		By \ref{it:pointwiseF},
		$\sum_{i=1}^k |t_i|F_i\le CW^{p-1}v
		\le C(M_0^{p-1}+R_*^{p-1})v$.
		By duality and the above two estimates, \ref{it:Fzero} follows.
	\end{proof}
	
	For the variations in \eqref{an:variations}, let
	$\Phi_t=\Phi(t,\cdot)$ and $W_t=W(t,\cdot)$.
	
	\begin{proposition}\label{prop:residual}
		For some $\kappa>0$, the following estimates hold.
		\begin{enumerate}[beginpenalty=10000,topsep=3pt,itemsep=2pt,parsep=0pt]
			\item\label{it:residual}
			$\norm{J_\mu'(W)}_{-1}\le C_\mu\varepsilon^{(1+\kappa)/2}$.
			\item\label{it:dotres} For every variation in \eqref{an:variations}
			and every $\varphi\in H^1(\Om)$,
			$
			\big|\frac{d}{dt}J_\mu'(W_t)[\varphi\circ\Phi_t^{-1}]\big|_{t=0}
			\le C_\mu\varepsilon^{(1+\kappa)/2}\norm{\varphi}_\mu.
			$
		\end{enumerate}
	\end{proposition}
	
	\begin{proof}
		\ref*{it:residual} Since $W_i\le CU_i$ by \eqref{an:reflection-profile},
		we obtain from \eqref{an:residual-identity} and \eqref{eq:Fi},
		for $\varphi\in H^1(\Om)$,
		\[
		\begin{aligned}
			|J_\mu'(W)[\varphi]|
			\le C_\mu\int_\Om\sum_{i=1}^k
			\bigl(U_i+|\Delta\bar U_i|+F_i\bigr)|\varphi|\dx \le C_\mu\varepsilon^{\kappa/2}
			\Big(\sum_{i=1}^k b_i\Big)^{1/2}\norm{\varphi}_\mu
			\le C_\mu\varepsilon^{(1+\kappa)/2}\norm{\varphi}_\mu.
		\end{aligned}
		\]
		Here we used Lemma~\ref{lem:linearerror}\,\ref{it:linearzero}
		with $g_i=U_i+|\Delta\bar U_i|$, Lemma~\ref{lem:nonlinearerror}\,\ref{it:Fzero}
		and \eqref{an:bi}, taking $t_1=\cdots=t_k=1$.
		
		\ref*{it:dotres} By \eqref{an:residual-identity} and \eqref{eq:Fi},
		changing variables by $y=\Phi(t,x)$ gives
		\begin{equation}\label{an:pullback}
			J_\mu'(W_t)[\varphi\circ\Phi_t^{-1}]
			=\int_\Om\sum_{i=1}^k
			(\mu W_i-\Delta_x\bar U_i-F_i)(t,\Phi(t,x))
			\,\varphi(x)\det D_x\Phi(t,x)\dx.
		\end{equation}
		Here $\det D_x\Phi(t,x)>0$ for sufficiently small $|t|$
		since $D_x\Phi(0,x)=I_n$.
		Moreover, since $\partial_tD_x\Phi(0,x)=DX(x)$,
		Jacobi's formula gives
		$
		\left.\frac{d}{dt}\det D_x\Phi(t,x)\right|_{t=0}
		=\operatorname{tr}(DX(x))=\operatorname{div}X(x).
		$
		Thus, differentiating \eqref{an:pullback} at $t=0$
		and using \eqref{an:material}, we obtain
		\[
		\begin{aligned}
			\left.\frac{d}{dt}J_\mu'(W_t)[\varphi\circ\Phi_t^{-1}]\right|_{t=0}
			&=\int_\Om\sum_{i=1}^k
			(\mu W_i-\Delta\bar U_i-F_i)\varphi\operatorname{div}X\dx\\
			&\qquad{}+\int_\Om\sum_{i=1}^k
			\left[\mu\dot W_i(0,x)
			-\left.\frac{d}{dt}(\Delta_x\bar U_i)(t,\Phi(t,x))
			\right|_{t=0}\right]\varphi\dx
			-\int_\Om\sum_{i=1}^k\dot F_i(0,x)\varphi\dx.
		\end{aligned}
		\]
		Since $|\operatorname{div}X|\le C$ by \eqref{an:variations},
		as in the proof of \ref{it:residual}, we have
		\[
		\begin{aligned}
			\Big|\int_\Om\sum_{i=1}^k
			(\mu W_i-\Delta\bar U_i-F_i)\varphi\operatorname{div}X\dx\Big| \le C_\mu\int_\Om\sum_{i=1}^k
			(U_i+|\Delta\bar U_i|+F_i)|\varphi|\dx
			\le C_\mu\varepsilon^{(1+\kappa)/2}\norm{\varphi}_\mu.
		\end{aligned}
		\]
		Moreover, by Lemma~\ref{lem:variations}\,\ref{it:varprofiles}
		and $\Lambda_i<h_i$,
		$
		|\dot W_i(0,x)|
		\le|\dot U_i(0,x)|+|\dot{\bar U}_i(0,x)|
		\le CU_i.
		$
		Thus, by Lemma~\ref{lem:linearerror}\,\ref{it:defect}--\ref{it:linearzero}
		with $t_1=\cdots=t_k=1$ and \eqref{an:bi}, we obtain
		\[
		\begin{aligned}
			\int_\Om\sum_{i=1}^k
			\left[\mu|\dot W_i(0,x)|
			+\left|\frac{d}{dt}(\Delta_x\bar U_i)(t,\Phi(t,x))
			\right|_{t=0}\right]|\varphi|\dx\le C_\mu\varepsilon^{\kappa/2}
			\Big(\sum_{i=1}^k b_i\Big)^{1/2}\norm{\varphi}_\mu
			\le C_\mu\varepsilon^{(1+\kappa)/2}\norm{\varphi}_\mu.
		\end{aligned}
		\]
		
		It remains to estimate
		$\int_\Om\big|\sum_{i=1}^k\dot F_i(0,x)\big|\,|\varphi|\dx$.
		On the support of $\nabla\chi$, $|x^*-Q_i|\ge h(x)\ge h_0$.
		Hence \eqref{app:cutoff} and \eqref{eq:bubble} give
		\begin{equation}\label{an:cutoff-bound}
			|\dot{\bar U}_i(0,x)|
			\le C\bar U_i(x)+C|\nabla\chi(x)|U_i(x^*)
			\le C\bar U_i(x)+C\Lambda_i^{(n-2)/2}.
		\end{equation}
		Since $\sum_{i=1}^k\Lambda_i^{(n-2)/2}\le D^{(n-2)/4}
		\le\varepsilon^{(n-2)/4}$, differentiating $\sum_{i=1}^k F_i=W^p-\sum_{i=1}^k U_i^p$ along
		the flow and using $|\dot U_i(0,x)|\le CU_i(x)$, we obtain
		\[
		\begin{aligned}
			\Big|\sum_{i=1}^k\dot F_i(0,x)\Big|
			&=p\Big|\sum_{i=1}^k\big[(W^{p-1}-U_i^{p-1})\dot U_i(0,x)
			+W^{p-1}\dot{\bar U}_i(0,x)\big]\Big|\\
			&\le C\sum_{i=1}^k\big[(W^{p-1}-U_i^{p-1})U_i
			+W^{p-1}\bar U_i\big]
			+CW^{p-1}\sum_{i=1}^k\Lambda_i^{(n-2)/2}\\
			&=C\sum_{i=1}^k F_i
			+CW^{p-1}\sum_{i=1}^k\Lambda_i^{(n-2)/2}
			\le C\sum_{i=1}^k F_i+C\varepsilon^{(n-2)/4}W^{p-1}.
		\end{aligned}
		\]
		By 
		Lemma~\ref{lem:profiles}\,\ref{it:potential} applied to $1$ and $\varphi$,
		$
		\int_\Om W^{p-1}|\varphi|\dx
		\le\Big(\int_\Om W^{p-1}\dx\Big)^{1/2}
		\Big(\int_\Om W^{p-1}\varphi^2\dx\Big)^{1/2}
		\le C_\mu\norm{\varphi}_\mu.
		$
		Hence, by Lemma~\ref{lem:nonlinearerror}\,\ref{it:Fzero} and \eqref{an:bi},
		\[
		\int_\Om\Big|\sum_{i=1}^k\dot F_i(0,x)\Big|\,|\varphi|\dx
		\le C_\mu\bigl(\varepsilon^{(1+\kappa)/2}
		+\varepsilon^{(n-2)/4}\bigr)\norm{\varphi}_\mu.
		\]
		Since $(n-2)/4>1/2$, this proves \ref{it:dotres} after decreasing
		$\kappa$ if necessary.
	\end{proof}
	
	\section{The Lyapunov--Schmidt reduction}\label{sec:reduction}
	
	We seek a solution of \eqref{eq:main} of the form $u=W+\phi$.
	We first consider the linearized problem at $W$.
	
	\subsection{Localization and interaction estimates}\label{sec:localization}
	
	For $1\le i\le k$, set
	\begin{equation}\label{eq:normalized}
		\begin{aligned}
			&\partial_{i0}:=\Lambda_i\partial_{\Lambda_i},\qquad
			\partial_{il}:=\Lambda_i\partial_{(Q_i)_l},\quad 1\le l\le n,\\
			&Y_{il}:=\partial_{il}U_i,\qquad\  
			Z_{il}:=-\Delta Y_{il},\quad\quad 0\le l\le n.
		\end{aligned}
	\end{equation}
	Since $-\Delta U_i=U_i^p$ in $\R^n$, we have
	\begin{equation}\label{an:modes}
		Z_{il}=-\Delta(\partial_{il}U_i)
		=\partial_{il}(-\Delta U_i)
		=\partial_{il}(U_i^p)
		=pU_i^{p-1}Y_{il}.
	\end{equation}
	
	The matrix in the following lemma arises when differentiating the reduced
	energy in Section~\ref{sec:energy}. Its rows are indexed by $(j,m)$
	and its columns by $(i,l)$, where $1\le i,j\le k$ and $0\le l,m\le n$.
	The proof is given in the \hyperref[app:variations]{Appendix}.
	
	\begin{lemma}\label{lem:matrices}
		If $\varepsilon_0>0$ is sufficiently small, there exist constants
		$\rho_0,C_\mu>0$, independent of $k$, the centers and the scales,
		such that for every $(\Lambda,Q)\in\mathcal P_k$ and
		$v\in H^1(\Om)$ with $\norm v_\mu\le\rho_0$, the matrix
		$
		\left(\int_\Om Z_{il}\partial_{jm}W\dx
		-\int_\Om(\partial_{jm}Z_{il})v\dx\right)_{jm,il}
		$
		is invertible and the $\ell^2$ operator norm of its inverse
		is at most $C_\mu$.
	\end{lemma}
	
	Given $g\in(H^1(\Om))^*$, we look for $v\in H^1(\Om)$ and
	$c=(c_{il})\in\R^{k(n+1)}$ satisfying
	\begin{equation}\label{eq:projectlin}
		\begin{aligned}
			&(v,\varphi)_\mu-p\int_\Om W^{p-1}v\varphi\dx
			=g[\varphi]+\sum_{i=1}^k\sum_{l=0}^n c_{il}
			\int_\Om Z_{il}\varphi\dx,\quad \varphi\in H^1(\Om),\\
			&\int_\Om Z_{il}v\dx=0,\quad 1\le i\le k,\quad 0\le l\le n.
		\end{aligned}
	\end{equation}
	Set
	\[
	K=\operatorname{span}\bigl\{(-\Delta+\mu I)^{-1}Z_{il}:
	1\le i\le k,\ 0\le l\le n\bigr\}.
	\]
	Since $(v,(-\Delta+\mu I)^{-1}Z_{il})_\mu=\int_\Om Z_{il}v\dx$,
	the constraints in \eqref{eq:projectlin} are equivalent to $v\in K^\perp$.
	Let $\Pi\colon H^1(\Om)\to K^\perp$ denote the orthogonal projection.
	For $v\in H^1(\Om)$ we have
	\[
	\Pi v=v-\sum_{i=1}^k\sum_{l=0}^n a_{il}(-\Delta+\mu I)^{-1}Z_{il},
	\qquad \int_\Om Z_{jm}\Pi v\dx=0,\quad 1\le j\le k,\quad 0\le m\le n.
	\]
	The generators of $K$ are linearly independent. Indeed, if
	$\sum_{i=1}^k\sum_{l=0}^n c_{il}(-\Delta+\mu I)^{-1}Z_{il}=0$,
	taking the inner product $(\cdot,\cdot)_\mu$ with $\partial_{jm}W$ gives
	\[
	\sum_{i=1}^k\sum_{l=0}^n c_{il}\int_\Om Z_{il}\partial_{jm}W\dx=0
	\quad\text{for }1\le j\le k\text{ and }0\le m\le n.
	\]
	Lemma~\ref{lem:matrices} with $v=0$ gives $c_{il}=0$ for all $i,l$.
	Thus the Gram matrix of these generators is invertible, so the
	coefficients $a_{il}$ are uniquely determined.
	Applying $(-\Delta+\mu I)^{-1}$ to the first equation in \eqref{eq:projectlin} gives
	\[
	v-(-\Delta+\mu I)^{-1}(pW^{p-1}v)
	=(-\Delta+\mu I)^{-1}g+\sum_{i=1}^k\sum_{l=0}^n
	c_{il}(-\Delta+\mu I)^{-1}Z_{il}.
	\]
	Since $\Pi v=v$ for $v\in K^\perp$ and $\ker\Pi=K$,
	problem \eqref{eq:projectlin} is equivalent to finding
	$v\in K^\perp$ such that
	\begin{equation}\label{an:projected-linear}
		\mathscr{L}v:=v-\Pi(-\Delta+\mu I)^{-1}(pW^{p-1}v)
		=\Pi(-\Delta+\mu I)^{-1}g.
	\end{equation}
	
	From \eqref{eq:bubble} and \eqref{an:modes}
	we obtain, for $0\le l,m\le n$,
	\begin{equation}\label{an:modebounds}
		|Y_{il}|\le CU_i,\qquad
		|\nabla Y_{il}|\le C\Lambda_i^{(n-2)/2}(\Lambda_i+|x-Q_i|)^{1-n},
		\qquad |Z_{il}|+|\partial_{im}Z_{il}|\le CU_i^p.
	\end{equation}
	By \eqref{eq:bubble} and \eqref{eq:normalized},
	$Y_{il}(Q_i+\Lambda_i y)=\Lambda_i^{-(n-2)/2}Y_l^\infty(y)$, where
	$Y_0^\infty=-\tfrac{n-2}{2}U-y\cdot\nabla U$ and
	$Y_l^\infty=-\partial_l U$ for $1\le l\le n$.
	Rescaling \eqref{an:modes} gives
	$-\Delta Y_l^\infty=pU^{p-1}Y_l^\infty$ in $\R^n$.
	Testing this equation with $Y_m^\infty$ gives
	\begin{equation}\label{an:modegram}
		M_{lm}:=\int_{\R^n}\nabla Y_l^\infty\cdot\nabla Y_m^\infty\,\dd y
		=p\int_{\R^n}U^{p-1}Y_l^\infty Y_m^\infty\,\dd y,
		\quad 0\le l,m\le n.
	\end{equation}
	Since $Y_0^\infty$ is radial and $Y_l^\infty$ is odd in $y_l$
	and even in the other variables for $1\le l\le n$,
	\eqref{an:modegram} gives $M_{lm}=0$ for $l\ne m$.
	Each $Y_l^\infty$ is nonzero, so $M_{ll}>0$ and $M=(M_{lm})$
	is positive definite.
	
	Set
	\begin{equation}\label{an:regions}
		D_i=\{x\in\Om:U_\Sigma(x)-U_i(x)\le\sqrt\varepsilon\,U_i(x)\},
		\qquad \omega_i=\sqrt p\,U_i^{(p-1)/2},\quad 1\le i\le k.
	\end{equation}
	For $x\in D_i$ and $j\ne i$,
	$U_j(x)\le U_\Sigma(x)-U_i(x)\le\sqrt\varepsilon\,U_i(x)<U_i(x)$.
	Hence the $D_i$ are pairwise disjoint and $M_0=U_i$ on $D_i$.
	On $\Om\setminus D_i$ we have $\sqrt\varepsilon\,U_i<U_\Sigma-U_i$.
	Thus \eqref{an:cross} and \eqref{eq:totals} yield
	\begin{equation}\label{an:lost}
		\sum_{i=1}^k\int_{\Om\setminus D_i}U_i^{p+1}\dx
		\le\frac1{\sqrt\varepsilon}
		\sum_{\substack{1\le i,j\le k\\i\ne j}}\int_\Om U_i^pU_j\dx
		\le C\sqrt\varepsilon.
	\end{equation}
	Also, $B_{h_i}(Q_i)\subset\Om$ and \eqref{an:height} give
	\begin{equation}\label{an:exterior}
		\int_{\R^n\setminus\Om}U_i^{p+1}\dx
		\le\int_{|y|\ge h_i/\Lambda_i}U^{p+1}\,\dd y
		\le C(\Lambda_i/h_i)^n\le C\varepsilon^{n/(n-2)}.
	\end{equation}
	
	Given $v\in H^1(\Om)$ and $c=(c_{il})\in\R^{k(n+1)}$, write
	$c_i=(c_{il})_{l=0}^n$ and let $v_i\in H^1(\Om)$ be the unique solution of
	\begin{equation}\label{an:local-linear}
		(v_i,\varphi)_\mu
		=\int_{D_i}\Big(\omega_i^2v+\sum_{l=0}^n c_{il}Z_{il}\Big)\varphi\dx,
		\qquad \varphi\in H^1(\Om).
	\end{equation}
	The following estimate is proved in the \hyperref[app:local-proof]{Appendix}.
	
	\begin{lemma}\label{lem:local-linear}
		If $\varepsilon_0>0$ is sufficiently small, then for every
		$(\Lambda,Q)\in\mathcal P_k$ and $1\le i\le k$, the solution
		of \eqref{an:local-linear} satisfies
		\[
		\norm{v_i}_\mu+|c_i|
		\le C_\mu\Big(
		\norm{\mathbf 1_{D_i}\omega_i^2(v-v_i)}_{-1}
		+\sum_{l=0}^n\Big|\int_{D_i}Z_{il}v_i\dx\Big|\Big),
		\]
		where $C_\mu$ is independent of $i$, $k$, the centers and the scales.
	\end{lemma}
	
	Since $W=M_0+R_*$, $0<p-1<1$ and $M_0=U_i$ on $D_i$,
	$
	0\le W^{p-1}-\sum_{i=1}^k U_i^{p-1}\mathbf 1_{D_i}
	\le R_*^{p-1}+M_0^{p-1}\mathbf 1_{\Om\setminus\bigcup_{i=1}^k D_i}.
	$
	Since $(p-1)n/2=p+1$ and $M_0^{p+1}\le\sum_{i=1}^k U_i^{p+1}$,
	Lemma~\ref{lem:profiles}\,\ref{it:quadratic} and \eqref{an:lost} give
	\begin{equation}\label{an:perturb}
		\Big|pW^{p-1}-\sum_{i=1}^k\omega_i^2\mathbf 1_{D_i}\Big|_{n/2}
		\le C|R_*|_{2^*}^{p-1}
		+C\Big(\sum_{i=1}^k\int_{\Om\setminus D_i}U_i^{p+1}\dx\Big)^{2/n}
		\le C\varepsilon^{1/n}.
	\end{equation}
	
	For $1\le j\le k$, let $f_j\in L^2(D_j)$ and extend it by zero
	to $\Om$. By \eqref{an:green}, for almost every $x\in D_i$,
	\[
	\omega_i(x)\Big|\sum_{\substack{1\le j\le k\\j\ne i}}
	(-\Delta+\mu I)^{-1}(\omega_j f_j)(x)\Big|
	\le C_\mu\sum_{\substack{1\le j\le k\\j\ne i}}
	\int_{D_j}\frac{\omega_i(x)\omega_j(y)}{|x-y|^{n-2}}
	|f_j(y)|\,\dd y.
	\]
	Since $\omega_j U_j^{(p+1)/2}=\sqrt p\,U_j^p$, it follows from
	\eqref{an:green-bubble} and \eqref{an:regions} that
	\[
	\begin{aligned}
		\sum_{\substack{1\le j\le k\\j\ne i}}
		\int_{D_j}\frac{\omega_i(x)\omega_j(y)}{|x-y|^{n-2}}
		U_j(y)^{(p+1)/2}\,\dd y
		&\le\sqrt p\,\omega_i(x)
		\sum_{\substack{1\le j\le k\\j\ne i}}
		\int_{\R^n}\frac{U_j^p(y)}{|x-y|^{n-2}}\,\dd y\\
		&\le C\omega_i(x)(U_\Sigma(x)-U_i(x))
		\le C\sqrt\varepsilon\,U_i(x)^{(p+1)/2},
		\qquad x\in D_i.
	\end{aligned}
	\]
	By the weighted Cauchy--Schwarz inequality, the preceding estimate
	and symmetry, we obtain
	\begin{equation}\label{an:offdiag}
		\begin{aligned}
			&\sum_{i=1}^k\int_{D_i}\omega_i^2
			\Big|\sum_{\substack{1\le j\le k\\j\ne i}}
			(-\Delta+\mu I)^{-1}(\omega_j f_j)\Big|^2\dx\\
			&\le C_\mu\sqrt\varepsilon
			\sum_{i=1}^k\int_{D_i}U_i(x)^{(p+1)/2}
			\sum_{\substack{1\le j\le k\\j\ne i}}
			\int_{D_j}\frac{\omega_i(x)\omega_j(y)}{|x-y|^{n-2}}
			\frac{|f_j(y)|^2}{U_j(y)^{(p+1)/2}}\,\dd y\dx\\
			&=C_\mu\sqrt\varepsilon
			\sum_{j=1}^k\int_{D_j}
			\frac{|f_j(y)|^2}{U_j(y)^{(p+1)/2}}
			\Big(\sum_{\substack{1\le i\le k\\i\ne j}}
			\int_{D_i}\frac{\omega_i(x)\omega_j(y)}{|x-y|^{n-2}}
			U_i(x)^{(p+1)/2}\dx\Big)\,\dd y\\
			&\le C_\mu\varepsilon
			\sum_{j=1}^k\int_{D_j}|f_j(y)|^2\,\dd y.
		\end{aligned}
	\end{equation}
	
	For $-1\le\theta\le1$, let
	\[
	r(\theta)=\frac{2n}{n-\theta},\qquad
	|c|_{\theta,2}=\Big(\sum_{i=1}^k\Lambda_i^{-\theta}
	\sum_{l=0}^n|c_{il}|^2\Big)^{1/2}.
	\]
	Write $r=r(\theta)$, so that $r'=r(-\theta)$.
	By the standard Neumann theory \cite{DK}, for every
	$g\in(W^{1,r'}(\Om))^*$, we have
	$(-\Delta+\mu I)^{-1}g\in W^{1,r}(\Om)$ and
	\begin{equation}\label{an:neumannr}
		\norm{(-\Delta+\mu I)^{-1}g}_{W^{1,r}(\Om)}
		\le C\norm g_{(W^{1,r'}(\Om))^*}.
	\end{equation}
	
	Set $\omega=\sum_{i=1}^k\mathbf 1_{D_i}\omega_i$.
	We first show that
	\begin{equation}\label{an:multiplier}
		|\omega v|_r\le Ck^{|\theta|/n}\norm v_{W^{1,r}(\Om)},
		\qquad v\in W^{1,r}(\Om),\quad -1\le\theta\le1.
	\end{equation}
	For $\theta=0$, the disjointness of the $D_i$ and
	Lemma~\ref{lem:profiles}\,\ref{it:potential} give
	\[
	|\omega v|_2^2
	=\sum_{i=1}^k\int_{D_i}pU_i^{p-1}v^2\dx
	\le p\int_\Om W^{p-1}v^2\dx
	\le C\norm v_\mu^2.
	\]
	Since $(p-1)n/2=2^*$,
	$|\omega|_n^n=p^{n/2}\sum_{i=1}^k\int_{D_i}U_i^{2^*}\dx\le Ck$.
	For $\theta=\pm1$, H\"older's inequality and Sobolev embedding give
	\[
	|\omega v|_r
	\le|\omega|_n|v|_{nr/(n-r)}
	\le Ck^{1/n}\norm v_{W^{1,r}(\Om)}.
	\]
	To interpolate, take $a\in L^r(\Om)$ and $\xi\in L^r(\Om;\R^n)$
	and let $u\in W^{1,r}(\Om)$ solve
	\begin{equation}\label{an:gradientmaps}
		\int_\Om(\nabla u\cdot\nabla\varphi+\mu u\varphi)\dx
		=\int_\Om(\mu a\varphi+\xi\cdot\nabla\varphi)\dx,
		\qquad\varphi\in W^{1,r'}(\Om).
	\end{equation}
	For $r=r(\pm1)$, \eqref{an:neumannr} and H\"older's inequality give
	$|(u,\nabla u)|_r\le C_0|(a,\xi)|_r$,
	where $C_0$ is chosen to be the larger of the two endpoint constants.
	For $r(-1)\le r\le r(1)$, take $t\in[0,1]$ such that
	$\frac1r=\frac{1-t}{r(-1)}+\frac{t}{r(1)}$.
	Applying the Riesz--Thorin interpolation theorem to the linear map
	$(a,\xi)\longmapsto(u,\nabla u)$, we obtain
	$
	|(u,\nabla u)|_r
	\le C_0^{1-t}C_0^t|(a,\xi)|_r
	=C_0|(a,\xi)|_r.
	$
	Hence $\norm u_{W^{1,r}(\Om)}\le C(|a|_r+|\xi|_r)$
	with $C$ independent of $r$.
	By the Hahn--Banach theorem and the duality between $L^{r'}$ and $L^r$,
	for every $g\in(W^{1,r'}(\Om))^*$ there exist $a\in L^r(\Om)$ and
	$\xi\in L^r(\Om;\R^n)$ satisfying
	$|a|_r+|\xi|_r\le C_\mu\norm g_{(W^{1,r'}(\Om))^*}$ such that
	\[
	g[\varphi]=\int_\Om(\mu a\varphi+\xi\cdot\nabla\varphi)\dx
	\quad\text{for every }\varphi\in W^{1,r'}(\Om).
	\]
	By the above identity and \eqref{an:gradientmaps}, we have
	$u=(-\Delta+\mu I)^{-1}g$ and hence 
	\[
	\norm{(-\Delta+\mu I)^{-1}g}_{W^{1,r}(\Om)}
	\le C(|a|_r+|\xi|_r)
	\le C_\mu\norm g_{(W^{1,r'}(\Om))^*},
	\]
	where $C_\mu$ is independent of $r$.
	Define $T\colon L^r(\Om;\R^{n+1})\to L^r(\Om)$ by
	$T(a,\xi)=\omega u$.
	Applying the bounds for $\theta=0,\pm1$ to $u$ gives
	\[
	\begin{aligned}
		|T(a,\xi)|_2
		\le C\norm u_\mu
		\le C(|a|_2+|\xi|_2),\quad
		|T(a,\xi)|_{r(\pm1)}
		\le Ck^{1/n}\norm u_{W^{1,r(\pm1)}(\Om)}
		\le Ck^{1/n}(|a|_{r(\pm1)}+|\xi|_{r(\pm1)}).
	\end{aligned}
	\]
	Since
	$\frac1{r(\pm t)}=\frac{1-t}{2}+\frac{t}{r(\pm1)}$
	for $0\le t\le1$, the Riesz--Thorin interpolation theorem gives
	\[
	|T(a,\xi)|_{r(\pm t)}
	\le C^{1-t}(Ck^{1/n})^t
	(|a|_{r(\pm t)}+|\xi|_{r(\pm t)})
	=Ck^{t/n}(|a|_{r(\pm t)}+|\xi|_{r(\pm t)}).
	\]
	Taking $a=v$ and $\xi=\nabla v$ gives $u=v$ by \eqref{an:gradientmaps}.
	Thus, for $t=|\theta|$,
	$
	|\omega v|_r=|T(v,\nabla v)|_r
	\le Ck^{|\theta|/n}(|v|_r+|\nabla v|_r)
	\le Ck^{|\theta|/n}\norm v_{W^{1,r}(\Om)},
	$
	which proves \eqref{an:multiplier}.
	
	For $0\le\theta\le1$ and $f\in L^r(\Om)$, set
	\[
	u_i=(-\Delta+\mu I)^{-1}(\mathbf 1_{D_i}\omega_i f),
	\qquad 1\le i\le k.
	\]
	By the comparison principle for the Neumann problem,
	$
	\big|\sum_{\substack{1\le j\le k\\j\ne i}}u_j\big|
	\le(-\Delta+\mu I)^{-1}
	\big(\sum_{\substack{1\le j\le k\\j\ne i}}
	\mathbf 1_{D_j}\omega_j|f|\big)
	\le(-\Delta+\mu I)^{-1}(\omega|f|).
	$
	By \eqref{an:neumannr} and \eqref{an:multiplier} with $r'=r(-\theta)$,
	\begin{equation}\label{an:sum-resolvent}
		\begin{aligned}
			\Big\|\sum_{i=1}^k u_i\Big\|_{W^{1,r}(\Om)}
			&=\norm{(-\Delta+\mu I)^{-1}(\omega f)}_{W^{1,r}(\Om)}
			\le C\norm{\omega f}_{(W^{1,r'}(\Om))^*}\\
			&=C\sup_{\norm\varphi_{W^{1,r'}(\Om)}=1}
			\Big|\int_\Om\omega f\varphi\dx\Big|
			\le C|f|_r\sup_{\norm\varphi_{W^{1,r'}(\Om)}=1}
			|\omega\varphi|_{r'}
			\le Ck^{\theta/n}|f|_r.
		\end{aligned}
	\end{equation}
	At $\theta=1$, \eqref{an:multiplier} and \eqref{an:sum-resolvent} give
	\[
	\begin{aligned}
		\Big|\sum_{i=1}^k\mathbf 1_{D_i}\omega_i
		\sum_{\substack{1\le j\le k\\j\ne i}}u_j\Big|_r
		\le\big|\omega(-\Delta+\mu I)^{-1}(\omega|f|)\big|_r\le Ck^{1/n}
		\norm{(-\Delta+\mu I)^{-1}(\omega|f|)}_{W^{1,r}(\Om)}
		\le Ck^{2/n}|f|_r.
	\end{aligned}
	\]
	At $\theta=0$, \eqref{an:offdiag} with $f_j=f|_{D_j}$ gives
	\[
	\Big|\sum_{i=1}^k\mathbf 1_{D_i}\omega_i
	\sum_{\substack{1\le j\le k\\j\ne i}}u_j\Big|_2
	\le C\sqrt\varepsilon
	\Big(\sum_{j=1}^k|f|_{2,D_j}^2\Big)^{1/2}
	\le C\sqrt\varepsilon\,|f|_2.
	\]
	Since each $u_j$ depends linearly on $f$ and
	$\frac1r=\frac{1-\theta}{2}+\frac{\theta}{r(1)}$,
	the Riesz--Thorin interpolation theorem gives
	\begin{equation}\label{an:weighted-offdiag}
		\begin{aligned}
			\Big(\sum_{i=1}^k\Big|\omega_i
			\sum_{\substack{1\le j\le k\\j\ne i}}u_j
			\Big|_{r,D_i}^r\Big)^{1/r}
			=\Big|\sum_{i=1}^k\mathbf 1_{D_i}\omega_i
			\sum_{\substack{1\le j\le k\\j\ne i}}u_j\Big|_r \le C\varepsilon^{(1-\theta)/2}
			k^{2\theta/n}|f|_r.
		\end{aligned}
	\end{equation}
	
	\subsection{Solvability of the projected problem}
	
	\begin{proposition}\label{an:linear}
		If $\varepsilon_0>0$ is sufficiently small, the following statements
		hold for every $(\Lambda,Q)\in\mathcal P_k$.
		\begin{enumerate}[beginpenalty=10000,topsep=3pt,itemsep=2pt,parsep=0pt]
			\item\label{it:linear-H}
			For every $g\in(H^1(\Om))^*$, problem \eqref{eq:projectlin} has
			a unique solution $(v,c)$ and
			\[
			\norm{v}_\mu+\norm c_{\ell^2}\le C_\mu\norm g_{-1}.
			\]
			In particular, $\mathscr{L}$ is invertible on $K^\perp$ and
			$\norm{\mathscr{L}^{-1}u}_\mu\le C_\mu\norm{u}_\mu$ for all $u\in K^\perp$.
			\item\label{it:linear-r}
			There exists $c_*>0$ such that, if $0\le\theta\le1/2$,
			$k^{7\theta/(2n)}\varepsilon^{1/n}\le c_*$ and
			$g\in(W^{1,r'}(\Om))^*$, then $v\in W^{1,r}(\Om)$ and
			\[
			\norm v_{W^{1,r}(\Om)}+|c|_{\theta,2}
			\le C_\mu k^{7\theta/(2n)}\norm g_{(W^{1,r'}(\Om))^*}.
			\]
		\end{enumerate}
		The constants are independent of $k$, $\theta$, the centers and the scales.
	\end{proposition}
	
	\begin{proof}
		\textit{Step 1. Estimates on $D_i$.}
		Let $0\le\theta\le1/2$, $r=r(\theta)$ and $g\in(W^{1,r'}(\Om))^*$.
		Suppose that $(v,c)$ solves \eqref{eq:projectlin}.
		Since $2\le r\le r(1)$, we have
		$
		H^1(\Om)\hookrightarrow W^{1,r'}(\Om)\hookrightarrow L^2(\Om),
		\
		L^2(\Om)\hookrightarrow (W^{1,r'}(\Om))^*
		\hookrightarrow (H^1(\Om))^*.
		$
		For fixed parameters, $W^{p-1},Z_{il}\in L^\infty(\Om)$, so
		$
		pW^{p-1}v+\sum_{i=1}^k\sum_{l=0}^n c_{il}Z_{il}
		\in L^2(\Om)\hookrightarrow(W^{1,r'}(\Om))^*.
		$
		It follows from \eqref{eq:projectlin} and \eqref{an:neumannr} that
		\[
		v=(-\Delta+\mu I)^{-1}
		\Big(g+pW^{p-1}v+\sum_{i=1}^k\sum_{l=0}^n c_{il}Z_{il}\Big)
		\in W^{1,r}(\Om).
		\]
		
		Since $Z_{il}=\omega_i^2Y_{il}$ and the $D_i$ are disjoint,
		\eqref{an:local-linear} becomes
		\begin{equation}\label{an:weighted-local}
			v_i=(-\Delta+\mu I)^{-1}(\mathbf 1_{D_i}\omega_i f),
			\qquad
			f:=\sum_{i=1}^k\mathbf 1_{D_i}\omega_i
			\Big(v+\sum_{l=0}^n c_{il}Y_{il}\Big).
		\end{equation}
		
		Since $\omega_i$ and $Y_{il}$ are bounded for fixed parameters,
		$f\in L^r(\Om)$ and $v_i\in W^{1,r}(\Om)$ by \eqref{an:neumannr}.
		To estimate the two terms in Lemma~\ref{lem:local-linear}, set
		$
		\eta_i=|\omega_i(v-v_i)|_{r,D_i},\ 
		\delta_i=\Big(\int_{\Om\setminus D_i}U_i^{p+1}\dx\Big)^{1/2},
		\  1\le i\le k.
		$
		For $-1\le\sigma\le1$, scaling gives
		$|\omega_i|_{2n/(2+\sigma)}\le C\Lambda_i^{\sigma/2}$.
		By H\"older's inequality and Sobolev embedding,
		\begin{equation}\label{an:mixedr}
			|\omega_i z|_{r(\sigma)}
			\le|\omega_i|_{2n/(2-\sigma)}|z|_{2^*}
			\le C\Lambda_i^{-\sigma/2}\norm z_\mu,
			\qquad z\in H^1(\Om).
		\end{equation}
		Similarly, since $\sqrt p\,U_i^p=\omega_i U_i^{(p+1)/2}$,
		for every measurable $O\subset\Om$ and $u\in W^{1,r(\sigma)}(\Om)$,
		\begin{equation}\label{an:mixedr2}
			\begin{aligned}
				\int_O U_i^p|u|\dx
				\le C\Big(\int_O U_i^{p+1}\dx\Big)^{1/2}
				|\omega_i|_{2n/(2+\sigma)}
				|u|_{2n/(n-2-\sigma)} \le C\Lambda_i^{\sigma/2}
				\Big(\int_O U_i^{p+1}\dx\Big)^{1/2}
				\norm u_{W^{1,r(\sigma)}(\Om)}.
			\end{aligned}
		\end{equation}
		By \eqref{an:mixedr} with $\sigma=-\theta$ and $r'=r(-\theta)$,
		\[
		\Big|\int_{D_i}\omega_i^2(v-v_i)z\dx\Big|
		\le\eta_i|\omega_i z|_{r'}
		\le C\Lambda_i^{\theta/2}\eta_i\norm z_\mu.
		\]
		Thus $\norm{\mathbf 1_{D_i}\omega_i^2(v-v_i)}_{-1}\le C\Lambda_i^{\theta/2}\eta_i$.
		By \eqref{eq:projectlin}, $\int_{D_i}Z_{il}v\dx=-\int_{\Om\setminus D_i}Z_{il}v\dx$.
		Since $\norm{Y_{il}}_\mu\le C_\mu$ by \eqref{an:modebounds} and scaling,
		taking $z=Y_{il}$ above and applying \eqref{an:mixedr2} with $\sigma=\theta$
		to the integral over $\Om\setminus D_i$ gives
		\[
		\begin{aligned}
			\Big|\int_{D_i}Z_{il}v_i\dx\Big|
			=\Big|\int_{D_i}\omega_i^2(v_i-v)Y_{il}\dx
			-\int_{\Om\setminus D_i}Z_{il}v\dx\Big| \le C\Lambda_i^{\theta/2}\eta_i
			+C\int_{\Om\setminus D_i}U_i^p|v|\dx
			\le C\Lambda_i^{\theta/2}
			\bigl(\eta_i+\delta_i\norm v_{W^{1,r}(\Om)}\bigr).
		\end{aligned}
		\]
		Hence Lemma~\ref{lem:local-linear} gives
		\[
		\Lambda_i^{-\theta/2}(\norm{v_i}_\mu+|c_i|)
		\le C\bigl(\eta_i+\delta_i\norm v_{W^{1,r}(\Om)}\bigr).
		\]
		On $D_i$, \eqref{an:weighted-local} gives
		$f=\omega_i(v-v_i)+\omega_i(v_i+\sum_{l=0}^n c_{il}Y_{il})$.
		Thus, by \eqref{an:mixedr} with $\sigma=\theta$ and the preceding estimate,
		\[
		\begin{aligned}
			|f|_{r,D_i}+\Lambda_i^{-\theta/2}|c_i|
			\le\eta_i+C\Lambda_i^{-\theta/2}
			(\norm{v_i}_\mu+|c_i|) \le C\bigl(\eta_i+\delta_i\norm v_{W^{1,r}(\Om)}\bigr).
		\end{aligned}
		\]
		Taking the $\ell^2$ norm in $i$ and using $r\ge2$ and
		$\sum_{i=1}^k\delta_i^2\le C\sqrt\varepsilon$ by \eqref{an:lost}, we obtain
		\begin{equation}\label{an:weighted-local-sum}
			\begin{aligned}
				|f|_r+|c|_{\theta,2}
				\le\Big(\sum_{i=1}^k|f|_{r,D_i}^2\Big)^{1/2}
				+|c|_{\theta,2} \le C\Big[
				\Big(\sum_{i=1}^k\eta_i^2\Big)^{1/2}
				+\varepsilon^{1/4}\norm v_{W^{1,r}(\Om)}\Big].
			\end{aligned}
		\end{equation}
		
		\smallskip
		\noindent\textit{Step 2. The a priori estimate.}
		Since $v,v_i\in W^{1,r}(\Om)$ and $r'\le2$, the equations
		\eqref{eq:projectlin} and \eqref{an:local-linear} hold for all
		$\varphi\in W^{1,r'}(\Om)$ by density.
		Subtracting the sum of \eqref{an:local-linear} from \eqref{eq:projectlin} gives, for $z=v-\sum_{i=1}^k v_i$,
		\[
		(-\Delta+\mu I)z
		=g+(pW^{p-1}-\omega^2)v
		+\sum_{i=1}^k\sum_{l=0}^n
		c_{il}\mathbf 1_{\Om\setminus D_i}Z_{il}.
		\]
		Set
		$
		A_{k,r}=\norm v_{W^{1,r}(\Om)}+|f|_r+|c|_{\theta,2},
		\ B_{k,r}=\norm g_{(W^{1,r'}(\Om))^*}.
		$
		For $\norm\varphi_{W^{1,r'}(\Om)}=1$, we obtain by \eqref{an:perturb},
		H\"older's inequality and Sobolev embedding, and by \eqref{an:modebounds},
		\eqref{an:mixedr2} with $\sigma=-\theta$ and Cauchy--Schwarz, respectively,
		\[
		\begin{aligned}
			&\Big|\int_\Om(pW^{p-1}-\omega^2)v\varphi\dx\Big|
			\le C\varepsilon^{1/n}|v|_{nr/(n-r)}
			|\varphi|_{nr'/(n-r')}
			\le C\varepsilon^{1/n}A_{k,r},\\
			&\Big|\sum_{i=1}^k\sum_{l=0}^n c_{il}
			\int_{\Om\setminus D_i}Z_{il}\varphi\dx\Big|
			\le C\sum_{i=1}^k\Lambda_i^{-\theta/2}|c_i|\delta_i
			\le C\varepsilon^{1/4}|c|_{\theta,2}.
		\end{aligned}
		\]
		Here we used $\sum_{i=1}^k\delta_i^2\le C\sqrt\varepsilon$ by \eqref{an:lost}.
		Hence \eqref{an:neumannr} gives $\norm z_{W^{1,r}(\Om)}\le C(B_{k,r}+\varepsilon^{1/n}A_{k,r})$.
		Writing $v-v_i=z+\sum_{\substack{1\le j\le k\\j\ne i}}v_j$,
		we apply \eqref{an:multiplier} to $z$ and \eqref{an:weighted-offdiag}
		to the sum, since $u_j=v_j$ by \eqref{an:weighted-local}.
		Since $1/2-1/r=\theta/(2n)$, H\"older's inequality gives
		\[
		\begin{aligned}
			\Big(\sum_{i=1}^k\eta_i^2\Big)^{1/2}
			\le k^{1/2-1/r}\Big(\sum_{i=1}^k\eta_i^r\Big)^{1/r}
			&\le k^{\theta/(2n)}
			\Big[|\omega z|_r+
			\Big(\sum_{i=1}^k\Big|\omega_i
			\sum_{\substack{1\le j\le k\\j\ne i}}v_j
			\Big|_{r,D_i}^r\Big)^{1/r}\Big]\\
			&\le Ck^{\theta/(2n)}
			\Big(k^{\theta/n}\norm z_{W^{1,r}(\Om)}
			+\varepsilon^{(1-\theta)/2}k^{2\theta/n}|f|_r\Big) \\
			&\le Ck^{5\theta/(2n)}(B_{k,r}+\varepsilon^{1/n}A_{k,r}),
		\end{aligned}
		\]
		where $(1-\theta)/2\ge1/4>1/n$.
		Using \eqref{an:weighted-local-sum} for $|f|_r+|c|_{\theta,2}$
		and \eqref{an:sum-resolvent} for $\sum_{i=1}^k v_i$, we obtain
		\[
		\begin{aligned}
			A_{k,r}&\le\norm z_{W^{1,r}(\Om)}
			+\Big\|\sum_{i=1}^k v_i\Big\|_{W^{1,r}(\Om)}
			+|f|_r+|c|_{\theta,2} \\
			&\le\norm z_{W^{1,r}(\Om)}
			+Ck^{\theta/n}(|f|_r+|c|_{\theta,2}) \le Ck^{7\theta/(2n)}(B_{k,r}+\varepsilon^{1/n}A_{k,r}).
		\end{aligned}
		\]
		Choose $c_*>0$ so that $Cc_*\le1/2$. If
		$k^{7\theta/(2n)}\varepsilon^{1/n}\le c_*$, then
		$A_{k,r}\le Ck^{7\theta/(2n)}B_{k,r}+\tfrac12 A_{k,r}$.
		This proves the estimate in \ref{it:linear-r}.
		
		\smallskip
		\noindent\textit{Step 3. Existence and uniqueness.}
		Choose $\varepsilon_0$ so small that $\varepsilon_0^{1/n}\le c_*$.
		For $\theta=0$, we have $r=r'=2$ and $|c|_{0,2}=\norm c_{\ell^2}$.
		Since $\varepsilon<\varepsilon_0$ and the norms $\norm{\cdot}_\mu$
		and $\norm{\cdot}_{H^1(\Om)}$ are equivalent, Step~2 gives
		$\norm v_\mu+\norm c_{\ell^2}\le C_\mu\norm g_{-1}$.
		For each fixed configuration, $W^{p-1}\in L^\infty(\Om)$.
		Since $H^1(\Om)$ embeds compactly into $L^2(\Om)$,
		$I-\mathscr{L}$ is compact on $K^\perp$.
		By the equivalence of \eqref{eq:projectlin} and \eqref{an:projected-linear},
		the above estimate with $g=0$ gives $\ker\mathscr{L}=\{0\}$.
		The Fredholm alternative therefore yields a unique solution
		$v\in K^\perp$ of \eqref{an:projected-linear}.
		The corresponding coefficients $c$ in \eqref{eq:projectlin}
		are unique by the same estimate.
		For $u\in K^\perp$, taking $g[\varphi]=(u,\varphi)_\mu$ gives
		$\Pi(-\Delta+\mu I)^{-1}g=u$ and $\norm g_{-1}=\norm u_\mu$.
		Hence $\norm{\mathscr{L}^{-1}u}_\mu\le C_\mu\norm u_\mu$.
	\end{proof}
	
	Fix $(\Lambda,Q)\in\mathcal P_k$. We seek $\phi\in K^\perp$ such that
	$J_\mu'(W+\phi)[v]=0$ for every $v\in K^\perp$. 
	By the definition of $K$, this is equivalent to finding
	$(\phi,c)\in H^1(\Om)\times\R^{k(n+1)}$ satisfying
	\begin{equation}\label{an:proj}
		\begin{aligned}
			&J_\mu'(W+\phi)[v]=\sum_{i=1}^k\sum_{l=0}^n c_{il}\int_\Om Z_{il}v\dx,\quad v\in H^1(\Om),\\
			&\int_\Om Z_{il}\phi\dx=0,\quad 1\le i\le k,\quad 0\le l\le n.
		\end{aligned}
	\end{equation}
	
	\begin{proposition}\label{prop:phi}
		Let $\rho_0>0$ be sufficiently small as in Lemma~\ref{lem:matrices}.
		If $\varepsilon_0>0$ is sufficiently small, then for every
		$(\Lambda,Q)\in\mathcal P_k$, problem \eqref{an:proj} has a unique
		solution $(\phi,c)$ with $\norm\phi_\mu\le\rho_0$.
		Moreover, $\phi\in H^2(\Om)$ and, for some $\kappa>0$,
		\begin{equation}\label{an:smallphi}
			\norm{\phi}_\mu+\norm c_{\ell^2}\le C_\mu\varepsilon^{(1+\kappa)/2}.
		\end{equation}
		The map
		\[
		\phi\colon\mathcal P_k\to H^1(\Om),\qquad
		(\Lambda,Q)\longmapsto\phi(\Lambda,Q),
		\]
		is of class $C^1$ and is invariant under permutations of the pairs
		$(\Lambda_i,Q_i)$.
	\end{proposition}
	
	\begin{proof}
		For $v\in H^1(\Om)$, set
		$N_v=(W+v)_+^p-W^p-pW^{p-1}v$.
		Since
		$J_\mu'(W+\phi)=J_\mu'(W)+J_\mu''(W)[\phi,\cdot]-N_\phi$,
		\eqref{an:proj} is equivalent to \eqref{eq:projectlin}
		with $v=\phi$ and $g=-J_\mu'(W)+N_\phi$.
		By \eqref{an:projected-linear} and Proposition~\ref{an:linear}\,\ref{it:linear-H},
		it suffices to solve $\phi=\mathcal T(\phi)$ in $K^\perp$, where
		\[
		\mathcal T(v)=\mathscr{L}^{-1}\Pi(-\Delta+\mu I)^{-1}
		\bigl(-J_\mu'(W)+N_v\bigr).
		\]
		Since $1<p<2$, we have
		$|a_+^{p-1}-b_+^{p-1}|\le|a-b|^{p-1}$ for all $a,b\in\R$.
		Hence, by the mean value theorem,
		\begin{equation}\label{an:nonlinear-diff}
			|N_v-N_w|\le C(|v|^{p-1}+|w|^{p-1})|v-w|.
		\end{equation}
		Since $p+1=2^*$, H\"older's inequality and Sobolev embedding give
		$\norm{N_v-N_w}_{-1}\le C_\mu|N_v-N_w|_{(p+1)/p}
		\le C_\mu(|v|_{p+1}^{p-1}+|w|_{p+1}^{p-1})|v-w|_{p+1}$.
		Thus, by Proposition~\ref{an:linear}\,\ref{it:linear-H} and
		Proposition~\ref{prop:residual}\,\ref{it:residual}, we obtain
		\begin{equation}\label{an:contraction}
			\norm{\mathcal T(0)}_\mu\le C_\mu\varepsilon^{(1+\kappa)/2},\qquad
			\norm{\mathcal T(v)-\mathcal T(w)}_\mu
			\le C_\mu\bigl(\norm{v}_\mu^{p-1}+\norm{w}_\mu^{p-1}\bigr)
			\norm{v-w}_\mu .
		\end{equation}
		Decrease $\rho_0$ if necessary so that $2C_\mu\rho_0^{p-1}\le1/2$ and then
		take $\varepsilon_0$ sufficiently small that
		$\norm{\mathcal T(0)}_\mu\le\rho_0/2$.
		By \eqref{an:contraction}, $\mathcal T$ maps the closed ball
		of radius $\rho_0$ centered at zero in $K^\perp$ into itself
		and is a contraction there.
		The contraction mapping theorem yields a unique fixed point
		$\phi$ satisfying
		$\norm\phi_\mu=\norm{\mathcal T(\phi)}_\mu
		\le\norm{\mathcal T(\phi)-\mathcal T(0)}_\mu
		+\norm{\mathcal T(0)}_\mu
		\le\tfrac12\norm\phi_\mu+\norm{\mathcal T(0)}_\mu$.
		Hence $\norm\phi_\mu\le2\norm{\mathcal T(0)}_\mu
		\le C_\mu\varepsilon^{(1+\kappa)/2}$.
		Applying Proposition~\ref{an:linear}\,\ref{it:linear-H} with
		$g=-J_\mu'(W)+N_\phi$ gives the uniqueness of $c$ and,
		by \eqref{an:nonlinear-diff} with $w=0$,
		\[
		\norm c_{\ell^2}
		\le C_\mu\bigl(\norm{J_\mu'(W)}_{-1}+\norm{N_\phi}_{-1}\bigr)
		\le C_\mu\bigl(\varepsilon^{(1+\kappa)/2}+\norm\phi_\mu^p\bigr)
		\le C_\mu\varepsilon^{(1+\kappa)/2}.
		\]
		This proves \eqref{an:smallphi}.
		
		For the dependence on $(\Lambda,Q)$, consider on $H^1(\Om)$ the equation
		$(I-\Pi)v+\Pi(-\Delta+\mu I)^{-1}J_\mu'(W+\Pi v)=0$.
		The two terms lie in $K$ and $K^\perp$, respectively.
		Hence both vanish, giving $v=\Pi v$ and $J_\mu'(W+v)[z]=0$ for all $z\in K^\perp$.
		For fixed $k$, $W$ and the generators of $K$ depend smoothly on the parameters.
		The Gram matrix of these linearly independent generators therefore
		has a smooth inverse, so $\Pi$ depends smoothly on $(\Lambda,Q)$.
		Since the map
		\[
		f\colon L^{p+1}(\Om)\to L^{(p+1)/p}(\Om),\qquad
		v\longmapsto(v_+)^p,
		\]
		is $C^1$, the left-hand side is $C^1$ in $(\Lambda,Q,v)$.
		At $v=\phi$ its derivative in $v$ is the identity on $K$.
		On $K^\perp$ the left-hand side equals $\mathscr L(v-\mathcal T(v))$,
		so its derivative there is $\mathscr L(I-D\mathcal T(\phi))$.
		Both factors are invertible by Proposition~\ref{an:linear}\,\ref{it:linear-H} and
		the bound $\norm{D\mathcal T(\phi)}_{*}\le1/2$ following from \eqref{an:contraction}.
		Fix $(\Lambda_0,Q_0)\in\mathcal P_k$. By the implicit function
		theorem, the above equation admits a local $C^1$ solution
		$v=v(\Lambda,Q)$ with $v(\Lambda_0,Q_0)=\phi(\Lambda_0,Q_0)$.
		Since $\norm{\phi(\Lambda_0,Q_0)}_\mu<\rho_0$ by
		\eqref{an:smallphi} for sufficiently small $\varepsilon_0$,
		continuity gives $\norm{v(\Lambda,Q)}_\mu<\rho_0$ for
		$(\Lambda,Q)$ sufficiently close to $(\Lambda_0,Q_0)$.
		Hence $v(\Lambda,Q)=\phi(\Lambda,Q)$ by uniqueness, proving
		the $C^1$ dependence of $\phi$ on $(\Lambda,Q)$.
		Permuting the pairs $(\Lambda_i,Q_i)$ leaves $W$ and $K$
		unchanged, so uniqueness gives the asserted invariance.
		
		Finally, fix $(\Lambda,Q)$ and set $u=W+\phi$. By \eqref{an:proj},
		\begin{equation}\label{an:projectedreg}
			-\Delta u+\mu u=(u_+)^{p-1}u+g_0\quad\text{in }\Om,\qquad
			\partial_\nu u=0\quad\text{on }\bd,
		\end{equation}
		where $(u_+)^{p-1}\in L^{n/2}(\Om)$,
		and $g_0=\sum_{i=1}^k\sum_{l=0}^n c_{il}Z_{il}$ is smooth on $\overline\Om$.
		By the standard Brezis--Kato iteration applied to
		\eqref{an:projectedreg}, we have $u\in L^q(\Om)$ for every
		$1\le q<\infty$. Since $(u_+)^{p-1}u=(u_+)^p$, standard elliptic
		regularity yields $u\in W^{2,q}(\Om)$ for every $1<q<\infty$.
		In particular, $\phi=u-W\in H^2(\Om)$.
		By Schauder estimates, $u$ is a classical solution
		of \eqref{an:projectedreg}.
	\end{proof}
	
	\section{The reduced energy}\label{sec:energy}
	
	For $(\Lambda,Q)\in\mathcal P_k$, let $\phi=\phi(\Lambda,Q)$ be
	the correction given by Proposition~\ref{prop:phi}. Define
	the reduced energy by
	\begin{equation}\label{eq:reduced}
		\mathcal I_k\colon\mathcal P_k\to\R,\qquad
		\mathcal I_k(\Lambda,Q)=J_\mu(W+\phi).
	\end{equation}
	We first show that the critical point equations for $\mathcal I_k$
	are equivalent to the vanishing of all the coefficients $c_{il}$
	in \eqref{an:proj}.
	
	\begin{proposition}\label{prop:reduction}
		Let $\varepsilon_0>0$ be sufficiently small and
		$(\Lambda,Q)\in\mathcal P_k$. Then $u=W+\phi$ solves \eqref{eq:main}
		if and only if $(\Lambda,Q)$ is a critical point of $\mathcal I_k$.
		Every such solution is nonconstant.
	\end{proposition}
	
	\begin{proof}
		If $u$ solves \eqref{eq:main}, then $J_\mu'(u)=0$, so
		$\nabla_{\Lambda,Q}\mathcal I_k(\Lambda,Q)=0$ by the chain rule.
		Conversely, differentiating the orthogonality conditions
		in \eqref{an:proj} gives
		$\int_\Om Z_{il}\partial_{jm}\phi\dx
		=-\int_\Om(\partial_{jm}Z_{il})\phi\dx$.
		Thus, by \eqref{an:proj} and \eqref{eq:reduced},
		\begin{equation}\label{an:derivmatrix}
			\begin{aligned}
				\partial_{jm}\mathcal I_k(\Lambda,Q)
				=J_\mu'(W+\phi)[\partial_{jm}W+\partial_{jm}\phi] =\sum_{i=1}^k\sum_{l=0}^n c_{il}
				\Big(\int_\Om Z_{il}\partial_{jm}W\dx
				-\int_\Om(\partial_{jm}Z_{il})\phi\dx\Big).
			\end{aligned}
		\end{equation}
		Since $\norm\phi_\mu\le\rho_0$ by Proposition~\ref{prop:phi},
		Lemma~\ref{lem:matrices} with $v=\phi$
		gives
		\begin{equation}\label{eq:coefficients-I}
			\norm c_{\ell^2}\le C_\mu
			\left(\sum_{j=1}^k\sum_{m=0}^n
			|\partial_{jm}\mathcal I_k(\Lambda,Q)|^2\right)^{1/2}.
		\end{equation}
		Hence, at a critical point of $\mathcal I_k$, we have $c=0$
		and consequently $J_\mu'(u)=0$ by \eqref{an:proj}.
		
		Testing with $u_-=\max\{-u,0\}$ gives
		$0=J_\mu'(u)[u_-]=-\norm{u_-}_\mu^2$, so $u\ge0$.
		By \eqref{an:height}, $B_{\Lambda_i}(Q_i)\subset\Om$.
		Since $W\ge U_i$, scaling and \eqref{an:smallphi} yield
		$
		|u|_{2^*,B_{\Lambda_i}(Q_i)}
		\ge |U_i|_{2^*,B_{\Lambda_i}(Q_i)}-|\phi|_{2^*}
		=|U|_{2^*,B_1(0)}-|\phi|_{2^*}
		\ge\tfrac12|U|_{2^*,B_1(0)}.
		$
		If $u$ were constant, then $u\equiv0$ or
		$u\equiv\mu^{(n-2)/4}$. Since $\Lambda_i^2\le D\le\varepsilon$,
		we would have
		$
		|u|_{2^*,B_{\Lambda_i}(Q_i)}
		\le\mu^{(n-2)/4}|B_1|^{1/2^*}\Lambda_i^{(n-2)/2}
		\le C_\mu\varepsilon^{(n-2)/4},
		$
		a contradiction for sufficiently small $\varepsilon$.
		Thus $u$ is nonconstant. Since $c=0$ and $u\ge0$, it follows
		from \eqref{an:projectedreg} and the regularity proved there that
		$u$ is a classical solution of $-\Delta u+\mu u=u^p$ in $\Om$
		with $\partial_\nu u=0$ on $\bd$. The strong maximum principle
		gives $u>0$ in $\Om$. If $u(x_0)=0$ at some $x_0\in\bd$,
		Hopf's lemma would give $\partial_\nu u(x_0)<0$, contrary to
		the Neumann condition. Thus $u>0$ on $\overline\Om$.
	\end{proof}
	
	\subsection{Expansion of the reduced energy}
	
	Recall that $U=U_{1,0}$ and
	$\alpha_n=[n(n-2)]^{(n-2)/4}$ by \eqref{eq:bubble}. Set
	\begin{equation}\label{an:constants}
		E_0=\frac1n\int_{\R^n}U^{2^*}\dx,\qquad
		A=\frac12\int_{\R^n}U^2\dx,\qquad
		B=\alpha_n\int_{\R^n}U^p\dx .
	\end{equation}
	
	\begin{proposition}\label{prop:analytic}
		If $\varepsilon_0>0$ is sufficiently small, then for every
		$(\Lambda,Q)\in\mathcal P_k$ and every variation in
		\eqref{an:variations}, we have
		\begin{equation}\label{an:expansion}
			\mathcal I_k(\Lambda,Q)=kE_0+A\mu D-BS+\mathcal R(\Lambda,Q),\qquad
			|\mathcal R(\Lambda,Q)|+|\dot{\mathcal R}(0)|
			\le C_\mu\varepsilon^{1+\kappa}
		\end{equation}
		for some $\kappa>0$, uniformly in $k$, the centers and the scales.
		Here $\dot{\mathcal R}(0)=
		\frac{d}{dt}\mathcal R(\Lambda(t),Q(t))\big|_{t=0}$.
	\end{proposition}
	
	\begin{proof}
		Fix $(\Lambda,Q)\in\mathcal P_k$ and a variation
		$(\Lambda(t),Q(t))$ as in \eqref{an:variations}.
		For a scalar function $a(t)$, write $[a]_1=|a(0)|+|a'(0)|$.
		For an expression $a$ depending on the parameters but with no
		explicit $t$, we write
		$[a]_1=[a(\Lambda(t),Q(t))]_1$. In particular,
		$[\mathcal R]_1=|\mathcal R(\Lambda,Q)|+|\dot{\mathcal R}(0)|$.
		Outside $[\cdot]_1$, quantities written without $t$, such as
		$\varepsilon$ and $b_i$, are evaluated at $(\Lambda,Q)$.
		For smooth $g(t,x)$, \eqref{an:material} and $Q_i(t)=\Phi(t,Q_i)$ give
		$\dot g(0,Q_i)=\frac{d}{dt}g(t,Q_i(t))\big|_{t=0}$.
		
		To isolate the pairwise interactions, put
		\begin{equation}\label{an:E-nonlinear}
			\mathcal E=W^{p+1}-\sum_{i=1}^k U_i^{p+1}
			-(p+1)\sum_{i=1}^k U_i^p(W-U_i).
		\end{equation}
		Since $-\Delta W=\sum_{i=1}^k(U_i^p-\Delta\bar U_i)$ and
		$\partial_\nu W=0$, testing against $W$ gives
		$\int_\Om|\nabla W|^2\dx=\sum_{i=1}^k\int_\Om(U_i^p-\Delta\bar U_i)W\dx$.
		Using $U_i^pW=U_i^{p+1}+U_i^p(W-U_i)$ and
		$\tfrac12-\tfrac1{p+1}=\tfrac1n$, we obtain
		\begin{equation}\label{eq:energyidentity}
			\begin{aligned}
				J_\mu(W)+\frac1{p+1}\int_\Om\mathcal E\dx
				&=\frac1n\sum_{i=1}^k\int_\Om U_i^{p+1}\dx
				+\frac\mu2\int_\Om W^2\dx\\
				&\qquad{}-\frac12\sum_{i=1}^k\int_\Om U_i^p(W-U_i)\dx
				-\frac12\sum_{i=1}^k\sum_{j=1}^k\int_\Om(\Delta\bar U_i)W_j\dx\\
				&=:kE_0+A\mu D-BS+\mathcal R_0 .
			\end{aligned}
		\end{equation}
		Subtracting \eqref{eq:energyidentity}
		from the first equality in \eqref{an:expansion} gives
		\begin{equation}\label{eq:remainder-decomposition}
			\mathcal R=\mathcal I_k-J_\mu(W)+\mathcal R_0-\frac1{p+1}\int_\Om\mathcal E\dx .
		\end{equation}
		
		\smallskip
		\noindent\textit{Step 1. Estimate of $\mathcal I_k-J_\mu(W)$.}
		We first show that
		\begin{equation}\label{an:energyphi}
			\bigl[\mathcal I_k-J_\mu(W)\bigr]_1\le C_\mu\varepsilon^{1+\kappa}.
		\end{equation}
		Let $\Phi_t=\Phi(t,\cdot)$ be the flow of $X$ defined just before
		\eqref{an:variations}. By \eqref{an:profiles} and \eqref{an:varied-profiles},
		$W_t=\sum_{i=1}^k(U_i(t,\cdot)+\bar U_i(t,\cdot))$.
		Set $\phi_t=\phi(\Lambda(t),Q(t))$.
		By Proposition~\ref{prop:phi}, $\phi_t$ is $C^1$ in $t$ with
		values in $H^1(\Om)$ and $\phi=\phi(\Lambda,Q)\in H^2(\Om)$.
		In $\phi\circ\Phi_t^{-1}$ we keep $\phi$ fixed at $\phi_0$.
		Since $\Phi_t^{-1}=\Phi_{-t}$ and $\partial_t\Phi_{-t}=-X\circ\Phi_{-t}$,
		the chain rule and smooth approximation in $H^2(\Om)$ give
		\[
		\frac{d}{dt}(\phi\circ\Phi_t^{-1})
		=(\nabla\phi\circ\Phi_{-t})\cdot\partial_t\Phi_{-t}
		=-(X\cdot\nabla\phi)\circ\Phi_{-t}\quad\text{in }H^1(\Om).
		\]
		Since $X\cdot\nabla\phi\in H^1(\Om)$ and
		$\Phi_{-t}\to\mathrm{Id}$ in $C^1(\overline\Om)$ as $t\to0$,
		integrating from $0$ to $t$ yields
		\[
		\phi\circ\Phi_t^{-1}-\phi
		=-\int_0^t(X\cdot\nabla\phi)\circ\Phi_{-s}\,\dd s
		=-tX\cdot\nabla\phi+o(t)\quad\text{in }H^1(\Om).
		\]
		By \eqref{eq:reduced}, we have
		$\mathcal I_k(\Lambda(t),Q(t))=J_\mu(W_t+\phi_t)$.
		Since $W_0=W$, $\phi_0=\phi$ and $\Phi_0$ is the identity,
		$W_0+\phi_0=W_0+\phi\circ\Phi_0^{-1}=W+\phi$.
		Applying the chain rule to both terms and using the above
		expansion, we obtain
		\[
		\begin{aligned}
			&\frac{d}{dt}\bigl[\mathcal I_k(\Lambda(t),Q(t))
			-J_\mu(W_t+\phi\circ\Phi_t^{-1})\bigr]\Big|_{t=0}\\
			&\qquad=J_\mu'(W+\phi)
			\Big[\partial_tW_t\big|_{t=0}
			+\partial_t\phi_t\big|_{t=0}\Big]
			-J_\mu'(W+\phi)
			\Big[\partial_tW_t\big|_{t=0}
			+\frac{d}{dt}(\phi\circ\Phi_t^{-1})\Big|_{t=0}\Big]\\
			&\qquad=J_\mu'(W+\phi)
			\Big[\partial_t\phi_t\big|_{t=0}
			+X\cdot\nabla\phi\Big]
			=J_\mu'(W+\phi)[\dot\phi(0,\cdot)],
		\end{aligned}
		\]
		where the last equality follows from \eqref{an:material}.
		Thus, by the definition of $[\cdot]_1$ and
		$[a+b]_1\le[a]_1+[b]_1$, we obtain
		\begin{equation}\label{eq:energy-split}
			\begin{aligned}
				\bigl[\mathcal I_k-J_\mu(W)\bigr]_1
				&\le\bigl[J_\mu(W_t+\phi\circ\Phi_t^{-1})-J_\mu(W_t)\bigr]_1
				+\bigl[\mathcal I_k(\Lambda(t),Q(t))
				-J_\mu(W_t+\phi\circ\Phi_t^{-1})\bigr]_1\\
				&=\bigl[J_\mu(W_t+\phi\circ\Phi_t^{-1})-J_\mu(W_t)\bigr]_1
				+|J_\mu'(W+\phi)[\dot\phi(0,\cdot)]|.
			\end{aligned}
		\end{equation}
		
		Expanding $J_\mu(W_t+\phi\circ\Phi_t^{-1})$ at $W_t$, changing variables
		by $y=\Phi(t,x)$ and using $\nabla(\phi\circ\Phi_t^{-1})(\Phi_t(x))
		=(D\Phi_t(x))^{-\mathsf T}\nabla\phi(x)$, we obtain
		\begin{equation}\label{eq:energy-flow-expansion}
			\begin{aligned}
				&J_\mu(W_t+\phi\circ\Phi_t^{-1})-J_\mu(W_t)
				=J_\mu'(W_t)[\phi\circ\Phi_t^{-1}]
				+\frac12\int_\Om\bigl(|(D\Phi_t)^{-\mathsf T}\nabla\phi|^2
				+\mu\phi^2\bigr)\det D\Phi_t\dx\\
				&\qquad{}-\frac1{p+1}\int_\Om
				\bigl[(W_t\circ\Phi_t+\phi)_+^{p+1}-(W_t\circ\Phi_t)^{p+1}
				-(p+1)(W_t\circ\Phi_t)^p\phi\bigr]\det D\Phi_t\dx .
			\end{aligned}
		\end{equation}
		Since $\partial_t(D\Phi_t)^{-\mathsf T}\big|_{t=0}
		=-(DX)^{\mathsf T}$ and
		$\partial_t\det D\Phi_t\big|_{t=0}=\operatorname{div}X$,
		we have
		\begin{equation}\label{eq:quadratic-flow}
			\left[\int_\Om\bigl(|(D\Phi_t)^{-\mathsf T}\nabla\phi|^2
			+\mu\phi^2\bigr)\det D\Phi_t\dx\right]_1
			\le C\int_\Om\bigl(|\nabla\phi|^2+\mu\phi^2\bigr)\dx
			=C\norm\phi_\mu^2.
		\end{equation}
		For $a>0$ and $b\in\R$, we have
		\begin{equation}\label{eq:scalarR}
			\begin{aligned}
				&|(a+b)_+^{p+1}-a^{p+1}-(p+1)a^pb|
				\le C(a^{p-1}b^2+|b|^{p+1}),\\
				&|(a+b)_+^p-a^p-pa^{p-1}b|\le Ca^{p-2}b^2.
			\end{aligned}
		\end{equation}
		Indeed, for $|b|\le a/2$, both inequalities follow from
		Taylor's formula. For $|b|>a/2$, the left-hand sides are bounded
		by $C|b|^{p+1}$ and $C|b|^p$, respectively, and
		$|b|^p\le Ca^{p-2}b^2$ since $1<p<2$.
		As in the proof of Proposition~\ref{prop:residual}\,\ref{it:dotres},
		we have $|\dot W_i(0,x)|\le CU_i(x)$.
		By \eqref{an:material},
		$\frac{d}{dt}W_t(\Phi_t(x))\big|_{t=0}=\dot W(0,x)$,
		so $|\dot W(0,x)|\le CW(x)$.
		Applying \eqref{eq:scalarR} with $a=W$ and $b=\phi$ and using
		$W^{p-2}|\dot W(0,x)|\le CW^{p-1}$, we obtain
		\[
		\begin{aligned}
			&\bigl[(W_t\circ\Phi_t+\phi)_+^{p+1}-(W_t\circ\Phi_t)^{p+1}
			-(p+1)(W_t\circ\Phi_t)^p\phi\bigr]_1\\
			&\quad=|(W+\phi)_+^{p+1}-W^{p+1}-(p+1)W^p\phi|
			+(p+1)|(W+\phi)_+^p-W^p-pW^{p-1}\phi|\,|\dot W(0,x)|\\
			&\quad\le C\bigl(W^{p-1}\phi^2+|\phi|^{p+1}\bigr).
		\end{aligned}
		\]
		Since $[\det D\Phi_t]_1\le C$, we can estimate the three terms in
		\eqref{eq:energy-flow-expansion} by
		Proposition~\ref{prop:residual}\,\ref{it:residual}--\ref{it:dotres},
		\eqref{eq:quadratic-flow} and the preceding inequality, respectively.
		Using Lemma~\ref{lem:profiles}\,\ref{it:potential}, Sobolev embedding
		and \eqref{an:smallphi}, we obtain
		\begin{equation}\label{eq:energy-fixed}
			\begin{aligned}
				\bigl[J_\mu(W_t+\phi\circ\Phi_t^{-1})-J_\mu(W_t)\bigr]_1
				&\le C_\mu\varepsilon^{(1+\kappa)/2}\norm\phi_\mu
				+C\norm\phi_\mu^2
				+C\int_\Om\bigl(W^{p-1}\phi^2+|\phi|^{p+1}\bigr)\dx\\
				&\le C_\mu\bigl(\varepsilon^{(1+\kappa)/2}\norm\phi_\mu
				+\norm\phi_\mu^2+\norm\phi_\mu^{p+1}\bigr)
				\le C_\mu\varepsilon^{1+\kappa}.
			\end{aligned}
		\end{equation}
		
		For the second term in \eqref{eq:energy-split}, we use
		$\int_\Om Z_{il}(t,x)\phi_t(x)\dx=0$ for all small $t$ by
		\eqref{an:proj}. Applying \eqref{an:transport} to the product
		$Z_{il}(t,x)\phi_t(x)$ gives
		\[
		0=\frac{d}{dt}\int_\Om Z_{il}(t,x)\phi_t(x)\dx\Big|_{t=0}
		=\int_\Om Z_{il}\dot\phi(0,x)\dx
		+\int_\Om\bigl(\dot Z_{il}(0,x)+Z_{il}\operatorname{div}X\bigr)\phi\dx.
		\]
		Thus, by \eqref{an:proj},
		\begin{equation}\label{eq:energy-orthogonality}
			J_\mu'(W+\phi)[\dot\phi(0,\cdot)]
			=\sum_{i=1}^k\sum_{l=0}^n c_{il}\int_\Om Z_{il}\dot\phi(0,x)\dx
			=-\sum_{i=1}^k\sum_{l=0}^n c_{il}\int_\Om
			\bigl(\dot Z_{il}(0,x)+Z_{il}\operatorname{div}X\bigr)\phi\dx.
		\end{equation}
		By \eqref{eq:bubble}, \eqref{an:modes} and \eqref{an:modebounds},
		$|x-Q_i||\nabla Z_{il}|\le CU_i^p$.
		Since $Z_{il}$ depends on $x$ and $Q_i$ through $x-Q_i$,
		it follows from \eqref{an:velocity} that
		\begin{equation}\label{eq:energy-dotZ}
			|\dot Z_{il}(0,x)|
			=\big|\tau_i\partial_{i0}Z_{il}
			+(X(x)-X(Q_i))\cdot\nabla Z_{il}\big|
			\le|\partial_{i0}Z_{il}|+C|x-Q_i||\nabla Z_{il}|
			\le CU_i^p.
		\end{equation}
		Moreover, by \eqref{an:reflection-profile}, \eqref{an:cross}
		and \eqref{eq:totals},
		\begin{equation}\label{eq:mass-W}
			\int_\Om U_i^pW\dx
			\le C\int_{\R^n}U_i^{p+1}\dx
			+C\sum_{\substack{1\le j\le k\\j\ne i}}\varepsilon_{ij}
			\le C,\qquad 1\le i\le k.
		\end{equation}
		Since $\sum_{i=1}^k U_i^p\le W^p$, it follows from Cauchy--Schwarz,
		\eqref{eq:mass-W} and Lemma~\ref{lem:profiles}\,\ref{it:potential}
		that, for every $v\in H^1(\Om)$,
		\begin{equation}\label{eq:bubble-testing}
			\sum_{i=1}^k\Big(\int_\Om U_i^p|v|\dx\Big)^2
			\le\sum_{i=1}^k\Big(\int_\Om U_i^pW\dx\Big)
			\Big(\int_\Om\frac{U_i^p}{W}v^2\dx\Big)
			\le C\int_\Om W^{p-1}v^2\dx
			\le C_\mu\norm v_\mu^2.
		\end{equation}
		Consequently, by \eqref{eq:energy-orthogonality}, \eqref{an:modebounds},
		\eqref{eq:energy-dotZ}, Cauchy--Schwarz, \eqref{eq:bubble-testing}
		with $v=\phi$ and \eqref{an:smallphi},
		\[
		\begin{aligned}
			|J_\mu'(W+\phi)[\dot\phi(0,\cdot)]|
			\le C\sum_{i=1}^k\sum_{l=0}^n|c_{il}|
			\int_\Om U_i^p|\phi|\dx\le C\norm c_{\ell^2}
			\left(\sum_{i=1}^k\Big(\int_\Om U_i^p|\phi|\dx\Big)^2\right)^{1/2}
			\le C_\mu\norm c_{\ell^2}\norm\phi_\mu
			\le C_\mu\varepsilon^{1+\kappa}.
		\end{aligned}
		\]
		Substituting this estimate and \eqref{eq:energy-fixed}
		into \eqref{eq:energy-split} proves \eqref{an:energyphi}.
		
		\smallskip
		\noindent\textit{Step 2. Estimate of $\mathcal R_0$.}
		Recall that at the beginning of the proof we fixed an arbitrary
		$(\Lambda,Q)\in\mathcal P_k$ and an arbitrary variation
		$(\Lambda(t),Q(t))$ as in \eqref{an:variations}.
		We prove that
		\begin{equation}\label{eq:rawpartial}
			[\mathcal R_0]_1\le C_\mu\varepsilon^{1+\kappa},\qquad
			|\partial_{i0}\mathcal R_0(\Lambda,Q)|
			\le C_\mu\varepsilon^\kappa b_i
			\quad\text{for }1\le i\le k.
		\end{equation}
		By scaling and \eqref{an:constants},
		$\frac1n\int_{\R^n} U_i^{p+1}\dx=E_0$ and
		$\frac12\int_{\R^n} U_i^2\dx=A\Lambda_i^2$.
		Since $W-U_i=\sum_{\substack{1\le j\le k\\j\ne i}}U_j+\sum_{j=1}^k\bar U_j$
		and $\varepsilon_{ij}=\varepsilon_{ji}$, it follows from
		\eqref{eq:energyidentity}, \eqref{an:profiles} and \eqref{eq:totals} that
		\begin{equation}\label{eq:raw-errors}
			\begin{aligned}
				\mathcal R_0&=-\frac1n\sum_{i=1}^k\int_{\R^n\setminus\Om}U_i^{p+1}\dx+\frac\mu2\sum_{i=1}^k\Big(\int_\Om(W_i^2-U_i^2)\dx
				-\int_{\R^n\setminus\Om}U_i^2\dx\Big)
				+\mu\sum_{1\le i<j\le k}\int_\Om W_iW_j\dx\\
				&\quad{}-\frac12\sum_{\substack{1\le i,j\le k\\i\ne j}}
				\Big(\int_\Om U_i^pU_j\dx-B\varepsilon_{ij}\Big)
				-\frac12\sum_{i=1}^k\sum_{j=1}^k
				\Big(\int_\Om U_i^p\bar U_j\dx-B\bar\varepsilon_{ij}\Big)-\frac12\sum_{i=1}^k\sum_{j=1}^k\int_\Om(\Delta\bar U_i)W_j\dx .
			\end{aligned}
		\end{equation}
		
		To estimate $[\mathcal R_0]_1$, we apply \eqref{eq:raw-errors}
		at $(\Lambda(t),Q(t))$ for $|t|$ sufficiently small.
		Extend $X$ to a compactly supported $C^1$ vector field on $\R^n$
		with uniformly bounded $C^1$ norm. Since $X$ is tangent to $\bd$,
		\eqref{an:transport} gives
		\begin{equation}\label{eq:intC1}
			\left[\int_{\mathcal O}g(t,x)\dx\right]_1
			\le C\int_{\mathcal O}\bigl(|g(0,x)|+|\dot g(0,x)|\bigr)\dx,
			\qquad \mathcal O=\Om,\ \R^n\setminus\Om,\ \R^n .
		\end{equation}
		By \eqref{an:profile-derivatives}, $|\dot U_i(0,x)|\le CU_i(x)$
		on $\R^n$. Since $B_{h_i}(Q_i)\subset\Om$, it follows from
		\eqref{eq:intC1} that
		\[
		\left[\int_{\R^n\setminus\Om} U_i^{p+1}\dx\right]_1
		\le C(\Lambda_i/h_i)^n,\qquad
		\left[\int_{\R^n\setminus\Om}U_i^2\dx\right]_1
		\le C\Lambda_i^2(\Lambda_i/h_i)^{n-4}.
		\]
		Next, $W_i^2-U_i^2=(2U_i+\bar U_i)\bar U_i$. For the first integral
		below we apply \eqref{an:convolution} with $a=b=n-2$, scales
		$\Lambda_i,h_i$ and both centers equal to $Q_i$. For the second we use
		\eqref{an:cross}. Together with \eqref{eq:intC1}, \eqref{an:reflection-profile}
		and Lemma~\ref{lem:variations}\,\ref{it:varprofiles}, this gives
		\[
		\begin{aligned}
			&\left[\int_\Om(W_i^2-U_i^2)\dx\right]_1
			\le C\int_\Om U_i\bigl(\bar U_i+|\dot{\bar U}_i(0,x)|\bigr)\dx
			\le C\Lambda_i^{n-2}h_i^{4-n}
			=C\Lambda_i^2(\Lambda_i/h_i)^{n-4},\\
			&\left[\int_\Om W_iW_j\dx\right]_1
			\le C\int_\Om U_iU_j\dx\le C L_{ij}^2\varepsilon_{ij},\qquad i\ne j.
		\end{aligned}
		\]
		By \eqref{an:height} and the definition of $b_i$
		preceding \eqref{an:bi},
		$(\Lambda_i/h_i)^{n-2}\le Cb_i$, $\Lambda_i^2\le b_i$ and
		$\Lambda_i/h_i\le C\varepsilon^{1/(n-2)}$.
		Thus, by \eqref{an:small} with $\beta=2$, the sum of the bounds
		for these terms is at most
		\[
		C_\mu\Big((\Lambda_i/h_i)^n+\Lambda_i^2(\Lambda_i/h_i)^{n-4}
		+\sum_{\substack{1\le j\le k\\j\ne i}}L_{ij}^2\varepsilon_{ij}\Big)
		\le C_\mu\varepsilon^\kappa b_i.
		\]
		
		We claim that
		\begin{align}
			&\left[\int_\Om U_i^p U_j\dx-B\varepsilon_{ij}\right]_1
			\le C\varepsilon^\kappa\varepsilon_{ij},\qquad i\ne j,\label{an:pair}\\
			&\left[\int_\Om U_i^p\bar U_j\dx-B\bar\varepsilon_{ij}\right]_1
			\le C\varepsilon^\kappa
			\frac{(\Lambda_i\Lambda_j)^{(n-2)/2}}{(h_i+h_j+|Q_i-Q_j|)^{n-2}},
			\qquad 1\le i,j\le k.\label{eq:imagepair}
		\end{align}
		We first prove \eqref{an:pair}. By \eqref{eq:bubble} and radial integration,
		for every $r>0$ we have
		\begin{equation}\label{eq:bubble-tail}
			U_i^p(x)\le\frac{C\Lambda_i^{(n+2)/2}}{(r+|x-Q_i|)^{n+2}}
			\quad\text{for }|x-Q_i|\ge r,\qquad
			\int_{|x-Q_i|\ge r}U_i^p\dx\le C\Lambda_i^{(n+2)/2}r^{-2}.
		\end{equation}
		Since $|x-Q_i|\ge h_i$ outside $\Om$, we apply \eqref{eq:bubble-tail}
		with $r=h_i$ and \eqref{an:convolution} with $(a,b)=(n+2,n-2)$
		and scales $h_i,\Lambda_j$. By \eqref{eq:intC1} and \eqref{an:height},
		\[
		\left[\int_{\R^n\setminus\Om}U_i^pU_j\dx\right]_1
		\le C\left(\frac{\Lambda_i}{h_i}\right)^2
		\frac{(\Lambda_i\Lambda_j)^{(n-2)/2}}
		{(h_i+\Lambda_j+|Q_i-Q_j|)^{n-2}}
		\le C\varepsilon^{2/(n-2)}\varepsilon_{ij}.
		\]
		Thus, by \eqref{an:cross} and $\varepsilon_{ij}=\varepsilon_{ji}$,
		it suffices to prove \eqref{an:pair} on $\R^n$
		with $\Lambda_i\le\Lambda_j$.
		By \eqref{eq:bubble}, \eqref{an:parameters} and \eqref{an:constants},
		\begin{equation}\label{eq:pair-decomposition}
			\begin{aligned}
				\int_{\R^n}U_i^pU_j\dx
				&=U_j(Q_i)\int_{\R^n}U_i^p\dx
				+\int_{\R^n}U_i^p(U_j-U_j(Q_i))\dx\\
				&=B\varepsilon_{ij}
				\left(1-(\Lambda_i^2/L_{ij}^2)\right)^{-(n-2)/2}
				+\int_{\R^n}U_i^p(U_j-U_j(Q_i))\dx .
			\end{aligned}
		\end{equation}
		For $|x-Q_i|\le L_{ij}/4$, we have
		$\Lambda_j+|x-Q_j|\asymp L_{ij}$. Hence, by
		\eqref{eq:bubble}, \eqref{an:velocity} and
		\eqref{an:profile-derivatives},
		$|\nabla U_j(x)|+|\nabla_x\dot U_j(0,x)|
		\le C\Lambda_j^{(n-2)/2}L_{ij}^{1-n}$.
		The mean value theorem gives
		\begin{equation}\label{an:energyfreeze}
			|U_j(x)-U_j(Q_i)|+|\dot U_j(0,x)-\dot U_j(0,Q_i)|
			\le C\Lambda_j^{(n-2)/2}L_{ij}^{1-n}|x-Q_i|.
		\end{equation}
		For $|x-Q_i|\ge L_{ij}/4$, we use \eqref{eq:bubble-tail} with $r=L_{ij}/4$.
		For the term containing $U_j(x)$ we also apply \eqref{an:convolution}
		with $(a,b)=(n+2,n-2)$ and scales $L_{ij}/4,\Lambda_j$.
		Together with \eqref{eq:intC1} and \eqref{an:energyfreeze}, this gives
		\[
		\begin{aligned}
			\left[\int_{\R^n}U_i^p(U_j-U_j(Q_i))\dx\right]_1 \le C\Lambda_j^{(n-2)/2}L_{ij}^{1-n}
			\int_{\R^n}|x-Q_i|U_i^p\dx
			+C\left(\frac{\Lambda_i}{L_{ij}}\right)^2\varepsilon_{ij}
			\le C\frac{\Lambda_i}{L_{ij}}\varepsilon_{ij},
		\end{aligned}
		\]
		where we used $\int_{\R^n}|x-Q_i|U_i^p\dx=C\Lambda_i^{n/2}$.
		Since $\Lambda_i/L_{ij}\le\varepsilon_{ij}^{1/(n-2)}
		\le\varepsilon^{1/(n-2)}$, it follows from
		Lemma~\ref{lem:variations}\,\ref{it:varlengths} that
		\[
		\left[B\varepsilon_{ij}
		\left(1-(\Lambda_i^2/L_{ij}^2)\right)^{-(n-2)/2}
		-B\varepsilon_{ij}\right]_1
		\le C\left(\frac{\Lambda_i}{L_{ij}}\right)^2\varepsilon_{ij}.
		\]
		Substituting these estimates into \eqref{eq:pair-decomposition}
		proves \eqref{an:pair}.
		
		We next prove \eqref{eq:imagepair}. Put
		$L=h_i+h_j+|Q_i-Q_j|$.
		For $|x-Q_i|\le cL$ with $c>0$ sufficiently small,
		if either $x$ or $Q_i$ belongs to the support of $\chi$,
		then $\min\{h(x),h_i\}\le2h_0$ and hence
		\[
		\max\{h(x),h_i\}
		=\min\{h(x),h_i\}+|h(x)-h_i|
		\le2h_0+|x-Q_i|
		\le2h_0+cL<4h_0,
		\]
		where the last inequality follows from $L\le3\operatorname{diam}(\Om)$
		and the choice of $c$.
		Thus both reflected points are defined. By
		\eqref{an:reflection-distance} and $h_i\le h_j+|Q_i-Q_j|$,
		we have $|Q_i^*-Q_j|\asymp h_j+|Q_i-Q_j|\asymp L$.
		Since $|x^*-Q_i^*|\le C|x-Q_i|\le CcL$, it follows that
		$|y-Q_j|\asymp L$ for every $y\in[Q_i^*,x^*]$.
		Applying the mean value theorem to $U_j$, $Y_{j0}$ and
		$\nabla U_j$ on this segment and using \eqref{an:velocity}
		and \eqref{app:reflected-derivative}, we obtain, as in
		\eqref{an:energyfreeze},
		\[
		|\bar U_j(x)-\bar U_j(Q_i)|
		+|\dot{\bar U}_j(0,x)-\dot{\bar U}_j(0,Q_i)|
		\le C\Lambda_j^{(n-2)/2}L^{1-n}|x-Q_i|.
		\]
		For $|x-Q_i|\ge cL$, we use \eqref{eq:bubble-tail} with $r=cL$
		and \eqref{an:convolution} with $(a,b)=(n+2,n-2)$ and scales $cL,h_j$.
		Arguing as above with \eqref{an:reflection-profile} and
		Lemma~\ref{lem:variations}\,\ref{it:varprofiles}, we obtain
		\[
		\begin{aligned}
			\left[\int_\Om U_i^p\bar U_j\dx
			-\bar U_j(Q_i)\int_{\R^n}U_i^p\dx\right]_1
			&\le
			\left[\int_\Om U_i^p(\bar U_j-\bar U_j(Q_i))\dx\right]_1
			+\left[\bar U_j(Q_i)\int_{\R^n\setminus\Om}U_i^p\dx\right]_1\\
			&\le C\left(\frac{\Lambda_i}{L}
			+\frac{\Lambda_i^2}{h_i^2}\right)
			\frac{(\Lambda_i\Lambda_j)^{(n-2)/2}}{L^{n-2}}
			\le C\varepsilon^{1/(n-2)}
			\frac{(\Lambda_i\Lambda_j)^{(n-2)/2}}{L^{n-2}},
		\end{aligned}
		\]
		where we used \eqref{an:height} and, for the integral over
		$\R^n\setminus\Om$, \eqref{eq:bubble-tail} with $r=h_i$.
		For $h_i<4h_0$, by \eqref{an:parameters},
		\eqref{an:self-image} and \eqref{an:constants},
		\[
		\begin{aligned}
			\bar U_j(Q_i)\int_{\R^n}U_i^p\dx
			=B\bar\varepsilon_{ij}
			\left(1-\frac{\Lambda_i^2}{L_{i^*j}^2}\right)^{-(n-2)/2},
			\  i\ne j;\qquad
			\bar U_i(Q_i)\int_{\R^n}U_i^p\dx
			=B\bar\varepsilon_{ii}
			\left(1+\frac{\Lambda_i^2}{4h_i^2}\right)^{-(n-2)/2}.
		\end{aligned}
		\]
		Since $L_{i^*j}\asymp L$ for $i\ne j$ and
		$[\chi(Q_i)]_1\le C$, it follows from
		Lemma~\ref{lem:variations}\,\ref{it:varlengths},
		\eqref{an:height-derivative} and \eqref{an:height} that
		\[
		\left[\bar U_j(Q_i)\int_{\R^n}U_i^p\dx
		-B\bar\varepsilon_{ij}\right]_1
		\le C\left(\frac{\Lambda_i}{L}\right)^2
		\frac{(\Lambda_i\Lambda_j)^{(n-2)/2}}{L^{n-2}}
		\le C\varepsilon^{2/(n-2)}
		\frac{(\Lambda_i\Lambda_j)^{(n-2)/2}}{L^{n-2}}.
		\]
		If $h_i\ge4h_0$, then $h_i(t)>2h_0$ for small $|t|$, so
		$\chi(Q_i(t))=0$ and $\bar U_j(t,Q_i(t))=\bar\varepsilon_{ij}(t)=0$.
		This proves \eqref{eq:imagepair}.
		
		Since $h_i+h_j+|Q_i-Q_j|\ge L_{ij}$ for $i\ne j$,
		by \eqref{an:pair}, \eqref{eq:imagepair} and \eqref{an:height},
		we have
		\[
		\begin{aligned}
			\sum_{\substack{1\le l,m\le k\\l\ne m,\ i\in\{l,m\}}}
			\left[\int_\Om U_l^pU_m\dx-B\varepsilon_{lm}\right]_1
			+\sum_{\substack{1\le l,m\le k\\i\in\{l,m\}}}
			\left[\int_\Om U_l^p\bar U_m\dx-B\bar\varepsilon_{lm}\right]_1 \le C\varepsilon^\kappa\Big[
			\left(\frac{\Lambda_i}{h_i}\right)^{n-2}
			+\sum_{\substack{1\le j\le k\\j\ne i}}\varepsilon_{ij}\Big]
			\le C\varepsilon^\kappa b_i.
		\end{aligned}
		\]
		For the last term in \eqref{eq:raw-errors}, put
		$\ell=h_i+\Lambda_j+|Q_i-Q_j|$.
		We apply \eqref{an:convolution} with scales $h_i,\Lambda_j$ and
		$(a,b)=(n-1,n-2)$ and $(n+2,n-2)$, respectively, to the two terms
		in Lemma~\ref{lem:linearerror}\,\ref{it:defect} multiplied by $U_j$.
		Since $W_j+|\dot W_j(0,x)|\le CU_j$, \eqref{eq:intC1} gives
		\[
		\left[\int_\Om(\Delta\bar U_i)W_j\dx\right]_1
		\le C(\Lambda_i\Lambda_j)^{(n-2)/2}
		\bigl[\ell^{3-n}+(\Lambda_i/h_i)^2\ell^{2-n}\bigr].
		\]
		For $i=j$, we have $\ell=h_i+\Lambda_i\ge h_i$.
		By \eqref{an:height} and the definition of $b_i$,
		$\Lambda_i\le b_i^{1/2}$ and
		$\Lambda_i/h_i\le Cb_i^{1/(n-2)}$.
		Thus, using $b_i\le C\varepsilon$ by \eqref{an:bi}, we obtain
		\[
		\begin{aligned}
			\left[\int_\Om(\Delta\bar U_i)W_i\dx\right]_1
			&\le C\Lambda_i^{n-2}
			\bigl[h_i^{3-n}+(\Lambda_i/h_i)^2h_i^{2-n}\bigr]
			=C\bigl[\Lambda_i(\Lambda_i/h_i)^{n-3}
			+(\Lambda_i/h_i)^n\bigr]\\
			&\le Cb_i\bigl[b_i^{(n-4)/(2(n-2))}
			+b_i^{2/(n-2)}\bigr]
			\le C\varepsilon^\kappa b_i.
		\end{aligned}
		\]
		For $i\ne j$, $\ell\ge L_{ij}$ and $\Lambda_i/h_i\le C\varepsilon^{1/(n-2)}$
		by \eqref{an:height}. Since $L_{ij}=L_{ji}$ and $\varepsilon_{ij}=\varepsilon_{ji}$,
		\eqref{an:small} with $\beta=1$ and the definition of $b_i$ give
		\[
		\begin{aligned}
			\sum_{\substack{1\le l,m\le k\\l\ne m,\ i\in\{l,m\}}}
			\left[\int_\Om(\Delta\bar U_l)W_m\dx\right]_1
			\le C\sum_{\substack{1\le j\le k\\j\ne i}}
			(L_{ij}+\varepsilon^{2/(n-2)})\varepsilon_{ij}\le C\varepsilon^\kappa b_i+C\varepsilon^{2/(n-2)}b_i
			\le C\varepsilon^\kappa b_i.
		\end{aligned}
		\]
		Recalling \eqref{eq:raw-errors}, summing the preceding
		bounds over $i$ and using \eqref{an:bi}, we obtain
		\begin{equation}\label{eq:raw-total}
			[\mathcal R_0]_1
			\le C_\mu\varepsilon^\kappa\sum_{i=1}^k b_i
			\le C_\mu\varepsilon^{1+\kappa}.
		\end{equation}
		
		For the second estimate in \eqref{eq:rawpartial}, fix $1\le i\le k$.
		Since the preceding estimates hold for every variation in
		\eqref{an:variations}, we may take $X=0$, $\tau_i=1$ and
		$\tau_j=0$ for $j\ne i$. Then $\Lambda_i(t)=e^t\Lambda_i$,
		$\Lambda_j(t)=\Lambda_j$ for $j\ne i$ and $Q_j(t)=Q_j$
		for $1\le j\le k$. Hence, by \eqref{eq:normalized} and
		the definition of $[\cdot]_1$, for any differentiable function
		$a(\Lambda,Q)$ we have
		\[
		|\partial_{i0}a(\Lambda,Q)|
		=\Big|\frac{d}{dt}a(\Lambda(t),Q(t))\Big|_{t=0}
		\le[a]_1.
		\]
		Since only the terms involving the index $i$ in \eqref{eq:raw-errors}
		can depend on $t$, applying the estimates used in the first
		inequality of \eqref{eq:raw-total} to these terms gives
		$
		|\partial_{i0}\mathcal R_0(\Lambda,Q)|
		\le C_\mu\varepsilon^\kappa b_i.
		$
		
		\smallskip
		\noindent\textit{Step 3. Estimate of the nonlinear remainder.}
		For an arbitrary variation in \eqref{an:variations}, we prove that
		\begin{equation}\label{eq:nonlinear-energy}
			\left[\int_\Om\mathcal E\dx\right]_1\le C_\mu\varepsilon^{1+\kappa}.
		\end{equation}
		Regard $\mathcal E$ in \eqref{an:E-nonlinear} as a function of the
		$2k$ independent variables $U_i,\bar U_i$ for $1\le i\le k$,
		with $W=\sum_{i=1}^k(U_i+\bar U_i)$. Differentiating and using
		\eqref{eq:Fi}, we obtain
		\begin{equation}\label{eq:dEnl}
			\frac{\partial_{U_i}\mathcal E}{p+1}
			=\sum_{l=1}^k F_l-pU_i^{p-1}(W-U_i),\qquad
			\frac{\partial_{\bar U_i}\mathcal E}{p+1}
			=\sum_{l=1}^k F_l.
		\end{equation}
		We first show that, for $1\le i\le k$,
		\begin{equation}\label{eq:nonlinear-pointwise}
			U_i|\partial_{U_i}\mathcal E|+\bar U_i|\partial_{\bar U_i}\mathcal E|
			\le CV_i\sum_{l=1}^k F_l
			+C\sum_{\substack{1\le l\le k\\l\ne i}}(U_iU_l)^{n/(n-2)}.
		\end{equation}
		Since $\bar U_i\le V_i$ by \eqref{an:decomposition} and
		$F_l\ge0$ by Lemma~\ref{lem:nonlinearerror}\,\ref{it:pointwiseF},
		it follows from \eqref{eq:dEnl} that
		$$
		\bar U_i|\partial_{\bar U_i}\mathcal E|
		=(p+1)\bar U_i\sum_{l=1}^kF_l
		\le(p+1)V_i\sum_{l=1}^kF_l.
		$$
		It remains to estimate $U_i|\partial_{U_i}\mathcal E|$.
		
		For each $x\in\Om$, choose $j$ such that $U_j(x)=M_0(x)$.
		By \eqref{an:decomposition}, $W=M_0+R_*$.
		Since $\sum_{l=1}^k U_l^p\le M_0^{p-1}\sum_{l=1}^k U_l
		\le M_0^{p-1}W$ and the concavity of $s\longmapsto s^{p-1}$ gives
		$W^{p-1}-M_0^{p-1}\ge(p-1)W^{p-2}R_*$,
		it follows from \eqref{eq:Fi} that
		\begin{equation}\label{eq:nonlinear-lower}
			\sum_{l=1}^k F_l
			=W^p-\sum_{l=1}^k U_l^p
			\ge W(W^{p-1}-M_0^{p-1})
			\ge(p-1)W^{p-1}R_*.
		\end{equation}
		Moreover, since $U_l\le U_j=M_0$, we have
		\begin{equation}\label{eq:max-product}
			M_0U_l^p
			=(U_lU_j)^{n/(n-2)}(U_l/U_j)^{2/(n-2)}
			\le(U_lU_j)^{n/(n-2)}
			\quad\text{for }l\ne j.
		\end{equation}
		For $i\ne j$, since $U_\Sigma-U_i\ge U_j\ge U_i$,
		we have $V_i=W_i\ge U_i$ by \eqref{an:decomposition}.
		Moreover, by \eqref{eq:nonlinear-lower},
		$U_i^pR_*\le U_iW^{p-1}R_*
		\le\frac{U_i}{p-1}\sum_{l=1}^k F_l$.
		Thus, by \eqref{eq:dEnl}, $W=M_0+R_*$ and
		\eqref{eq:max-product} with $l=i$, we obtain
		\[
		\begin{aligned}
			U_i|\partial_{U_i}\mathcal E|
			\le CU_i\sum_{l=1}^k F_l+CU_i^p(M_0+R_*)\le CV_i\sum_{l=1}^k F_l+CM_0U_i^p
			\le CV_i\sum_{l=1}^k F_l+C(U_iU_j)^{n/(n-2)}.
		\end{aligned}
		\]
		For $i=j$, since $U_j=M_0$ and $W-U_j=R_*$,
		it follows from \eqref{eq:dEnl} and \eqref{eq:Fi} that
		\begin{equation}\label{eq:max-derivative}
			\begin{aligned}
				\frac{\partial_{U_j}\mathcal E}{p+1}
				=\sum_{l=1}^k F_l-pU_j^{p-1}(W-U_j)=W^p-\sum_{l=1}^k U_l^p-pM_0^{p-1}R_*=W^p-M_0^p-pM_0^{p-1}R_*
				-\sum_{\substack{1\le l\le k\\l\ne j}}U_l^p.
			\end{aligned}
		\end{equation}
		By the mean value theorem,
		$pM_0^{p-1}R_*\le W^p-M_0^p\le pW^{p-1}R_*$.
		Since $M_0R_*/W\le\min\{U_j,W-U_j\}\le CV_j$
		by \eqref{eq:minor-min}, we obtain from \eqref{eq:nonlinear-lower} that
		\[
		\begin{aligned}
			0\le M_0(W^p-M_0^p-pM_0^{p-1}R_*)
			\le pM_0R_*(W^{p-1}-M_0^{p-1})\le\frac{pM_0R_*}{W}\sum_{l=1}^k F_l
			\le CV_j\sum_{l=1}^k F_l.
		\end{aligned}
		\]
		Substituting this estimate and \eqref{eq:max-product}
		into \eqref{eq:max-derivative}, we obtain
		\[
		U_j|\partial_{U_j}\mathcal E|
		\le CV_j\sum_{l=1}^k F_l
		+CM_0\sum_{\substack{1\le l\le k\\l\ne j}}U_l^p
		\le CV_j\sum_{l=1}^k F_l
		+C\sum_{\substack{1\le l\le k\\l\ne j}}(U_jU_l)^{n/(n-2)}.
		\]
		Combining the two cases with the estimate for
		$\bar U_i|\partial_{\bar U_i}\mathcal E|$
		proves \eqref{eq:nonlinear-pointwise}.
		
		Since $\mathcal E$ is homogeneous of degree $p+1$, Euler's identity
		and the chain rule applied to $\mathcal E(t,\Phi_t(x))$ at $t=0$ give
		\[
		\begin{aligned}
			(p+1)\mathcal E
			=\sum_{i=1}^k\bigl(U_i\partial_{U_i}\mathcal E
			+\bar U_i\partial_{\bar U_i}\mathcal E\bigr),\qquad 
			\dot{\mathcal E}(0,x)
			=\sum_{i=1}^k\bigl(\dot U_i(0,x)\partial_{U_i}\mathcal E
			+\dot{\bar U}_i(0,x)\partial_{\bar U_i}\mathcal E\bigr).
		\end{aligned}
		\]
		By Lemma~\ref{lem:variations}\,\ref{it:varprofiles} and \eqref{an:cutoff-bound},
		$|\dot U_i(0,x)|\le CU_i$ and
		$|\dot{\bar U}_i(0,x)|\le C\bar U_i+C\Lambda_i^{(n-2)/2}$.
		Since $\sum_{i=1}^k\Lambda_i^{(n-2)/2}\le D^{(n-2)/4}
		\le\varepsilon^{(n-2)/4}$ for $n\ge7$, it follows from
		\eqref{eq:dEnl} and \eqref{eq:nonlinear-pointwise} that
		\[
		|\mathcal E|+|\dot{\mathcal E}(0,x)|
		\le C\Big(\sum_{i=1}^k V_i+\varepsilon^{(n-2)/4}\Big)\sum_{l=1}^k F_l
		+C\sum_{1\le i<l\le k}(U_iU_l)^{n/(n-2)}.
		\]
		Taking $t_i=1$ for $1\le i\le k$ in
		Lemma~\ref{lem:profiles}\,\ref{it:minor} and
		Lemma~\ref{lem:nonlinearerror}\,\ref{it:Fzero}, we obtain by
		duality and \eqref{an:bi},
		\[
		\begin{aligned}
			\int_\Om\Big(\sum_{i=1}^k V_i+\varepsilon^{(n-2)/4}\Big)\sum_{l=1}^k F_l\dx
			&\le\Big\|\sum_{i=1}^k V_i+\varepsilon^{(n-2)/4}\Big\|_\mu
			\Big\|\sum_{l=1}^k F_l\Big\|_{-1} \le C_\mu\big(\sqrt\varepsilon+\varepsilon^{(n-2)/4}\big)
			\varepsilon^{(1+\kappa)/2}\le C_\mu\varepsilon^{1+\kappa/2}.
		\end{aligned}
		\]
		For $i\ne l$, \eqref{eq:bubble}, \eqref{an:parameters} and
		\eqref{an:convolution} with $a=b=n$ give
		\begin{equation}\label{eq:mixed-product}
			\int_\Om(U_iU_l)^{n/(n-2)}\dx
			\le C\varepsilon_{il}^{n/(n-2)}(1+|\log\varepsilon_{il}|)
			\le C\varepsilon_{il}^{(n-1)/(n-2)},
		\end{equation}
		since $s^{1/(n-2)}(1+|\log s|)$ is bounded for $0<s<1$.
		By \eqref{eq:totals},
		$\sum_{1\le i<l\le k}\varepsilon_{il}^{(n-1)/(n-2)}
		\le S^{1/(n-2)}\sum_{1\le i<l\le k}\varepsilon_{il}
		\le\varepsilon^{1+1/(n-2)}$.
		Thus \eqref{eq:intC1} and the preceding estimates give
		\[
		\left[\int_\Om\mathcal E\dx\right]_1
		\le C_\mu\big(\varepsilon^{1+\kappa/2}+\varepsilon^{1+1/(n-2)}\big),
		\]
		which proves \eqref{eq:nonlinear-energy} for a possibly smaller $\kappa$.
		Applying $[\cdot]_1$ to \eqref{eq:remainder-decomposition} and using
		\eqref{an:energyphi}, \eqref{eq:rawpartial} and \eqref{eq:nonlinear-energy}
		proves \eqref{an:expansion}.
	\end{proof}
	
	For the fixed $\mu>0$ in \eqref{eq:main}, the constants $C_\mu$
	and $\kappa$ in \eqref{an:expansion} are independent of $k$,
	$\Lambda$ and $Q$. Hence we may decrease $\varepsilon_0$ in
	\eqref{eq:parameter-space}, if necessary, so that
	$C_\mu\varepsilon_0^\kappa\le B/2$. For every $k\ge1$ and every
	$(\Lambda,Q)\in\mathcal P_k$ with $\mathcal I_k(\Lambda,Q)>kE_0$,
	it follows from \eqref{eq:totals} and \eqref{an:expansion} that
	\[
	0<\mathcal I_k(\Lambda,Q)-kE_0
	\le A\mu D-BS+C_\mu\varepsilon_0^\kappa(D+S)
	\le (A\mu+B/2)D-\tfrac B2 S.
	\]
	Consequently,
	\begin{equation}\label{eq:positivity}
		S\le CD,\qquad \mathcal I_k(\Lambda,Q)-kE_0\le CD.
	\end{equation}
	
	\subsection{Weighted estimates for the scale derivatives}\label{sec:unequal}
	
	For small fixed $\theta>0$, with $b_i$ as defined before \eqref{an:bi}, set
	\begin{equation}\label{eq:weights}
		T_\theta=\sum_{i=1}^k\Lambda_i^{-\theta}b_i
		=\sum_{i=1}^k\Lambda_i^{-\theta}\Big(\Lambda_i^2+\bar\varepsilon_{ii}
		+\sum_{\substack{1\le j\le k\\j\ne i}}\varepsilon_{ij}\Big).
	\end{equation}	
	\begin{lemma}\label{lem:wr}
		Suppose that $(\Lambda,Q)\in\mathcal P_k$ satisfies $\varepsilon\le k^{-1/2}$.
		Let $F_i$ be given by \eqref{eq:Fi} and let $g_i$ satisfy the assumptions
		of Lemma~\ref{lem:linearerror}\,\ref{it:linearzero}. With
		$r(\sigma)=2n/(n-\sigma)$ as in Subsection~\ref{sec:localization},
		there exist $\sigma_*>0$ and $\delta_*>0$ such that,
		for $|\sigma|\le\sigma_*$ and $t_1,\ldots,t_k\in\R$,
		\[
		\Big\|\sum_{i=1}^k |t_i|(F_i+|g_i|)\Big\|_{(W^{1,r(-\sigma)}(\Om))^*}
		\le Ck^{-\delta_*}
		\Big(\sum_{i=1}^k\Lambda_i^{-\sigma}b_i|t_i|^2\Big)^{1/2}.
		\]
	\end{lemma}
	
	\begin{proof}
		By \eqref{an:decomposition} and \eqref{an:reflection-profile},
		$V_i\le W-U_i$ and $V_i\le W_i\le CU_i$, so
		$WV_i=U_iV_i+(W-U_i)V_i\le CU_i(W-U_i)$.
		Since $p<2$ and $U_i(W-U_i)\le W^2$, it follows from
		Lemma~\ref{lem:nonlinearerror}\,\ref{it:pointwiseF} and
		\eqref{an:reflection-profile} that
		\begin{equation}\label{eq:F-products}
			\begin{aligned}
				0\le F_i\le CW^{p-1}V_i\le CW^{p-2}U_i(W-U_i)
				\le C\bigl[U_i(W-U_i)\bigr]^{p/2} \le C(U_i\bar U_i)^{p/2}
				+C\sum_{\substack{1\le j\le k\\j\ne i}}(U_iU_j)^{p/2}.
			\end{aligned}
		\end{equation}
		For $|\sigma|\le1/4$, let $\ell=2n/(n+2-\sigma)$.
		Since $\ell'=\frac{nr(-\sigma)}{n-r(-\sigma)}$,
		we have
		$W^{1,r(-\sigma)}(\Om)\hookrightarrow L^{\ell'}(\Om)$.
		By \eqref{an:reflection-profile} and $\Lambda_i<h_i$,
		\[
		U_i^{p/2}\le\frac{C\Lambda_i^{n/4}}{(\Lambda_i+|x-Q_i|)^{(n+1)/2}},
		\qquad
		\bar U_i^{p/2}\le\frac{C\Lambda_i^{n/4}}{(h_i+|x-Q_i|)^{(n+1)/2}}.
		\]
		Since $n/2<(n+1)\ell/2<n$, we apply \eqref{an:convolution}
		with $a=b=(n+1)\ell/2$, taking both centers equal to $Q_i$
		and scales $\Lambda_i,h_i$ for the second product. This gives
		\begin{equation}\label{eq:wr-products}
			\begin{aligned}
				&|(U_iU_j)^{p/2}|_\ell
				\le C(\Lambda_i\Lambda_j)^{n/4}L_{ij}^{n/\ell-n-1}
				=CL_{ij}^{-\sigma/2}\varepsilon_{ij}^{n/(2(n-2))},\qquad i\ne j,\\
				&|(U_i\bar U_i)^{p/2}|_\ell
				\le C\Lambda_i^{n/2}h_i^{n/\ell-n-1}
				=Ch_i^{-\sigma/2}(\Lambda_i/h_i)^{n/2}.
			\end{aligned}
		\end{equation}
		By \eqref{an:parameters} and \eqref{an:height},
		\[
		\begin{aligned}
			&L_{ij}^{-\sigma/2}\varepsilon_{ij}^{n/(2(n-2))}
			=\Lambda_i^{-\sigma/2}\varepsilon_{ij}^{1/2}
			(\Lambda_i/L_{ij})^{(1+\sigma)/2}(\Lambda_j/L_{ij})^{1/2}
			\le\Lambda_i^{-\sigma/2}\varepsilon_{ij}^{1/2},\qquad i\ne j,\\
			&h_i^{-\sigma/2}(\Lambda_i/h_i)^{n/2}
			=\Lambda_i^{-\sigma/2}(\Lambda_i/h_i)^{(n+\sigma)/2}
			\le C\Lambda_i^{-\sigma/2}b_i^{1/2}.
		\end{aligned}
		\]
		Thus \eqref{eq:F-products}, \eqref{eq:wr-products} and the Cauchy--Schwarz inequality give
		\[
		|F_i|_\ell\le C\Lambda_i^{-\sigma/2}
		\Big[b_i^{1/2}+\sum_{\substack{1\le j\le k\\j\ne i}}\varepsilon_{ij}^{1/2}\Big]
		\le C k^{1/2}\Lambda_i^{-\sigma/2}b_i^{1/2}.
		\]
		Since $(n-2)\ell>n$ for $n\ge7$, 
		$
		\big|(\rho+|x-Q_i|)^{-m}\big|_\ell
		\le\big|(\rho+|x-Q_i|)^{-m}\big|_{\ell,\R^n}
		=C\rho^{n/\ell-m},\  m=n-2,n-1,n+2,\ \rho>0.
		$
		Applying this estimate with
		$(m,\rho)=(n-2,\Lambda_i),(n-1,h_i),(n+2,h_i)$,
		respectively, and using \eqref{eq:bubble} and
		$n/\ell=(n+2-\sigma)/2$, we deduce from the assumption on
		$g_i$ in Lemma~\ref{lem:linearerror}\,\ref{it:linearzero} that
		\[
		\begin{aligned}
			|g_i|_\ell
			&\le C\Lambda_i^{(n-2)/2}
			\big|(\Lambda_i+|x-Q_i|)^{2-n}\big|_\ell
			+C\Lambda_i^{(n-2)/2}
			\big|(h_i+|x-Q_i|)^{1-n}\big|_\ell
			+C\Lambda_i^{(n+2)/2}
			\big|(h_i+|x-Q_i|)^{-n-2}\big|_\ell\\
			&\le C\Lambda_i^{-\sigma/2}
			\Big[\Lambda_i^2+\Lambda_i(\Lambda_i/h_i)^{(n-4+\sigma)/2}
			+(\Lambda_i/h_i)^{(n+2+\sigma)/2}\Big]\\
			&\le C\Lambda_i^{-\sigma/2}
			\Big[\Lambda_i+(\Lambda_i/h_i)^{(n-2)/2}\Big]
			\le C\Lambda_i^{-\sigma/2}b_i^{1/2}.
		\end{aligned}
		\]
		Here we used $\Lambda_i<\min\{1,h_i\}$ and
		$\Lambda_i^2+(\Lambda_i/h_i)^{n-2}\le Cb_i$
		by \eqref{an:height} and the definition of $b_i$.
		Let $u=(-\Delta+\mu I)^{-1}\big(\sum_{i=1}^k t_i(F_i+|g_i|)\big)$.
		By \eqref{an:neumannr}, the Sobolev embedding and the Cauchy--Schwarz inequality,
		\[
		\norm u_{W^{1,r(\sigma)}(\Om)}
		\le C\sum_{i=1}^k |t_i|(|F_i|_\ell+|g_i|_\ell)
		\le Ck\Big(\sum_{i=1}^k\Lambda_i^{-\sigma}b_i|t_i|^2\Big)^{1/2}.
		\]
		For $\sigma=0$, testing the equation for $u$ with $u$, we obtain
		\[
		\begin{aligned}
			\norm u_\mu^2
			=\int_\Om\sum_{i=1}^k t_i(F_i+|g_i|)u\dx
			\le\int_\Om\sum_{i=1}^k |t_i|(F_i+|g_i|)|u|\dx \le\Big\|\sum_{i=1}^k |t_i|(F_i+|g_i|)\Big\|_{-1}
			\norm u_\mu.
		\end{aligned}
		\]
		Thus, by 
		Lemma~\ref{lem:linearerror}\,\ref{it:linearzero},
		Lemma~\ref{lem:nonlinearerror}\,\ref{it:Fzero}
		and $\varepsilon\le k^{-1/2}$, we have
		\[
		\begin{aligned}
			\norm u_\mu
			\le\Big\|\sum_{i=1}^k |t_i|F_i\Big\|_{-1}
			+\Big\|\sum_{i=1}^k |t_i||g_i|\Big\|_{-1} \le C\varepsilon^{\kappa/2}
			\Big(\sum_{i=1}^k b_i|t_i|^2\Big)^{1/2}
			\le Ck^{-\kappa/4}
			\Big(\sum_{i=1}^k b_i|t_i|^2\Big)^{1/2}.
		\end{aligned}
		\]
		For $\tau=\pm1/4$ and $\sigma=s\tau$, $0\le s\le1$, we have
		$1/r(\sigma)=(1-s)/2+s/r(\tau)$ and
		$b_i^{1-s}(\Lambda_i^{-\tau}b_i)^s=\Lambda_i^{-\sigma}b_i$.
		Applying the Stein--Weiss interpolation theorem with change of measures
		to the linear map $(t_i)_{i=1}^k\longmapsto(u,\nabla u)$ gives
		\[
		\norm u_{W^{1,r(\sigma)}(\Om)}
		\le Ck^{-(1-s)\kappa/4+s}
		\Big(\sum_{i=1}^k\Lambda_i^{-\sigma}b_i|t_i|^2\Big)^{1/2}.
		\]
		For $|\sigma|\le\sigma_*$ with $\sigma_*>0$ sufficiently small,
		$s=4|\sigma|$ gives $(1-s)\kappa/4-s\ge\kappa/8$.
		Replacing $t_i$ by $|t_i|$ and using
		$|(u,\varphi)_\mu|\le C\norm u_{W^{1,r(\sigma)}(\Om)}
		\norm\varphi_{W^{1,r(-\sigma)}(\Om)}$ proves the lemma
		with $\delta_*=\kappa/8$.
	\end{proof}
	
	\begin{lemma}\label{lem:rawweight}
		Suppose that $(\Lambda,Q)\in\mathcal P_k$ satisfies $\varepsilon\le k^{-1/2}$.
		Let $\mathcal E$ and $T_\theta$ be defined by \eqref{an:E-nonlinear}
		and \eqref{eq:weights}, respectively. For every sufficiently small
		fixed $\theta>0$, we have
		\[
		\sum_{i=1}^k \Lambda_i^{-\theta}\int_\Om|\partial_{i0}\mathcal E|\dx
		=o(T_\theta)\qquad\text{as }k\to\infty,\ \text{uniformly in }(\Lambda,Q).
		\]
	\end{lemma}
	
	\begin{proof}
		By \eqref{eq:bubble}, \eqref{an:profiles} and
		\eqref{eq:normalized}, we have
		$\partial_{i0}U_i=Y_{i0}$ and
		$\partial_{i0}U_l=\partial_{i0}\bar U_l=0$ for $l\ne i$.
		Thus, applying the chain rule to \eqref{an:E-nonlinear}, we obtain
		\[
		\partial_{i0}\mathcal E
		=Y_{i0}\partial_{U_i}\mathcal E
		+(\partial_{i0}\bar U_i)\partial_{\bar U_i}\mathcal E.
		\]
		By \eqref{an:modebounds} and \eqref{app:W-derivative},
		$|Y_{i0}|\le CU_i$ and $|\partial_{i0}\bar U_i|\le C\bar U_i$.
		Hence \eqref{eq:nonlinear-pointwise} yields, for $1\le i\le k$,
		\begin{equation}\label{eq:weighted-point}
			|\partial_{i0}\mathcal E|
			\le C	U_i|\partial_{U_i}\mathcal E|+C\bar U_i|\partial_{\bar U_i}\mathcal E|
			\le CV_i\sum_{l=1}^k F_l
			+C\sum_{\substack{1\le l\le k\\l\ne i}}(U_iU_l)^{n/(n-2)}.
		\end{equation}
		Set $I_{il}=\int_\Om V_iF_l\dx$ for $1\le i,l\le k$.
		Integrating \eqref{eq:weighted-point} and using \eqref{eq:mixed-product},
		$\varepsilon_{il}\le S$ and \eqref{eq:weights}, we obtain
		\[
		\begin{aligned}
			\sum_{i=1}^k\Lambda_i^{-\theta}
			\int_\Om|\partial_{i0}\mathcal E|\dx
			&\le C\sum_{1\le i,l\le k}\Lambda_i^{-\theta}I_{il}
			+CS^{1/(n-2)}\sum_{i=1}^k\Lambda_i^{-\theta}
			\sum_{\substack{1\le l\le k\\l\ne i}}\varepsilon_{il}\\
			&\le C\sum_{1\le i,l\le k}\Lambda_i^{-\theta}I_{il}
			+CS^{1/(n-2)}\sum_{i=1}^k\Lambda_i^{-\theta}b_i
			=C\sum_{1\le i,l\le k}\Lambda_i^{-\theta}I_{il}
			+CS^{1/(n-2)}T_\theta.
		\end{aligned}
		\]
		Since $S\le\varepsilon\le k^{-1/2}$, it remains to prove that
		$\sum_{1\le i,l\le k}\Lambda_i^{-\theta}I_{il}=o(T_\theta)$.
		
		By \eqref{an:decomposition} and \eqref{an:reflection-profile},
		$V_i\le W_i\le CU_i$ and $W\le CkM_0$.
		Hence Lemma~\ref{lem:nonlinearerror}\,\ref{it:pointwiseF} gives
		$F_l\le CW^{p-1}V_l\le Ck^{p-1}M_0^{p-1}V_l$.
		Thus, for $i\ne l$, by H\"older's inequality,
		Lemma~\ref{lem:profiles}\,\ref{it:quadratic} and
		\eqref{eq:mixed-product}, we have
		\[
		\begin{aligned}
			I_{il}
			&\le Ck^{p-1}\int_\Om M_0^{p-1}V_iV_l\dx\\
			&\le Ck^{p-1}
			\Big(\int_\Om M_0^pV_i\dx\Big)^{(p-1)/(2p)}
			\Big(\int_\Om M_0^pV_l\dx\Big)^{(p-1)/(2p)}
			\Big(\int_\Om(V_iV_l)^{(p+1)/2}\dx\Big)^{1/p}\\
			&\le Ck^{p-1}(b_ib_l)^{2/(n+2)}\varepsilon_{il}^{(n-1)/(n+2)}
			\le Ck(b_ib_l)^{1/2}\varepsilon_{il}^{1/(n+2)}.
		\end{aligned}
		\]
		In the last inequality we used $p<2$ and
		$\varepsilon_{il}^2=\varepsilon_{il}\varepsilon_{li}
		\le b_ib_l$ by the definition of $b_i$ before \eqref{an:bi}.
		Since $n\ge7$ and $\varepsilon_{il}<1$, \eqref{an:parameters} gives
		$
		\varepsilon_{il}^{1/(n+2)}
		\le\varepsilon_{il}^{1/(2(n-2))}
		=\left( \Lambda_i\Lambda_l/L_{il}^2\right)^{1/4}
		\le(\Lambda_i/\Lambda_l)^{1/4}.
		$
		For $i=l$, since $V_i\le CU_i\le CM_0$, we have
		$F_i\le Ck^{p-1}M_0^{p-1}V_i\le Ck^{p-1}M_0^p$.
		By this, Lemma~\ref{lem:profiles}\,\ref{it:quadratic} and $p<2$,
		$
		I_{ii}=\int_\Om V_iF_i\dx
		\le Ck^{p-1}\int_\Om M_0^pV_i\dx
		\le Ck^{p-1}b_i\le Ckb_i.
		$
		Thus
		\begin{equation}\label{eq:VI-ratio}
			I_{il}\le Ck(b_ib_l)^{1/2}(\Lambda_i/\Lambda_l)^{1/4},
			\qquad 1\le i,l\le k.
		\end{equation}
		
		Taking $t_i=\Lambda_i^{-\theta/2}$ in
		Lemma~\ref{lem:profiles}\,\ref{it:minor} and
		Lemma~\ref{lem:nonlinearerror}\,\ref{it:Fzero},
		and using \eqref{eq:weights} and $\varepsilon\le k^{-1/2}$,
		we obtain
		\begin{equation}\label{eq:VI-symmetric}
			\begin{aligned}
				\sum_{1\le i,l\le k}(\Lambda_i\Lambda_l)^{-\theta/2}I_{il}
				&=\int_\Om\Big(\sum_{i=1}^k\Lambda_i^{-\theta/2}V_i\Big)
				\Big(\sum_{l=1}^k\Lambda_l^{-\theta/2}F_l\Big)\dx\\
				&\le\Big\|\sum_{i=1}^k\Lambda_i^{-\theta/2}V_i\Big\|_\mu
				\Big\|\sum_{l=1}^k\Lambda_l^{-\theta/2}F_l\Big\|_{-1}
				\le C\varepsilon^{\kappa/2}
				\sum_{i=1}^k\Lambda_i^{-\theta}b_i
				\le Ck^{-\kappa/4}T_\theta.
			\end{aligned}
		\end{equation}
		On the other hand, by \eqref{eq:VI-ratio},
		Cauchy--Schwarz and \eqref{eq:weights},
		\[
		\begin{aligned}
			\sum_{1\le i,l\le k}(\Lambda_i\Lambda_l)^{-\theta/2}
			(\Lambda_l/\Lambda_i)^{1/4}I_{il}
			&\le Ck\sum_{1\le i,l\le k}(\Lambda_i\Lambda_l)^{-\theta/2}(b_ib_l)^{1/2}\\
			&=Ck\Big(\sum_{i=1}^k\Lambda_i^{-\theta/2}b_i^{1/2}\Big)^2
			\le Ck^2\sum_{i=1}^k\Lambda_i^{-\theta}b_i
			=Ck^2T_\theta.
		\end{aligned}
		\]
		Since $\Lambda_i^{-\theta}=(\Lambda_i\Lambda_l)^{-\theta/2}
		\big[(\Lambda_l/\Lambda_i)^{1/4}\big]^{2\theta}$,
		applying H\"older's inequality with exponents
		$1/(1-2\theta)$ and $1/(2\theta)$ and using
		\eqref{eq:VI-symmetric} and the preceding estimate, we obtain
		\[
		\begin{aligned}
			\sum_{1\le i,l\le k}\Lambda_i^{-\theta}I_{il}
			&\le
			\Big(\sum_{1\le i,l\le k}
			(\Lambda_i\Lambda_l)^{-\theta/2}I_{il}\Big)^{1-2\theta}
			\Big(\sum_{1\le i,l\le k}
			(\Lambda_i\Lambda_l)^{-\theta/2}
			(\Lambda_l/\Lambda_i)^{1/4}I_{il}\Big)^{2\theta}\\
			&\le(Ck^{-\kappa/4}T_\theta)^{1-2\theta}
			(Ck^2T_\theta)^{2\theta}
			=Ck^{4\theta-(1-2\theta)\kappa/4}T_\theta
			=o(T_\theta),
		\end{aligned}
		\]
		provided that $4\theta<(1-2\theta)\kappa/4$.
		This proves the lemma.
	\end{proof}
	
	\begin{lemma}\label{lem:wcorr}
		Let $(\phi,c)$ be given by Proposition~\ref{prop:phi} and let $\delta_*$
		be as in Lemma~\ref{lem:wr}.
		For every sufficiently small fixed $\theta>0$, all sufficiently
		large $k$ and every $(\Lambda,Q)\in\mathcal P_k$ satisfying
		$\varepsilon\le k^{-1/2}$, we have, with $r=r(\theta)=\frac{2n}{n-\theta}$,
		\begin{center}
			\begin{enumerate*}[label={\normalfont(\roman*)},ref={(\roman*)},itemjoin={\hspace{5em}}]
				\item\label{it:wcorrnorm}
				$\norm\phi_{W^{1,r}(\Om)}+|c|_{\theta,2}\le Ck^{-\delta_*/2}T_\theta^{1/2}$,
				\item\label{it:wcorrdiff}
				$\displaystyle\sum_{i=1}^k \Lambda_i^{-\theta}
				\big|\partial_{i0}\big(\mathcal I_k-J_\mu(W)\big)\big|
				\le Ck^{-\delta_*/2}T_\theta$.
			\end{enumerate*}
		\end{center}
	\end{lemma}
	
	\begin{proof}
		\ref*{it:wcorrnorm} Take $0<\theta\le\min\{1/14,\sigma_*,\delta_*/2\}$.
		Set $g_i=\mu W_i-\Delta\bar U_i$. By \eqref{an:reflection-profile}
		and Lemma~\ref{lem:linearerror}\,\ref{it:defect}, $g_i$ satisfies
		the hypothesis of Lemma~\ref{lem:wr}.
		Since $J_\mu'(W)=\sum_{i=1}^k(g_i-F_i)$ by \eqref{an:residual-identity}
		and \eqref{eq:Fi}, taking $\sigma=\theta$ and $t_i=1$ gives, for $r'=r(-\theta)$,
		\[
		\norm{J_\mu'(W)}_{(W^{1,r'}(\Om))^*}
		\le\Big\|\sum_{i=1}^k(F_i+|g_i|)\Big\|_{(W^{1,r'}(\Om))^*}
		\le Ck^{-\delta_*}T_\theta^{1/2}.
		\]
		Proposition~\ref{prop:phi} and the embedding
		$H^2(\Om)\hookrightarrow W^{1,r}(\Om)$ give $\phi\in W^{1,r}(\Om)$.
		For $N_\phi=(W+\phi)_+^p-W^p-pW^{p-1}\phi$, \eqref{an:nonlinear-diff}
		gives $|N_\phi|\le C|\phi|^p$. Since $(p-1)/2^*=2/n$, by
		H\"older's inequality and Sobolev embedding, we have
		\[
		\norm{N_\phi}_{(W^{1,r'}(\Om))^*}
		\le C|N_\phi|_{nr/(n+r)}
		\le C|\phi|_{2^*}^{p-1}|\phi|_{nr/(n-r)}
		\le Ck^{-(p-1)/4}\norm\phi_{W^{1,r}(\Om)},
		\]
		where we used \eqref{an:smallphi} and $\varepsilon\le k^{-1/2}$.
		By \eqref{an:proj}, $(\phi,c)$ solves \eqref{eq:projectlin}
		with $g=-J_\mu'(W)+N_\phi$. Since $\theta\le1/14$ and
		$\varepsilon\le k^{-1/2}$, we have
		$k^{7\theta/(2n)}\varepsilon^{1/n}\le k^{(7\theta-1)/(2n)}
		\le k^{-1/(4n)}\le c_*$
		for sufficiently large $k$. Thus Proposition~\ref{an:linear}\,\ref{it:linear-r}
		and the preceding two estimates give
		\[
		\norm\phi_{W^{1,r}(\Om)}+|c|_{\theta,2}
		\le C k^{7\theta/(2n)-\delta_*}T_\theta^{1/2}
		+C k^{7\theta/(2n)-(p-1)/4}\norm\phi_{W^{1,r}(\Om)}.
		\]
		Since $n\ge7$ and $p-1=4/(n-2)$, the choice of $\theta$ gives
		$7\theta/(2n)\le\min\{1/(4n),\delta_*/4\}<\min\{(p-1)/4,\delta_*/2\}$.
		Thus the first term is at most
		$Ck^{-\delta_*/2}T_\theta^{1/2}$ and the coefficient of
		$\norm\phi_{W^{1,r}(\Om)}$ on the right is at most $1/2$
		for sufficiently large $k$. This proves \ref{it:wcorrnorm}.
		
		\ref*{it:wcorrdiff}
		Since $\partial_{i0}Z_{jl}=0$ for $j\ne i$ and
		$J_\mu'(W+\phi)-J_\mu'(W)=J_\mu''(W)[\phi,\cdot]-N_\phi$,
		it follows from \eqref{an:proj} and \eqref{an:derivmatrix} that
		\begin{equation}\label{eq:wcorridentity}
			\partial_{i0}\big(\mathcal I_k-J_\mu(W)\big)
			=J_\mu''(W)[\partial_{i0}W,\phi]
			-\int_\Om N_\phi\,\partial_{i0}W\dx
			-\sum_{l=0}^n c_{il}\int_\Om(\partial_{i0}Z_{il})\phi\dx .
		\end{equation}
		Applying $\partial_{i0}$ to \eqref{an:residual-identity} with $\varphi$ fixed
		and then taking $\varphi=\phi$, we obtain
		\[
		\begin{aligned}
			J_\mu''(W)[\partial_{i0}W,\phi]
			=\int_\Om\bigl[\mu\partial_{i0}W-\Delta(\partial_{i0}\bar U_i)\bigr]\phi\dx-p\int_\Om\bigl[(W^{p-1}-U_i^{p-1})Y_{i0}
			+W^{p-1}\partial_{i0}\bar U_i\bigr]\phi\dx .
		\end{aligned}
		\]
		By \eqref{an:modebounds}, \eqref{app:W-derivative} and \eqref{eq:Fi},
		the absolute value of the second bracket is at most
		$C\big[(W^{p-1}-U_i^{p-1})U_i+W^{p-1}\bar U_i\big]=CF_i$.
		For $g_i$ defined in the proof of \ref{it:wcorrnorm},
		\eqref{app:W-derivative} gives
		$\partial_{i0}g_i=\mu\partial_{i0}W-\Delta(\partial_{i0}\bar U_i)$.
		By Lemma~\ref{lem:linearerror}\,\ref{it:defect} and
		\eqref{app:W-derivative}, we may apply Lemma~\ref{lem:wr}
		with $\partial_{i0}g_i$ in place of $g_i$.
		With $\sigma=-\theta$ and $t_i=\Lambda_i^{-\theta}$, we have
		$r(-\sigma)=r$ and $\Lambda_i^{-\sigma}|t_i|^2=\Lambda_i^{-\theta}$.
		Testing against $|\phi|$ gives
		\[
		\sum_{i=1}^k\Lambda_i^{-\theta}|J_\mu''(W)[\partial_{i0}W,\phi]|
		\le C\int_\Om\sum_{i=1}^k\Lambda_i^{-\theta}(F_i+|\partial_{i0}g_i|)|\phi|\dx
		\le Ck^{-\delta_*}T_\theta^{1/2}\norm\phi_{W^{1,r}(\Om)}.
		\]
		For the remaining terms in \eqref{eq:wcorridentity}, we use
		\begin{equation}\label{eq:wctest}
			\sum_{i=1}^k \Lambda_i^{-\theta}\int_\Om W^{p-2}U_i v^2\dx
			\le Ck^\theta\norm v_{W^{1,r}(\Om)}^2,\qquad v\in W^{1,r}(\Om).
		\end{equation}
		Indeed, $\sum_{i=1}^k U_i\le W$, $W^{p-2}U_i\le U_i^{p-1}$ and
		$|U_i^{p-1}|_{n/3}\le C\Lambda_i$ by scaling.
		Thus Lemma~\ref{lem:profiles}\,\ref{it:potential},
		H\"older's inequality and Sobolev embedding give
		\[
		\begin{aligned}
			&\sum_{i=1}^k\int_\Om W^{p-2}U_i v^2\dx
			\le\int_\Om W^{p-1}v^2\dx\le C\norm v_\mu^2,\\
			&\sum_{i=1}^k\Lambda_i^{-1}\int_\Om W^{p-2}U_i v^2\dx
			\le\sum_{i=1}^k\Lambda_i^{-1}|U_i^{p-1}|_{n/3}|v|_{2n/(n-3)}^2
			\le Ck\norm v_{W^{1,r(1)}(\Om)}^2.
		\end{aligned}
		\]
		As in the proof of \eqref{an:multiplier}, let $u$ solve \eqref{an:gradientmaps}.
		By \eqref{an:neumannr}, $\norm u_{W^{1,q}(\Om)}\le C(|a|_q+|\xi|_q)$
		for $q=2,r(1)$. Taking $v=u$ in the two estimates above and applying
		the Stein--Weiss interpolation theorem to the linear map
		$(a,\xi)\longmapsto\big((W^{p-2}U_i)^{1/2}u\big)_{i=1}^k$
		with $1/r=(1-\theta)/2+\theta/r(1)$ and weights
		$1$ and $\Lambda_i^{-1}$ in the sum over $i$, we obtain
		\[
		\Big(\sum_{i=1}^k\Lambda_i^{-\theta}\int_\Om W^{p-2}U_i u^2\dx\Big)^{1/2}
		\le Ck^{\theta/2}(|a|_r+|\xi|_r).
		\]
		Taking $(a,\xi)=(v,\nabla v)$ gives $u=v$ and proves \eqref{eq:wctest}.
		
		By \eqref{eq:scalarR} and \eqref{app:W-derivative},
		$|N_\phi\,\partial_{i0}W|\le CW^{p-2}U_i\phi^2$.
		Since $U_i\le W$, \eqref{an:modebounds} and Young's inequality give
		\[
		|c_{il}(\partial_{i0}Z_{il})\phi|
		\le C|c_{il}|U_i^p|\phi|
		\le C W^{p-2}U_i\phi^2+C|c_{il}|^2 U_i^{2p-1}W^{2-p}
		\le C W^{p-2}U_i\phi^2+C|c_{il}|^2 U_i^pW.
		\]
		Thus, by \eqref{eq:mass-W} and \eqref{eq:wctest},
		\[
		\begin{aligned}
			&\sum_{i=1}^k\Lambda_i^{-\theta}\Big(
			\Big|\int_\Om N_\phi\,\partial_{i0}W\dx\Big|
			+\sum_{l=0}^n|c_{il}|\Big|\int_\Om(\partial_{i0}Z_{il})\phi\dx\Big|\Big)\\
			&\quad\le C\sum_{i=1}^k\Lambda_i^{-\theta}\int_\Om W^{p-2}U_i\phi^2\dx
			+C|c|_{\theta,2}^2
			\le Ck^\theta\norm\phi_{W^{1,r}(\Om)}^2+C|c|_{\theta,2}^2.
		\end{aligned}
		\]
		Inserting these estimates into \eqref{eq:wcorridentity} and using
		\ref{it:wcorrnorm}, we conclude that
		\[
		\sum_{i=1}^k \Lambda_i^{-\theta}\big|\partial_{i0}(\mathcal I_k-J_\mu(W))\big|
		\le C\big(k^{-3\delta_*/2}+k^{\theta-\delta_*}\big)T_\theta
		\le Ck^{-\delta_*/2}T_\theta,\qquad 0<\theta\le\delta_*/2.\qedhere
		\]
	\end{proof}
	
	\begin{corollary}\label{cor:weighted}
		For every sufficiently small fixed $\theta>0$, the remainder in
		\eqref{an:expansion} satisfies
		\begin{equation}\label{eq:weightedR}
			\sum_{i=1}^k \Lambda_i^{-\theta}|\partial_{i0}\mathcal R|=o(T_\theta)
			\qquad\text{as }k\to\infty,
		\end{equation}
		uniformly for $(\Lambda,Q)\in\mathcal P_k$ with $\varepsilon\le k^{-1/2}$.
	\end{corollary}
	
	\begin{proof}
		Applying $\partial_{i0}$ to \eqref{eq:remainder-decomposition},
		we obtain
		\[
		\begin{aligned}
			\sum_{i=1}^k\Lambda_i^{-\theta}|\partial_{i0}\mathcal R|
			\le\sum_{i=1}^k\Lambda_i^{-\theta}
			\big|\partial_{i0}(\mathcal I_k-J_\mu(W))\big|
			+\sum_{i=1}^k\Lambda_i^{-\theta}|\partial_{i0}\mathcal R_0|+\frac1{p+1}\sum_{i=1}^k\Lambda_i^{-\theta}
			\int_\Om|\partial_{i0}\mathcal E|\dx.
		\end{aligned}
		\]
		By Lemma~\ref{lem:wcorr}\,\ref{it:wcorrdiff},
		\eqref{eq:rawpartial} and Lemma~\ref{lem:rawweight}, respectively,
		together with \eqref{eq:weights} and $\varepsilon\le k^{-1/2}$,
		we obtain
		\[
		\begin{aligned}
			\sum_{i=1}^k\Lambda_i^{-\theta}|\partial_{i0}\mathcal R|
			\le Ck^{-\delta_*/2}T_\theta
			+C_\mu\varepsilon^\kappa\sum_{i=1}^k\Lambda_i^{-\theta}b_i
			+o(T_\theta)=o(T_\theta).
		\end{aligned}
		\qedhere
		\]
	\end{proof}
	
	\subsection{Compactness for a fixed number of bubbles}\label{sec:psfixed}
	
	Fix $k\ge1$ and suppress the sequence index throughout this subsection.
	
	\begin{lemma}\label{lem:psfixed}
		Let $(\Lambda,Q)$ be a sequence in $\mathcal P_k$ satisfying
		$\varepsilon(\Lambda,Q)\le\varepsilon_0/2$ and
		$\liminf D(\Lambda)>0$. Assume that 
		$\max_{1\le i\le k,\,0\le l\le n}
		|\partial_{il}\mathcal I_k(\Lambda,Q)|\to0$.
		Then, after passing to a subsequence and relabeling, we find that the parameters
		converge in $[0,\infty)^k\times\overline\Om^k$, and for some
		$1\le j\le k$ we have
		$
		(\Lambda_i,Q_i)\to(\Lambda_i^\infty,Q_i^\infty)
		\in(0,\infty)\times\Om,\  1\le i\le j,\ 
		\Lambda_b\to0,\  j<b\le k.
		$
		Moreover, the first $j$ limiting pairs form a critical point
		$(\Lambda^\infty,Q^\infty)\in\mathcal P_j$ of $\mathcal I_j$, and
		\begin{equation}\label{eq:psactive}
			\begin{gathered}
				D(\Lambda^\infty)=\lim D(\Lambda),\qquad
				S(\Lambda^\infty,Q^\infty)\le\liminf S(\Lambda,Q).
			\end{gathered}
		\end{equation}
	\end{lemma}
	
	\begin{proof}
		First pass to a subsequence along which $S(\Lambda,Q)$ tends
		to its lower limit. Since $\Lambda_i^2\le D\le\varepsilon_0/2$
		and $\Om$ is bounded, we may pass to a further subsequence such that
		\[
		(\Lambda_i,Q_i)\to(\Lambda_i^\infty,Q_i^\infty)
		\in[0,\infty)\times\overline\Om
		\quad\text{for }1\le i\le k.
		\]
		By \eqref{eq:totals}, $\liminf D(\Lambda)>0$ implies that
		at least one scale has a positive limit. Relabel the indices
		so that precisely the first $j$ scales have positive limits, and set
		$\Lambda^\infty=(\Lambda_1^\infty,\ldots,\Lambda_j^\infty)$
		and $Q^\infty=(Q_1^\infty,\ldots,Q_j^\infty)$.
		For $1\le i\le j$, \eqref{an:height} gives
		$\dist(Q_i^\infty,\bd)=\lim h_i\ge\Lambda_i^\infty>0$,
		so $Q_i^\infty\in\Om$.
		Clearly, $D(\Lambda)\to D(\Lambda^\infty)$.
		In the expression for $S$ in \eqref{eq:totals}, the terms
		involving only the first $j$ indices converge by
		\eqref{an:parameters} and \eqref{an:self-image}, and all other
		terms are nonnegative. This proves \eqref{eq:psactive}.
		Along this subsequence,
		$\varepsilon(\Lambda^\infty,Q^\infty)
		\le\liminf\varepsilon(\Lambda,Q)\le\varepsilon_0/2$,
		so $(\Lambda^\infty,Q^\infty)\in\mathcal P_j$
		by \eqref{eq:parameter-space}.
		
		For each $(\Lambda,Q)$ in this subsequence, let $(\phi,c)$ be given by
		Proposition~\ref{prop:phi} and set $u=W+\phi$.
		By \eqref{an:proj}, \eqref{an:modebounds}, Cauchy--Schwarz
		and \eqref{eq:bubble-testing}, for every $v\in H^1(\Om)$ we have
		\[
		|J_\mu'(u)[v]|
		=\Big|\sum_{i=1}^k\sum_{l=0}^n c_{il}\int_\Om Z_{il}v\dx\Big|
		\le C\norm c_{\ell^2}
		\Bigg(\sum_{i=1}^k\Big(\int_\Om U_i^p|v|\dx\Big)^2\Bigg)^{1/2}
		\le C_\mu\norm c_{\ell^2}\norm v_\mu.
		\]
		Thus $\norm{J_\mu'(u)}_{-1}\le C_\mu\norm c_{\ell^2}$.
		Since $k$ is fixed, it follows from \eqref{eq:coefficients-I}
		and the hypothesis that
		\begin{equation}\label{eq:psvanish}
			\norm c_{\ell^2}+\norm{J_\mu'(u)}_{-1}
			\le C_\mu\sqrt{k(n+1)}
			\max_{\substack{1\le i\le k\\0\le l\le n}}
			|\partial_{il}\mathcal I_k(\Lambda,Q)|\to0.
		\end{equation}
		Let $W_i^\infty$, $W^\infty$ and $Z_{il}^\infty$ be defined by
		\eqref{an:profiles} and \eqref{eq:normalized} at
		$(\Lambda^\infty,Q^\infty)$. For $1\le i\le j$, the scales
		stay bounded away from zero. Hence the explicit formulas in
		\eqref{eq:bubble}, \eqref{an:profiles} and \eqref{an:modes} give
		$W_i\to W_i^\infty$ in $H^1(\Om)$ and
		$Z_{il}\to Z_{il}^\infty$ in $L^{2^*/p}(\Om)$ for $0\le l\le n$.
		For $j<b\le k$, we have $h_b>\Lambda_b$ by \eqref{an:height}.
		Using \eqref{eq:bubble} and \eqref{an:reflection-profile} and
		changing variables $x=Q_b+\Lambda_b y$, we obtain
		$|\nabla W_b|_2\le C$ and $|W_b|_2\le C\Lambda_b\to0$.
		Thus $W_b\rightharpoonup0$ in $H^1(\Om)$ and, since $k$ is fixed,
		$W\rightharpoonup W^\infty$ in $H^1(\Om)$.
		
		By Proposition~\ref{prop:phi}, $\norm\phi_\mu\le\rho_0$.
		Passing to a further subsequence, we have
		$\phi\rightharpoonup\phi^\infty$ in $H^1(\Om)$ with
		$\norm{\phi^\infty}_\mu\le\liminf\norm\phi_\mu\le\rho_0$.
		It follows that $u\rightharpoonup W^\infty+\phi^\infty$ in
		$H^1(\Om)$ and, by the compact embedding into $L^2(\Om)$,
		$u\to W^\infty+\phi^\infty$ almost everywhere after passage
		to a subsequence. By the Sobolev embedding, $(u_+)^p$ is bounded
		in $L^{2^*/p}(\Om)$. Since $2^*/p>1$, the almost everywhere
		convergence gives $(u_+)^p\rightharpoonup(W^\infty+\phi^\infty)_+^p$
		in $L^{2^*/p}(\Om)$.
		Thus, for every $v\in H^1(\Om)\subset L^{2^*}(\Om)$,
		\eqref{eq:psvanish} and \eqref{eq:energy-functional} give
		\[
		0=\lim J_\mu'(u)[v]
		=(W^\infty+\phi^\infty,v)_\mu
		-\int_\Om (W^\infty+\phi^\infty)_+^p v\dx
		=J_\mu'(W^\infty+\phi^\infty)[v].
		\]
		Moreover, since $\phi\rightharpoonup\phi^\infty$ in $L^{2^*}(\Om)$
		and $Z_{il}\to Z_{il}^\infty$ in $L^{2^*/p}(\Om)$,
		\eqref{an:proj} yields
		\[
		\int_\Om Z_{il}^\infty\phi^\infty\dx
		=\lim\int_\Om Z_{il}\phi\dx=0
		\quad\text{for }1\le i\le j\text{ and }0\le l\le n.
		\]
		Hence $(\phi^\infty,0)$ solves \eqref{an:proj} at
		$(\Lambda^\infty,Q^\infty)$. By uniqueness in
		Proposition~\ref{prop:phi}, $\phi^\infty$ is the correction at
		$(\Lambda^\infty,Q^\infty)$. Since $J_\mu'(W^\infty+\phi^\infty)=0$,
		the chain rule applied to \eqref{eq:reduced} gives
		$\nabla\mathcal I_j(\Lambda^\infty,Q^\infty)=0$.
	\end{proof}
	
	\section{The finite-dimensional problem}\label{sec:flow}
	
	By Proposition~\ref{prop:reduction}, it suffices to find critical
	points of the reduced energy with critical values tending to infinity.
	For each sufficiently large $k=2^m$, we shall find $1\le j_k\le k$
	and a critical point $(\Lambda^{(k)},Q^{(k)})\in\mathcal P_{j_k}$
	of $\mathcal I_{j_k}$ such that
	\[
	j_k\to\infty,\qquad
	\mathcal I_{j_k}(\Lambda^{(k)},Q^{(k)})=j_kE_0+o(1)
	\quad\text{as }m\to\infty.
	\]
	Choose $\varepsilon_0$ in \eqref{eq:parameter-space} so that
	$\varepsilon_0^{2/(n-2)}\le1/4$, and let $C_2$ be a common constant
	in \eqref{eq:positivity}. We first prove that for every sufficiently large $k=2^m$,
	there exist $1\le j\le k$ and a critical point
	$(\Lambda,Q)\in\mathcal P_j$ of $\mathcal I_j$ satisfying
	\begin{equation}\label{flow:critical}
		D(\Lambda)\le2k^{-n/(n-4)}\log k,\qquad
		S(\Lambda,Q)\le C_2D(\Lambda).
	\end{equation}
	In this section we argue by contradiction and assume the following.
	\begin{enumerate}[label=\textnormal{\bfseries(\Alph*)},ref={(\Alph*)},
		align=left,labelindent=1.5em,labelsep=.8em,leftmargin=*,
		beginpenalty=10000,topsep=7pt,partopsep=0pt,parsep=0pt]
		\item\label{ass:flow}\itshape
		For arbitrarily large $k=2^m$, none of the functionals
		$\mathcal I_1,\ldots,\mathcal I_k$ has a critical point satisfying \eqref{flow:critical}.
	\end{enumerate}
	Under~\ref{ass:flow}, we construct an ascending flow and show that,
	for suitable initial data, the energy at time $T$ exceeds a prescribed
	level if all scales are equal at $T$. We then construct a family of
	such data and show that the energy cannot exceed this level if, in
	addition, the centers lie in order on a line parallel to the last
	coordinate axis. Finally, we use the Brouwer degree to find initial
	data in this family for which both conditions hold at time $T$,
	yielding a contradiction.
	
	\subsection{The ascending flow and a lower bound for the terminal energy}\label{sec:ascent}
	
	Without using~\ref{ass:flow}, we first obtain an ascent estimate
	for $\mathcal I_k$ when $D$ is close to its upper bound in \eqref{flow:critical}.
	
	\begin{proposition}\label{prop:cap}
		Fix $C_*>0$ and let $0<\theta<1$ be sufficiently small
		as in Corollary~\ref{cor:weighted}.
		There exists $C_0>0$ such that, for all sufficiently large $k$
		and every $(\Lambda,Q)\in\mathcal P_k$ satisfying
		\begin{equation}\label{cap:range}
			k^{-n/(n-4)}\log k\le D\le2k^{-n/(n-4)}\log k,\qquad
			0<\mathcal I_k-kE_0\le C_*k^{-n/(n-4)},
		\end{equation}
		there exist $\tau_1,\ldots,\tau_k\in\R$ and
		$X\in C^1(\overline\Om;\R^n)$ such that
		\begin{equation}\label{cap:ascent}
			\sum_{i=1}^k\Big(
			\tau_i\partial_{i0}\mathcal I_k(\Lambda,Q)
			+X(Q_i)\cdot\nabla_{Q_i}\mathcal I_k(\Lambda,Q)
			\Big)\ge C_0D.
		\end{equation}
		Moreover, $\tau_1,\ldots,\tau_k$ and $X$ can be chosen
		to satisfy one of the following conditions.
		\begin{enumerate}[beginpenalty=10000,topsep=3pt,itemsep=2pt,parsep=0pt]
			\item\label{it:scale}
			$X=0$ and $\max_{1\le i\le k}|\tau_i|\le1$.
			\item\label{it:spacevar}
			$\tau_i=0$ for $1\le i\le k$, $X$ is tangent to $\bd$,
			$\norm X_{C^1(\overline\Om)}\le1$ and its extension
			by \eqref{an:extension} is $C^1$ across $\bd$.
			\item\label{it:smallvar}
			$X=0$ and $\tau_i=-(D/k)^{\theta/2}\Lambda_i^{-\theta}$
			for $1\le i\le k$.
		\end{enumerate}
	\end{proposition}
	
	\begin{proof}
		Suppose, to the contrary, that for each integer $s\ge1$ there
		exist $k\ge s$ and $(\Lambda,Q)\in\mathcal P_k$ satisfying
		\eqref{cap:range} such that
		\[
		\sum_{i=1}^k\Big(
		\tau_i\partial_{i0}\mathcal I_k
		+X(Q_i)\cdot\nabla_{Q_i}\mathcal I_k
		\Big)<  D/s
		\]
		for every choice of $\tau_1,\ldots,\tau_k$ and $X$ satisfying
		one of \ref{it:scale}--\ref{it:smallvar}.
		
		\begin{subequations}
			In \ref{it:scale}, taking $X=0$ and
			$\tau_i=\operatorname{sgn}(\partial_{i0}\mathcal I_k)$,
			we obtain
			\begin{equation}\label{cap:contradiction-scale}
				\sum_{i=1}^k|\partial_{i0}\mathcal I_k|
				=\sum_{i=1}^k\tau_i\partial_{i0}\mathcal I_k
				<D/s.
			\end{equation}
			In \ref{it:spacevar}, since $\tau_i=0$ for $1\le i\le k$
			and both $X$ and $-X$ are admissible, we obtain
			\begin{equation}\label{cap:contradiction-space}
				\Big|\sum_{i=1}^k X(Q_i)\cdot\nabla_{Q_i}\mathcal I_k\Big|
				<D/s
			\end{equation}
			uniformly for all $X$ satisfying \ref{it:spacevar}.
			In \ref{it:smallvar}, taking $X=0$ and
			$\tau_i=-(D/k)^{\theta/2}\Lambda_i^{-\theta}$, we obtain
			\begin{equation}\label{cap:contradiction-weight}
				-(D/k)^{\theta/2}\sum_{i=1}^k
				\Lambda_i^{-\theta}\partial_{i0}\mathcal I_k
				<D/s.
			\end{equation}
		\end{subequations}
		Since $k=k(s)\ge s$, we have $k\to\infty$ as $s\to\infty$.
		By \eqref{eq:totals}, \eqref{cap:range} and \eqref{eq:positivity},
		\begin{equation}\label{cap:smallness}
			\varepsilon=D+S\le CD\le Ck^{-n/(n-4)}\log k=o(k^{-1}),
			\quad
			\varepsilon^{1+\kappa}+D^{(n-2)/2}=o(D)\quad\text{as }k\to\infty.
		\end{equation}
		
		\smallskip
		\noindent\textit{Step 1. Reduction to an interaction estimate.}
		For any differentiable curve $(\Lambda(t),Q(t))$ with
		$(\Lambda(0),Q(0))=(\Lambda,Q)$, the chain rule and
		\eqref{eq:normalized} give
		\begin{equation}\label{cap:direction}
			\left.\frac{d}{dt}\mathcal I_k(\Lambda(t),Q(t))\right|_{t=0}
			=\sum_{i=1}^k\left(
			\frac{\dot\Lambda_i(0)}{\Lambda_i}\partial_{i0}\mathcal I_k(\Lambda,Q)
			+\dot Q_i(0)\cdot\nabla_{Q_i}\mathcal I_k(\Lambda,Q)\right).
		\end{equation}
		In this step, take $\tau_i=1$ for $1\le i\le k$ and $X=0$ in
		\eqref{an:variations}. Then $\Lambda_i(t)=e^t\Lambda_i$,
		$Q_i(t)=Q_i$ and, by \eqref{eq:totals},
		$D(t)=\sum_{i=1}^k\Lambda_i(t)^2=e^{2t}D$.
		In particular, $\dot D(0)=2D$.
		By \eqref{eq:normalized} and \eqref{an:parameters},
		$\partial_{l0}L_{ij}^2
		=\Lambda_l\partial_{\Lambda_l}L_{ij}^2
		=2\Lambda_l^2$ for $l\in\{i,j\}$.
		Thus \eqref{an:parameters} yields
		\begin{equation}\label{cap:fixed-centers}
			\partial_{l0}\varepsilon_{ij}
			=\frac{n-2}{2}\left(1- 2\Lambda_l^2/L_{ij}^2\right)
			\varepsilon_{ij},\qquad i\ne j,\quad l\in\{i,j\}.
		\end{equation}
		For $i\ne j$ and $\chi(Q_i)>0$, the same formula holds for
		$\bar\varepsilon_{ij}$ with $L_{i^*j}$ in place of $L_{ij}$,
		since $\chi(Q_i)$ and $Q_i^*$ are independent of the scales.
		Moreover, since $Q_i$ and $Q_i^*$ have the same nearest point
		$\pi(Q_i)$ on $\bd$, we have
		$\dist(Q_i^*,\bd)=|Q_i-\pi(Q_i)|=h_i$.
		The line segment joining $Q_i^*$ and $Q_j$ meets $\bd$ at some
		point $y$. Hence $|Q_i^*-Q_j|=|Q_i^*-y|+|y-Q_j|\ge h_i+h_j$.
		Thus, by \eqref{an:parameters} and \eqref{an:height},
		\begin{equation}\label{cap:image}
			\frac{\Lambda_i^2+\Lambda_j^2}{L_{i^*j}^2}
			\le\frac{\Lambda_i^2+\Lambda_j^2}{(h_i+h_j)^2}
			\le\max_{1\le l\le k}\left(\frac{\Lambda_l}{h_l}\right)^2
			\le C\varepsilon^{2/(n-2)},\qquad i\ne j,\quad \chi(Q_i)>0.
		\end{equation}
		If $\chi(Q_i)=0$, all scale derivatives of $\bar\varepsilon_{ij}$ vanish.
		For $i\ne j$, since $\Lambda_i(t)=e^t\Lambda_i$ and
		$\Lambda_j(t)=e^t\Lambda_j$, we have
		$\dot\varepsilon_{ij}(0)=\partial_{i0}\varepsilon_{ij}
		+\partial_{j0}\varepsilon_{ij}$, and similarly for
		$\bar\varepsilon_{ij}$.
		Thus, by \eqref{cap:fixed-centers} and \eqref{cap:image},
		\[
		\dot\varepsilon_{ij}(0)=(n-2)\varepsilon_{ij}
		\left(1-(\Lambda_i^2+\Lambda_j^2)/L_{ij}^2\right),\qquad
		\big|\dot{\bar\varepsilon}_{ij}(0)-(n-2)\bar\varepsilon_{ij}\big|
		\le C\varepsilon^{2/(n-2)}\bar\varepsilon_{ij}.
		\]
		For $i=j$, \eqref{an:self-image} gives
		$\dot{\bar\varepsilon}_{ii}(0)=\partial_{i0}\bar\varepsilon_{ii}
		=(n-2)\bar\varepsilon_{ii}$.
		Since $\varepsilon^{2/(n-2)}S=o(D)$ as $k\to\infty$
		by \eqref{eq:positivity} and \eqref{cap:smallness},
		it follows from \eqref{eq:totals} and \eqref{cap:fixed-centers} that
		\[
		\begin{aligned}
			\dot S(0)
			=\sum_{1\le i<j\le k}\dot\varepsilon_{ij}(0)
			+\frac12\sum_{i=1}^k\sum_{j=1}^k
			\dot{\bar\varepsilon}_{ij}(0)=(n-2)\left(S-\sum_{1\le i<j\le k}
			\frac{\Lambda_i^2+\Lambda_j^2}{L_{ij}^2}
			\varepsilon_{ij}\right)+o(D),
			\qquad\text{as }k\to\infty.
		\end{aligned}
		\]
		
		Since $\dot\Lambda_i(0)=\Lambda_i$ and $\dot Q_i(0)=0$,
		\eqref{cap:direction} gives
		$\left.\frac{d}{dt}\mathcal I_k(e^t\Lambda,Q)\right|_{t=0}
		=\sum_{i=1}^k\partial_{i0}\mathcal I_k$.
		By \eqref{cap:contradiction-scale},
		$\big|\sum_{i=1}^k\partial_{i0}\mathcal I_k\big|
		\le\sum_{i=1}^k|\partial_{i0}\mathcal I_k|<D/s$.
		Moreover, by \eqref{an:expansion} and \eqref{cap:smallness},
		$|\mathcal R|+|\dot{\mathcal R}(0)|
		\le C_\mu\varepsilon^{1+\kappa}=o(D)$ as $k\to\infty$.
		Since $k=k(s)\ge s$, we have $k\to\infty$ as $s\to\infty$.
		Differentiating \eqref{an:expansion} at $t=0$ and using
		the above estimates and $\dot D(0)=2D$, we obtain
		\begin{equation}\label{cap:balance}
			\begin{aligned}
				2A\mu D
				=B\dot S(0)+\sum_{i=1}^k\partial_{i0}\mathcal I_k-\dot{\mathcal R}(0)
				=(n-2)B\left(S-\sum_{1\le i<j\le k}
				\frac{\Lambda_i^2+\Lambda_j^2}{L_{ij}^2}\varepsilon_{ij}\right)+o(D),
				\quad\text{as }s\to\infty.
			\end{aligned}
		\end{equation}
		By \eqref{cap:range}, $0<(\mathcal I_k-kE_0)/D\le C_*/\log k\to0$
		as $k\to\infty$. Hence \eqref{an:expansion} and \eqref{cap:balance} give, as $s\to \infty$,
		\[
		\begin{aligned}
			\frac BD\sum_{1\le i<j\le k}
			\frac{\Lambda_i^2+\Lambda_j^2}{L_{ij}^2}\varepsilon_{ij}
			=\frac{BS}D-\frac{2A\mu}{n-2}+o(1) =\frac{n-4}{n-2}A\mu
			-\frac{\mathcal I_k-kE_0}D+\frac{\mathcal R}D+o(1)
			\to\frac{n-4}{n-2}A\mu>0.
		\end{aligned}
		\]
		To obtain a contradiction, it therefore suffices to prove that
		\begin{equation}\label{cap:goal}
			\sum_{1\le i<j\le k}
			\frac{\Lambda_i^2+\Lambda_j^2}{L_{ij}^2}\varepsilon_{ij}=o(D),
			\qquad\text{as }s\to\infty.
		\end{equation}
		
		\smallskip
		\noindent\textit{Step 2. Estimates for the pairwise interactions.}
		By \eqref{an:parameters}, for $i\ne j$, we have
		$$(\Lambda_i^2+\Lambda_j^2)/L_{ij}^2
		=(\Lambda_i/\Lambda_j+\Lambda_j/\Lambda_i)
		\varepsilon_{ij}^{2/(n-2)}.$$
		Since $kS\le k\varepsilon\to0$ as $k\to\infty$
		by \eqref{cap:smallness}, for
		$k^{-2/(n-2)}\le\Lambda_i/\Lambda_j\le k^{2/(n-2)}$
		we have
		\[
		(\Lambda_i^2+\Lambda_j^2)/L_{ij}^2
		=(\Lambda_i/\Lambda_j+\Lambda_j/\Lambda_i)
		\varepsilon_{ij}^{2/(n-2)}
		\le2k^{2/(n-2)}\varepsilon_{ij}^{2/(n-2)}
		\le2(kS)^{2/(n-2)}=o(1),\quad\text{as }k\to\infty.
		\]
		Thus, by \eqref{eq:totals} and \eqref{eq:positivity},
		\begin{equation}\label{cap:comparable}
			\sum_{\substack{1\le i<j\le k\\
					k^{-2/(n-2)}\le\Lambda_i/\Lambda_j\le k^{2/(n-2)}}}
			\frac{\Lambda_i^2+\Lambda_j^2}{L_{ij}^2}\varepsilon_{ij}
			=o(D),\quad\text{as }k\to\infty.
		\end{equation}
		
		We next consider pairs satisfying
		$\min\{\Lambda_i^2,\Lambda_j^2\}\le Dk^{-1-1/(n-2)}$.
		Since $\varepsilon_{ij}=\varepsilon_{ji}$,
		by the definition of $b_i$ before \eqref{an:bi} and
		\eqref{eq:weights}, we have
		\begin{equation}\label{cap:small-weight}
			\begin{aligned}
				\sum_{\substack{1\le i<j\le k\\
						\min\{\Lambda_i^2,\Lambda_j^2\}\le Dk^{-1-1/(n-2)}}}
				\varepsilon_{ij}
				&\le\sum_{\substack{1\le i\le k\\
						\Lambda_i^2\le Dk^{-1-1/(n-2)}}}
				\sum_{\substack{1\le j\le k\\j\ne i}}\varepsilon_{ij}
				\le\sum_{\substack{1\le i\le k\\
						\Lambda_i^2\le Dk^{-1-1/(n-2)}}}b_i\\
				&\le(Dk^{-1-1/(n-2)})^{\theta/2}
				\sum_{i=1}^k\Lambda_i^{-\theta}b_i
				=(Dk^{-1-1/(n-2)})^{\theta/2}T_\theta.
			\end{aligned}
		\end{equation}
		For $i\ne j$, since $0<\theta<1$ and $\Lambda_i^2\le L_{ij}^2$,
		it follows from \eqref{an:parameters} and \eqref{eq:totals} that
		\[
		\frac{\Lambda_i^{2-\theta}}{L_{ij}^2}
		=\left(\frac{\Lambda_i^2}{L_{ij}^2}\right)^{1-\theta}
		\left(\frac{\Lambda_i\Lambda_j}{L_{ij}^2}\right)^\theta
		\Lambda_j^{-\theta}
		\le\varepsilon_{ij}^{2\theta/(n-2)}\Lambda_j^{-\theta}
		\le S^{2\theta/(n-2)}\Lambda_j^{-\theta}.
		\]
		Interchanging $i$ and $j$ gives
		$\Lambda_j^{2-\theta}/L_{ij}^2
		\le S^{2\theta/(n-2)}\Lambda_i^{-\theta}$.
		Since $S\to0$ as $k\to\infty$ by \eqref{cap:smallness},
		we obtain from \eqref{cap:fixed-centers}, for sufficiently large $k$,
		\[
		\begin{aligned}
			(\Lambda_i^{-\theta}\partial_{i0}+\Lambda_j^{-\theta}\partial_{j0})
			\varepsilon_{ij}
			&=\frac{n-2}{2}\left(\Lambda_i^{-\theta}+\Lambda_j^{-\theta}
			-2\frac{\Lambda_i^{2-\theta}+\Lambda_j^{2-\theta}}{L_{ij}^2}
			\right)\varepsilon_{ij}\\
			&\ge\frac{n-2}{2}\bigl(1-2S^{2\theta/(n-2)}\bigr)
			(\Lambda_i^{-\theta}+\Lambda_j^{-\theta})\varepsilon_{ij}
			\ge\frac{n-2}{4}(\Lambda_i^{-\theta}+\Lambda_j^{-\theta})
			\varepsilon_{ij}.
		\end{aligned}
		\]
		For $i\ne j$ and $\chi(Q_i)>0$, by \eqref{cap:image},
		$2\Lambda_l^2/L_{i^*j}^2\le C\varepsilon^{2/(n-2)}<1$
		for $l\in\{i,j\}$ and sufficiently large $k$.
		Thus $\partial_{l0}\bar\varepsilon_{ij}\ge0$ by
		\eqref{cap:fixed-centers} with $\bar\varepsilon_{ij}$ and
		$L_{i^*j}$ in place of $\varepsilon_{ij}$ and $L_{ij}$.
		If $\chi(Q_i)=0$, then $\partial_{l0}\bar\varepsilon_{ij}=0$.
		Moreover, $\partial_{i0}\bar\varepsilon_{ii}
		=(n-2)\bar\varepsilon_{ii}$ by \eqref{an:self-image}.
		Since $\partial_{l0}\varepsilon_{ij}
		=\partial_{l0}\bar\varepsilon_{ij}=0$ for $l\notin\{i,j\}$
		and $\varepsilon_{ij}=\varepsilon_{ji}$ for $i\ne j$,
		by \eqref{eq:totals}, the above estimates and \eqref{eq:weights},
		we obtain
		\begin{equation}\label{cap:weighted-S}
			\begin{aligned}
				\sum_{i=1}^k\Lambda_i^{-\theta}\partial_{i0}S
				&=\sum_{1\le i<j\le k}
				(\Lambda_i^{-\theta}\partial_{i0}
				+\Lambda_j^{-\theta}\partial_{j0})\varepsilon_{ij} +\frac12\sum_{\substack{1\le i,j\le k\\i\ne j}}
				(\Lambda_i^{-\theta}\partial_{i0}
				+\Lambda_j^{-\theta}\partial_{j0})\bar\varepsilon_{ij}
				+\frac12\sum_{i=1}^k\Lambda_i^{-\theta}
				\partial_{i0}\bar\varepsilon_{ii}\\
				&\ge\frac{n-2}{4}\sum_{1\le i<j\le k}
				(\Lambda_i^{-\theta}+\Lambda_j^{-\theta})\varepsilon_{ij}
				+\frac{n-2}{2}\sum_{i=1}^k\Lambda_i^{-\theta}\bar\varepsilon_{ii}=\frac{n-2}{4}\sum_{i=1}^k\Lambda_i^{-\theta}
				\sum_{\substack{1\le j\le k\\j\ne i}}\varepsilon_{ij}
				+\frac{n-2}{2}\sum_{i=1}^k\Lambda_i^{-\theta}\bar\varepsilon_{ii}\\
				&\ge\frac{n-2}{4}\sum_{i=1}^k\Lambda_i^{-\theta}
				\Big(\bar\varepsilon_{ii}
				+\sum_{\substack{1\le j\le k\\j\ne i}}\varepsilon_{ij}\Big)
				=\frac{n-2}{4}\Big(T_\theta-\sum_{i=1}^k\Lambda_i^{2-\theta}\Big).
			\end{aligned}
		\end{equation}
		
		On the other hand, by H\"older's inequality and \eqref{eq:totals},
		\begin{equation}\label{cap:holder}
			\sum_{i=1}^k\Lambda_i^{2-\theta}
			=\sum_{i=1}^k(\Lambda_i^2)^{1-\theta/2}
			\le\Big(\sum_{i=1}^k\Lambda_i^2\Big)^{1-\theta/2}
			\Big(\sum_{i=1}^k1\Big)^{\theta/2}
			=k^{\theta/2}D^{1-\theta/2}.
		\end{equation}
		Multiplying \eqref{cap:contradiction-weight} by $(k/D)^{\theta/2}$
		gives
		$-\sum_{i=1}^k\Lambda_i^{-\theta}\partial_{i0}\mathcal I_k
		<k^{\theta/2}D^{1-\theta/2}/s$.
		By \eqref{cap:smallness}, $\varepsilon\le k^{-1/2}$ for sufficiently
		large $k$. Hence \eqref{eq:weightedR} gives
		$\sum_{i=1}^k\Lambda_i^{-\theta}|\partial_{i0}\mathcal R|
		=o(T_\theta)$ as $k\to\infty$.
		In particular, $\sum_{i=1}^k\Lambda_i^{-\theta}
		|\partial_{i0}\mathcal R|\le(n-2)BT_\theta/8$
		for sufficiently large $k$.
		Applying $\partial_{i0}$ to \eqref{an:expansion} and using
		$\partial_{i0}D=2\Lambda_i^2$, we obtain
		$B\partial_{i0}S=2A\mu\Lambda_i^2-\partial_{i0}\mathcal I_k
		+\partial_{i0}\mathcal R$.
		Multiplying by $\Lambda_i^{-\theta}$, summing over $1\le i\le k$
		and using \eqref{cap:weighted-S}, \eqref{cap:holder}
		and the preceding estimates, we obtain
		\[
		\begin{aligned}
			\frac{n-2}{4}B\left(T_\theta-\sum_{i=1}^k\Lambda_i^{2-\theta}\right)
			\le B\sum_{i=1}^k\Lambda_i^{-\theta}\partial_{i0}S&=2A\mu\sum_{i=1}^k\Lambda_i^{2-\theta}
			-\sum_{i=1}^k\Lambda_i^{-\theta}\partial_{i0}\mathcal I_k
			+\sum_{i=1}^k\Lambda_i^{-\theta}\partial_{i0}\mathcal R\\
			& \le(2A\mu+1/s)k^{\theta/2}D^{1-\theta/2}
			+\frac{n-2}{8}BT_\theta.
		\end{aligned}
		\]
		Rearranging the terms and using \eqref{cap:holder} again, we obtain
		\[
		\frac{n-2}{8}BT_\theta
		\le\frac{n-2}{4}B\sum_{i=1}^k\Lambda_i^{2-\theta}
		+(2A\mu+1/s)k^{\theta/2}D^{1-\theta/2}
		\le Ck^{\theta/2}D^{1-\theta/2}.
		\]
		Since $(\Lambda_i^2+\Lambda_j^2)/L_{ij}^2\le1$,
		it follows from \eqref{cap:small-weight} and the above estimate
		for $T_\theta$ that
		\begin{equation}\label{cap:small-scales}
			\sum_{\substack{1\le i<j\le k\\
					\min\{\Lambda_i^2,\Lambda_j^2\}\le Dk^{-1-1/(n-2)}}}
			\frac{\Lambda_i^2+\Lambda_j^2}{L_{ij}^2}\varepsilon_{ij}
			\le(Dk^{-1-1/(n-2)})^{\theta/2}T_\theta
			\le Ck^{-\theta/(2(n-2))}D=o(D),\qquad\text{as }k\to\infty.
		\end{equation}
		
		By \eqref{cap:comparable} and \eqref{cap:small-scales},
		it remains to consider pairs for which, after interchanging $i$ and
		$j$ if necessary, $\Lambda_i/\Lambda_j>k^{2/(n-2)}$ and
		$\Lambda_j^2>Dk^{-1-1/(n-2)}$. In particular,
		$\Lambda_i^2>k^{4/(n-2)}\Lambda_j^2>Dk^{-1+3/(n-2)}$.
		Set
		\begin{equation}\label{cap:rates}
			\tau_i=\frac{\max\{0,\log(k^{1-2/(n-2)}\Lambda_i^2/D)\}}{\log k},
			\qquad 1\le i\le k.
		\end{equation}
		Since $\Lambda_i^2>Dk^{-1+3/(n-2)}$, we have
		$k^{1-2/(n-2)}\Lambda_i^2/D>k^{1/(n-2)}$.
		Hence $\tau_i-\tau_j=\tau_i>1/(n-2)$ if $\tau_j=0$, while
		$\tau_i-\tau_j=2\log(\Lambda_i/\Lambda_j)/\log k>4/(n-2)$
		if $\tau_j>0$.
		Thus, for sufficiently large $k$,
		\[
		(\tau_i-\tau_j)\frac{\Lambda_i^2-\Lambda_j^2}{\Lambda_i^2+\Lambda_j^2}
		\ge\frac{1}{n-2}\frac{(\Lambda_i/\Lambda_j)^2-1}{(\Lambda_i/\Lambda_j)^2+1}
		\ge\frac{1}{n-2}\frac{k^{4/(n-2)}-1}{k^{4/(n-2)}+1}
		\ge\frac{1}{2(n-2)}.
		\]
		Multiplying the last displayed inequality by
		$2(n-2)(\Lambda_i^2+\Lambda_j^2)\varepsilon_{ij}/L_{ij}^2$
		and summing over the remaining pairs, we obtain the desired
		bound for these pairs. Since $\tau_i$ in \eqref{cap:rates}
		is nondecreasing in $\Lambda_i^2/D$, we have
		$(\tau_i-\tau_j)(\Lambda_i^2-\Lambda_j^2)\ge0$ for all $i,j$.
		Thus, extending the sum on the right to all $1\le i<j\le k$
		and using \eqref{cap:comparable} and \eqref{cap:small-scales},
		we obtain
		\begin{equation}\label{cap:separated}
			\sum_{1\le i<j\le k}
			\frac{\Lambda_i^2+\Lambda_j^2}{L_{ij}^2}\varepsilon_{ij}
			\le 2(n-2)\sum_{1\le i<j\le k}
			(\tau_i-\tau_j)\frac{\Lambda_i^2-\Lambda_j^2}{L_{ij}^2}
			\varepsilon_{ij}+o(D),\quad\text{as }k\to\infty.
		\end{equation}
		
		\smallskip
		\noindent\textit{Step 3. A vector field tangent to $\bd$.}
		We shall construct a vector field $X$ tangent to $\bd$, with
		$\norm X_{C^1(\overline\Om)}\le C$ and a $C^1$ extension by
		\eqref{an:extension}, such that for $x=Q_i$ and also for
		$x=Q_i^*$ when $\chi(Q_i)>0$, we have
		\begin{equation}\label{cap:field-bound}
			(x-Q_j)\cdot\bigl(X(x)-X(Q_j)\bigr)
			\ge\left(\tfrac12\mathbf 1_{\{|x-Q_j|\le\max\{r_i,r_j\}\}}-C\delta\right)
			|x-Q_j|^2,\qquad 1\le i,j\le k,
		\end{equation}
		where $r_i=\Lambda_i^2/(D\log k)$ for $1\le i\le k$ and
		$\delta=(\log k)^{-1/2}$.
		
		By \eqref{eq:totals}, we have
		$\sum_{i=1}^k r_i=\sum_{i=1}^k\Lambda_i^2/(D\log k)
		=1/\log k=\delta^2$.
		Write $Q_i=(Q_{i,1},\ldots,Q_{i,n})$. For $1\le l\le n$,
		choose a smooth function $0\le g_l\le1$ on $\R$ equal
		to one on each interval $[Q_{i,l}-3r_i,Q_{i,l}+3r_i]$, $1\le i\le k$,
		and supported in $\bigcup_{i=1}^k[Q_{i,l}-6r_i,Q_{i,l}+6r_i]$.
		Set
		\[
		Y_l(x)=\int_0^{x_l}g_l(t)\,\dd t,\qquad
		Y(x)=(Y_1(x),\ldots,Y_n(x)),\qquad x\in\R^n.
		\]
		Then $|Y_l|\le|\operatorname{supp}g_l|\le12\sum_{i=1}^k r_i=12\delta^2$
		and $DY(x)=\operatorname{diag}(g_1(x_1),\ldots,g_n(x_n))$.
		Thus integrating $DY$ along the line segment joining $x$ and $y$ gives
		\begin{equation}\label{cap:Y}
			(x-y)\cdot(Y(x)-Y(y))\ge0,\quad x,y\in\R^n,\qquad
			Y(x)-Y(y)=x-y,\quad x,y\in\overline B_{3r_i}(Q_i),
		\end{equation}
		since $DY$ is positive semidefinite in $\R^n$ and
		$DY=I_n$ on each of these balls.
		
		Take $k$ sufficiently large that $4\delta<h_0$. Choose a smooth
		function $0\le\beta\le1$ on $[0,\infty)$ equal to one on $[0,1]$
		and zero on $[2,\infty)$. To obtain a vector field tangent to
		$\bd$, set
		\begin{equation}\label{cap:tangent-field}
			X(x)=
			\begin{cases}
				Y(x)+\dfrac12\beta(h(x)/\delta)
				\bigl(DF(F(x))Y(F(x))-Y(x)\bigr),& h(x)<2\delta,\\[4pt]
				Y(x),& h(x)\ge2\delta,
			\end{cases}
			\qquad x\in\overline\Om.
		\end{equation}
		For $x\in\bd$, since $F(x)=x$ and $DF(x)=I_n-2\nu(x)\nu(x)^T$,
		we have
		$X(x)=\tfrac12(I_n+DF(x))Y(x)=Y(x)-(Y(x)\cdot\nu(x))\nu(x)$.
		Thus $X$ is tangent to $\bd$. Moreover, for $x\in\Om$ with
		$h(x)\le\delta$, since $F(F(x))=x$ and $DF(x)DF(F(x))=I_n$,
		the extension of $X$ by \eqref{an:extension} satisfies
		\[
		X(F(x))=DF(x)X(x)
		=\tfrac12DF(x)\bigl(Y(x)+DF(F(x))Y(F(x))\bigr)
		=\tfrac12\bigl(Y(F(x))+DF(x)Y(x)\bigr).
		\]
		Setting $y=F(x)$ and using $x=F(y)$, we obtain
		$
		X(y)
		=\tfrac12\bigl(Y(y)+DF(F(y))Y(F(y))\bigr),
		$
		for $y\notin\overline\Om$ with $h(y)\le\delta$.
		On the other hand, for $y\in\overline\Om$ with $h(y)\le\delta$,
		since $\beta(h(y)/\delta)=1$, by \eqref{cap:tangent-field} we have
		$
		X(y)
		=\tfrac12\bigl(Y(y)+DF(F(y))Y(F(y))\bigr).
		$
		Thus $X$ has the same expression on both sides of $\bd$
		and is therefore $C^1$ across $\bd$. Since $DF$ and $D^2F$ are bounded,
		$|Y(x)| \le C\delta^2$
		and $|DY|\le C$, it follows from
		\eqref{cap:tangent-field} that $|X|\le C\delta^2$ and
		$\norm X_{C^1(\overline\Om)}\le C$, where we have used
		$|\nabla(\beta(h/\delta))||DF(F(x))Y(F(x))-Y(x)|
		\le C\delta^{-1}\delta^2=C\delta$.
		
		For $h(x)<2\delta$, since $DF(\pi(x))=I_n-2\nu(\pi(x))\nu(\pi(x))^T=DF(\pi(x))^T$ and
		$|F(x)-\pi(x)|=|x-\pi(x)|=h(x)$, we have
		\[
		\begin{aligned}
			|DF(F(x))^T-DF(x)|
			&\le |DF(F(x))^T-DF(\pi(x))^T|
			+|DF(\pi(x))-DF(x)|\\
			&=|DF(F(x))-DF(\pi(x))|+|DF(\pi(x))-DF(x)|  \le C\delta.
		\end{aligned}
		\]
		Differentiating \eqref{cap:tangent-field} and using the above
		estimates, we obtain for $x\in\Om$ with $h(x)<2\delta$
		and $\xi\in\R^n$,
		\[
		\begin{aligned}
			&\xi\cdot DX(x)\xi
			=\bigl(1-\tfrac12\beta(h(x)/\delta)\bigr)\xi\cdot DY(x)\xi +\tfrac12\beta(h(x)/\delta)
			(DF(F(x))^T\xi)\cdot DY(F(x))DF(x)\xi+O(\delta)|\xi|^2\\
			&\quad=\bigl(1-\tfrac12\beta(h(x)/\delta)\bigr)\xi\cdot DY(x)\xi +\tfrac12\beta(h(x)/\delta)
			(DF(x)\xi)\cdot DY(F(x))DF(x)\xi+O(\delta)|\xi|^2\\
			&\quad\ge\tfrac12\xi\cdot DY(x)\xi-C\delta|\xi|^2
		\end{aligned}
		\]
		as $k\to\infty$. The last inequality also holds for $x\in\Om$
		with $h(x)\ge2\delta$, where $X=Y$, and for $x\notin\Om$
		with $h(x)\le\delta$ by the same calculation with $\beta=1$.
		Let $y\in\Om$ and $x\in\R^n$ satisfy $|x-y|\le\delta$.
		If $z=y+t(x-y)\notin\Om$ for some $t\in[0,1]$, then
		$h(z)=\dist(z,\bd)\le|z-y|=t|x-y|\le\delta$. Taking $\xi=x-y$ in the above estimate for $DX$ at $y+t(x-y)$
		and integrating with respect to $t$ over $[0,1]$, we obtain
		\begin{equation}\label{cap:segment}
			\begin{aligned}
				(x-y)\cdot(X(x)-X(y))
				&=\int_0^1(x-y)\cdot DX(y+t(x-y))(x-y)\,\dd t\\
				&\ge\tfrac12\int_0^1(x-y)\cdot DY(y+t(x-y))(x-y)\,\dd t
				-C\delta|x-y|^2\\
				&=\tfrac12(x-y)\cdot(Y(x)-Y(y))-C\delta|x-y|^2.
			\end{aligned}
		\end{equation}
		Take $y=Q_j$ and $x=Q_i$, and also $x=Q_i^*$ when $\chi(Q_i)>0$.
		Since $\max\{r_i,r_j\}\le\sum_{l=1}^k r_l=\delta^2<\delta$,
		we distinguish three cases.
		
		If $|x-Q_j|\le\max\{r_i,r_j\}$, we claim that
		$Y(x)-Y(Q_j)=x-Q_j$. For $|x-Q_j|\le r_j$, this follows
		directly from \eqref{cap:Y}.
		For $|x-Q_j|\le r_i$, we have
		$x,Q_j\in\overline B_{3r_i}(Q_i)$ if $x=Q_i$.
		If $x=Q_i^*$, since $|Q_i^*-Q_j|\ge h_i+h_j$, we have
		\[
		\begin{aligned}
			|x-Q_i|=2h_i\le2|x-Q_j|\le2r_i,\qquad |Q_j-Q_i|\le|Q_j-x|+|x-Q_i|
			\le3|x-Q_j|\le3r_i.
		\end{aligned}
		\]
		Thus $x,Q_j\in\overline B_{3r_i}(Q_i)$ and the claim follows
		from \eqref{cap:Y}. Substituting $y=Q_j$ and $Y(x)-Y(Q_j)=x-Q_j$
		into \eqref{cap:segment}, we obtain
		\[
		(x-Q_j)\cdot(X(x)-X(Q_j))
		\ge\tfrac12|x-Q_j|^2-C\delta|x-Q_j|^2
		=\left(\tfrac12-C\delta\right)|x-Q_j|^2.
		\]
		If $\max\{r_i,r_j\}<|x-Q_j|\le\delta$, by
		\eqref{cap:segment} and \eqref{cap:Y}, we have
		\[
		(x-Q_j)\cdot(X(x)-X(Q_j))
		\ge\tfrac12(x-Q_j)\cdot(Y(x)-Y(Q_j))-C\delta|x-Q_j|^2
		\ge-C\delta|x-Q_j|^2.
		\]
		If $|x-Q_j|>\delta$, since $|X|\le C\delta^2$ in $\Om$
		and $|X(Q_i^*)|=|DF(Q_i)X(Q_i)|\le C\delta^2$
		by \eqref{an:extension}, we have
		\[
		(x-Q_j)\cdot(X(x)-X(Q_j))
		\ge-|x-Q_j|(|X(x)|+|X(Q_j)|)
		\ge-C\delta^2|x-Q_j|.
		\]
		This proves \eqref{cap:field-bound}.
		
		\smallskip
		\noindent\textit{Step 4. Simultaneous variation of the scales and centers.}
		Let $1\le j_0\le k$ and consider any
		$(\Lambda,Q)\in\mathcal P_{j_0}$ satisfying
		\[
		D=\sum_{i=1}^{j_0}\Lambda_i^2\le2k^{-n/(n-4)}\log k.
		\]
		For $1\le i\le j_0$, use \eqref{cap:rates} for $\tau_i$ and
		the definitions of $r_i$ and $\delta$ following
		\eqref{cap:field-bound}, keeping $k$ unchanged. Since $\Lambda_i^2\le D$, we have
		$0\le\tau_i\le1-2/(n-2)<1$. Moreover,
		$\sum_{i=1}^{j_0}r_i=\sum_{i=1}^{j_0}\Lambda_i^2/(D\log k)
		=1/\log k=\delta^2$.
		Thus the construction in Step~3 gives a vector field $X$
		satisfying \eqref{cap:field-bound} for $1\le i,j\le j_0$.
		It is tangent to $\bd$, satisfies
		$\norm X_{C^1(\overline\Om)}\le C$ and has a $C^1$ extension
		across $\bd$ by \eqref{an:extension}.
		Choose $\alpha>0$ independent of $j_0$ and $k$ such that
		$\alpha(1+2C)\le1$.
		Let $\Phi(t,x)$ be defined by
		$\partial_t\Phi(t,x)=X(\Phi(t,x))$ and $\Phi(0,x)=x$
		for $x\in\overline\Om$ and $|t|$ sufficiently small.
		Set
		\[
		\Lambda_i(t)=e^{\alpha t\tau_i}\Lambda_i,\qquad
		Q_i(t)=\Phi(2\alpha t,Q_i)\quad\text{for }1\le i\le j_0.
		\]
		Then $\Lambda_i(0)=\Lambda_i$, $Q_i(0)=Q_i$ and
		$\frac{d}{dt}Q_i(t)=2\alpha X(\Phi(2\alpha t,Q_i))=2\alpha X(Q_i(t))$.
		Since $\max_{1\le i\le j_0}|\alpha\tau_i|
		+\norm{2\alpha X}_{C^1(\overline\Om)}\le\alpha(1+2C)\le1$,
		this variation satisfies \eqref{an:variations}.
		In particular, $\dot\Lambda_i(0)=\alpha\tau_i\Lambda_i$ and
		$\dot Q_i(0)=2\alpha X(Q_i)$.
		
		For $i\ne j$, differentiating $L_{ij}^2$ in
		\eqref{an:parameters} gives
		$L_{ij}\dot L_{ij}(0)=\alpha\tau_i\Lambda_i^2
		+\alpha\tau_j\Lambda_j^2
		+2\alpha(Q_i-Q_j)\cdot(X(Q_i)-X(Q_j))$.
		By logarithmic differentiation of $\varepsilon_{ij}$ in
		\eqref{an:parameters} at $t=0$, we have
		$\frac{2}{n-2}\dot\varepsilon_{ij}(0)
		=\varepsilon_{ij}\bigl(\alpha(\tau_i+\tau_j)
		-2\dot L_{ij}(0)/L_{ij}\bigr)$.
		Substituting the expression for $L_{ij}\dot L_{ij}(0)$, we obtain
		\begin{equation}\label{cap:pair}
			\frac{2}{n-2}\dot\varepsilon_{ij}(0)
			=\frac{\alpha\varepsilon_{ij}}{L_{ij}^2}
			\Big[(\tau_i+\tau_j)|Q_i-Q_j|^2
			-4(Q_i-Q_j)\cdot\bigl(X(Q_i)-X(Q_j)\bigr)
			-(\tau_i-\tau_j)(\Lambda_i^2-\Lambda_j^2)\Big].
		\end{equation}
		For $\chi(Q_i)>0$, by \eqref{an:extension},
		$\dot Q_i^*(0)=DF(Q_i)\dot Q_i(0)
		=2\alpha DF(Q_i)X(Q_i)=2\alpha X(Q_i^*)$.
		Differentiating $4h_i(t)^2=|Q_i^*(t)-Q_i(t)|^2$ gives
		$4h_i\dot h_i(0)=2\alpha(Q_i^*-Q_i)\cdot(X(Q_i^*)-X(Q_i))$.
		Since $\left.\frac{d}{dt}\chi(Q_i(t))\right|_{t=0}
		=2\alpha\nabla\chi(Q_i)\cdot X(Q_i)$, it follows from
		\eqref{an:parameters} and \eqref{an:self-image} that
		\begin{equation}\label{cap:reflected}
			\begin{aligned}
				&\frac{2}{n-2}\dot{\bar\varepsilon}_{ij}(0)
				=\frac{\alpha\bar\varepsilon_{ij}}{L_{i^*j}^2}
				\Big[(\tau_i+\tau_j)|Q_i^*-Q_j|^2
				-4(Q_i^*-Q_j)\cdot\bigl(X(Q_i^*)-X(Q_j)\bigr)\\
				&\qquad\qquad\qquad{}-(\tau_i-\tau_j)(\Lambda_i^2-\Lambda_j^2)\Big]
				+\frac{4\alpha}{n-2}
				\left(\frac{\Lambda_i\Lambda_j}{L_{i^*j}^2}\right)^{(n-2)/2}
				\nabla\chi(Q_i)\cdot X(Q_i),\qquad i\ne j,\\
				&\dot{\bar\varepsilon}_{ii}(0)
				=\alpha(n-2)\bar\varepsilon_{ii}\left(\tau_i-
				2\frac{(Q_i^*-Q_i)\cdot\bigl(X(Q_i^*)-X(Q_i)\bigr)}{4h_i^2}\right)
				+2\alpha\left(\frac{\Lambda_i}{2h_i}\right)^{n-2}
				\nabla\chi(Q_i)\cdot X(Q_i).
			\end{aligned}
		\end{equation}
		If $\chi(Q_i)=0$, then $\nabla\chi(Q_i)=0$ and
		$\dot{\bar\varepsilon}_{ij}(0)=0$ for every $j$.
		
		By \eqref{eq:totals}, we have
		\begin{equation}\label{cap:dotS}
			\dot S(0)=\sum_{1\le i<j\le j_0}\dot\varepsilon_{ij}(0)
			+\frac12\sum_{i=1}^{j_0}\sum_{j=1}^{j_0}
			\dot{\bar\varepsilon}_{ij}(0).
		\end{equation}
		For $i\ne j$, by \eqref{cap:pair} and
		\eqref{cap:field-bound} with $x=Q_i$, we obtain
		\begin{equation}\label{cap:direct-derivative}
			\begin{aligned}
				\frac{2}{n-2}\dot\varepsilon_{ij}(0)
				+\alpha(\tau_i-\tau_j)
				\frac{\Lambda_i^2-\Lambda_j^2}{L_{ij}^2}\varepsilon_{ij}
				&=\frac{\alpha\varepsilon_{ij}}{L_{ij}^2}
				\Big[(\tau_i+\tau_j)|Q_i-Q_j|^2
				-4(Q_i-Q_j)\cdot\bigl(X(Q_i)-X(Q_j)\bigr)\Big]\\
				&\le\alpha\frac{|Q_i-Q_j|^2}{L_{ij}^2}\varepsilon_{ij}
				\Big[\tau_i+\tau_j
				-2\mathbf 1_{\{|Q_i-Q_j|\le\max\{r_i,r_j\}\}}
				+C\delta\Big]\\
				&\le \alpha(\tau_i+\tau_j)\varepsilon_{ij}
				\mathbf 1_{\{|Q_i-Q_j|>\max\{r_i,r_j\}\}}
				+C\delta\varepsilon_{ij},
			\end{aligned}
		\end{equation}
		where the last inequality follows from
		$0\le\tau_i+\tau_j\le2$ and $|Q_i-Q_j|\le L_{ij}$.
		
		We next estimate $\dot{\bar\varepsilon}_{ij}(0)$
		for $\chi(Q_i)>0$. If $\nabla\chi(Q_i)\ne0$, then
		$h_i\ge h_0$ and $|Q_i^*-Q_j|\ge h_i+h_j\ge h_0$
		as in Step~1. Since $|X(Q_i)|\le C\delta^2$ by Step~3,
		$n\ge7$ and $\Lambda_i\Lambda_j\le D<1$, the terms involving
		$\nabla\chi(Q_i)$ in \eqref{cap:reflected} are bounded
		in absolute value by
		\[
		C\delta^2(\Lambda_i\Lambda_j)^{(n-2)/2}
		\le C\delta^2\Lambda_i^2\Lambda_j^2
		\le C\delta\Lambda_i^2\Lambda_j^2/D.
		\]
		Moreover, $(\tau_i-\tau_j)(\Lambda_i^2-\Lambda_j^2)\ge0$
		by \eqref{cap:rates}. Thus, for $i\ne j$, by
		\eqref{cap:reflected} and \eqref{cap:field-bound} with
		$x=Q_i^*$, we obtain as in \eqref{cap:direct-derivative}
		\begin{equation}\label{cap:reflected-derivative}
			\begin{aligned}
				\frac{2}{n-2}\dot{\bar\varepsilon}_{ij}(0)
				&\le\frac{\alpha\bar\varepsilon_{ij}}{L_{i^*j}^2}
				\Big[(\tau_i+\tau_j)|Q_i^*-Q_j|^2
				-4(Q_i^*-Q_j)\cdot\bigl(X(Q_i^*)-X(Q_j)\bigr)\Big]
				+C\delta\frac{\Lambda_i^2\Lambda_j^2}{D}\\
				&\le C\delta\Big(\bar\varepsilon_{ij}
				+\Lambda_i^2\Lambda_j^2/D\Big)
				+\alpha(\tau_i+\tau_j)\bar\varepsilon_{ij}
				\mathbf 1_{\{|Q_i^*-Q_j|>\max\{r_i,r_j\}\}}.
			\end{aligned}
		\end{equation}
		For $i=j$, since $|Q_i^*-Q_i|=2h_i$ and $0\le\tau_i\le1$,
		\eqref{cap:reflected} and \eqref{cap:field-bound}
		with $x=Q_i^*$ and $j=i$ give
		\begin{equation}\label{cap:self-derivative}
			\begin{aligned}
				\frac{2}{n-2}\dot{\bar\varepsilon}_{ii}(0)
				&\le 2\alpha\bar\varepsilon_{ii}\left(\tau_i-
				2\frac{(Q_i^*-Q_i)\cdot(X(Q_i^*)-X(Q_i))}
				{4h_i^2}\right)+C\delta\frac{\Lambda_i^4}{D}\\
				&\le 2\alpha\bar\varepsilon_{ii}
				\Big(\tau_i-\mathbf 1_{\{2h_i\le r_i\}}\Big)
				+C\delta\Big(\bar\varepsilon_{ii}+\Lambda_i^4/D\Big) \le C\delta\Big(\bar\varepsilon_{ii}+\Lambda_i^4/D\Big)
				+2\alpha\tau_i\bar\varepsilon_{ii}\mathbf 1_{\{2h_i>r_i\}}.
			\end{aligned}
		\end{equation}
		
		It remains to estimate the terms containing the indicator
		functions in \eqref{cap:direct-derivative}--\eqref{cap:self-derivative}.
		By \eqref{an:parameters} and \eqref{an:self-image},
		\[
		\varepsilon_{ij}
		\le\frac{(\Lambda_i\Lambda_j)^{(n-2)/2}}{|Q_i-Q_j|^{n-2}},
		\quad Q_i\ne Q_j;\qquad
		\bar\varepsilon_{ij}
		\le\frac{(\Lambda_i\Lambda_j)^{(n-2)/2}}{|Q_i^*-Q_j|^{n-2}},
		\quad \chi(Q_i)>0,\quad 1\le i,j\le j_0,
		\]
		where the second inequality also holds for $i=j$ since
		$|Q_i^*-Q_i|=2h_i$.
		For $x=Q_i$ and also for $x=Q_i^*$ when $\chi(Q_i)>0$,
		suppose that $|x-Q_j|>\max\{r_i,r_j\}$ and $\tau_i+\tau_j>0$.
		By \eqref{cap:rates},
		$\max\{\Lambda_i^2,\Lambda_j^2\}>Dk^{-1+2/(n-2)}$.
		Hence, by the definition of $r_i$ in \eqref{cap:field-bound},
		\[
		|x-Q_j|>\max\{r_i,r_j\}
		=\frac{\max\{\Lambda_i^2,\Lambda_j^2\}}{D\log k}
		>\frac{k^{-1+2/(n-2)}}{\log k}.
		\]
		Since $n\ge7$ and
		$\Lambda_i\Lambda_j\le\max\{\Lambda_i^2,\Lambda_j^2\}
		<D(\log k)|x-Q_j|$,
		we obtain from $D\le2k^{-n/(n-4)}\log k$ and
		$\delta=(\log k)^{-1/2}$, for sufficiently large $k$,
		\[
		\begin{aligned}
			&\frac{(\Lambda_i\Lambda_j)^{(n-2)/2}}{|x-Q_j|^{n-2}}
			=\frac{\Lambda_i^2\Lambda_j^2}{D}
			\frac{D(\Lambda_i\Lambda_j)^{(n-6)/2}}{|x-Q_j|^{n-2}}
			\le\frac{\Lambda_i^2\Lambda_j^2}{D}
			\frac{D^{(n-4)/2}(\log k)^{(n-6)/2}}{|x-Q_j|^{(n+2)/2}}\\
			&\quad\le C\frac{\Lambda_i^2\Lambda_j^2}{D}
			(\log k)^{(3n-8)/2}k^{-n/2+(1-2/(n-2))(n+2)/2}
			=C\frac{\Lambda_i^2\Lambda_j^2}{D}
			(\log k)^{(3n-8)/2}k^{-4/(n-2)}
			\le C\delta\frac{\Lambda_i^2\Lambda_j^2}{D}.
		\end{aligned}
		\]
		Since $0\le\tau_i+\tau_j\le2$ and
		$\dot{\bar\varepsilon}_{ij}(0)=0$ whenever $\chi(Q_i)=0$,
		substituting the above bound into
		\eqref{cap:direct-derivative}--\eqref{cap:self-derivative} gives
		\begin{equation}\label{cap:interaction-derivatives}
			\begin{aligned}
				&\dot\varepsilon_{ij}(0)
				+\frac{\alpha(n-2)}{2}(\tau_i-\tau_j)
				\frac{\Lambda_i^2-\Lambda_j^2}{L_{ij}^2}\varepsilon_{ij}
				\le C\delta(\varepsilon_{ij}+\Lambda_i^2\Lambda_j^2/D),
				\qquad i\ne j,\\
				&\dot{\bar\varepsilon}_{ij}(0)
				\le C\delta(\bar\varepsilon_{ij}+\Lambda_i^2\Lambda_j^2/D),
				\qquad 1\le i,j\le j_0.
			\end{aligned}
		\end{equation}
		
		Substituting \eqref{cap:interaction-derivatives} into
		\eqref{cap:dotS} and using \eqref{eq:totals} and the symmetry
		of $\Lambda_i^2\Lambda_j^2$ in $i,j$, we obtain
		\begin{equation}\label{cap:dotS-estimate}
			\begin{aligned}
				&\dot S(0)
				+\frac{\alpha(n-2)}2\sum_{1\le i<j\le j_0}
				(\tau_i-\tau_j)\frac{\Lambda_i^2-\Lambda_j^2}{L_{ij}^2}
				\varepsilon_{ij}\\
				&\qquad=\sum_{1\le i<j\le j_0}
				\Big[\dot\varepsilon_{ij}(0)
				+\frac{\alpha(n-2)}2(\tau_i-\tau_j)
				\frac{\Lambda_i^2-\Lambda_j^2}{L_{ij}^2}\varepsilon_{ij}\Big]
				+\frac12\sum_{i=1}^{j_0}\sum_{j=1}^{j_0}\dot{\bar\varepsilon}_{ij}(0)\\
				&\qquad\le C\delta S+C\delta\Big[
				\sum_{1\le i<j\le j_0}\frac{\Lambda_i^2\Lambda_j^2}{D}
				+\frac12\sum_{i=1}^{j_0}\sum_{j=1}^{j_0}
				\frac{\Lambda_i^2\Lambda_j^2}{D}\Big]\le C\delta(S+D).
			\end{aligned}
		\end{equation}
		Assume in addition that $S\le CD$ with $C$ independent of
		$j_0$ and $k$. Since $\dot\Lambda_i(0)=\alpha\tau_i\Lambda_i$,
		it follows from \eqref{eq:totals} and \eqref{an:expansion} that
		\[
		\dot D(0)=2\sum_{i=1}^{j_0}\Lambda_i\dot\Lambda_i(0)
		=2\alpha\sum_{i=1}^{j_0}\tau_i\Lambda_i^2,\qquad
		\delta(S+D)+|\dot{\mathcal R}(0)|
		\le C_\mu(\delta+D^\kappa)D=o(D)
		\]
		as $k\to\infty$, uniformly for $1\le j_0\le k$, since
		$\delta=(\log k)^{-1/2}$ and $D\le2k^{-n/(n-4)}\log k$.
		Using \eqref{cap:dotS-estimate} and differentiating
		\eqref{an:expansion} along the above variation, we obtain
		\begin{equation}\label{cap:joint}
			\begin{aligned}
				&2\alpha A\mu\sum_{i=1}^{j_0}\tau_i\Lambda_i^2
				+\frac{\alpha(n-2)B}{2}\sum_{1\le i<j\le j_0}
				(\tau_i-\tau_j)\frac{\Lambda_i^2-\Lambda_j^2}{L_{ij}^2}
				\varepsilon_{ij}\\
				&\qquad\le A\mu\dot D(0)-B\dot S(0)+C\delta(S+D)
				=\left.\frac{d}{dt}\mathcal I_{j_0}(\Lambda(t),Q(t))\right|_{t=0}
				+o(D).
			\end{aligned}
		\end{equation}
		Both sums on the left are nonnegative, since \eqref{cap:rates}
		gives $\tau_i\ge0$ and
		$(\tau_i-\tau_j)(\Lambda_i^2-\Lambda_j^2)\ge0$.
		
		We now take $j_0=k$ and return to the sequence chosen at the
		beginning of the proof. By \eqref{cap:range} and
		\eqref{eq:positivity}, we have $S\le CD$.
		Since $0\le\tau_i\le1$ and $\norm{2\alpha X}_{C^1(\overline\Om)}\le1$,
		we obtain from \eqref{cap:direction}, \eqref{cap:contradiction-scale}
		and \eqref{cap:contradiction-space} applied to $2\alpha X$ that
		\[
		\left| \frac{d}{dt}\mathcal I_k(\Lambda(t),Q(t))\Big|_{t=0}\right|
		=\Big|\alpha\sum_{i=1}^k\tau_i\partial_{i0}\mathcal I_k
		+2\alpha\sum_{i=1}^k X(Q_i)\cdot\nabla_{Q_i}\mathcal I_k\Big|
		\le(\alpha+1)\frac Ds=o(D)
		\]
		as $s\to\infty$. Since $k=k(s)\ge s$, the second sum in
		\eqref{cap:joint} is therefore $o(D)$.
		Hence \eqref{cap:separated} gives \eqref{cap:goal},
		contradicting the strictly positive limit in Step~1.
		This proves \eqref{cap:ascent} for at least one of the three
		types of directions.
	\end{proof}
	
	\begin{proposition}\label{prop:flow}
		Fix $0<c_1<C_1$. For each sufficiently large $k=2^m$ as in~\ref{ass:flow}
		and each $0<D_0\le k^{-n/(n-4)}$, there exist $T>0$ and a compactly
		supported $C^1$ vector field $\mathcal Y$ on $\R^{k(n+1)}$ such that,
		for every $(\Lambda,Q)\in\mathcal P_k$ satisfying
		\begin{equation}\label{flow:data}
			D(\Lambda)=D_0,\qquad
			k^{n/(n-4)}\bigl(\mathcal I_k(\Lambda,Q)-kE_0\bigr)\ge c_1,
		\end{equation}
		the initial value problem
		\begin{equation}\label{flow:ode}
			(\partial_t\lambda,\partial_t q)=\mathcal Y(\lambda,q),\qquad
			\lambda_i(0)=\Lambda_i,\quad
			q_i(0)=Q_i,\quad 1\le i\le k
		\end{equation}
		has a unique solution $(\lambda(t),q(t))$ for all $t\in\R$,
		depending continuously on $t$ and the initial data.
		With $\eta_T=e^{-4T}D_0/(4k)$, this solution has the following properties.
		\begin{enumerate}[beginpenalty=10000,topsep=3pt,itemsep=2pt,parsep=0pt]
			\item\label{it:flow-admissible}
			For $0\le t\le T$, we have $(\lambda(t),q(t))\in\mathcal P_k$
			and $\varepsilon(\lambda(t),q(t))<2^{-(n-2)/2}$.
			\item\label{it:flow-constant}
			If $\Lambda_i^2\le\eta_T$ for some $1\le i\le k$, then
			$(\lambda(t),q(t))=(\lambda(0),q(0))$ for all $t\in\R$.
			\item\label{it:flow-lower}
			If $\lambda_1(T)=\cdots=\lambda_k(T)$, then
			$k^{n/(n-4)}\bigl(\mathcal I_k(\lambda(T),q(T))-kE_0\bigr)>C_1$.
		\end{enumerate}
	\end{proposition}
	
	\begin{proof}
		\textit{Step 1. Construction of the  ascending flow.}
		Take $C_*=2C_1$ and fix $0<\theta<1$ sufficiently small
		as in Corollary~\ref{cor:weighted}.
		Let $C_0>0$ be given by Proposition~\ref{prop:cap}.
		We consider sufficiently large $k=2^m$ as in~\ref{ass:flow}.
		Consider all $(\Lambda,Q)\in\mathcal P_k$ satisfying
		\begin{equation}\label{flow:strip}
			D(\Lambda)\le2k^{-n/(n-4)}\log k,\qquad
			\frac{c_1}{2}\le k^{n/(n-4)}
			\bigl(\mathcal I_k(\Lambda,Q)-kE_0\bigr)\le2C_1.
		\end{equation}
		We first show that there exists $\sigma_k>0$ such that at
		every such point
		\begin{equation}\label{flow:fixed}
			\max_{\substack{1\le i\le k\\0\le l\le n}}
			|\partial_{il}\mathcal I_k(\Lambda,Q)|\ge\sigma_k.
		\end{equation}
		Indeed, for every $(\Lambda,Q)\in\mathcal P_k$ satisfying
		\eqref{flow:strip}, we have
		$\mathcal I_k(\Lambda,Q)-kE_0\ge(c_1/2)k^{-n/(n-4)}>0$.
		Using \eqref{eq:positivity}, \eqref{eq:totals} and the upper
		bound on $D(\Lambda)$ in \eqref{flow:strip}, we obtain
		\begin{equation}\label{flow:strip-bounds}
			\frac{c_1}{2C_2}k^{-n/(n-4)}\le D(\Lambda),\qquad
			S(\Lambda,Q)\le C_2D(\Lambda),\qquad
			\varepsilon(\Lambda,Q)\le(1+C_2)D(\Lambda)<\varepsilon_0/2.
		\end{equation}
		If no such $\sigma_k$ exists, then for each integer $s\ge1$,
		we can find $(\Lambda^{(s)},Q^{(s)})\in\mathcal P_k$ satisfying
		\eqref{flow:strip} such that
		\[
		\max_{\substack{1\le i\le k\\0\le l\le n}}
		|\partial_{il}\mathcal I_k(\Lambda^{(s)},Q^{(s)})|
		<\frac1s\to0\quad\text{as }s\to\infty.
		\]
		Since $k$ is fixed, \eqref{flow:strip-bounds} gives a positive
		lower bound on $D(\Lambda^{(s)})$ independent of $s$.
		By Lemma~\ref{lem:psfixed}, after passing to a subsequence and
		relabeling, we find that the pairs with positive limiting scales form a
		critical point $(\Lambda^\infty,Q^\infty)\in\mathcal P_j$
		of $\mathcal I_j$ for some $1\le j\le k$.
		By \eqref{eq:psactive}, \eqref{flow:strip} and
		\eqref{flow:strip-bounds}, we have
		\[
		D(\Lambda^\infty)=\lim_{s\to\infty}D(\Lambda^{(s)})
		\le2k^{-n/(n-4)}\log k,\qquad
		S(\Lambda^\infty,Q^\infty)
		\le\liminf_{s\to\infty} S(\Lambda^{(s)},Q^{(s)})
		\le C_2 D(\Lambda^\infty).
		\]
		Thus $(\Lambda^\infty,Q^\infty)$ is a critical point of
		$\mathcal I_j$ satisfying \eqref{flow:critical}, contrary
		to~\ref{ass:flow} for this $k$. This proves \eqref{flow:fixed}.
		
		We now choose a variation near each $(\Lambda,Q)\in\mathcal P_k$
		satisfying \eqref{flow:strip}.
		If $D(\Lambda)<\tfrac54 k^{-n/(n-4)}\log k$, then by
		\eqref{flow:fixed} we can choose $i$ and $l$ such that
		$|\partial_{il}\mathcal I_k(\Lambda,Q)|\ge\sigma_k$.
		For $|t|$ small, set
		\[
		(\Lambda_i(t),Q_i(t))=
		\begin{cases}
			(e^t\Lambda_i,Q_i), & l=0,\\
			(\Lambda_i,Q_i+t\Lambda_i e_l), & 1\le l\le n,
		\end{cases}
		\qquad
		(\Lambda_j(t),Q_j(t))=(\Lambda_j,Q_j)\quad\text{for }j\ne i,
		\]
		where $e_l$ denotes the $l$-th standard unit vector in $\R^n$.
		If $\partial_{il}\mathcal I_k(\Lambda,Q)<0$, replace $t$ by $-t$
		in these formulas. Keep $i$, $l$ and this choice of sign fixed.
		By continuity, $\partial_{il}\mathcal I_k$ retains its sign and
		has absolute value at least $\sigma_k/2$ near the given point.
		Thus, by \eqref{eq:normalized} and the continuity of $D$, we have
		throughout a sufficiently small neighborhood
		\begin{equation}\label{flow:coordinate}
			D(\Lambda)<\tfrac54 k^{-n/(n-4)}\log k,\quad
			\left.\frac{d}{dt}\mathcal I_k(\Lambda(t),Q(t))\right|_{t=0}
			=\dot\Lambda_i(0)\partial_{\Lambda_i}\mathcal I_k
			+\dot Q_i(0)\cdot\nabla_{Q_i}\mathcal I_k
			=|\partial_{il}\mathcal I_k(\Lambda,Q)|
			\ge\frac{\sigma_k}{2}.
		\end{equation}
		
		If $D(\Lambda)\ge\tfrac54 k^{-n/(n-4)}\log k$, then \eqref{flow:strip}
		implies \eqref{cap:range} with $C_*=2C_1$.
		By Proposition~\ref{prop:cap}, in at least
		one of the cases \ref{it:scale}--\ref{it:smallvar} we can choose
		$\tau_1,\ldots,\tau_k$ and $X$ satisfying \eqref{cap:ascent}
		at the given point. Fix any such choice. For $|t|$ small, set
		\[
		\Lambda_i(t)=e^{t\tau_i}\Lambda_i,\qquad
		Q_i(t)=\Phi(t,Q_i)\quad\text{for }1\le i\le k,
		\]
		where $\Phi$ is the flow generated by $X$ as defined
		before \eqref{an:variations}.
		In all three cases, $\dot\Lambda_i(0)=\tau_i\Lambda_i$ and
		$\dot Q_i(0)=X(Q_i)$ for $1\le i\le k$. Thus, by \eqref{cap:direction} and
		\eqref{cap:ascent}, we have
		\[
		\left.\frac{d}{dt}\mathcal I_k(\Lambda(t),Q(t))\right|_{t=0}
		=\sum_{i=1}^k\Big(
		\tau_i\partial_{i0}\mathcal I_k(\Lambda,Q)
		+X(Q_i)\cdot\nabla_{Q_i}\mathcal I_k(\Lambda,Q)
		\Big)\ge C_0D.
		\]
		We use the same case for all nearby initial points.
		In \ref{it:scale} and \ref{it:spacevar}, we keep the chosen
		$\tau_1,\ldots,\tau_k$ and $X$ fixed. In \ref{it:smallvar},
		we take $X=0$ and set
		$\tau_i=-(D(\Lambda)/k)^{\theta/2}\Lambda_i^{-\theta}$
		for $1\le i\le k$ at each initial point $(\Lambda,Q)$.
		These values are held fixed as $t$ varies.
		Since all scales are positive, the initial velocity is a $C^1$
		function of $(\Lambda,Q)$. By continuity of $D$ and
		$\nabla\mathcal I_k$, we therefore have in a sufficiently small
		neighborhood of the given point
		\begin{equation}\label{flow:cap}
			D(\Lambda)>k^{-n/(n-4)}\log k,\qquad
			\left.\frac{d}{dt}\mathcal I_k(\Lambda(t),Q(t))\right|_{t=0}
			\ge\frac{C_0}{2}D(\Lambda).
		\end{equation}
		
		Both the variations defined for $D<\tfrac54 k^{-n/(n-4)}\log k$
		and those in \ref{it:scale} and \ref{it:spacevar} of
		Proposition~\ref{prop:cap} satisfy
		$|\dot\Lambda_i(0)|\le\Lambda_i$ for all $1\le i\le k$.
		Thus, by \eqref{eq:totals},
		$
		|\dot D(0)|
		=2\,\Big|\sum_{i=1}^k\Lambda_i\dot\Lambda_i(0)\Big|
		\le2\sum_{i=1}^k\Lambda_i^2=2D.
		$
		In \ref{it:smallvar}, $\dot\Lambda_i(0)=\tau_i\Lambda_i<0$
		and, by \eqref{cap:holder},
		$|\dot D(0)|
		=2\big|\sum_{i=1}^k\tau_i\Lambda_i^2\big|
		=2(D/k)^{\theta/2}\sum_{i=1}^k\Lambda_i^{2-\theta}
		\le2(D/k)^{\theta/2}k^{\theta/2}D^{1-\theta/2}
		=2D$.
		Combining these estimates with \eqref{flow:coordinate} and \eqref{flow:cap}, we obtain, for each of the above
		variations and all initial parameters in the corresponding neighborhood,
		\begin{equation}\label{flow:local}
			\left.\frac{d}{dt}\mathcal I_k(\Lambda(t),Q(t))\right|_{t=0}
			\ge\frac12\min\{\sigma_k,C_0k^{-n/(n-4)}\log k\},
			\qquad |\dot D(0)|\le2D,\quad
			\dot\Lambda_i(0)\le\Lambda_i,\quad 1\le i\le k.
		\end{equation}
		Since $\sigma_k>0$ in \eqref{flow:fixed} is independent of
		$(\Lambda,Q)$ satisfying \eqref{flow:strip}, we can choose
		$T=T(k)>0$ so large that
		\begin{equation}\label{flow:time}
			\frac T2\min\{\sigma_k,C_0k^{-n/(n-4)}\log k\}
			>C_1k^{-n/(n-4)}.
		\end{equation}
		Fix $0<D_0\le k^{-n/(n-4)}$ and set
		$\eta_T=e^{-4T}D_0/(4k)$.
		Define the open set
		\begin{equation}\label{flow:open}
			\mathcal U_T:=
			\left\{(\Lambda,Q)\in\mathcal P_k\ \middle|\
			\begin{aligned}
				&D(\Lambda)<2k^{-n/(n-4)}\log k,\quad
				\min_{1\le i\le k}\Lambda_i^2>\eta_T,\\
				&\tfrac{c_1}{2}<k^{n/(n-4)}
				\bigl(\mathcal I_k(\Lambda,Q)-kE_0\bigr)<2C_1
			\end{aligned}
			\right\}.
		\end{equation}
		Every $(\Lambda,Q)\in\mathcal U_T$ satisfies \eqref{flow:strip}
		and hence $\varepsilon(\Lambda,Q)<\varepsilon_0/2$ by
		\eqref{flow:strip-bounds}.
		Set
		\begin{equation}\label{flow:inner}
			\mathcal K_T:=
			\left\{(\Lambda,Q)\in\mathcal U_T\ \middle|\
			\begin{aligned}
				&D(\Lambda)\le\tfrac74 k^{-n/(n-4)}\log k,\quad
				\min_{1\le i\le k}\Lambda_i^2\ge2\eta_T,\\
				&c_1\le k^{n/(n-4)}
				\bigl(\mathcal I_k(\Lambda,Q)-kE_0\bigr)\le C_1
			\end{aligned}
			\right\}.
		\end{equation}
		This subset is compact. Indeed, by \eqref{an:height} and \eqref{flow:inner},
		$h_i>\Lambda_i\ge\sqrt{2\eta_T}>0$ for $1\le i\le k$.
		Since $\Om$ is bounded, it follows from \eqref{flow:inner}
		that every sequence in this subset has a subsequence converging
		in $(0,\infty)^k\times\Om^k$.
		By continuity of $\varepsilon$, its limit satisfies
		$\varepsilon\le\varepsilon_0/2$ and thus belongs to $\mathcal P_k$.
		The continuity of $D$ and $\mathcal I_k$ then implies that
		the limit satisfies \eqref{flow:inner}.
		
		At each point of $\mathcal K_T$ with
		$D<\tfrac54 k^{-n/(n-4)}\log k$, fix the indices $i,l$ and the
		sign as in the proof of \eqref{flow:coordinate}. At each remaining point, by Proposition~\ref{prop:cap},
		we can choose $\tau_1,\ldots,\tau_k$ and $X$ satisfying
		\eqref{cap:ascent} and one of
		\ref{it:scale}--\ref{it:smallvar}. Around each point, choose an open ball centered there
		whose closure lies in $\mathcal U_T$ and in the corresponding
		neighborhood where \eqref{flow:coordinate} or \eqref{flow:cap} holds.
		By compactness, finitely many of these balls, denoted by
		$\mathcal B_1,\ldots,\mathcal B_N$, cover $\mathcal K_T$.
		For each $1\le j\le N$ and $(\Lambda,Q)\in \mathcal B_j$, let
		$(\Lambda(t),Q(t))$ be the variation selected at the center
		of $\mathcal B_j$ in the proof of \eqref{flow:coordinate} or \eqref{flow:cap},
		with initial value $(\Lambda(0),Q(0))=(\Lambda,Q)$, and define
		\begin{equation}\label{flow:local-field}
			\mathcal Y_j(\Lambda,Q)
			=\left.\frac{d}{dt}(\Lambda(t),Q(t))\right|_{t=0}
			=\bigl((\dot\Lambda_i(0))_{i=1}^k,
			(\dot Q_i(0))_{i=1}^k\bigr).
		\end{equation}
		By the choice of $\mathcal B_j$, this variation satisfies \eqref{flow:local}.
		Hence, by \eqref{flow:local-field} and the chain rule,
		\begin{equation}\label{flow:local-estimates}
			\begin{aligned}
				&\nabla\mathcal I_k(\Lambda,Q)\cdot\mathcal Y_j(\Lambda,Q)
				=\left.\frac{d}{dt}\mathcal I_k(\Lambda(t),Q(t))\right|_{t=0}
				\ge\frac12\min\{\sigma_k,C_0k^{-n/(n-4)}\log k\},\\
				&\Big|\,2\sum_{i=1}^k\Lambda_i(\mathcal Y_j(\Lambda,Q))_i\,\Big|
				=\Big|\,2\sum_{i=1}^k\Lambda_i\dot\Lambda_i(0)\,\Big|
				=|\dot D(0)|\le2D(\Lambda),\\
				&(\mathcal Y_j(\Lambda,Q))_i
				=\dot\Lambda_i(0)\le\Lambda_i,\quad 1\le i\le k,\quad\text{where $(\mathcal Y_j)_i$ denotes the $i$-th scale component of $\mathcal Y_j$.}
			\end{aligned}
		\end{equation}
		
		Each $\mathcal Y_j$ is of class $C^1$ on $\mathcal B_j$.
		The fields need not agree on the intersections of the balls.
		Set $\mathcal B_0=\R^{k(n+1)}\setminus\mathcal K_T$ and $\mathcal Y_0=0$.
		Let $\{\zeta_j\}_{j=0}^N$ be a smooth partition of unity
		subordinate to the open cover $\{\mathcal B_j\}_{j=0}^N$ of
		$\R^{k(n+1)}$, so that
		$
		\zeta_j\ge0,\ \operatorname{supp}\zeta_j\subset \mathcal B_j,
		\  0\le j\le N,\ 
		\sum_{j=0}^N\zeta_j=1.
		$
		Define
		\begin{equation}\label{flow:field}
			\mathcal Y(\Lambda,Q)
			=\sum_{j=0}^N\zeta_j(\Lambda,Q)\mathcal Y_j(\Lambda,Q),
		\end{equation}
		where each $\zeta_j\mathcal Y_j$ is extended by zero outside $\mathcal B_j$.
		Since $\operatorname{supp}\zeta_j\subset \mathcal B_j$, these extensions
		are of class $C^1$. Moreover, since $\mathcal Y_0=0$,
		\[
		\operatorname{supp}\mathcal Y
		\subset\bigcup_{j=1}^N\overline{\mathcal B_j}\subset\mathcal U_T.
		\]
		Thus $\mathcal Y$ is a $C^1$ vector field on $\R^{k(n+1)}$
		with compact support in $\mathcal U_T$.
		
		\smallskip
		\noindent\textit{Step 2. Properties of the ascending flow.}
		Let $(\Lambda,Q)\in\mathcal P_k$ satisfy \eqref{flow:data}.
		Since $\mathcal Y$ is of class $C^1$ and compactly supported,
		it is globally Lipschitz on $\R^{k(n+1)}$.
		Hence \eqref{flow:ode} has a unique solution $(\lambda(t),q(t))$
		for all $t\in\R$, depending continuously on $t$ and the initial data.
		Since $\mathcal Y=0$ outside $\mathcal U_T$, every solution
		starting outside $\mathcal U_T$ remains at its initial point.
		If $\Lambda_i^2\le\eta_T$ for some $1\le i\le k$, then
		$(\Lambda,Q)\notin\mathcal U_T$ by \eqref{flow:open},
		which proves \ref{it:flow-constant}.
		Moreover, since $\mathcal Y=0$ on $\partial\mathcal U_T$,
		the uniqueness of solutions implies that a solution starting
		in $\mathcal U_T$ cannot reach $\partial\mathcal U_T$ in finite time.
		Since $D(\Lambda)=D_0\le k^{-n/(n-4)}<2k^{-n/(n-4)}\log k$,
		it follows from \eqref{flow:open} that
		\begin{equation}\label{flow:bounds}
			(\lambda(t),q(t))\in\mathcal P_k,\qquad
			D(\lambda(t))<2k^{-n/(n-4)}\log k,\qquad 0\le t\le T.
		\end{equation}
		
		Since $\mathcal Y_0=0$, the chain rule, \eqref{flow:field} and
		\eqref{flow:ode} give, for $0\le t\le T$,
		\[
		\partial_t\bigl[\mathcal I_k(\lambda,q)\bigr]
		=\nabla\mathcal I_k(\lambda,q)\cdot\mathcal Y(\lambda,q)
		=\sum_{j=1}^N\zeta_j(\lambda,q)
		\nabla\mathcal I_k(\lambda,q)\cdot\mathcal Y_j(\lambda,q).
		\]
		For each $1\le j\le N$ with $\zeta_j(\lambda,q)>0$, we have
		$(\lambda,q)\in\operatorname{supp}\zeta_j\subset \mathcal B_j$.
		Hence \eqref{flow:local-estimates} gives
		$\nabla\mathcal I_k(\lambda,q)\cdot\mathcal Y_j(\lambda,q)\ge0$,
		and thus $\partial_t[\mathcal I_k(\lambda,q)]\ge0$.
		Applying the other two estimates in \eqref{flow:local-estimates}
		similarly and using $\sum_{j=1}^N\zeta_j(\lambda,q)\le1$, we obtain
		\begin{equation}\label{flow:speed}
			\partial_t\bigl[\mathcal I_k(\lambda,q)\bigr]\ge0,\qquad
			|\partial_t D(\lambda)|\le2D(\lambda),\qquad
			\partial_t\lambda_i\le\lambda_i,\quad 1\le i\le k.
		\end{equation}
		By \eqref{flow:data}, \eqref{flow:ode} and \eqref{flow:speed},
		we have $\mathcal I_k(\lambda,q)
		\ge\mathcal I_k(\Lambda,Q)>kE_0$
		for $0\le t\le T$. Hence, by \eqref{eq:totals},
		\eqref{eq:positivity} and \eqref{flow:bounds}, we obtain,
		for sufficiently large $k$,
		\[
		\varepsilon(\lambda,q)\le(1+C_2)D(\lambda)
		\le2(1+C_2)k^{-n/(n-4)}\log k
		<\min\{\varepsilon_0/2,2^{-(n-2)/2}\}.
		\]
		This proves \ref{it:flow-admissible}.
		
		We next prove that, for $0\le t\le T$,
		\begin{equation}\label{flow:increase}
			\begin{aligned}
				&\partial_t\bigl[\mathcal I_k(\lambda,q)\bigr]
				\ge\tfrac12\min\{\sigma_k,C_0k^{-n/(n-4)}\log k\}
				&&\text{if }(\lambda,q)\in\mathcal K_T,\\
				&\partial_t\bigl[\mathcal I_k(\lambda,q)\bigr]
				\ge\tfrac{C_0}{4}|\partial_t D(\lambda)|
				&&\text{if }D(\lambda)\ge\tfrac54 k^{-n/(n-4)}\log k.
			\end{aligned}
		\end{equation}
		To prove the first inequality, suppose that
		$(\lambda,q)\in\mathcal K_T$. Then $\zeta_0(\lambda,q)=0$
		and hence $\sum_{j=1}^N\zeta_j(\lambda,q)=1$.
		It follows from the above expression for
		$\partial_t[\mathcal I_k(\lambda,q)]$ and
		\eqref{flow:local-estimates} that
		\[
		\partial_t\bigl[\mathcal I_k(\lambda,q)\bigr]
		\ge\frac12\min\{\sigma_k,C_0k^{-n/(n-4)}\log k\}
		\sum_{j=1}^N\zeta_j(\lambda,q)
		=\frac12\min\{\sigma_k,C_0k^{-n/(n-4)}\log k\}.
		\]
		To prove the second inequality, suppose that
		$D(\lambda)\ge\tfrac54 k^{-n/(n-4)}\log k$.
		For each $1\le j\le N$ with $\zeta_j(\lambda,q)>0$, we have
		$(\lambda,q)\in \mathcal B_j$. By construction, the variation used to
		define $\mathcal Y_j$ satisfies either \eqref{flow:coordinate} or \eqref{flow:cap}
		throughout $\mathcal B_j$. Since \eqref{flow:coordinate} with $(\Lambda,Q)=(\lambda,q)$
		would give $D(\lambda)<\tfrac54 k^{-n/(n-4)}\log k$,
		\eqref{flow:cap} must hold at $(\Lambda,Q)=(\lambda,q)$.
		Hence, by \eqref{flow:cap} and \eqref{flow:local-estimates}, we obtain
		\[
		\nabla\mathcal I_k(\lambda,q)\cdot\mathcal Y_j(\lambda,q)
		\ge\frac{C_0}{2}D(\lambda)
		\ge\frac{C_0}{2}
		\Big|\sum_{i=1}^k\lambda_i(\mathcal Y_j(\lambda,q))_i\Big|.
		\]
		Since $\partial_t\lambda_i=\sum_{j=1}^N\zeta_j(\lambda,q)
		(\mathcal Y_j(\lambda,q))_i$ by \eqref{flow:field} and
		\eqref{flow:ode}, it follows from the above
		estimate that
		\[
		\begin{aligned}
			\partial_t\bigl[\mathcal I_k(\lambda,q)\bigr]
			&=\sum_{j=1}^N\zeta_j(\lambda,q)
			\nabla\mathcal I_k(\lambda,q)\cdot\mathcal Y_j(\lambda,q)\\
			&\ge\frac{C_0}{2}\Big|\sum_{i=1}^k\lambda_i
			\sum_{j=1}^N\zeta_j(\lambda,q)(\mathcal Y_j(\lambda,q))_i\Big|=\frac{C_0}{2}\Big|\sum_{i=1}^k
			\lambda_i\partial_t\lambda_i\Big|
			=\frac{C_0}{4}|\partial_t D(\lambda)|.
		\end{aligned}
		\]
		
		To prove \ref{it:flow-lower}, assume that $\lambda_1(T)=\cdots=\lambda_k(T)$
		and suppose, to the contrary, that
		$k^{n/(n-4)}\bigl(\mathcal I_k(\lambda(T),q(T))-kE_0\bigr)\le C_1$.
		By \eqref{flow:data}
		and the monotonicity of $\mathcal I_k(\lambda(t),q(t))$
		in \eqref{flow:speed}, we have
		\begin{equation}\label{flow:energy-bound}
			c_1\le k^{n/(n-4)}
			\bigl(\mathcal I_k(\lambda(t),q(t))-kE_0\bigr)
			\le C_1,\qquad 0\le t\le T.
		\end{equation}
		By \eqref{flow:speed}, we have
		$\partial_t\lambda_i(t)\le\lambda_i(t)$ for $1\le i\le k$
		and $\partial_t D(\lambda(t))\ge-2D(\lambda(t))$.
		Hence $e^{-t}\lambda_i(t)$ is nonincreasing and
		$e^{2t}D(\lambda(t))$ is nondecreasing. In particular,
		$D(\lambda(T))\ge e^{-2T}D(\lambda(0))=e^{-2T}D_0$.
		Since $\lambda_1(T)=\cdots=\lambda_k(T)$, we obtain,
		for $1\le i\le k$ and $0\le t\le T$,
		\begin{equation}\label{flow:scale-bound}
			\lambda_i(t)^2
			\ge e^{-2(T-t)}\lambda_i(T)^2
			=e^{-2(T-t)}\frac{D(\lambda(T))}{k}
			\ge e^{-4T}\frac{D_0}{k}=4\eta_T,
		\end{equation}
		where the last equality follows from the definition of $\eta_T$
		immediately after \eqref{flow:time}.
		
		We next show that
		$D(\lambda(t))<\tfrac74 k^{-n/(n-4)}\log k$
		for all $0\le t\le T$.
		Fix $t\in[0,T]$. If $D(\lambda(t))\le\tfrac54 k^{-n/(n-4)}\log k$,
		the desired bound holds. Otherwise, since
		$D(\lambda(0))=D_0\le k^{-n/(n-4)}<\tfrac54 k^{-n/(n-4)}\log k$,
		by continuity we may choose $s\in(0,t)$ such that
		$
		D(\lambda(s))=\tfrac54 k^{-n/(n-4)}\log k,\ 
		D(\lambda(\tau))>\tfrac54 k^{-n/(n-4)}\log k
		\ \text{for }s<\tau\le t.
		$
		Integrating the second inequality in \eqref{flow:increase}
		over $[s,t]$ and using  
		$\partial_\tau[\mathcal I_k(\lambda(\tau),q(\tau))]\geq 0$
		by \eqref{flow:speed}, we obtain from \eqref{flow:energy-bound}
		that
		\[
		D(\lambda(t))-D(\lambda(s))
		\le\frac4{C_0}\int_0^t
		\partial_\tau\bigl[\mathcal I_k(\lambda(\tau),q(\tau))\bigr]\,\dd\tau
		\le\frac{4C_1}{C_0}k^{-n/(n-4)}
		<\tfrac12 k^{-n/(n-4)}\log k
		\]
		for sufficiently large $k$, since $C_0>0$ and $C_1$
		are independent of $k$. Thus
		$D(\lambda(t))<\tfrac74 k^{-n/(n-4)}\log k$.
		Together with \eqref{flow:bounds}, \eqref{flow:scale-bound}
		and \eqref{flow:energy-bound}, this proves that
		$(\lambda(t),q(t))\in\mathcal K_T$ for all $0\le t\le T$
		by \eqref{flow:inner}.
		
		We may therefore integrate the first inequality in
		\eqref{flow:increase} over $[0,T]$.
		By \eqref{flow:energy-bound} and \eqref{flow:time}, we obtain
		\[
		\begin{aligned}
			C_1k^{-n/(n-4)}
			\ge\mathcal I_k(\lambda(T),q(T))
			-\mathcal I_k(\lambda(0),q(0))\ge\frac T2
			\min\{\sigma_k,C_0k^{-n/(n-4)}\log k\}
			>C_1k^{-n/(n-4)},
		\end{aligned}
		\]
		a contradiction. This proves \ref{it:flow-lower}.
	\end{proof}
	
	\subsection{Initial configurations and an upper bound for the terminal energy}\label{sec:initial}
	
	Fix $P\in\Om$ and $0<r<\dist(P,\bd)$. Let $k=2^m$, $m\ge1$.
	We shall choose the $k$ centers in $B_r(P)$ for any prescribed
	nonnegative scales whose squares sum to $D_0>0$.
	
	Divide $\{1,\ldots,k\}$ into two consecutive halves and repeat
	the division on each half containing at least two indices.
	The sets that are divided form the family
	\[
	\mathcal V=\Big\{
	\{j2^s+1,\ldots,(j+1)2^s\}
	\;\Big|\;
	s,j\in\mathbb Z,\quad 1\le s\le m,\quad 0\le j<2^{m-s}
	\Big\}.
	\]
	Thus $\mathcal V$ contains no singletons. There are $k/2^s$
	members of size $2^s$, so
	$|\mathcal V|=\sum_{s=1}^m k/2^s=k-1$.
	For $N=\{j+1,\ldots,j+2l\}\in\mathcal V$, its two halves are
	\[
	N_1=\{j+1,\ldots,j+l\},\qquad N_2=\{j+l+1,\ldots,j+2l\}.
	\]
	Any two members of $\mathcal V$ are disjoint or one contains the other.
	In particular, every $M\in\mathcal V$ with $M\subsetneq N$ lies
	in one of $N_1,N_2$.
	For $1\le i\le k-1$, let $N(i)$ be the smallest member of
	$\mathcal V$ containing both $i$ and $i+1$.
	Since the two halves of $N$ are consecutive, $N(i)=N$ if and
	only if $i=\max N_1$ and $i+1=\min N_2$. Thus $i\longmapsto N(i)$
	is a bijection from $\{1,\ldots,k-1\}$ onto $\mathcal V$.
	
	For each $N\in\mathcal V$ choose a direction $v_N$ along which to
	separate the centers indexed by $N_1$ from those indexed by $N_2$.
	Let $z_i$ be the fraction of $D_0$ assigned to the $i$-th squared scale.
	Write $v=(v_N)_{N\in\mathcal V}$ and $z=(z_1,\ldots,z_k)$, where
	\begin{equation}\label{eq:initial-parameters}
		v_N\in\mathbb S^{n-1},\quad N\in\mathcal V,\qquad
		z_i\ge0,\quad 1\le i\le k,\qquad \sum_{i=1}^k z_i=1.
	\end{equation}
	The initial scales are
	\begin{equation}\label{eq:initial-scales}
		\Lambda_i^0=\sqrt{D_0z_i},\qquad 1\le i\le k,\qquad
		\sum_{i=1}^k(\Lambda_i^0)^2=D_0.
	\end{equation}
	
	Choose $a>0$ depending only on $n$ and $r$ such that
	$a\sum_{s=1}^\infty 2^{-s/(n-1)}<r$.
	In increasing order of $|N|$, define
	\begin{equation}\label{eq:initial-radii}
		R_{\{i\}}=0,\quad 1\le i\le k,\qquad
		d_N=a|N|^{-1/(n-1)}\sum_{i\in N}(z_i+1/k),\qquad
		R_N=R_{N_1}+R_{N_2}+d_N/2,\quad N\in\mathcal V.
	\end{equation}
	The term $1/k$ ensures that $d_N>0$ even if $z_i=0$ for all $i\in N$.
	Define the initial centers by
	\begin{equation}\label{eq:initial-centers}
		Q_i^0(v,z)=P+\sum_{\substack{N\in\mathcal V\\i\in N_1}}(R_N-R_{N_1})v_N
		-\sum_{\substack{N\in\mathcal V\\i\in N_2}}(R_N-R_{N_2})v_N,
		\qquad 1\le i\le k.
	\end{equation}
	
	\begin{lemma}\label{lem:initial}
		The centers $Q_i^0=Q_i^0(v,z)$ in \eqref{eq:initial-centers}
		depend continuously on $(v,z)$ and lie in $B_r(P)$.
		For every $N\in\mathcal V$,
		\[
		|Q_i^0-Q_j^0|\ge (Q_i^0-Q_j^0)\cdot v_N\ge d_N>0,
		\qquad i\in N_1,\quad j\in N_2.
		\]
		Moreover, there is a constant $C$ depending only on $n$ and $r$ such that
		\[
		\sum_{1\le i<j\le k}
		\frac{(z_i z_j)^{(n-2)/4}}
		{|Q_i^0(v,z)-Q_j^0(v,z)|^{n-2}}
		\le Ck^{n/2}.
		\]
	\end{lemma}
	
	\begin{proof}
		Continuity follows from \eqref{eq:initial-radii} and
		\eqref{eq:initial-centers}. To show that $Q_i^0\in B_r(P)$ for $1\le i\le k$, we first
		prove that $R_{\{1,\ldots,k\}}<r$.
		Summing \eqref{eq:initial-radii} over $N\in\mathcal V$, we obtain
		\[
		\frac12\sum_{N\in\mathcal V}d_N
		=\sum_{N\in\mathcal V}(R_N-R_{N_1}-R_{N_2})
		=R_{\{1,\ldots,k\}},
		\]
		since every member of $\mathcal V$ except $\{1,\ldots,k\}$
		is a half of exactly one larger member and $R_{\{i\}}=0$.
		Fix $1\le s\le m$. By the construction of $\mathcal V$,
		the members $N\in\mathcal V$ with $|N|=2^s$ are pairwise disjoint
		and their union is $\{1,\ldots,k\}$. Hence, by
		\eqref{eq:initial-radii} and \eqref{eq:initial-parameters},
		\[
		\sum_{\substack{N\in\mathcal V\\|N|=2^s}}d_N
		=a2^{-s/(n-1)}
		\sum_{\substack{N\in\mathcal V\\|N|=2^s}}
		\sum_{i\in N}(z_i+1/k)
		=a2^{-s/(n-1)}\sum_{i=1}^k(z_i+1/k)
		=2a2^{-s/(n-1)}.
		\]
		Summing over $1\le s\le m$ and using the choice of $a$, we obtain
		\[
		R_{\{1,\ldots,k\}}
		=\frac12\sum_{N\in\mathcal V}d_N
		=\frac12\sum_{s=1}^m\sum_{\substack{N\in\mathcal V\\|N|=2^s}}d_N
		=a\sum_{s=1}^m2^{-s/(n-1)}<r.
		\]
		Fix $1\le i\le k$. We show that for $N=\{i\}$ and every
		$N\in\mathcal V$ containing $i$,
		\begin{equation}\label{eq:initial-sum}
			\sum_{\substack{M\in\mathcal V\\M\subseteq N,\ i\in M_1}}
			(R_M-R_{M_1})
			+\sum_{\substack{M\in\mathcal V\\M\subseteq N,\ i\in M_2}}
			(R_M-R_{M_2})=R_N.
		\end{equation}
		For $N=\{i\}$, both sums are empty and $R_{\{i\}}=0$.
		For $N\in\mathcal V$ containing $i$, let
		$
		\{i\}=M^{(0)}\subsetneq M^{(1)}\subsetneq\cdots
		\subsetneq M^{(s)}=N,
		$
		where $M^{(1)},\ldots,M^{(s)}$ are all the members of
		$\mathcal V$ containing $i$ and contained in $N$.
		By the construction of $\mathcal V$, $M^{(l-1)}$ is the
		half of $M^{(l)}$ containing $i$ for $1\le l\le s$.
		Thus the left-hand side of \eqref{eq:initial-sum} equals
		\[
		\sum_{l=1}^s(R_{M^{(l)}}-R_{M^{(l-1)}})
		=R_N-R_{\{i\}}=R_N.
		\]
		By \eqref{eq:initial-centers}, $|v_M|=1$ and
		\eqref{eq:initial-sum} with $N=\{1,\ldots,k\}$, we obtain
		\[
		|Q_i^0-P|
		\le\sum_{\substack{M\in\mathcal V\\i\in M_1}}(R_M-R_{M_1})
		+\sum_{\substack{M\in\mathcal V\\i\in M_2}}(R_M-R_{M_2})
		=R_{\{1,\ldots,k\}}<r,\qquad 1\le i\le k.
		\]
		\par
		For $1\le i<j\le k$, by \eqref{eq:initial-centers}, we have
		\[
		\begin{aligned}
			Q_i^0-Q_j^0
			&=\sum_{\substack{M\in\mathcal V\\i\in M_1}}(R_M-R_{M_1})v_M
			-\sum_{\substack{M\in\mathcal V\\i\in M_2}}(R_M-R_{M_2})v_M -\sum_{\substack{M\in\mathcal V\\j\in M_1}}(R_M-R_{M_1})v_M
			+\sum_{\substack{M\in\mathcal V\\j\in M_2}}(R_M-R_{M_2})v_M.
		\end{aligned}
		\]
		Let $N$ be the smallest member of $\mathcal V$ containing both
		$i$ and $j$. Then $i\in N_1$ and $j\in N_2$. For $M\supsetneq N$, the corresponding terms
		cancel since $i$ and $j$ belong to the same half of $M$.
		For $M=N$, their sum is
		$\big[(R_N-R_{N_1})+(R_N-R_{N_2})\big]v_N$.
		For $M\subsetneq N$, we have $M\subseteq N_1$ if $i\in M$
		and $M\subseteq N_2$ if $j\in M$. Thus, by the triangle
		inequality, $|v_M|=1$ and \eqref{eq:initial-sum},
		\[
		\begin{aligned}
			&\big|Q_i^0-Q_j^0-\big[(R_N-R_{N_1})+(R_N-R_{N_2})\big]v_N\big|\\
			&\le\sum_{l=1}^2\sum_{\substack{M\in\mathcal V\\M\subseteq N_1,\ i\in M_l}}
			(R_M-R_{M_l})
			+\sum_{l=1}^2\sum_{\substack{M\in\mathcal V\\M\subseteq N_2,\ j\in M_l}}
			(R_M-R_{M_l})
			=R_{N_1}+R_{N_2}.
		\end{aligned}
		\]
		Taking the scalar product with $v_N$ and using $|v_N|=1$
		and \eqref{eq:initial-radii}, we obtain
		\[
		\begin{aligned}
			|Q_i^0-Q_j^0|
			\ge (Q_i^0-Q_j^0)\cdot v_N\ge (R_N-R_{N_1})+(R_N-R_{N_2})-R_{N_1}-R_{N_2}
			=2(R_N-R_{N_1}-R_{N_2})=d_N>0.
		\end{aligned}
		\]
		In particular, the centers are pairwise distinct.
		
		For each $N\in\mathcal V$, since $(n-2)/2>1$, we have
		$\sum_{i\in N_l}z_i^{(n-2)/4}
		\le(\sum_{i\in N_l}\sqrt{z_i})^{(n-2)/2}$ for $l=1,2$.
		Moreover, by $2\sqrt{z_i/k}\le z_i+1/k$ and \eqref{eq:initial-radii},
		\[
		\sum_{i\in N}\sqrt{z_i}
		\le\frac{\sqrt k}{2}\sum_{i\in N}(z_i+1/k)
		=\frac{\sqrt k}{2a}|N|^{1/(n-1)}d_N.
		\]
		Using $|Q_i^0-Q_j^0|\ge d_N$ for $i\in N_1$ and $j\in N_2$,
		we obtain
		\[
		\begin{aligned}
			\sum_{i\in N_1}\sum_{j\in N_2}
			\frac{(z_i z_j)^{(n-2)/4}}{|Q_i^0-Q_j^0|^{n-2}}
			&\le d_N^{2-n}
			\Big(\sum_{i\in N_1}z_i^{(n-2)/4}\Big)
			\Big(\sum_{j\in N_2}z_j^{(n-2)/4}\Big)\\
			&\le d_N^{2-n}\Big(\sum_{i\in N}\sqrt{z_i}\Big)^{n-2}
			\le (2a)^{2-n}k^{(n-2)/2}|N|^{(n-2)/(n-1)}.
		\end{aligned}
		\]
		As shown above, for each $i<j$ there is a unique $N\in\mathcal V$
		such that $i\in N_1$ and $j\in N_2$. Since there are $k/2^s$
		members of $\mathcal V$ of size $2^s$, summing over
		$N\in\mathcal V$ gives
		\[
		\begin{aligned}
			\sum_{1\le i<j\le k}
			\frac{(z_i z_j)^{(n-2)/4}}{|Q_i^0-Q_j^0|^{n-2}}
			&=\sum_{N\in\mathcal V}\sum_{i\in N_1}\sum_{j\in N_2}
			\frac{(z_i z_j)^{(n-2)/4}}{|Q_i^0-Q_j^0|^{n-2}}\\
			&\le Ck^{(n-2)/2}\sum_{s=1}^m\frac{k}{2^s}\,2^{s(n-2)/(n-1)}
			=Ck^{n/2}\sum_{s=1}^m2^{-s/(n-1)}\le Ck^{n/2}.
		\end{aligned}
		\]
	\end{proof}
	
	We next estimate the terminal energy when the scales are equal
	and the centers lie in order on a line parallel to the last
	coordinate axis.
	
	\begin{lemma}\label{lem:terminal}
		For $x\in\R^n$, write $\widehat x=(x_1,\ldots,x_{n-1})$.
		Let $k\ge2$ and suppose that 
		$(\Lambda,Q)\in\mathcal P_k$ satisfies $\mathcal I_k(\Lambda,Q)>kE_0$,
		$\Lambda_1=\cdots=\Lambda_k$,
		$\widehat Q_1=\cdots=\widehat Q_k$ and
		$Q_{1,n}<\cdots<Q_{k,n}$.
		Then there exists a constant $C_1>0$, independent of $k$,
		$\Lambda$ and $Q$, such that
		\begin{equation}\label{flow:end}
			k^{n/(n-4)}D\le C_1,\qquad
			k^{n/(n-4)}\bigl(\mathcal I_k(\Lambda,Q)-kE_0\bigr)\le C_1.
		\end{equation}
	\end{lemma}
	
	\begin{proof}
		Since $\Lambda_1=\cdots=\Lambda_k$, we have
		$\Lambda_i^2=D/k$ for $1\le i\le k$ by \eqref{eq:totals}.
		By the choice of $\varepsilon_0$ at the beginning of this
		section, we obtain from
		\eqref{an:parameters}, \eqref{eq:totals} and \eqref{eq:parameter-space}
		that $
		(D/k)/(2D/k+|Q_i-Q_{i+1}|^2)
		=\varepsilon_{i,i+1}^{2/(n-2)}
		\le\varepsilon^{2/(n-2)}
		<\varepsilon_0^{2/(n-2)}\le 1/4
		$
		for $1\le i\le k-1$.
		Thus $2D/k\leq |Q_i-Q_{i+1}|^2$, and hence
		\[
		\varepsilon_{i,i+1}
		=\bigl((D/k)/(2D/k+|Q_i-Q_{i+1}|^2)\bigr)^{(n-2)/2}
		\ge\bigl(D/(2k)\bigr)^{(n-2)/2}
		|Q_i-Q_{i+1}|^{2-n}.
		\]
		Since $\widehat Q_1=\cdots=\widehat Q_k$ and $Q_{1,n}<\cdots<Q_{k,n}$,
		we have
		\[
		\sum_{i=1}^{k-1}|Q_i-Q_{i+1}|
		=\sum_{i=1}^{k-1}(Q_{i+1,n}-Q_{i,n})
		=Q_{k,n}-Q_{1,n}\le\operatorname{diam}(\Om).
		\]
		By \eqref{eq:positivity}, \eqref{eq:totals} and Jensen's inequality
		applied to the convex function $s\longmapsto s^{2-n}$ on $(0,\infty)$,
		we obtain
		\[
		\begin{aligned}
			CD\ge S
			\ge\sum_{i=1}^{k-1}\varepsilon_{i,i+1}
			&\ge \bigl(D/(2k)\bigr)^{(n-2)/2}
			\sum_{i=1}^{k-1}|Q_i-Q_{i+1}|^{2-n}\\
			&\ge\bigl(D/(2k)\bigr)^{(n-2)/2}
			(k-1)^{n-1}\Bigl(\sum_{i=1}^{k-1}|Q_i-Q_{i+1}|\Bigr)^{2-n}
			\ge  C^{-1}k^{n/2}D^{(n-2)/2}.
		\end{aligned}
		\]
		Dividing by $D$ gives $D^{(n-4)/2}\le Ck^{-n/2}$,
		and hence $D\le Ck^{-n/(n-4)}$.
		Together with \eqref{eq:positivity}, this proves \eqref{flow:end}.
	\end{proof}
	
	\subsection{Proof of Theorem~\ref{thm:main} by Brouwer degree}\label{sec:degree}
	
	\begin{proof}
		Let $k=2^m$ and take $D_0=t_0k^{-n/(n-4)}$ in \eqref{eq:initial-scales},
		where $0<t_0<1$ will be fixed below. For $(v,z)$ satisfying
		\eqref{eq:initial-parameters} with $z_i>0$ for $1\le i\le k$, take
		$\Lambda_i=\Lambda_i^0$ and $Q_i=Q_i^0(v,z)$, given in
		\eqref{eq:initial-scales} and \eqref{eq:initial-centers}.
		Then
		\[
		D=\sum_{i=1}^k\Lambda_i^2
		=D_0\sum_{i=1}^k z_i=D_0,\qquad
		\Lambda_i\Lambda_j=D_0\sqrt{z_i z_j}.
		\]
		Since $L_{ij}\ge |Q_i-Q_j|$ and $\Lambda_i\Lambda_j=D\sqrt{z_i z_j}$,
		it follows from \eqref{an:parameters} and Lemma~\ref{lem:initial} that
		\[
		\sum_{1\le i<j\le k}\varepsilon_{ij}
		\le D^{(n-2)/2}\sum_{1\le i<j\le k}
		\frac{(z_i z_j)^{(n-2)/4}}{|Q_i-Q_j|^{n-2}}
		\le Ck^{n/2}D^{(n-2)/2}
		=Ct_0^{(n-4)/2}D.
		\]
		Moreover, $Q_i\in B_r(P)$ gives $h_i\ge\dist(P,\bd)-r>0$, so
		\eqref{an:self-image} yields
		$\sum_{i=1}^k\bar\varepsilon_{ii}\le C\sum_{i=1}^k\Lambda_i^{n-2}
		\le CD^{(n-2)/2}$. Since $D=D_0\le t_0$, by \eqref{an:reflection-interaction}
		and \eqref{eq:totals}, we have
		$
		S
		\le C\sum_{1\le i<j\le k}\varepsilon_{ij}
		+\frac12\sum_{i=1}^k\bar\varepsilon_{ii}
		\le Ct_0^{(n-4)/2}D+CD^{(n-2)/2}
		\le Ct_0^{(n-4)/2}D.
		$
		Consequently, for sufficiently large $k$,
		$\varepsilon=D+S\le CD<\varepsilon_0$ uniformly for all $(v,z)$
		satisfying \eqref{eq:initial-parameters} with $z_i>0$ for
		$1\le i\le k$. Thus $(\Lambda,Q)\in\mathcal P_k$, and
		\eqref{an:expansion} gives
		\[
		\mathcal I_k(\Lambda,Q)-kE_0
		\ge\bigl(A\mu-Ct_0^{(n-4)/2}-C_\mu D^\kappa\bigr)D,
		\]
		where $C$ and $C_\mu$ are independent of $t_0$, $k$ and $(v,z)$.
		Fix $0<t_0<1$ so small that $Ct_0^{(n-4)/2}\le A\mu/4$.
		Since $D=t_0k^{-n/(n-4)}$, we have
		$C_\mu D^\kappa\le A\mu/4$ for all sufficiently large $k$. Thus
		\begin{equation}\label{flow:start}
			(\Lambda,Q)\in\mathcal P_k,\qquad
			D(\Lambda)=D_0=t_0k^{-n/(n-4)},\qquad
			k^{n/(n-4)}\bigl(\mathcal I_k(\Lambda,Q)-kE_0\bigr)
			\ge\tfrac12 A\mu t_0.
		\end{equation}
		
		Set $c_1=\tfrac12 A\mu t_0$ and let $C_1$ be the constant in
		Lemma~\ref{lem:terminal}, enlarged if necessary so that $C_1>c_1$.
		Fix $k=2^m$ as in~\ref{ass:flow} sufficiently large for
		\eqref{flow:start} and Proposition~\ref{prop:flow} to hold.
		Since $0<D_0<k^{-n/(n-4)}$, Proposition~\ref{prop:flow} gives
		$T$, $\eta_T$ and $\mathcal Y$.
		For each $(v,z)$ satisfying \eqref{eq:initial-parameters}
		with $z_i>0$ for $1\le i\le k$, the initial configuration
		satisfies \eqref{flow:data} by \eqref{flow:start}.
		Denote the corresponding solution of \eqref{flow:ode} by
		$(\lambda(t,v,z),q(t,v,z))$, so that
		\begin{equation}\label{eq:deformation-initial}
			(\partial_t\lambda,\partial_t q)=\mathcal Y(\lambda,q),\qquad
			\lambda_i(0,v,z)=\sqrt{D_0z_i},\quad
			q_i(0,v,z)=Q_i^0(v,z),\quad 1\le i\le k.
		\end{equation}
		By \eqref{eq:initial-scales} and Lemma~\ref{lem:initial},
		the initial data depend continuously on $(v,z)$.
		Since $T$ and $\mathcal Y$ are the same for all $(v,z)$,
		Proposition~\ref{prop:flow} gives the continuity of
		$(\lambda,q)$ in $(t,v,z)$.
		
		\smallskip
		\noindent\textit{Step 1. Selection of a trajectory by Brouwer degree.}
		We prove that there exists a pair $(v,z)$ satisfying
		\eqref{eq:initial-parameters} with $z_i>0$ for $1\le i\le k$
		such that the solution of \eqref{eq:deformation-initial}
		satisfies, at $t=T$,
		\begin{equation}\label{eq:ordered-endpoint}
			\lambda_1(T)=\cdots=\lambda_k(T),\qquad
			\widehat q_1(T)=\cdots=\widehat q_k(T),\qquad
			q_{1,n}(T)<\cdots<q_{k,n}(T).
		\end{equation}
		
		For $y=(y_1,\ldots,y_{k-1})\in(\R^n)^{k-1}$ satisfying
		$y_i\ne0$ for $1\le i\le k-1$ and
		$\sum_{i=1}^{k-1}|y_i|<1$, set
		\[
		z_i=|y_i|,\qquad v_{N(i)}=\frac{y_i}{|y_i|}
		\quad\text{for }1\le i\le k-1,\qquad
		z_k=1-\sum_{i=1}^{k-1}|y_i|.
		\]
		By the bijection $i\longmapsto N(i)$ in Subsection~\ref{sec:initial},
		this defines $v_N$ for every $N\in\mathcal V$.
		For each such $y$, let $(\lambda(t),q(t))=(\lambda(t,v,z),q(t,v,z))$
		be the solution of \eqref{eq:deformation-initial} corresponding
		to these parameters.
		For $0\le t\le T$, define
		\[
		\Psi_t(y)=\left(
		\lambda_1(t)^2-\frac{D(\lambda(t))}k,\ldots,
		\lambda_{k-1}(t)^2-\frac{D(\lambda(t))}k,
		\widehat q_1(t)-\widehat q_2(t),\ldots,
		\widehat q_{k-1}(t)-\widehat q_k(t)
		\right)\in\R^{n(k-1)}.
		\]
		Since $(v,z)$ depends continuously on $y$ and the solution of
		\eqref{eq:deformation-initial} is continuous in $(t,v,z)$,
		$\Psi_t(y)$ is continuous in $(t,y)$.
		If $\Psi_t(y)=0$, then $\lambda_i(t)^2=D(\lambda(t))/k$
		for $1\le i\le k-1$. By \eqref{eq:totals}, we also have
		\[
		\lambda_k(t)^2=D(\lambda(t))-\sum_{i=1}^{k-1}\lambda_i(t)^2
		=D(\lambda(t))-\frac{k-1}{k}D(\lambda(t))=\frac{D(\lambda(t))}k.
		\]
		Since $\lambda_i(t)>0$ for $1\le i\le k$ by
		Proposition~\ref{prop:flow}\,\ref{it:flow-admissible},
		we conclude that $\Psi_t(y)=0$ if and only if
		$\lambda_1(t)=\cdots=\lambda_k(t)$ and
		$\widehat q_1(t)=\cdots=\widehat q_k(t)$.
		
		For $0\le t\le T$, define the bounded open set
		\[
		\mathcal O_t:=\left\{y\in(\R^n)^{k-1}\ \middle|\
		|y_i|>\frac{\eta_T}{D_0}\ \text{for }1\le i\le k-1,\quad
		\sum_{i=1}^{k-1}|y_i|<1-\frac{\eta_T}{D_0},\quad
		q_{1,n}(t)<\cdots<q_{k,n}(t)
		\right\}.
		\]
		We first show that $0\notin\Psi_t(\partial\mathcal O_t)$
		for $0\le t\le T$. Suppose that $\Psi_t(y)=0$ and that the
		inequalities defining $\mathcal O_t$ hold with equality allowed.
		Equality in either of the first two bounds would give
		$D_0z_i=\eta_T$ for some $1\le i\le k$, since
		$z_i=|y_i|$ for $1\le i\le k-1$ and
		$z_k=1-\sum_{i=1}^{k-1}|y_i|$.
		By Proposition~\ref{prop:flow}\,\ref{it:flow-constant},
		\eqref{eq:deformation-initial} and \eqref{flow:start},
		we would then have $\lambda_i(t)^2=\lambda_i(0)^2=\eta_T$
		and $D(\lambda(t))=D(\lambda(0))=D_0$, whereas $\Psi_t(y)=0$ gives
		\[
		\lambda_i(t)^2=\frac{D(\lambda(t))}k=\frac{D_0}k
		>\frac{e^{-4T}D_0}{4k}=\eta_T,
		\]
		a contradiction.
		If $q_{i,n}(t)=q_{i+1,n}(t)$ for some $1\le i\le k-1$,
		then, since $\Psi_t(y)=0$ implies
		$\widehat q_i(t)=\widehat q_{i+1}(t)$, we have
		$q_i(t)=q_{i+1}(t)$.
		Moreover, $\lambda_i(t)=\lambda_{i+1}(t)$ since $\Psi_t(y)=0$.
		Hence, by \eqref{an:parameters} and \eqref{eq:totals},
		\[
		\varepsilon(\lambda(t),q(t))\ge\varepsilon_{i,i+1}(\lambda(t),q(t))
		=\left(\frac{\lambda_i(t)\lambda_{i+1}(t)}
		{\lambda_i(t)^2+\lambda_{i+1}(t)^2+|q_i(t)-q_{i+1}(t)|^2}\right)^{(n-2)/2}
		=2^{-(n-2)/2},
		\]
		contrary to Proposition~\ref{prop:flow}\,\ref{it:flow-admissible}.
		Thus $0\notin\Psi_t(\partial\mathcal O_t)$.
		Moreover, the set
		\[
		\left\{(t,y)\in[0,T]\times(\R^n)^{k-1}\ \middle|\
		y\in\mathcal O_t,\ \Psi_t(y)=0\right\}
		\]
		is bounded since $0\le t\le T$ and $\sum_{i=1}^{k-1}|y_i|<1$.
		Let $(t,y)$ be the limit of a sequence in this set.
		Then $t\in[0,T]$ and
		$
		|y_i|\ge\frac{\eta_T}{D_0}\ \text{for }1\le i\le k-1,\
		\sum_{i=1}^{k-1}|y_i|\le1-\frac{\eta_T}{D_0}.
		$
		Since $\eta_T/D_0>0$, the limit $y$ still belongs to the domain
		of $\Psi_t$. By continuity in $(t,y)$, we have $\Psi_t(y)=0$ and
		$q_{1,n}(t)\le\cdots\le q_{k,n}(t)$.
		The preceding argument excludes equality in each of the
		inequalities defining $\mathcal O_t$, so $y\in\mathcal O_t$.
		Thus the set is closed and hence compact.
		
		We next show that $\deg(\Psi_0,\mathcal O_0,0)=\pm1$.
		By \eqref{eq:deformation-initial} and \eqref{eq:initial-scales},
		$q_i(0)=Q_i^0$ for $1\le i\le k$ and $D(\lambda(0))=D_0$.
		For $0\le s\le1$, define $H_s\colon\overline{\mathcal O_0}\to\R^{n(k-1)}$ by
		\[
		\begin{aligned}
			H_s(y)=\Bigl(
			D_0\bigl(|y_1|-\tfrac1k\bigr),\ldots,
			D_0\bigl(|y_{k-1}|-\tfrac1k\bigr),(1-s)(\widehat Q_1^0-\widehat Q_2^0)+s\widehat y_1,\ldots,
			(1-s)(\widehat Q_{k-1}^0-\widehat Q_k^0)
			+s\widehat y_{k-1}\Bigr).
		\end{aligned}
		\]
		Since $z_i\ge\eta_T/D_0>0$ for $1\le i\le k$ on
		$\overline{\mathcal O_0}$, the parameters $(v,z)$ depend
		continuously on $y$ there. Hence $H_s(y)$ is continuous in
		$(s,y)$ by Lemma~\ref{lem:initial}, and $H_0=\Psi_0$.
		Suppose that $H_s(y)=0$ for some $y\in\overline{\mathcal O_0}$.
		The first $k-1$ equations give
		\[
		0=\lambda_i(0)^2-\frac{D(\lambda(0))}{k}
		=D_0\Bigl(|y_i|-\frac1k\Bigr)
		\quad\text{for }1\le i\le k-1.
		\]
		Thus $z_i=|y_i|=1/k$ for $1\le i\le k-1$ and
		$z_k=1-\sum_{i=1}^{k-1}|y_i|=1/k$.
		Since $\eta_T/D_0=e^{-4T}/(4k)<1/k$, the first two inequalities
		defining $\mathcal O_0$ are strict.
		If $Q_{i,n}^0=Q_{i+1,n}^0$ for some $1\le i\le k-1$, then
		Lemma~\ref{lem:initial} with $N=N(i)$ gives
		$
		(\widehat Q_i^0-\widehat Q_{i+1}^0)\cdot\widehat v_{N(i)}
		=(Q_i^0-Q_{i+1}^0)\cdot v_{N(i)}\ge d_{N(i)}>0.
		$
		In particular, $\widehat v_{N(i)}\ne0$. Since
		$\widehat y_i=|y_i|\widehat v_{N(i)}$, we obtain
		\[
		\bigl[(1-s)(\widehat Q_i^0-\widehat Q_{i+1}^0)+s\widehat y_i\bigr]
		\cdot\widehat v_{N(i)}
		\ge (1-s)d_{N(i)}+s|y_i||\widehat v_{N(i)}|^2>0,
		\]
		contrary to $H_s(y)=0$. Hence $0\notin H_s(\partial\mathcal O_0)$
		for every $0\le s\le1$.
		
		At $s=1$, the remaining equations are $\widehat y_i=0$ for
		$1\le i\le k-1$. Together with $|y_i|=1/k$, this gives
		$y_i=\pm e_n/k$, where $e_n$ is the last coordinate vector
		in $\R^n$. Then Lemma~\ref{lem:initial}
		and $v_{N(i)}=y_i/|y_i|$ give
		\[
		0<d_{N(i)}\le (Q_i^0-Q_{i+1}^0)\cdot v_{N(i)}
		=(Q_{i,n}^0-Q_{i+1,n}^0)\frac{y_{i,n}}{|y_i|}
		\quad\text{for }1\le i\le k-1.
		\]
		Thus $Q_{i,n}^0<Q_{i+1,n}^0$ if and only if $y_i=-e_n/k$.
		The unique zero of $H_1$ in $\mathcal O_0$ is therefore given
		by $y_i=-e_n/k$ for $1\le i\le k-1$.
		At this zero, $\nabla_{y_i}|y_i|=y_i/|y_i|=-e_n$.
		With the variables ordered as
		$y_{1,n},\ldots,y_{k-1,n},\widehat y_1,\ldots,\widehat y_{k-1}$,
		we obtain
		\[
		DH_1(y)=
		\begin{pmatrix}
			-D_0I_{k-1}&0\\
			0&I_{(n-1)(k-1)}
		\end{pmatrix}.
		\]
		Since $D_0>0$, this matrix is invertible. By homotopy invariance
		and the formula for the Brouwer degree at a regular value,
		$\deg(\Psi_0,\mathcal O_0,0)=\deg(H_1,\mathcal O_0,0)=\pm1$.
		
		Finally, since the inequalities defining $\mathcal O_t$
		are strict and depend continuously on $(t,y)$, the set
		\[
		\mathcal O=\bigl\{(t,y)\in[0,T]\times(\R^n)^{k-1}
		\mid y\in\mathcal O_t\bigr\}
		\]
		is open in $[0,T]\times(\R^n)^{k-1}$.
		As shown above, the map $(t,y)\longmapsto\Psi_t(y)$ is continuous
		on $\mathcal O$ and its zero set in $\mathcal O$ is compact.
		Hence, by the generalized homotopy invariance of the Brouwer
		degree~\cite[Lemma~2.7]{BCFP}, we obtain
		$
		\deg(\Psi_T,\mathcal O_T,0)
		=\deg(\Psi_0,\mathcal O_0,0)=\pm1.
		$
		Thus there exists $y\in\mathcal O_T$ such that $\Psi_T(y)=0$.
		By the definitions of $\mathcal O_T$ and $\Psi_T$, the
		corresponding initial parameters $(v,z)$ satisfy
		\eqref{eq:initial-parameters} with $z_i>0$ for $1\le i\le k$,
		and the solution of \eqref{eq:deformation-initial} satisfies
		\eqref{eq:ordered-endpoint}.
		
		\smallskip
		\noindent\textit{Step 2. Completion of the proof.}
		The solution selected in Step~1 starts from data satisfying
		\eqref{flow:data}. By Proposition~\ref{prop:flow}\,\ref{it:flow-admissible},
		$(\lambda(T),q(T))\in\mathcal P_k$. Since the scales are equal at $T$
		by \eqref{eq:ordered-endpoint}, Proposition~\ref{prop:flow}\,\ref{it:flow-lower}
		and $C_1>0$ imply $k^{n/(n-4)}\bigl(\mathcal I_k(\lambda(T),q(T))-kE_0\bigr)>C_1>0.$
		On the other hand, by \eqref{eq:ordered-endpoint} and
		Lemma~\ref{lem:terminal}, we have
		$
		k^{n/(n-4)}\bigl(\mathcal I_k(\lambda(T),q(T))-kE_0\bigr)
		\le C_1,
		$
		a contradiction. Thus~\ref{ass:flow} is false.
		Hence, for every sufficiently large $k=2^m$,
		there exist $1\le j_k\le k$ and a critical point
		$(\Lambda^{(k)},Q^{(k)})\in\mathcal P_{j_k}$
		of $\mathcal I_{j_k}$ satisfying \eqref{flow:critical}.
		By Proposition~\ref{prop:reduction}, the corresponding
		$u_k=W+\phi$ is a nonconstant positive solution of
		\eqref{eq:main}.
		
		It remains to show that $j_k\to\infty$.
		Suppose otherwise. Passing to a subsequence, we may assume
		that $j_k=j_0$ is fixed.
		By \eqref{flow:critical}, we have
		$D(\Lambda^{(k)})\le2k^{-n/(n-4)}\log k\to0$ and
		$S(\Lambda^{(k)},Q^{(k)})\le C_2D(\Lambda^{(k)})$.
		Thus we may apply \eqref{cap:joint} from Step~4 of the proof of
		Proposition~\ref{prop:cap} with $j_0$ centers and $k$ unchanged.
		For $1\le i\le j_0$, let $\tau_i^{(k)}$ be given by
		\eqref{cap:rates} with $\Lambda=\Lambda^{(k)}$.
		Since $(\Lambda^{(k)},Q^{(k)})$ is a critical point of
		$\mathcal I_{j_0}$, the derivative in \eqref{cap:joint} vanishes.
		The second sum on the left of \eqref{cap:joint} is nonnegative
		by \eqref{cap:rates}, and $\alpha A\mu>0$ is independent of $k$.
		Hence
		\[
		\sum_{i=1}^{j_0}\tau_i^{(k)}(\Lambda_i^{(k)})^2
		=o\bigl(D(\Lambda^{(k)})\bigr).
		\]
		After relabeling, we may assume that
		$\Lambda_1^{(k)}=\max_{1\le i\le j_0}\Lambda_i^{(k)}$.
		Since $D(\Lambda^{(k)})\le j_0(\Lambda_1^{(k)})^2$
		and $j_0$ is fixed, \eqref{cap:rates} gives, for sufficiently large $k$,
		\[
		\tau_1^{(k)}
		\ge\frac{n-4}{n-2}-\frac{\log j_0}{\log k}
		\ge\frac{n-4}{2(n-2)}.
		\]
		As all $\tau_i^{(k)}$ are nonnegative, we obtain
		\[
		o\bigl(D(\Lambda^{(k)})\bigr)=\sum_{i=1}^{j_0}\tau_i^{(k)}(\Lambda_i^{(k)})^2
		\ge\tau_1^{(k)}(\Lambda_1^{(k)})^2
		\ge\frac{n-4}{2(n-2)j_0}D(\Lambda^{(k)}),
		\]
		a contradiction. Thus $j_k\to\infty$.
		Finally, \eqref{eq:totals} and \eqref{flow:critical} give
		$\varepsilon(\Lambda^{(k)},Q^{(k)})\le(1+C_2)D(\Lambda^{(k)})$.
		Hence, by \eqref{eq:reduced}, \eqref{an:expansion} and
		\eqref{flow:critical},
		\[
		\big|J_\mu(u_k)-j_kE_0\big|
		=\big|\mathcal I_{j_k}(\Lambda^{(k)},Q^{(k)})-j_kE_0\big|
		\le C_\mu D(\Lambda^{(k)})
		\le2C_\mu k^{-n/(n-4)}\log k\to0.
		\]
		Since $E_0>0$, we conclude that $J_\mu(u_k)\to+\infty$.
	\end{proof}
	
	\appendix
	\refstepcounter{section}
	\section*{Appendix}\label{app:variations}
	\addcontentsline{toc}{section}{Appendix}
	
	\begin{proof}[Proof of Lemma~\ref{lem:variations}]
		\ref*{it:varprofiles} For a variation as in \eqref{an:variations},
		extend $X$ across $\bd$ by
		\begin{equation}\label{an:extension}
			X(F(x))=DF(x)X(x),\qquad x\in\Om,\quad h(x)<4h_0.
		\end{equation}
		If $x\in\bd$, then $F(\Phi(t,x))=\Phi(t,x)$, whence
		$DF(x)X(x)=X(x)$. The extension is continuous across $\bd$
		and has uniformly bounded first derivatives on either side.
		It is therefore uniformly Lipschitz. In particular,
		\begin{equation}\label{an:velocity}
			|X(x)-X(Q_i)|\le C|x-Q_i|,\qquad
			|DF(x)X(x)-X(Q_i)|\le C|F(x)-Q_i|.
		\end{equation}
		
		Since $\dot\Lambda_i(0)=\tau_i\Lambda_i$ and $\dot Q_i(0)=X(Q_i)$,
		differentiating \eqref{an:varied-profiles} along a curve $y(t)$
		with $y(0)=y$ gives
		\begin{equation}\label{an:profile-derivatives}
			\left.\frac{d}{dt}U_i(t,y(t))\right|_{t=0}
			=\tau_iY_{i0}(y)+\nabla U_i(y)\cdot\bigl(\dot y(0)-X(Q_i)\bigr),
		\end{equation}
		where $Y_{i0}=\Lambda_i\partial_{\Lambda_i}U_i$ by
		\eqref{eq:normalized}. By \eqref{eq:bubble},
		\[
		Y_{i0}(y)=\frac{n-2}{2}\,
		\frac{|y-Q_i|^2-\Lambda_i^2}{\Lambda_i^2+|y-Q_i|^2}\,U_i(y),
		\qquad
		\nabla U_i(y)=-(n-2)\frac{y-Q_i}{\Lambda_i^2+|y-Q_i|^2}\,U_i(y).
		\]
		Taking $y(t)=\Phi(t,x)$ and using \eqref{an:material},
		\eqref{an:velocity} and $|\tau_i|\le1$, we obtain
		\[
		|\dot U_i(0,x)|
		=\big|\tau_iY_{i0}(x)+\nabla U_i(x)\cdot(X(x)-X(Q_i))\big| \le C U_i(x)\left(1+\frac{|x-Q_i|^2}{\Lambda_i^2+|x-Q_i|^2}\right)
		\le C U_i(x).
		\]
		
		For $h(x)<4h_0$, take $y(t)=F(\Phi(t,x))$.
		Then we have $y(0)=x^*$ and $\dot y(0)=DF(x)X(x)$.
		Differentiating the term $\chi(\Phi(t,x))U_i(t,y(t))$ gives
		\begin{equation}\label{app:reflected-derivative}
			\dot{\bar U}_i(0,x)
			={}(\nabla\chi(x)\cdot X(x))U_i(x^*) +\chi(x)\bigl[\tau_iY_{i0}(x^*)+
			\nabla U_i(x^*)\cdot(DF(x)X(x)-X(Q_i))\bigr].
		\end{equation}
		By \eqref{an:velocity}, the expression in brackets is bounded in
		absolute value by $C U_i(x^*)$. Hence
		\begin{equation}\label{app:cutoff}
			|\dot{\bar U}_i(0,x)|\le C\bigl(\chi(x)+|\nabla\chi(x)|\bigr)U_i(x^*).
		\end{equation}
		Since $\nabla\chi$ is supported where $h_0\le h(x)\le2h_0$,
		\eqref{an:reflection-distance} gives the second bound in
		\ref{it:varprofiles}. Outside the support of $\chi$ the derivative vanishes.
		
		\ref*{it:varlengths} Differentiating \eqref{an:parameters} for $i\ne j$ gives
		\[
		\begin{aligned}
			&L_{ij}\dot L_{ij}(0)
			=\tau_i\Lambda_i^2+\tau_j\Lambda_j^2+
			(Q_i-Q_j)\cdot(X(Q_i)-X(Q_j)),\\
			&L_{i^*j}\dot L_{i^*j}(0)
			=\tau_i\Lambda_i^2+\tau_j\Lambda_j^2+
			(Q_i^*-Q_j)\cdot(DF(Q_i)X(Q_i)-X(Q_j)),\quad h_i<4h_0.
		\end{aligned}
		\]
		By \eqref{an:velocity}
		with $x=Q_i$ and index $j$, the last terms are bounded in absolute
		value by $C|Q_i-Q_j|^2$ and $C|Q_i^*-Q_j|^2$, respectively.
		The right-hand sides are therefore bounded by $CL_{ij}^2$ and
		$CL_{i^*j}^2$. Division by the corresponding lengths proves the
		last two estimates.
	\end{proof}
	
	\begin{proof}[Proof of Lemma~\ref{lem:linearerror}]
		\ref*{it:defect} For $h(x)<2h_0$, \eqref{an:profiles} and $-\Delta U_i=U_i^p$ give
		\[
		\begin{aligned}
			&-\Delta\bar U_i(x)=\chi(x)U_i(x^*)^p
			-\chi(x)\sum_{a,b=1}^n(DF(x)DF(x)^{\mathsf T}-I_n)_{ab}
			\frac{\partial^2 U_i}{\partial x_a\,\partial x_b}(x^*)\\
			&\qquad\qquad\qquad{}-\chi(x)\Delta F(x)\cdot\nabla U_i(x^*)
			-2\nabla\chi(x)\cdot\nabla(U_i\circ F)(x)
			-(\Delta\chi)(x)U_i(x^*).
		\end{aligned}
		\]
		On $\bd$, $DF$ fixes tangent vectors and maps $\nu$ to $-\nu$.
		Hence $DF\,DF^{\mathsf T}=I_n$ on $\bd$. Differentiating along
		$\Phi(t,x)\in\bd$ gives $(X\cdot\nabla)(DF\,DF^{\mathsf T})=0$ there.
		By the mean value theorem and \eqref{an:variations},
		$|DF\,DF^{\mathsf T}-I_n|+|(X\cdot\nabla)(DF\,DF^{\mathsf T})|\le Ch(x)$.
		
		For $m=0,1,2$, differentiating as in \eqref{an:profile-derivatives}
		and using \eqref{an:velocity} and \eqref{eq:bubble}, we obtain
		\[
		\begin{aligned}
			\left|\frac{d}{dt}(D_x^m U_i)(t,F(\Phi(t,x)))\right|_{t=0}
			&\le\Lambda_i|\partial_{\Lambda_i}D^m U_i(x^*)|
			+|DF(x)X(x)-X(Q_i)|\,|D^{m+1}U_i(x^*)|\\
			&\le C\Lambda_i^{(n-2)/2}|x^*-Q_i|^{2-n-m}.
		\end{aligned}
		\]
		The same bound holds for $|D^m U_i(x^*)|$.
		Since $h(x)\le|x^*-Q_i|$, we have
		$h(x)|x^*-Q_i|^{-n}\le |x^*-Q_i|^{1-n}$.
		Thus, by \eqref{an:reflection-distance}, the terms containing
		derivatives of $F$ or $\chi$ and their derivatives along the flow
		are bounded by $C\Lambda_i^{(n-2)/2}(h_i+|x-Q_i|)^{1-n}$.
		Here we used that $h_0\le h(x)\le2h_0$ on the support of $\nabla\chi$.
		Since $(n-2)p=n+2$, the bound for $\chi(x)U_i(x^*)^p$ and its
		derivative is $C\Lambda_i^{(n+2)/2}(h_i+|x-Q_i|)^{-n-2}$.
		For $h(x)\ge2h_0$, both terms on the left of \ref{it:defect} vanish.
		Taking $X=0$, $\tau_i=1$ and $\tau_j=0$ for $j\ne i$ gives
		the estimate for $\Lambda_i\partial_{\Lambda_i}\Delta\bar U_i$.
		
		\ref*{it:linearzero} By testing against $|\varphi|$ and using the triangle
		inequality, we need only estimate $\big\|\sum_{i=1}^k |t_i|f_i\big\|_{-1}$ for $f_i=U_i$
		and for each of the two terms on the right-hand side of \ref{it:defect}.
		Let $u_i=(-\Delta+\mu I)^{-1}f_i$. By
		$\int_\Om f_i u_j\dx=(u_i,u_j)_\mu=\int_\Om f_j u_i\dx$
		and $2|t_it_j|\le |t_i|^2+|t_j|^2$, we obtain
		\[
		\Big\|\sum_{i=1}^k |t_i|f_i\Big\|_{-1}^2
		=\sum_{i=1}^k\sum_{j=1}^k |t_it_j|\int_\Om f_i u_j\dx
		\le\sum_{i=1}^k |t_i|^2\sum_{j=1}^k\int_\Om f_i|u_j|\dx.
		\]
		
		For $f_i=U_i$ and $f_i=\Lambda_i^{(n-2)/2}(h_i+|x-Q_i|)^{1-n}$,
		we have $f_i(x)\le C\Lambda_i^{(n-2)/2}(d_i+|x-Q_i|)^{-a}$
		with $(a,d_i)=(n-2,\Lambda_i)$ and $(n-1,h_i)$, respectively.
		Applying \eqref{an:convolution} with exponents $n-2,a$, scales $0,d_j$
		and centers $x,Q_j$, we deduce from \eqref{an:green} that
		\[
		|u_j(x)|\le C_\mu\Lambda_j^{(n-2)/2}
		\int_{\R^n}\frac{\dd y}{|x-y|^{n-2}(d_j+|y-Q_j|)^a}
		\le\frac{C_\mu\Lambda_j^{(n-2)/2}}{(d_j+|x-Q_j|)^{a-2}}.
		\]
		Since $2a-2\ge2n-6>n$, applying \eqref{an:convolution} again
		with exponents $a,a-2$ and scales $d_i,d_j$ gives
		\[
		\int_\Om f_i|u_j|\dx
		\le C_\mu(\Lambda_i\Lambda_j)^{(n-2)/2}
		(d_i+d_j+|Q_i-Q_j|)^{n+2-2a}.
		\]
		For $f_i(x)=\Lambda_i^{(n+2)/2}(h_i+|x-Q_i|)^{-n-2}$, write
		$\Lambda_i^{(n+2)/2}=\Lambda_i^{(n-2)/2}(\Lambda_i/h_i)^2h_i^2$.
		We apply \eqref{an:convolution} with $(a,b)=(n+2,n-2)$, first
		with scales $h_j,0$ and centers $Q_j,x$ in \eqref{an:green},
		then with scales $h_i,h_j$ and centers $Q_i,Q_j$. This gives
		\[
		\begin{aligned}
			&|u_j(x)|\le C_\mu\Big(\frac{\Lambda_j}{h_j}\Big)^2
			\frac{\Lambda_j^{(n-2)/2}}{(h_j+|x-Q_j|)^{n-2}},\\
			&\int_\Om f_i|u_j|\dx
			\le C_\mu\Big(\frac{\Lambda_i}{h_i}\Big)^2
			\Big(\frac{\Lambda_j}{h_j}\Big)^2
			\frac{(\Lambda_i\Lambda_j)^{(n-2)/2}}{(h_i+h_j+|Q_i-Q_j|)^{n-2}}.
		\end{aligned}
		\]
		For $i=j$, using $\Lambda_i^2\le b_i$, $\Lambda_i^2\le D\le\varepsilon$
		and \eqref{an:height}, we obtain in all three cases
		\[
		\int_\Om f_i|u_i|\dx
		\le C_\mu\bigl[\Lambda_i^4+\Lambda_i^2(\Lambda_i/h_i)^{n-4}
		+(\Lambda_i/h_i)^{n+2}\bigr]
		\le C_\mu\bigl(\varepsilon+\varepsilon^{(n-4)/(n-2)}
		+\varepsilon^{4/(n-2)}\bigr)b_i.
		\]
		For $i\ne j$, $h_i+h_j+|Q_i-Q_j|\ge\Lambda_i+\Lambda_j+|Q_i-Q_j|
		\ge L_{ij}$. By \eqref{an:parameters}, \eqref{an:height} and
		\eqref{an:small} with $\beta=2,4$,
		\[
		\sum_{\substack{1\le j\le k\\j\ne i}}\int_\Om f_i|u_j|\dx
		\le C_\mu\sum_{\substack{1\le j\le k\\j\ne i}}
		\bigl(L_{ij}^4+L_{ij}^2+\varepsilon^{4/(n-2)}\bigr)\varepsilon_{ij}
		\le C_\mu\varepsilon^\kappa b_i.
		\]
		Thus $\sum_{j=1}^k\int_\Om f_i|u_j|\dx\le C_\mu\varepsilon^\kappa b_i$.
		Multiplying by $|t_i|^2$ and summing over $i$ proves \ref{it:linearzero}.
	\end{proof}
	
	\begin{proof}[Proof of Lemma~\ref{lem:matrices}]
		Recall from \eqref{an:modegram} that $M=(M_{lm})_{0\le l,m\le n}$
		is positive definite. By scaling,
		$M_{lm}=\int_{\R^n}Z_{il}Y_{im}\dx$ for every $1\le i\le k$.
		Since $\chi$ and $F$ are independent of the parameters,
		\eqref{an:profiles}, \eqref{eq:normalized}, \eqref{an:modebounds}
		and \eqref{an:reflection-profile} give
		\begin{equation}\label{app:W-derivative}
			\begin{aligned}
				&\partial_{jm}W=\partial_{jm}W_j=Y_{jm}+\partial_{jm}\bar U_j
				=Y_{jm}+\chi(Y_{jm}\circ F),\\
				&|\partial_{jm}\bar U_j|\le C\bar U_j,\qquad
				|\partial_{jm}W|\le CU_j,\qquad 1\le j\le k,\quad 0\le m\le n.
			\end{aligned}
		\end{equation}
		Write the matrix in Lemma~\ref{lem:matrices} as
		$
		\operatorname{diag}(\underbrace{M,\ldots,M}_{k})+E,
		$
		where
		$
		E_{jm,il}
		=\int_\Om Z_{il}\partial_{jm}W\dx
		-\int_\Om(\partial_{jm}Z_{il})v\dx
		-\delta_{ij}M_{lm}.
		$
		
		For $i=j$, by \eqref{app:W-derivative}, \eqref{an:modebounds},
		\eqref{an:exterior}, \eqref{an:self-integral}, \eqref{an:height}
		and the Sobolev inequality,
		\[
		\begin{aligned}
			|E_{im,il}|
			&\le\Big|\int_{\R^n\setminus\Om}Z_{il}Y_{im}\dx\Big|
			+\Big|\int_\Om Z_{il}(\partial_{im}W-Y_{im})\dx\Big|
			+\Big|\int_\Om(\partial_{im}Z_{il})v\dx\Big|\\
			&\le C\int_{\R^n\setminus\Om}U_i^{p+1}\dx
			+C\int_\Om U_i^p\bar U_i\dx
			+C|U_i^p|_{(p+1)/p}|v|_{p+1}\\
			&\le C\left(\frac{\Lambda_i}{h_i}\right)^n
			+C\left(\frac{\Lambda_i}{h_i}\right)^{n-2}
			+C_\mu\norm v_\mu
			\le C_\mu(\varepsilon+\norm v_\mu).
		\end{aligned}
		\]
		For $i\ne j$, since $\partial_{jm}Z_{il}=0$,
		it follows from \eqref{an:modebounds}, \eqref{app:W-derivative},
		\eqref{an:reflection-profile} and \eqref{an:cross} that
		\[
		|E_{jm,il}|
		=\Big|\int_\Om Z_{il}\partial_{jm}W\dx\Big|
		\le C\int_\Om U_i^p(U_j+\bar U_j)\dx
		\le C\int_\Om U_i^pU_j\dx
		\le C\varepsilon_{ij}.
		\]
		For $c\in\R^{k(n+1)}$, write $c_i=(c_{i0},\ldots,c_{in})$
		for $1\le i\le k$.
		Since $2|c_{il}c_{jm}|\le c_{il}^2+c_{jm}^2$ and
		$\varepsilon_{ij}=\varepsilon_{ji}$, \eqref{eq:totals} gives
		\begin{equation}\label{app:matrix-cross}
			\sum_{\substack{1\le i,j\le k\\i\ne j}}
			\sum_{l,m=0}^n |c_{il}c_{jm}|\varepsilon_{ij}
			\le(n+1)\sum_{i=1}^k|c_i|^2
			\sum_{\substack{1\le j\le k\\j\ne i}}\varepsilon_{ij}
			\le(n+1)\varepsilon\norm c_{\ell^2}^2 .
		\end{equation}
		Combining the bounds on $E_{jm,il}$ with \eqref{app:matrix-cross}, we obtain
		\[
		\begin{aligned}
			\big|c^TEc\big|
			\le C_\mu(\varepsilon+\norm v_\mu)
			\sum_{i=1}^k\sum_{l,m=0}^n|c_{il}c_{im}|
			+C_\mu\sum_{\substack{1\le i,j\le k\\i\ne j}}
			\sum_{l,m=0}^n|c_{il}c_{jm}|\varepsilon_{ij}\le C_\mu(\varepsilon+\norm v_\mu)\norm c_{\ell^2}^2.
		\end{aligned}
		\]
		Choose $\varepsilon_0$ and $\rho_0$ so that
		$C_\mu(\varepsilon_0+\rho_0)\le\lambda_{\min}(M)/2$.
		Then
		\[
		c^T\big(\operatorname{diag}(M,\ldots,M)+E\big)c
		\ge\sum_{i=1}^k c_i^TMc_i-\big|c^TEc\big|
		\ge\tfrac12\lambda_{\min}(M)\norm c_{\ell^2}^2.
		\]
		By Cauchy--Schwarz, the matrix is invertible and the $\ell^2$ operator
		norm of its inverse is at most $2/\lambda_{\min}(M)$.
	\end{proof}
	
	\phantomsection\label{app:local-proof}
	\begin{proof}[Proof of Lemma~\ref{lem:local-linear}]
		If the lemma were false, for each integer $s\ge1$ we could choose
		parameters with $\varepsilon<1/s$ and data for which the estimate
		fails with $C_\mu=s$. Both $k$ and $i$ may depend on $s$.
		By linearity of \eqref{an:local-linear}, we may divide $v$, $c_i$
		and $v_i$ by $(\norm{v_i}_\mu^2+|c_i|^2)^{1/2}$.
		Then $\norm{v_i}_\mu+|c_i|\le\sqrt2$, so the sum in parentheses
		in Lemma~\ref{lem:local-linear} is less than $\sqrt2/s$. Thus
		\begin{equation}\label{app:local-normalization}
			\norm{v_i}_\mu^2+|c_i|^2=1,\qquad
			\norm{\mathbf 1_{D_i}\omega_i^2(v-v_i)}_{-1}
			+\sum_{l=0}^n\Big|\int_{D_i}Z_{il}v_i\dx\Big|=o(1).
		\end{equation}
		Since $Z_{il}=\omega_i^2Y_{il}$, writing $v=v_i+(v-v_i)$ in
		\eqref{an:local-linear} gives
		\begin{equation}\label{app:local-weak}
			(v_i,\varphi)_\mu
			=\int_{D_i}\omega_i^2\Big(v_i+\sum_{l=0}^n c_{il}Y_{il}\Big)\varphi\dx
			+o(1)\norm\varphi_\mu,\qquad \varphi\in H^1(\Om).
		\end{equation}
		
		Extend $v_i$ to $\R^n$ with $\norm{v_i}_{H^1(\R^n)}\le C_\mu$ and set
		\[
		\widetilde v_i(y)=\Lambda_i^{(n-2)/2}v_i(Q_i+\Lambda_i y).
		\]
		Since $|\nabla\widetilde v_i|_{2,\R^n}=|\nabla v_i|_{2,\R^n}\le C_\mu$,
		up to a subsequence, $c_i\to d=(d_0,\ldots,d_n)$ and
		\[
		\widetilde v_i\rightharpoonup w_0\quad\text{in }D^{1,2}(\R^n),\qquad
		\widetilde v_i\to w_0\quad\text{in }L^2(\R^n,U^{p-1}\dd y).
		\]
		The strong convergence follows from local compactness in $L^2$
		and H\"older's inequality outside large balls, since $U^{p-1}\in L^{n/2}(\R^n)$.
		By H\"older's inequality, \eqref{an:lost} and \eqref{an:exterior},
		for $a,b\in L^{2^*}(\R^n)$,
		\begin{equation}\label{an:rescaled-tail}
			\Big|\int_{\R^n\setminus D_i}\omega_i^2 ab\dx\Big|
			\le p\Big(\int_{\R^n\setminus D_i}U_i^{p+1}\dx\Big)^{2/n}
			|a|_{2^*,\R^n}|b|_{2^*,\R^n}
			\le C\varepsilon^{1/n}|a|_{2^*,\R^n}|b|_{2^*,\R^n}.
		\end{equation}
		By \eqref{an:modebounds}, $|Y_{il}|_{2^*,\R^n}\le C$.
		Taking $a=v_i$ and $b=Y_{il}$ in \eqref{an:rescaled-tail},
		using \eqref{app:local-normalization} and setting $x=Q_i+\Lambda_i y$,
		we obtain
		\[
		p\int_{\R^n}U^{p-1}Y_l^\infty\widetilde v_i\,\dd y
		=\int_{\R^n}Z_{il}v_i\dx
		=\int_{D_i}Z_{il}v_i\dx+o(1)=o(1),\qquad 0\le l\le n.
		\]
		Hence $\int_{\R^n}U^{p-1}Y_l^\infty w_0\,\dd y=0$ for $0\le l\le n$.
		
		For $\psi\in C_c^\infty(\R^n)$, take
		$\varphi(x)=\Lambda_i^{-(n-2)/2}\psi((x-Q_i)/\Lambda_i)$.
		Since $h_i/\Lambda_i\to\infty$ by \eqref{an:height},
		we have $\operatorname{supp}\varphi\subset\Om$ for sufficiently
		small $\varepsilon$ and
		$\norm\varphi_\mu^2=|\nabla\psi|_{2,\R^n}^2
		+\mu\Lambda_i^2|\psi|_{2,\R^n}^2=O(1)$.
		Applying \eqref{an:rescaled-tail} with
		$a=v_i+\sum_{l=0}^n c_{il}Y_{il}$ and $b=\varphi$ in
		\eqref{app:local-weak} and setting $x=Q_i+\Lambda_i y$, we obtain
		\[
		\begin{aligned}
			\int_{\R^n}\bigl(\nabla\widetilde v_i\cdot\nabla\psi
			+\mu\Lambda_i^2\widetilde v_i\psi\bigr)\,\dd y
			=(v_i,\varphi)_\mu
			&=\int_{\R^n}\omega_i^2\Big(v_i+\sum_{l=0}^n c_{il}Y_{il}\Big)\varphi\dx+o(1)\\
			&=p\int_{\R^n}U^{p-1}\Big(\widetilde v_i
			+\sum_{l=0}^n c_{il}Y_l^\infty\Big)\psi\,\dd y+o(1).
		\end{aligned}
		\]
		Since $\Lambda_i^2\le\varepsilon\to0$, passing to the limit gives
		\[
		-\Delta w_0=pU^{p-1}\Big(w_0+\sum_{l=0}^n d_lY_l^\infty\Big)
		\quad\text{in }\R^n.
		\]
		Testing this equation with $Y_m^\infty$ by density and using
		$-\Delta Y_m^\infty=pU^{p-1}Y_m^\infty$, we obtain by \eqref{an:modegram}
		\[
		\sum_{l=0}^n M_{lm}d_l
		=\int_{\R^n}\nabla w_0\cdot\nabla Y_m^\infty\,\dd y
		-p\int_{\R^n}U^{p-1}w_0Y_m^\infty\,\dd y=0,\qquad 0\le m\le n.
		\]
		Thus $d=0$ since $M$ is positive definite.
		By the nondegeneracy of $U$~\cite[Appendix]{BE},
		$w_0\in\operatorname{span}\{Y_0^\infty,\ldots,Y_n^\infty\}$.
		The orthogonality conditions imply $w_0=0$.
		Finally, taking $\varphi=v_i$ in \eqref{app:local-weak} and using
		\eqref{app:local-normalization} and \eqref{an:rescaled-tail}, we get
		\[
		\norm{v_i}_\mu^2
		=\int_{D_i}\omega_i^2v_i^2\dx
		+\sum_{l=0}^n c_{il}\int_{D_i} Z_{il}v_i\dx+o(1)
		=p\int_{\R^n}U^{p-1}\widetilde v_i^2\,\dd y+o(1)=o(1),
		\]
		contrary to \eqref{app:local-normalization} since $c_i\to0$.
	\end{proof}
	
	\section*{Acknowledgement}
	We used AI assistance in developing and checking some of the mathematical arguments.

\end{document}